\documentclass[10pt]{amsart}

\usepackage{iftex}\ifPDFTeX\pdfoutput=1\fi

\usepackage[text={420pt,660pt},centering]{geometry}

\usepackage{cancel}
\usepackage{graphicx}
\IfFileExists{MnSymbol.sty}{\usepackage{MnSymbol}}{\usepackage{amssymb}}
\usepackage{mathtools}
\usepackage[colorlinks=true, pdfstartview=Fit, linkcolor=blue, citecolor=blue, urlcolor=blue,pagebackref=false]{hyperref}
\usepackage{microtype}

\usepackage{bm}
\IfFileExists{dsfont.sty}{\usepackage{dsfont}}{}
\usepackage{mathrsfs}
\usepackage{xcolor}
\usepackage{tikz}
\usetikzlibrary{arrows.meta}
\IfFileExists{accents.sty}{\usepackage{accents}}{}

\IfFileExists{ulem.sty}{\usepackage[normalem]{ulem}}{}
\usepackage{needspace}

\definecolor{darkgreen}{rgb}{0,0.5,0}
\definecolor{darkblue}{rgb}{0,0,0.7}
\definecolor{darkred}{rgb}{0.9,0.1,0.1}

\newtheorem{proposition}{Proposition}
\newtheorem{theorem}[proposition]{Theorem}
\newtheorem{lemma}[proposition]{Lemma}
\newtheorem{corollary}[proposition]{Corollary}

\theoremstyle{definition}
\newtheorem{remark}[proposition]{Remark}
\theoremstyle{remark}

\theoremstyle{definition}

\numberwithin{equation}{section}
\numberwithin{proposition}{section}
\numberwithin{figure}{section}
\numberwithin{table}{section}

\newcommand{\E}{\mathbb{E}}

\newcommand{\C}{\mathcal{C}}

\newcommand{\img}{\mathrm{i}}

\renewcommand{\le}{\leqslant}
\renewcommand{\ge}{\geqslant}
\renewcommand{\leq}{\leqslant}
\renewcommand{\geq}{\geqslant}

\renewcommand{\subset}{\subseteq}

\newcommand{\1}{\mathbf{1}}

\DeclareMathOperator{\dist}{dist}
\DeclareMathOperator{\diam}{diam}
\DeclareMathOperator{\tr}{tr}

\newcommand{\la}{\left\langle}
\newcommand{\ra}{\right\rangle}

\newcommand{\n}{\mathbf{n}}

\ifdefined\accentset
  
\fi

\newcommand{\smallturnedsquare}[2]{\vcenter{\hbox{\rotatebox[origin=c]{45}{\scalebox{.78}{\mathsurround=0pt$#1\square$}}}}}
\DeclareRobustCommand{\tssquare}{\mathord{\mathpalette\smallturnedsquare{}}}

\hypersetup{pdftitle={Three- and four-point connectivities in the critical planar random-cluster model with q=4}}
\providecolor{ForestGreen}{cmyk}{0.91,0,0.88,0.12}

\author[H.-B. Chen]{Hong-Bin Chen}
\address[H.-B. Chen]{NYU-ECNU Institute of Mathematical Sciences, NYU Shanghai, Shanghai, China}
\email{hbc236@nyu.edu}

\author[J. Xia]{Jiaming Xia}
\address[J. Xia]{
Center for Mathematics and Interdisciplinary Sciences,
Fudan University (Primary) \& Shanghai Institute for Mathematics and Interdisciplinary Sciences (SIMIS) (Secondary),
Shanghai 200433, China
}
\email{xia@simis.cn}

\author[H. Zhou]{Haoyu Zhou}
\address[H. Zhou]{Shanghai Institute for Mathematics and Interdisciplinary Sciences (SIMIS),
Shanghai 200433, China
}
\email{26114020033@m.fudan.edu.cn}

\newcommand{\stackref}[2]{\stackrel{#2}{#1}}

\title[Three- and four-point connectivities in the critical random-cluster model]{Three- and four-point connectivities\\ in the critical planar random-cluster model with $q=4$}
\date{Dec.\ 21, 2026}

\begin{document}
\global\marginparwidth=79pt\relax
\begin{abstract}
We determine the normalized three- and four-point connectivities in the critical full-plane random-cluster model with cluster-weight $q=4$. The normalized two-point connectivity was determined in~\cite{FK4}. The ratio of the three-point probability to the square root of the product of the three pair probabilities converges to $2^{1/4}$. For the normalized four-point connectivity, we obtain an explicit algebraic function of the cross-ratio and its complex conjugate. We extend the transfer matrix method developed in~\cite{DCKLM} for the six-vertex model. Conditional on two marked vertices being connected, we study a height function on the double cover of the Riemann sphere branched at these vertices. We prove that this height converges to a Gaussian field that changes sign under sheet exchange. Averaging a cosine of the height gives the conditional probability that a third vertex belongs to the common cluster. Averaging a product of two such cosines gives the conditional probability that two further vertices are connected to each other.
\end{abstract}
\maketitle
\tableofcontents

\section{Introduction}
\label{sec:introduction}

In the critical planar Fortuin--Kasteleyn (FK) random-cluster model, the probability that three marked vertices belong to the same cluster is predicted to be asymptotic to a constant times the square root of the product of the three pair-connection probabilities. Indeed, if the limiting connection functions are conformally covariant with the same weight at each marked point, these weights cancel in the ratio. Since a M\"obius transformation can map any ordered triple of distinct points to any other, the ratio must be constant. 
For the cluster weight $q\in[1,4]$, a formula for this constant in terms of a three-point structure constant of conformal field theory was proposed in~\cite[(8)--(11), (16), (29) and Table~1]{DV}. At $q=4$, the prediction takes the explicit form $2^{1/4}$, as observed in~\cite[Section~4.6]{PRS}.
We prove this prediction on the square lattice for $q=4$.

For four points, conformal covariance leaves a function of the cross-ratio to be determined. We compute this function explicitly for $q=4$ and recover the prediction in~\cite[Section~4.6]{PRS} based on the four-spin functions for the Ashkin--Teller model~\cite[Section~3]{Zam}. For numerical results on four-point connectivities at general $q$, see also the conformal bootstrap analysis in~\cite[Section~4]{HJS}. For critical loop models, formulas for the bulk three- and four-point functions on the sphere were proposed in~\cite[(3)]{ACJNRSW} and~\cite[(10)]{CJJRSSWZ}, respectively.

After stating the main results in Subsection~\ref{sec:intro-model}, we give a fairly detailed sketch of the proofs. We explain how the Gaussian limits of the heights on the plane and on the double cover (Subsections~\ref{sec:intro-height} and~\ref{sec:intro-double-cover}) yield the three- and four-point formulas (Subsections~\ref{sec:proof-structure} and~\ref{sec:intro-four-point}). We then outline the proof of the Gaussian limit on the double cover in Subsection~\ref{sec:intro-proof-gaussian} and discuss the physics predictions and fusion in Subsection~\ref{sec:intro-remarks}.

\subsection{Model and main results}
\label{sec:intro-model}

On a finite subgraph $(V,E)$ of the square lattice, the FK measure~\cite{FK} with free boundary conditions assigns to a set $\omega\subset E$ of open edges the probability
\begin{equation*}
 \frac1{Z_{V,E,p,q}}p^{|\omega|}(1-p)^{|E|-|\omega|}q^{k(\omega)},
\end{equation*}
where $p\in(0,1)$, $q>0$, $k(\omega)$ is the number of connected components of $(V,\omega)$, including isolated vertices, and $Z_{V,E,p,q}$ is the normalizing constant. We call these components clusters. For $q=4$, the critical point is $p_{\mathrm c}=\sqrt q/(1+\sqrt q)=2/3$ by~\cite[Theorem~1]{BD}. At this point the infinite-volume measure is unique and almost surely has no infinite cluster~\cite[Theorems~2 and~3]{DST}.

Denote by $\phi_\delta$ the critical full-plane FK measure with $q=4$ on $\delta\mathbb Z^2$ and put $\phi:=\phi_1$. We identify $\mathbb R^2$ with $\mathbb C$. For vertices $x,y\in\delta\mathbb Z^2$, write $x\leftrightarrow y$ if $x,y$ belong to the same cluster. For $k\in\{3,4\}$ and pairwise distinct $z_1,\ldots,z_k\in\delta\mathbb Z^2$, we set
\begin{equation}
 R_{k,\delta}(z_1,\ldots,z_k):=
 \frac{\phi_\delta[z_1\leftrightarrow\cdots\leftrightarrow z_k]}
 {\displaystyle\prod_{1\leq i<j\leq k}\phi_\delta[z_i\leftrightarrow z_j]^{1/(k-1)}}.
 \label{eq:normalized-three-point-definition}
\end{equation}
The event in the numerator is that all $k$ vertices belong to the same cluster. Write $x_\delta$ for any vertex of $\delta\mathbb Z^2$ tending to $x\in\mathbb C$ as $\delta\downarrow0$.

For $\alpha,\beta,\gamma>0$, define
\begin{equation}
 \mathbf f(\alpha,\beta,\gamma):=
 \frac12\sum_{\mathrm{cyc}}\left[
 \frac{1}{(\beta\gamma)^{1/8}}
 \sqrt{1+\sqrt{\tfrac{\alpha+\beta+\gamma}{2\alpha}}}
 -\frac12\left(\frac{\alpha}{\beta\gamma}\right)^{1/4}
 \right],
 \label{eq:four-point-function}
\end{equation}
where the sum runs over the three cyclic permutations of $(\alpha,\beta,\gamma)$.
We write 
\begin{align*}
    z_{ij}:=z_i-z_j\qquad\text{and}\qquad z_{ij,kl}=(z_i-z_j)(z_k-z_l).
\end{align*}
\begin{theorem}
\label{thm:completed-three-point-limit}
For pairwise distinct marked points in $\mathbb C$, we have
\begin{align*}
 \lim_{\delta\downarrow0}R_{3,\delta}(z_{1,\delta},z_{2,\delta},z_{3,\delta})
 =2^{1/4},\quad\text{and}\quad
 \lim_{\delta\downarrow0}R_{4,\delta}(z_{1,\delta},z_{2,\delta},z_{3,\delta},z_{4,\delta})
 =(\alpha\beta\gamma)^{1/12}\mathbf f(\alpha,\beta,\gamma),
\end{align*}
where $\alpha=|z_{12,34}|$, $\beta=|z_{13,24}|$, and $\gamma=|z_{14,23}|$.
Both convergences are locally uniform.
\end{theorem}

The second limit depends only on the cross-ratio $\eta:=z_{12,34}/z_{13,24}$. Indeed, $\alpha/\beta=|\eta|$, $\gamma/\beta=|1-\eta|$ and $\mathbf f$ is homogeneous of degree $-1/4$.
One may equivalently normalize the connection probabilities by a single two-point function at unit distance.

\begin{corollary}
\label{cor:explicit-normalization}
For pairwise distinct marked points in $\mathbb C$, we have
\begin{gather*}
 \lim_{\delta\downarrow0}
 \frac{\phi_\delta[z_{1,\delta}\leftrightarrow z_{2,\delta}]}{\phi_\delta[0_\delta\leftrightarrow1_\delta]}
 =|z_{12}|^{-1/4},\qquad
 \lim_{\delta\downarrow0}
 \frac{\phi_\delta[z_{1,\delta}\leftrightarrow z_{2,\delta}\leftrightarrow z_{3,\delta}]}{\phi_\delta[0_\delta\leftrightarrow1_\delta]^{3/2}}
 =\frac{2^{1/4}}{|z_{12}z_{13}z_{23}|^{1/8}},\\
 \lim_{\delta\downarrow0}
 \frac{\phi_\delta[z_{1,\delta}\leftrightarrow z_{2,\delta}\leftrightarrow z_{3,\delta}\leftrightarrow z_{4,\delta}]}{\phi_\delta[0_\delta\leftrightarrow1_\delta]^2}
 =\mathbf f(\alpha,\beta,\gamma).
\end{gather*}
All three convergences are locally uniform in the marked points.
\end{corollary}

We also obtain the limits for two pairs in distinct clusters. Suppressing the mesh subscripts on the vertices, we have, locally uniformly,
\begin{equation}
 \lim_{\delta\downarrow0}
 \frac{\phi_\delta[z_1\leftrightarrow z_2,\,z_3\leftrightarrow z_4,\,z_1\not\leftrightarrow z_3]}{\phi_\delta[0_\delta\leftrightarrow1_\delta]^2}
 =\frac{1}{(\beta\gamma)^{1/8}}\sqrt{1+\sqrt{\tfrac{\alpha+\beta+\gamma}{2\alpha}}}-\mathbf f(\alpha,\beta,\gamma).
 \label{eq:four-two-clusters}
\end{equation}
The other two limits follow by permutation.

We recover the first limit in Corollary~\ref{cor:explicit-normalization}, proved in~\cite[Proposition~1.3]{FK4}. Together with Theorem~\ref{thm:completed-three-point-limit}, it gives the second and third by~\eqref{eq:normalized-three-point-definition}.
At $q=4$ the scaling dimension is $1/8$. More precisely, by~\cite[Theorem~1.2 and Proposition~1.3]{FK4}, we have
\begin{equation*}
 \phi_\delta[0_\delta\leftrightarrow1_\delta]=\delta^{1/4+o(1)}\qquad\text{as }\delta\downarrow0.
\end{equation*}
The scaling analyses in~\cite{CNS,SS}, taking into account the marginally irrelevant dilution field, predict a multiplicative correction of order $(\log(1/\delta))^{-1/8}$ to $\delta^{1/4}$. Our normalization does not require a proof of this prediction. 

\smallskip
\textbf{Potts spins.}
In the Edwards--Sokal coupling~\cite{ES}, color each FK cluster independently with a uniform pair $(\sigma_\delta,\tau_\delta)\in\{-1,1\}^2$. Denote the law of the resulting critical full-plane four-state Potts model by $\mu_\delta^{\rm Potts}$ and put $\rho_\delta:=\sigma_\delta\tau_\delta$. Each of $\sigma_\delta,\tau_\delta,\rho_\delta$ is a two-state fuzzy Potts spin. Averaging over clusters and colors, we obtain for $S_\delta\in\{\sigma_\delta,\tau_\delta,\rho_\delta\}$
\begin{align*}
 \mu_\delta^{\rm Potts}[S_\delta(x)S_\delta(y)]=\phi_\delta[x\leftrightarrow y]
 \qquad\text{and}\qquad
 \mu_\delta^{\rm Potts}[\sigma_\delta(a)\rho_\delta(z)\tau_\delta(b)]=\phi_\delta[a\leftrightarrow z\leftrightarrow b].
\end{align*}
Each product equals one when its vertices lie in one cluster. Otherwise some cluster carries a single centered factor. For a single spin, $\mu_\delta^{\rm Potts}[S_\delta(a)S_\delta(z)S_\delta(b)]=0$ by symmetry. For the general relation between connectivities and spin correlations, see~\cite[(19)--(22)]{DVspin}.

The scaling limits of the multi-point functions and of the magnetization field of a single spin were determined in~\cite[Remark~2.1 and Theorems~2.2 and~2.3]{CX}.

\smallskip

We first explain the three-point formula. For distinct $a,z,b\in\delta\mathbb Z^2$, conditioning on $a\leftrightarrow b$ gives
\begin{equation}
 R_{3,\delta}(a,z,b)
 =\phi_\delta[a\leftrightarrow z\mid a\leftrightarrow b]
 \left(\frac{\phi_\delta[a\leftrightarrow b]}
 {\phi_\delta[a\leftrightarrow z]\phi_\delta[z\leftrightarrow b]}\right)^{1/2}.
 \label{eq:intro-factorization}
\end{equation}
The three pair probabilities inside $(\cdots)^{1/2}$ involve ordinary six-vertex height differences, which we study using the breakthrough in~\cite{DCKLM}, restated as Theorem~\ref{thm:DCKLM-full-plane-input}. For the conditional probability $\phi_\delta[a\leftrightarrow z\mid a\leftrightarrow b]$, we need a height on the double cover branched at $a,b$. Its scaling limit is stated in Theorem~\ref{thm:intro-odd}. In the following two subsections, we describe the background for and state these two theorems.

\subsection[The height coupling and the Gaussian limit on the plane]{The height coupling and the Gaussian limit on the plane~\cite{DCKLM}}
\label{sec:intro-height}

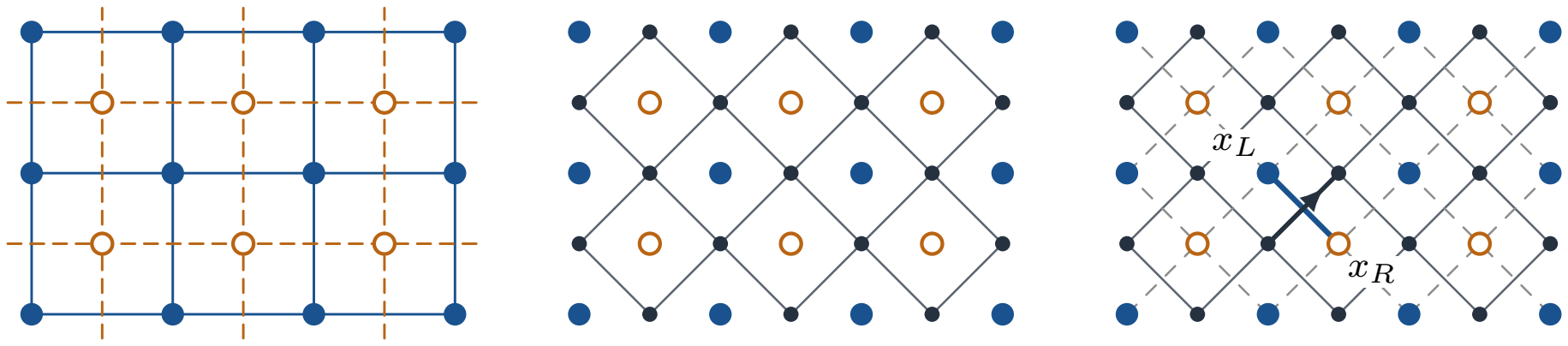
\begin{figure}[htbp]
\centering
\begin{tikzpicture}[x=1.09cm,y=1.09cm,line cap=round,line join=round,font=\footnotesize]
\definecolor{primalBlue}{RGB}{25,82,142}
\definecolor{dualGold}{RGB}{185,100,18}
\definecolor{medialInk}{RGB}{38,49,64}
\tikzset{primaldot/.style={circle,fill=primalBlue,inner sep=1.75pt},
  dualdot/.style={circle,draw=dualGold,fill=white,line width=.8pt,inner sep=1.6pt},
  middot/.style={circle,fill=medialInk,inner sep=1.18pt}}
\foreach \panel/\shift in {1/0,2/4.23,3/8.46}{
 \begin{scope}[xshift=\shift cm]
 \ifnum\panel=1
  \foreach \i in {0,...,3}{\draw[primalBlue,line width=.55pt] (\i,0)--(\i,2);}
  \foreach \j in {0,...,2}{\draw[primalBlue,line width=.55pt] (0,\j)--(3,\j);}
  \foreach \i in {.5,1.5,2.5}{\draw[dualGold,densely dashed,line width=.55pt] (\i,-.17)--(\i,2.17);}
  \foreach \j in {.5,1.5}{\draw[dualGold,densely dashed,line width=.55pt] (-.17,\j)--(3.17,\j);}
  \node at (1.5,-.48) {(a) Primal and dual\quad$\mathbb Z^2,\ \mathbb Z^{2,*}$};
 \else
  \foreach \i in {0,1,2}{\foreach \j in {0,1}{
   \draw[medialInk!75,line width=.48pt] (\i+.5,\j)--(\i+1,\j+.5)--(\i+.5,\j+1)--(\i,\j+.5)--cycle;
  }}
  \ifnum\panel=2
   \node at (1.5,-.48) {(b) Medial\quad$\mathbb Z^{2,\times}$};
  \else
   \foreach \i in {0,1,2}{\foreach \j in {0,1}{
    \draw[black!45,dashed,line width=.47pt] (\i,\j)--(\i+1,\j+1) (\i+1,\j)--(\i,\j+1);
   }}
   \draw[primalBlue,line width=1.2pt] (1,1)--(1.5,.5);
   \draw[medialInk,line width=1pt] (1,.5)--(1.5,1);
   \draw[medialInk,line width=.95pt,-{Latex[length=5.5pt,width=4.6pt]}] (1,.5)--(1.40,.9);
   \node[inner sep=1pt,fill=white] at (.77,1.20) {$x_L$};
   \node[inner sep=1pt,fill=white] at (1.74,.30) {$x_R$};
   \node at (1.5,-.48) {(c) Incidence\quad$\mathbb Z^{2,\tssquare}$};
  \fi
  \foreach \i in {.5,1.5,2.5}{\foreach \j in {0,1,2}{\node[middot] at (\i,\j) {};}}
  \foreach \i in {0,1,2,3}{\foreach \j in {.5,1.5}{\node[middot] at (\i,\j) {};}}
 \fi
 \foreach \i in {0,...,3}{\foreach \j in {0,1,2}{\node[primaldot] at (\i,\j) {};}}
 \foreach \i in {.5,1.5,2.5}{\foreach \j in {.5,1.5}{\node[dualdot] at (\i,\j) {};}}
 \end{scope}
}
\end{tikzpicture}
\caption{Blue dots mark primal vertices, open circles mark dual vertices and black dots mark medial vertices. In (c), moving from $x_R$ to $x_L$ crosses the arrow from right to left.}
\label{fig:intro-three-lattices}
\end{figure}

\leavevmode We denote the vertex sets of the primal, dual, medial and incidence lattices by $\delta\mathbb Z^2$, $\delta\mathbb Z^{2,*}$, $\delta\mathbb Z^{2,\times}$ and $\delta\mathbb Z^{2,\tssquare}$, respectively~\cite[(1.10)]{CK}. On the unit lattice we use the conventions, as illustrated in Figure~\ref{fig:intro-three-lattices},
\begin{equation*}
 \mathbb Z^{2,*}:=\mathbb Z^2+(\tfrac12,\tfrac12),\qquad
 \mathbb Z^{2,\times}:=\big(\mathbb Z^2+(\tfrac12,0)\big)\cup\big(\mathbb Z^2+(0,\tfrac12)\big),\qquad\text{and}\qquad
 \mathbb Z^{2,\tssquare}:=\mathbb Z^2\cup\mathbb Z^{2,*}.
\end{equation*}

\begin{figure}[htbp]
\centering
\begin{tikzpicture}[x=1cm,y=1cm,font=\footnotesize,line cap=round]
\definecolor{iceInk}{RGB}{38,49,64}
\foreach \k/\rev/\kind/\value in {0/0/a/1,1/1/a/1,2/0/b/1,3/1/b/1,4/0/c/2,5/1/c/2}{
 \begin{scope}[xshift={(\k*1.95+floor(\k/2)*.35)*1cm}]
  \foreach \angle/\idx in {45/0,135/1,225/2,315/3}{
   \pgfmathtruncatemacro{\inward}{mod(\rev+(\k<2 ? (\idx==1 || \idx==2) : (\k<4 ? (\idx==0 || \idx==1) : mod(\idx,2))),2)}
   \draw[iceInk,line width=.82pt] (0,0)--(\angle:.79);
   \ifnum\inward=1
    \draw[iceInk,line width=.82pt,-{Latex[length=5.9pt,width=5pt]}] (\angle:.79)--(\angle:.24);
   \else
    \draw[iceInk,line width=.82pt,-{Latex[length=5.9pt,width=5pt]}] (0,0)--(\angle:.56);
   \fi
  }
  \fill[iceInk] (0,0) circle[radius=1.6pt];
  \node at (0,-.98) {$\mathbf{\kind}=\value$};
 \end{scope}
}
\end{tikzpicture}
\caption{The six local configurations and their weights.}
\label{fig:intro-ice}
\end{figure}
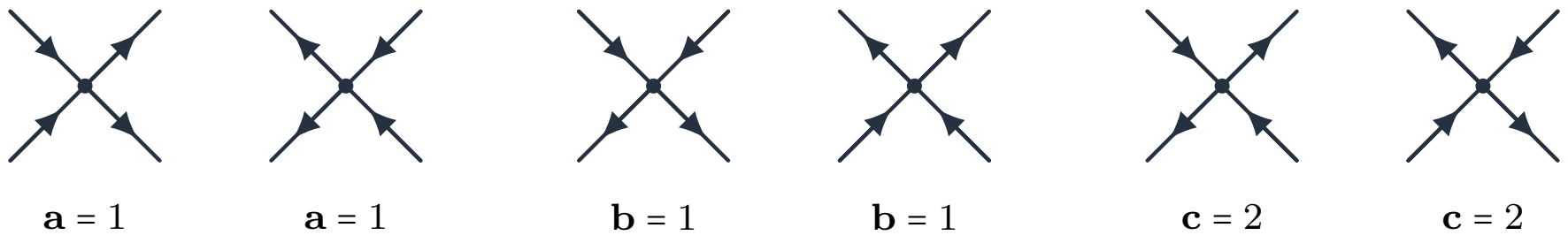

\textbf{The six-vertex model.}
Write $\omega^{\rm 6V}$ for an orientation of the edges of $\delta\mathbb Z^{2,\times}$ satisfying the \emph{ice rule}. At every medial vertex $m$, exactly two arrows point in and two point out. We use the weights $(\mathbf a,\mathbf b,\mathbf c)=(1,1,2)$~\cite[(1.16)]{CK}. The local weight at $m\in \delta\mathbb Z^{2,\times}$ is 
\begin{equation*}
 \mathsf w_m(\omega^{\rm 6V}):=
 \begin{cases}
 1 &\text{if the two incoming edges at $m$ are adjacent},\\
 2 &\text{if the two incoming edges at $m$ are opposite}.
 \end{cases}
\end{equation*}
Figure~\ref{fig:intro-ice} shows the six possibilities. On the medial torus of period $2n$ in each direction, an ice configuration has probability proportional to $\prod_m\mathsf w_m(\omega^{\rm 6V})$. We denote the local limit as $n\to\infty$ by $\nu_\delta^{\rm 6V}$. Its existence was proved in~\cite[Theorem~1.1(i)]{Lis}. See also~\cite[Theorem~2.2 and the discussion following (6)]{DCKLM}.

\textbf{The height function.} Define $h_\delta:\delta\mathbb Z^{2,\tssquare}\to\mathbb Z$ by $h_\delta(0)=0$ and $h_\delta(x_L)-h_\delta(x_R)=1$ for the face centers to the left and right of each arrow; see Figure~\ref{fig:intro-three-lattices}(c). The ice rule gives zero total increment around each medial vertex, hence path independence in the plane. Thus $h_\delta$ is even on primal vertices and odd on dual vertices, and its increments determine the arrows.

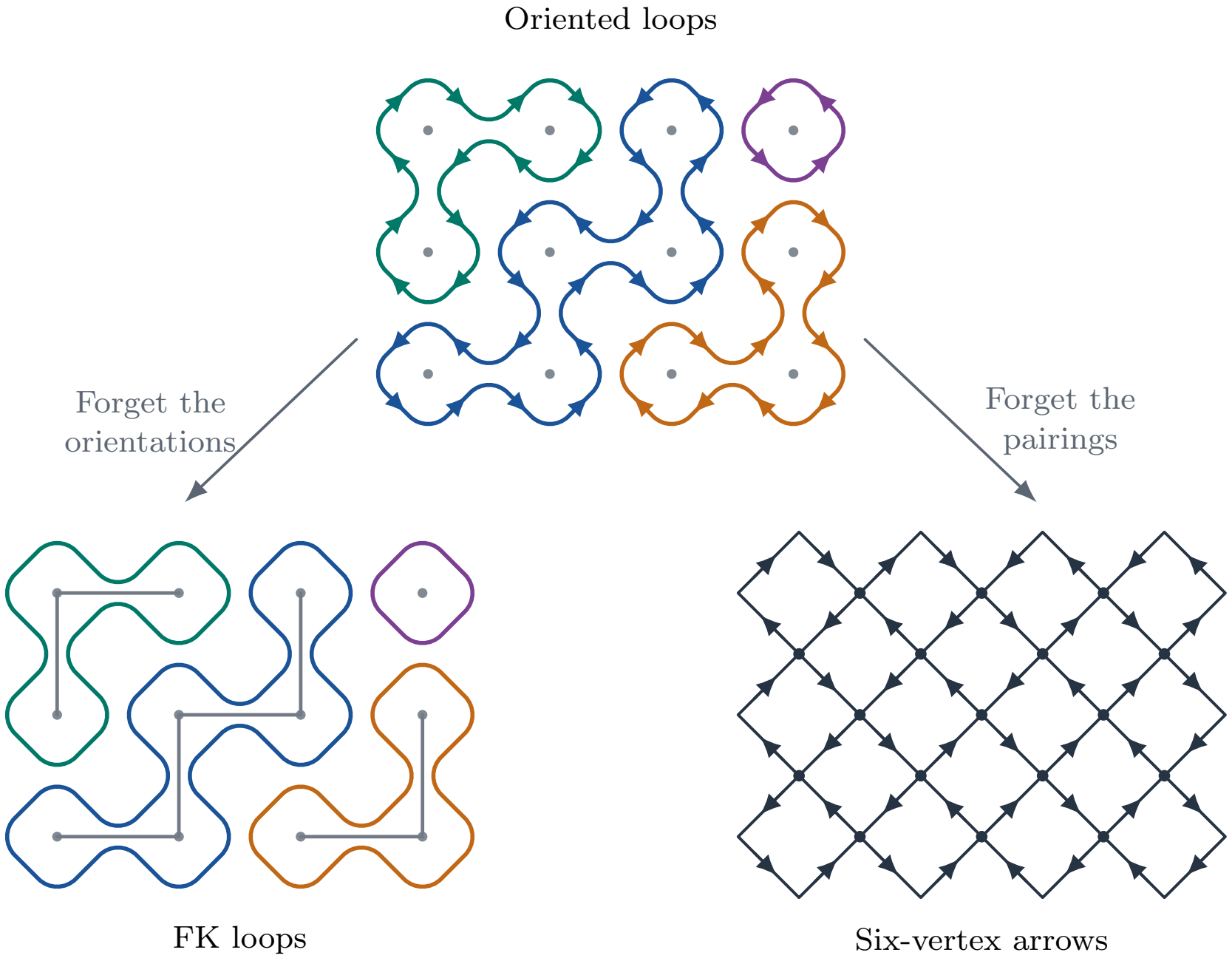
\begin{figure}[htbp]
\centering
\begin{tikzpicture}[x=1cm,y=1cm,font=\footnotesize,line cap=round,line join=round]
\definecolor{ocean}{RGB}{26,83,152}
\definecolor{pine}{RGB}{0,121,104}
\definecolor{amber}{RGB}{193,104,22}
\definecolor{plum}{RGB}{124,64,146}
\definecolor{ink}{RGB}{38,51,67}
\foreach \panel/\dx/\dy in {0/0/4.14,1/-3.32/0,2/3.32/0}{
 \begin{scope}[shift={(\dx,\dy)},scale=1.09]
 \ifnum\panel<2
  \foreach \x in {0,...,3}{\foreach \y in {0,1,2}{\fill[ink!58] (\x,\y) circle[radius=1.15pt];}}
  \ifnum\panel=1
   \draw[ink!65,line width=.9pt] (0,0)--(1,0)--(1,1)--(2,1)--(2,2)
    (0,1)--(0,2)--(1,2) (2,0)--(3,0)--(3,1);
  \fi
  \draw[ocean,line width=1.05pt,rounded corners=6.7pt] (0.5,0)--(0,0.5)--(-0.5,0)--(0,-0.5)--(0.5,0)--(1,-0.5)--(1.5,0)--(1,0.5)--(1.5,1)--(2,0.5)--(2.5,1)--(2,1.5)--(2.5,2)--(2,2.5)--(1.5,2)--(2,1.5)--(1.5,1)--(1,1.5)--(0.5,1)--(1,0.5)--cycle;
  \draw[pine,line width=1.05pt,rounded corners=6.7pt] (0,0.5)--(-0.5,1)--(0,1.5)--(-0.5,2)--(0,2.5)--(0.5,2)--(1,2.5)--(1.5,2)--(1,1.5)--(0.5,2)--(0,1.5)--(0.5,1)--cycle;
  \draw[amber,line width=1.05pt,rounded corners=6.7pt] (3,0.5)--(2.5,1)--(3,1.5)--(3.5,1)--(3,0.5)--(3.5,0)--(3,-0.5)--(2.5,0)--(2,-0.5)--(1.5,0)--(2,0.5)--(2.5,0)--cycle;
  \draw[plum,line width=1.05pt,rounded corners=6.7pt] (3.5,2)--(3,2.5)--(2.5,2)--(3,1.5)--cycle;
 \else
  \foreach \x in {0,...,3}{\foreach \y in {0,1,2}{
    \draw[ink,line width=.74pt] (\x+.5,\y)--(\x,\y+.5)--(\x-.5,\y)--(\x,\y-.5)--cycle;
  }}
  \foreach \x in {.5,1.5,2.5}{\foreach \y in {0,1,2}{\fill[ink] (\x,\y) circle[radius=1.35pt];}}
  \foreach \x in {0,1,2,3}{\foreach \y in {.5,1.5}{\fill[ink] (\x,\y) circle[radius=1.35pt];}}
 \fi
 \ifnum\panel=1\else
  \foreach \x/\y/\hue/\orient in {0/0/ocean/1,1/0/ocean/1,1/1/ocean/1,2/1/ocean/1,2/2/ocean/1,0/1/pine/-1,0/2/pine/-1,1/2/pine/-1,2/0/amber/-1,3/0/amber/-1,3/1/amber/-1,3/2/plum/1}{
   \ifnum\panel=2\def\hue{ink}\fi
   \begin{scope}[shift={(\x,\y)}]
    \foreach \ang in {0,90,180,270}{
     \begin{scope}[rotate=\ang]
     \ifnum\orient=1
      \draw[\hue,line width=.72pt,-{Latex[length=5.4pt,width=4.65pt]}] (.37,.13)--(.18,.32);
     \else
      \draw[\hue,line width=.72pt,-{Latex[length=5.4pt,width=4.65pt]}] (.13,.37)--(.32,.18);
     \fi
     \end{scope}
    }
   \end{scope}
  }
 \fi
 \end{scope}
}
\node at (1.635,7.30) {Oriented loops};
\node at (-1.685,-.92) {FK loops};
\node at (4.955,-.92) {Six-vertex arrows};
\draw[ink!75,line width=.7pt,-{Latex[length=6pt]}] (-.64,4.45)--(-2.18,2.99)
 node[midway,left=5pt,align=center] {Forget the\\orientations};
\draw[ink!75,line width=.7pt,-{Latex[length=6pt]}] (3.91,4.45)--(5.45,2.99)
 node[midway,right=5pt,align=center] {Forget the\\pairings};
\end{tikzpicture}
\caption{The two projections of an oriented loop configuration. On the left, the gray segments are open primal edges. On the right, the two turns at each interior medial vertex have been replaced by the four incident arrows.}
\label{fig:intro-bkw}
\end{figure}

\smallskip
\textbf{The Baxter--Kelland--Wu coupling.}
Sample $\omega$ from $\phi_\delta$ and open the duals of the closed edges. At each medial vertex, pair the two medial edges on each side of the open primal or dual edge. The resulting loops $\mathcal L_\delta$ separate primal and dual clusters; see Figure~\ref{fig:intro-bkw}.

Orient the loops independently and uniformly, writing $\boldsymbol{\epsilon}_\ell=+1$ for counterclockwise and $-1$ for clockwise. For integrable $F$, we set
\begin{equation}
 \E_\delta[F]
 :=\phi_\delta\!\left[\mathbb E_{\boldsymbol{\epsilon}}[F\mid\omega]\right],
 \label{eq:intro-six-vertex-expectation}
\end{equation}
where the inner expectation averages the signs at fixed $\omega$. For bounded functions $F$ of the FK configuration and $G$ of the arrows, we have
\begin{equation*}
 \E_\delta[F(\omega)]=\phi_\delta[F]
 \qquad\text{and}\qquad
 \E_\delta[G(\omega^{\rm 6V})]=\int G\,\mathrm d\nu_\delta^{\rm 6V}.
\end{equation*}
The first identity follows from the construction. The second is the Baxter--Kelland--Wu correspondence~\cite{BKW}. See Figure~\ref{fig:intro-bkw}, \cite[Section~3.2, (18)]{DCKLM} and~\cite[proof of Theorem~3.1]{FK4}.

The two orientations account for the loop weight $\sqrt q=2$. The local weight $\mathsf w_m$ counts noncrossing pairings of incoming with outgoing edges, one for adjacent incoming edges and two for opposite ones.

Let $h$ be the full-plane Gaussian free field, defined modulo constants, with covariance $-\frac1{\pi^2}\log|x-y|$. Throughout, we denote by $\la\cdot,\cdot\ra$ the pairing of a distribution with a suitable test function. Then, for bounded compactly supported measurable $f,g$ of integral zero, we have
\begin{equation}\label{e.GFF_cov}
 \mathbb E[\langle h,f\rangle\langle h,g\rangle]
 =-\frac1{\pi^2}\iint_{\mathbb C^2}f(x)g(y)\log|x-y|\,\mathrm dx\,\mathrm dy.
\end{equation}
Below is the part of~\cite[Theorem~2.8]{DCKLM} that we use (also see Definition~2.7(i)--(ii) therein).

\begin{theorem}[{\cite{DCKLM}}]
\label{thm:DCKLM-full-plane-input}

Extend $h_\delta$ constantly over each medial face and put $h_\delta(f):=\int_{\mathbb C} f h_\delta$. Under $\nu_\delta^{\rm 6V}$, for any finite collection of bounded compactly supported measurable functions $f_i$ of integral zero, we have
\begin{equation*}
 \big(h_\delta(f_i)\big)_{i=1}^k
 \ \xrightarrow[\delta\downarrow0]{\rm law}\
 \big(\langle h,f_i\rangle\big)_{i=1}^k.
\end{equation*}
For $2n$ distinct points $x_i,y_i\in\mathbb C$ and medial face centers $x_{i,\delta}\to x_i$, $y_{i,\delta}\to y_i$, we have
\begin{equation}
 \lim_{\delta\downarrow0}\E_\delta\!\left[
 \prod\nolimits_{i=1}^n\big(h_\delta(x_{i,\delta})-h_\delta(y_{i,\delta})\big)\right]
 =\sum\nolimits_{\mathcal P}\,\prod\nolimits_{\{i,j\}\in\mathcal P}
 \left(-\frac1{\pi^2}\log\frac{|x_i-x_j|\,|y_i-y_j|}{|x_i-y_j|\,|y_i-x_j|}\right),
 \label{eq:intro-plane-increments}
\end{equation}
locally uniformly. The sum runs over all pairings $\mathcal P$ of $\{1,\ldots,n\}$ and is zero for odd $n$.
\end{theorem}

Let us explain how pair probabilities inside $(\cdots)^{1/2}$ in~\eqref{eq:intro-factorization} can be computed using this theorem.
For distinct $x,y\in\delta\mathbb Z^2$, $h_\delta(x)-h_\delta(y)$ is a sum of independent uniform signs, one per loop separating $x$ and $y$. Averaging over the orientations gives, for $t\in\mathbb R$,
\begin{equation}
 \mathbb E_{\boldsymbol{\epsilon}}\left[\cos\big(t(h_\delta(x)-h_\delta(y))\big)\mid\omega\right]
 =\prod_{\ell\text{ separating }x,y}\cos t.
 \label{eq:intro-pair-cosine}
\end{equation}
At $t=\pi/2$ only the empty product survives. Since $x\leftrightarrow y$ precisely when no loop separates $x$ from $y$, we obtain
\begin{equation}\label{e.intro_phixtoy}
 \phi_\delta[x\leftrightarrow y]
 =\E_\delta\!\left[\cos\!\left(\tfrac\pi2(h_\delta(x)-h_\delta(y))\right)\right].
\end{equation}
However, $h$ does not make sense pointwise, so we will first average the heights over disks, which will be explained in Subsection~\ref{sec:proof-structure}. The conditional probability $\phi_\delta[a\leftrightarrow z\mid a\leftrightarrow b]$ in~\eqref{eq:intro-factorization} poses a further difficulty. Since $\phi_\delta[a_\delta\leftrightarrow b_\delta]\to0$ for $a\ne b$, Theorem~\ref{thm:DCKLM-full-plane-input} alone gives no conditional limit and we need the construction explained in the following subsection.

\subsection[The Gaussian limit on the double cover]{The Gaussian limit on the double cover}
\label{sec:intro-double-cover}

\leavevmode Condition on $a\leftrightarrow b$ and let $C_{a\leftrightarrow b}$ be their common cluster. In the six-vertex representation of this event, crossing a cut from $a$ to $b$ reverses the sign of a height increment (Subsection~\ref{sec:intro-proof-gaussian}). We record the sign by changing sheets.

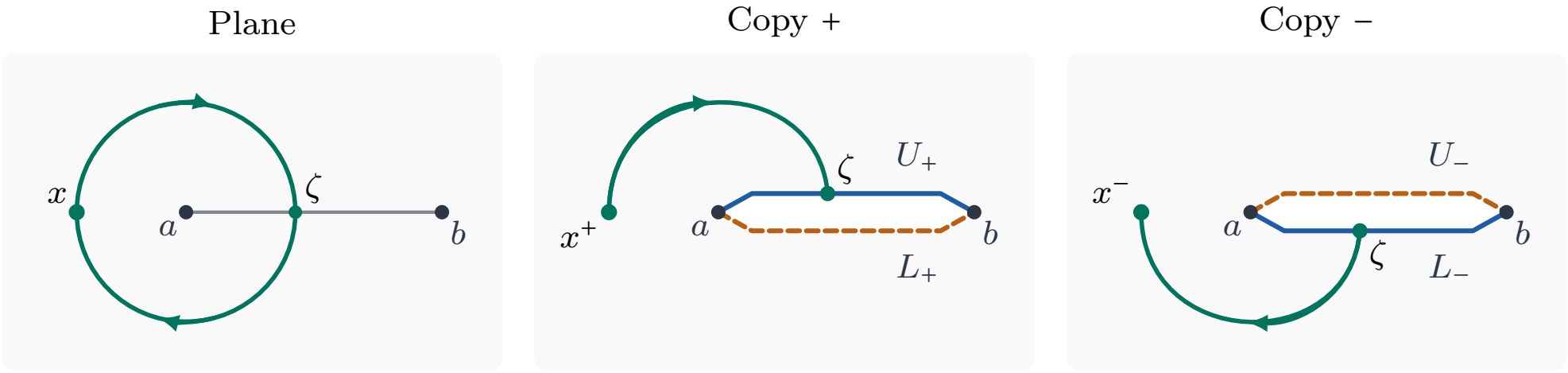
\begin{figure}[htbp]
\centering
\begin{tikzpicture}[x=1cm,y=1cm,line cap=round,line join=round,font=\footnotesize]
\definecolor{bankBlue}{RGB}{32,92,165}
\definecolor{bankGold}{RGB}{185,96,21}
\definecolor{route}{RGB}{0,116,92}
\definecolor{edgeInk}{RGB}{44,54,69}
\tikzset{firstbank/.style={draw=bankBlue,line width=1.15pt},
 secondbank/.style={draw=bankGold,line width=1.15pt,dash pattern=on 2.8pt off 1.6pt},
 track/.style={draw=route,line width=1.05pt},
 travel/.style={track,-{Latex[length=5pt,width=4.2pt]}}}
\foreach \j/\off/\name in {0/0/Plane,1/4.43/+,2/8.86/-}{
 \begin{scope}[xshift=\off cm]
  \fill[edgeInk!3,rounded corners=3pt] (-1.53,-1.32) rectangle (2.63,1.32);
  \node at (.55,1.58) {\ifnum\j=0 Plane\else Copy $\name$\fi};
  \ifnum\j=0
   \draw[edgeInk!60,thick] (0,0)--(2.13,0);
   \draw[track] (0,0) circle[radius=.91];
   \draw[travel] (-.22,.883) arc[start angle=104,end angle=75,radius=.91];
   \draw[travel] (.22,-.883) arc[start angle=-76,end angle=-105,radius=.91];
   \node[above left,inner sep=2pt] at (-.91,0) {$x$};
   \node[above right,inner sep=2pt] at (.91,0) {$\zeta$};
   \fill[route] (.91,0) circle[radius=1.6pt];
  \else
   \fill[white] (0,0)--(.28,.155)--(1.85,.155)--(2.13,0)--(1.85,-.155)--(.28,-.155)--cycle;
   \ifnum\j=1
    \draw[firstbank] (0,0)--(.28,.155)--(1.85,.155)--(2.13,0);
    \draw[secondbank] (0,0)--(.28,-.155)--(1.85,-.155)--(2.13,0);
    \draw[track] (-.91,0) .. controls (-.91,1.17) and (.82,1.21) .. (.91,.155);
    \draw[travel] (-.91,0) .. controls (-.91,.585) and (-.4775,.8875) .. (-.03375,.915625);
    \fill[route] (.91,.155) circle[radius=1.8pt];
    \node[above right,inner sep=2pt] at (.91,.155) {$\zeta$};
    \node[below left,inner sep=2pt] at (-.91,0) {$x^+$};
   \else
    \draw[secondbank] (0,0)--(.28,.155)--(1.85,.155)--(2.13,0);
    \draw[firstbank] (0,0)--(.28,-.155)--(1.85,-.155)--(2.13,0);
    \draw[track] (.91,-.155) .. controls (.82,-1.21) and (-.91,-1.17) .. (-.91,0);
    \draw[travel] (.91,-.155) .. controls (.865,-.6825) and (.41,-.93625) .. (-.03375,-.915625);
    \fill[route] (.91,-.155) circle[radius=1.8pt];
    \node[below right,inner sep=2pt] at (.91,-.155) {$\zeta$};
    \node[above left,inner sep=2pt] at (-.91,0) {$x^-$};
   \fi
   \node[above=2pt,edgeInk] at (1.66,.155) {$U_{\name}$};
   \node[below=2pt,edgeInk] at (1.66,-.155) {$L_{\name}$};
  \fi
  \fill[route] (-.91,0) circle[radius=1.9pt];
  \fill[edgeInk] (0,0) circle[radius=1.7pt] (2.13,0) circle[radius=1.7pt];
  \node[below left,inner sep=1.8pt,edgeInk] at (0,0) {$a$};
  \node[below right,inner sep=1.8pt,edgeInk] at (2.13,0) {$b$};
 \end{scope}
}
\end{tikzpicture}
\caption{A circuit around $a$ and its lift starting at $x^+$. At $\zeta$ the green path leaves the $+$ copy through $U_+$ and continues in the $-$ copy through $L_-$. It ends at $x^-=\iota x^+$. The solid banks are glued to each other, as are the dashed banks.}
\label{fig:intro-slit}
\end{figure}

\smallskip
\textbf{The double cover.} Slit two copies of $\widehat{\mathbb C}=\mathbb C\cup\{\infty\}$ along $[a,b]$. Glue the upper bank $U_\pm$ of each copy to the lower bank $L_\mp$ of the other at matching planar points, as in Figure~\ref{fig:intro-slit}. 
Denote the double cover by $\Sigma_{a,b}$, which is basically the Riemann surface for the function $x\mapsto \sqrt{(x-a)/(x-b)}$.
Write $\mathsf{proj}:\Sigma_{a,b}\to\widehat{\mathbb C}$ for the projection of the resulting surface. The sheet exchange $\iota$ fixes the unique lifts of $a,b$ and interchanges the two lifts $x^\pm$ of every other point. In the interior of the slit, $x^\pm$ denotes the point on the upper bank of the $\pm$ copy. We write $\widetilde x$ for a chosen lift. A circuit around $a$ alone exchanges the lifts. 

For $x\in\mathbb C\setminus[a,b]$ we set
\begin{equation}
 w(x^\pm):=\pm\sqrt{\frac{x-a}{x-b}},
 \label{eq:intro-cover-coordinate}
\end{equation}
where the square root has positive real part. Its opposite boundary values on the slit make $w$ continuous across the glued banks. Thus $w$ is a coordinate on the cover with $w(a)=0$, $w(b)=\infty$, $w(\infty^\pm)=\pm1$ and $w(\iota\widetilde x)=-w(\widetilde x)$.

For each $\ell\in\mathcal L_\delta$, let $D_\ell$ be the component of $\widehat{\mathbb C}\setminus\ell$ disjoint from $C_{a\leftrightarrow b}$. This disk contains neither branch point, so it lifts to two disks $D_\ell^\pm$ exchanged by $\iota$. Label them once for all observations, independently of the signs. Given $\omega$, take independent uniform signs $\boldsymbol{\epsilon}_\ell$ and define $H_\delta$ at lifts of finite points off the medial loops by
\begin{equation}
 H_\delta(\widetilde x):=\sum_{\ell\in\mathcal L_\delta}\boldsymbol{\epsilon}_\ell
 \big(\1_{D_\ell^+}(\widetilde x)-\1_{D_\ell^-}(\widetilde x)\big).
 \label{eq:intro-signed-height}
\end{equation}
Only loops separating $x$ from $C_{a\leftrightarrow b}$ contribute, each with a uniform sign. Thus $H_\delta$ vanishes above the common cluster and changes sign under $\iota$. For a third primal vertex $z$, averaging as in~\eqref{eq:intro-pair-cosine} gives
\begin{equation}
 \mathbb E_{\boldsymbol{\epsilon}}\left[\cos\left(\tfrac\pi2 H_\delta(z^\pm)\right)\Bigm|\omega\right]
 =\prod_{\ell:\,z\in D_\ell}\cos(\tfrac\pi2)
 =\1_{\{z\in C_{a\leftrightarrow b}\}}.
 \label{eq:intro-sign-average}
\end{equation}
The product is empty precisely when no loop separates $z$ from $C_{a\leftrightarrow b}$. For any integrable observable $F$ of the configuration and the signs on $\{a\leftrightarrow b\}$, set
\begin{equation}
 \E_{\delta,a\leftrightarrow b}[F]
 :=\frac{\phi_\delta\!\left[\1_{\{a\leftrightarrow b\}}
       \mathbb E_{\boldsymbol{\epsilon}}[F\mid\omega]\right]}
       {\phi_\delta[a\leftrightarrow b]}.
 \label{eq:conditioned-height-expectation}
\end{equation}
We take the integrand in the numerator to be zero off $\{a\leftrightarrow b\}$. Averaging~\eqref{eq:intro-sign-average} over $\omega$ given $a\leftrightarrow b$ yields
\begin{equation}
 \frac{\phi_\delta[a\leftrightarrow z\leftrightarrow b]}{\phi_\delta[a\leftrightarrow b]}
 =\E_{\delta,a\leftrightarrow b}\left[\cos\left(\tfrac\pi2 H_\delta(z^\pm)\right)\right].
 \label{eq:intro-conditional-cosine}
\end{equation}
This will allow us to compute the conditional probability in~\eqref{eq:intro-conditional-cosine} once we identify the limit of $H_\delta$, which we describe in the following.

\smallskip
\textbf{The limiting field of $H_\delta$.}
For distinct $a,b\in\mathbb C$, take the field $h$ of Theorem~\ref{thm:DCKLM-full-plane-input} in the $w$-plane. On a disk $U$ with $\overline U$ disjoint from $\{a,b\}$, choose a continuous lift and write $w(x)=w(\widetilde x)$. For bounded measurable $f:U\to\mathbb R$ compactly supported in $U$, the area change $\mathrm du=|w'(x)|^2\,\mathrm dx$ under $u=w(x)$ gives the transformed test function
\begin{equation*}
 f_w(w(x)):=\frac{f(x)}{|w'(x)|^2}\quad(x\in U),
 \qquad f_w(u):=0\quad(u\notin w(U)).
\end{equation*}
Since $w$ is injective and $w'$ never vanishes on $U$, $f_w$ is bounded and compactly supported. To give opposite signs to the two lifts, we set
\begin{equation*}
 H(f):=\frac1{\sqrt2}\big\langle h, f_w-f_w(-\,\cdot\,)\big\rangle.
\end{equation*}
The difference has integral zero for every $f$, so the additive constant in $h$ cancels. We use the same $h$ for all disks and lifts.

For distinct $x,y$ away from $a,b$, expanding the covariance of $H$ and using~\eqref{e.GFF_cov} gives the kernel
\begin{equation}
 G_{a,b}(\widetilde x,\widetilde y):=
 \frac1{\pi^2}\log\left|\frac{w(\widetilde x)+w(\widetilde y)}
 {w(\widetilde x)-w(\widetilde y)}\right|.
 \label{eq:intro-cover}
\end{equation}
For primal vertices $a_\delta\to a$, $b_\delta\to b$, choose the lift $s_\delta$ on $U$ with $w_\delta\circ s_\delta\to w$ uniformly, where $w_\delta$ is given by~\eqref{eq:intro-cover-coordinate} for $a_\delta,b_\delta$. Extend $H_\delta$ constantly over each lifted face of $\delta\mathbb Z^{2,\times}$ and put
\begin{equation*}
 H_\delta(f):=\int_U f(x)H_\delta(s_\delta(x))\,\mathrm dx.
\end{equation*}
Here $H_\delta(f)$ is taken under the law in~\eqref{eq:conditioned-height-expectation} with $a,b$ replaced by $a_\delta,b_\delta$.

\begin{theorem}
\label{thm:intro-odd}
Condition on $a_\delta\leftrightarrow b_\delta$ and assign independent uniform signs to the loops. For any finite collection of test functions on lifted disks as above, we have
\begin{equation*}
 \big(H_\delta(f_i)\big)_{i=1}^k
 \ \xrightarrow[\delta\downarrow0]{\rm law}\ 
 \big(H(f_i)\big)_{i=1}^k.
\end{equation*}
All joint moments converge as well. The disks may overlap.
\end{theorem}

\subsection{From the height averages to the three-point function}
\label{sec:proof-structure}

\leavevmode To apply Theorems~\ref{thm:DCKLM-full-plane-input} and~\ref{thm:intro-odd}, we replace the heights in the two cosine identities by disk averages in~\eqref{e.intro_phixtoy} and~\eqref{eq:intro-conditional-cosine}. 

Let $a,z,b$ be primal vertices at mutual distances at least $d>0$, with $\delta/\varepsilon$ and $\varepsilon/d$ sufficiently small. Extend the heights constantly over open cluster regions. For $x\in\{a,z,b\}$, using either lift at $z$, define the averages over closed disks by
\begin{equation*}
 \overline h_x:=\frac1{\pi\varepsilon^2}\int_{B_\varepsilon(x+(\delta/4,\delta/4))}h_\delta(u)\,\mathrm du,
 \qquad
 \overline H_z:=\frac1{\pi\varepsilon^2}\int_{B_\varepsilon(z+(\delta/4,\delta/4))} H_\delta(\widetilde u)\,\mathrm du.
\end{equation*}

\smallskip
\textbf{The factor $\sqrt2$.}
A loop separating the two disks gives a factor $\cos(\pi/2)=0$. Otherwise a primal or dual cluster region meets both. The shift by $(\delta/4,\delta/4)$ makes the half-turn exchanging the disks interchange the two lattices, so the two types contribute equally. For the signed height, only contact with the region of $C_{a\leftrightarrow b}$ contributes.

We suppress the shift $(\delta/4,\delta/4)$ in the disk centers below. Here $B_\varepsilon(z)\leftrightarrow\partial B_L(z)$ means that the closed region of a primal cluster reaching $\partial B_L(z)$ meets $B_\varepsilon(z)$. At fixed $\delta,\varepsilon$ we use the incipient infinite cluster (IIC) law 
\begin{equation*}
 \phi_\delta[\,\cdot\mid B_\varepsilon(z)\leftrightarrow\infty]
 :=\lim_{L\to\infty}\phi_\delta[\,\cdot\mid B_\varepsilon(z)\leftrightarrow\partial B_L(z)]
\end{equation*}
on local events. A loop enclosing a fraction $t$ of the disk contributes $\cos(\pi t/2)$. The local factors for the point and the disk are
\begin{align*}
 \mathbf e^\delta(\varepsilon)
 &:=\lim_{L\to\infty}\phi_\delta[z\leftrightarrow\partial B_L(z)\mid B_\varepsilon(z)\leftrightarrow\partial B_L(z)],\\
 \mathbf c^\delta(\varepsilon)
 &:=\phi_\delta\!\left[
 \prod_{\ell\in\mathcal L_\delta}
 \cos\!\left(\frac{|\operatorname{int}(\ell)\cap B_\varepsilon(z)|}{2\varepsilon^2}\right)
 \,\middle|\, B_\varepsilon(z)\leftrightarrow\infty\right].
\end{align*}
Here $\operatorname{int}(\ell)$ is the bounded interior of $\ell$ and $|\cdot|$ denotes area. Analogues of these factors appear in~\cite[proof of Corollary~1.5]{Rotations} and~\cite[(4.7)--(4.9)]{FK4}. 
For the construction of the IIC limit and a relative estimate for $\mathbf e^\delta(\varepsilon)$, we adapt the argument of~\cite[Section~3 and Proposition~5.2]{GPS} to FK percolation. A uniform positive lower bound on $\mathbf c^\delta(\varepsilon)$ makes the loop estimate relative as well (Lemmas~\ref{lem:cluster-region-onearm-extension} and~\ref{lem:positive-primal-local-factor}). For the analogous lower bound under a primal or dual arm condition, see~\cite[Definition~3.2 and Lemma~3.3]{FK4}.

Thus for some $\vartheta>0$ and all distinct $x,y\in\{a,z,b\}$ we have
\begin{equation}
 \begin{aligned}
 \phi_\delta[x\leftrightarrow y]
 &=\frac{\mathbf e^\delta(\varepsilon)^2}{2\mathbf c^\delta(\varepsilon)^2}\,\E_\delta\!\left[\cos\!\left(\tfrac\pi2(\overline h_x-\overline h_y)\right)\right]
 \big(1+O((\varepsilon/d)^\vartheta)\big),\\
 \phi_\delta[a\leftrightarrow z\mid a\leftrightarrow b]
 &=\frac{\mathbf e^\delta(\varepsilon)}{\mathbf c^\delta(\varepsilon)}\,\E_{\delta,a\leftrightarrow b}\!\left[\cos\!\left(\tfrac\pi2\overline H_z\right)\right]
 \big(1+O((\varepsilon/d)^\vartheta)\big).
 \end{aligned}
 \label{eq:intro-disk-observables}
\end{equation}
The factor $1/2$ selects primal contact. Simultaneous dual contact precludes a surrounding primal circuit and thus has conditional probability $O((\varepsilon/d)^\vartheta)$ given primal contact (see~\eqref{eq:dipole-calibration-final}, \eqref{eq:dipole-relative-circuit-failure} and~\eqref{eq:reflection-micro-smear-ratio}).

Substituting in~\eqref{eq:intro-factorization} cancels $\mathbf e^\delta(\varepsilon)/\mathbf c^\delta(\varepsilon)$ at fixed mesh and gives
\begin{equation}
 \begin{split}
 R_{3,\delta}(a,z,b)
 &=\sqrt2\,\E_{\delta,a\leftrightarrow b}\!\left[\cos\!\left(\tfrac\pi2\overline H_z\right)\right]
 \big(1+O((\varepsilon/d)^\vartheta)\big)\\
 &\quad\times\left(
 \frac{\E_\delta[\cos(\tfrac\pi2(\overline h_a-\overline h_b))]}
 {\E_\delta[\cos(\tfrac\pi2(\overline h_a-\overline h_z))]
  \,\E_\delta[\cos(\tfrac\pi2(\overline h_z-\overline h_b))]}
 \right)^{1/2}.
 \end{split}
 \label{eq:intro-cancellation}
\end{equation}
For the relation between the factor $\sqrt2$ and duality in the physics literature, see the last subsection of the Supplemental Material in~\cite{IJS}.

\smallskip
\textbf{The factor $4^{-1/8}$.}
Let $\delta\downarrow0$ at fixed $\varepsilon$. For distinct $u,v$ among the limiting points $a,z,b$, the difference of the ordinary disk averages, multiplied by $\pi/2$, has limiting test function
\begin{equation*}
 f=\frac{\1_{B_\varepsilon(u)}-\1_{B_\varepsilon(v)}}{2\varepsilon^2}.
\end{equation*}
For disjoint disks the average of $\log|x-y|$ over their product is $\log|u-v|$ by the mean-value property. On a single disk, scaling to radius one and averaging first over the angles gives
\begin{equation*}
 \frac{1}{\pi^2\varepsilon^4}
 \iint_{B_\varepsilon(u)^2}\log|x-y|\,\mathrm dx\,\mathrm dy
 =\log\varepsilon+4\int_0^1\!\!\int_0^1 st\log\max\{s,t\}\,\mathrm ds\,\mathrm dt
 =\log\varepsilon-\tfrac14
\end{equation*}
(see~\eqref{eq:disk-self-integral}). Hence the two diagonal terms and the two cross terms give
\begin{equation*}
 \operatorname{Var}\langle h,f\rangle
 =-\tfrac14\big(2(\log\varepsilon-\tfrac14)-2\log|u-v|\big)
 =\tfrac12\log\frac{|u-v|}{\varepsilon}+\tfrac18.
\end{equation*}
Using the coordinate~\eqref{eq:intro-cover-coordinate} on one local sheet near $z$ and recalling~\eqref{eq:intro-cover}, we find
\begin{equation*}
 \lim_{y\to z}\big(\pi^2G_{a,b}(\widetilde z,\widetilde y)+\log|z-y|\big)
 =\log\left|\frac{2w(z)}{w'(z)}\right|
 =\log\frac{4|z-a||z-b|}{|a-b|}.
\end{equation*}
Indeed, $w'(z)/w(z)=(a-b)/(2(z-a)(z-b))$. 
Applying Theorems~\ref{thm:DCKLM-full-plane-input} and~\ref{thm:intro-odd} to the cosine and using $\mathbb E[\cos X]=\exp(-\operatorname{Var}(X)/2)$ for centered Gaussian $X$ gives
\begin{equation}
 \begin{aligned}
 \lim_{\delta\downarrow0}\E_\delta\!\left[\cos\!\left(\tfrac\pi2(\overline h_{u_\delta}-\overline h_{v_\delta})\right)\right]
 &=e^{-1/16}\left(\frac{\varepsilon}{|u-v|}\right)^{1/4},\\
 \lim_{\delta\downarrow0}\E_{\delta,a_\delta\leftrightarrow b_\delta}\!\left[\cos\!\left(\tfrac\pi2\overline H_{z_\delta}\right)\right]
 &=e^{-1/32}\left(\frac{\varepsilon|a-b|}{4|z-a||z-b|}\right)^{1/8}.
 \end{aligned}
 \label{eq:intro-gaussian-averages}
\end{equation}

\smallskip
\textbf{Completing the proof sketch for the three-point limit in Theorem~\ref{thm:completed-three-point-limit}.}
Inserting~\eqref{eq:intro-gaussian-averages} into~\eqref{eq:intro-cancellation} cancels the exponentials, the powers of $\varepsilon$ and all three distances. Thus, we obtain
\begin{equation*}
 \limsup_{\delta\downarrow0}
 \left|R_{3,\delta}(a_\delta,z_\delta,b_\delta)-\sqrt2\,4^{-1/8}\right|
 \leq C(\varepsilon/d)^\vartheta.
\end{equation*}
Letting $\varepsilon\downarrow0$ gives the limit $\sqrt2\,4^{-1/8}=2^{1/4}$. Since the argument applies along every sequence converging to a distinct triple, compactness gives local uniformity.

\Needspace{9\baselineskip}
\subsection{From three-point to four-point connectivity}
\label{sec:intro-four-point}

\leavevmode We keep the branch points $a=z_1,b=z_2$ and insert a second cosine. Write $x=z_3,y=z_4$ and suppress the mesh subscripts on the vertices. Denote by $P_{i_1\cdots i_k}$ the probability that $z_{i_1},\ldots,z_{i_k}$ belong to the same cluster and put
\begin{equation}
 Q_{ij|kl}:=\phi_\delta[z_i\leftrightarrow z_j,\,z_k\leftrightarrow z_l].
 \label{eq:four-pair-event}
\end{equation}
The two pairs may lie in different clusters.

On $\{a\leftrightarrow b\}$, the analogue of~\eqref{eq:intro-sign-average} is
\begin{equation*}
 \mathbb E_{\boldsymbol{\epsilon}}\!\left[
 \cos\!\left(\tfrac\pi2 H_\delta(\widetilde x)\right)
 \cos\!\left(\tfrac\pi2 H_\delta(\widetilde y)\right)\Bigm|\omega\right]
 =\1_{\{x\leftrightarrow y\}}.
\end{equation*}
Indeed, if $x\leftrightarrow y$, their heights agree up to sign and are even, so the product is one. Otherwise, flipping the sign of a loop separating $x$ from $y$ changes exactly one height by $\pm2$ and hence reverses the product. Averaging over $\omega$ given $a\leftrightarrow b$ gives
\begin{equation*}
 Q_{12|34}=P_{12}\,\E_{\delta,a\leftrightarrow b}\!\left[
 \cos\!\left(\tfrac\pi2 H_\delta(\widetilde x)\right)
 \cos\!\left(\tfrac\pi2 H_\delta(\widetilde y)\right)\right].
\end{equation*}
Divide this expectation by the product of the two expectations in~\eqref{eq:intro-conditional-cosine} at $x$ and $y$. The resulting quotient is $Q_{12|34}P_{12}/(P_{123}P_{124})$. As in Subsection~\ref{sec:proof-structure}, the local factors cancel separately at the two points. For disjoint disks centered at $x,y$ and avoiding $a,b$, let
\begin{equation*}
 X:=\frac\pi2 H\!\left(\frac{\1_{B_\varepsilon(x)}}{\pi\varepsilon^2}\right),
 \qquad
 Y:=\frac\pi2 H\!\left(\frac{\1_{B_\varepsilon(y)}}{\pi\varepsilon^2}\right),
\end{equation*}
where $H$ is the limiting field of Theorem~\ref{thm:intro-odd} and the lifts pass through $\widetilde x,\widetilde y$, respectively. Since $X,Y$ are centered and jointly Gaussian, we have
\begin{equation*}
 \frac{\E[\cos X\cos Y]}{\E[\cos X]\E[\cos Y]}
 =\cosh\!\big(\operatorname{Cov}(X,Y)\big).
\end{equation*}
By~\eqref{eq:intro-cover} and the mean-value property in each disk,
\begin{equation*}
 \operatorname{Cov}(X,Y)=\frac{\pi^2}{4}G_{a,b}(\widetilde x,\widetilde y).
\end{equation*}
With $s:=(\alpha+\beta+\gamma)/2$, this yields
\begin{equation}
 \lim_{\delta\downarrow0}\frac{Q_{12|34}P_{12}}{P_{123}P_{124}}
 =\cosh\!\left(\tfrac{\pi^2}4G_{a,b}(\widetilde x,\widetilde y)\right)
 =\sqrt{\tfrac{1+\sqrt{s/\alpha}}{2}}.
 \label{eq:four-quotient}
\end{equation}
Subsection~\ref{sec:mixed-spin-proof} justifies the disk replacement and the last equality. By the two- and three-point limits in Corollary~\ref{cor:explicit-normalization},
\begin{equation*}
 \lim_{\delta\downarrow0}\frac{P_{123}P_{124}}{\phi_\delta[0_\delta\leftrightarrow1_\delta]^2P_{12}}
 =\frac{\sqrt2}{(\beta\gamma)^{1/8}}.
\end{equation*}
Multiplying the two limits gives
\begin{equation}
 \lim_{\delta\downarrow0}\frac{Q_{12|34}}{\phi_\delta[0_\delta\leftrightarrow1_\delta]^2}
 =\frac{\sqrt{1+\sqrt{s/\alpha}}}{(\beta\gamma)^{1/8}}.
 \label{eq:four-mixed}
\end{equation}

Let $\sigma_i = \sigma_\delta(z_{i,\delta})$ be the first coordinate of the Potts spin at $z_{i,\delta}$, as in Subsection~\ref{sec:intro-model}.
Given the clusters, $\sigma_1\sigma_2\sigma_3\sigma_4$ has mean one if every cluster contains an even number of marked vertices, and zero otherwise. The sum of the three pair probabilities in~\eqref{eq:four-pair-event} counts a partition into two pairs once and the event that all four vertices are connected three times. Hence, as in~\cite[(4.40)--(4.43), (4.69)]{PRS}, we have
\begin{equation}
 \mu_\delta^{\rm Potts}[\sigma_1\sigma_2\sigma_3\sigma_4]=Q_{12|34}+Q_{13|24}+Q_{14|23}-2P_{1234}.
 \label{eq:four-connected}
\end{equation}
By~\cite[Theorem~2.2, (2.2)--(2.3)]{CX}\footnote{The normalization there is $\varrho(\delta)\sim \phi_\delta[0_\delta\leftrightarrow1_\delta]/2$ and each pairing occurs twice in the sum over neutral charges.}, we have
\begin{equation}
 \lim_{\delta\downarrow0}\frac{\mu_\delta^{\rm Potts}[\sigma_1\sigma_2\sigma_3\sigma_4]}{\phi_\delta[0_\delta\leftrightarrow1_\delta]^2}
 =\frac12\sum_{\mathrm{cyc}}\left(\frac{\alpha}{\beta\gamma}\right)^{1/4}.
 \label{eq:four-single-spin}
\end{equation}
Solving~\eqref{eq:four-connected} for $P_{1234}$ and using~\eqref{eq:four-mixed} for each pairing together with~\eqref{eq:four-single-spin}, we obtain
\begin{equation*}
 \lim_{\delta\downarrow0}\frac{P_{1234}}{\phi_\delta[0_\delta\leftrightarrow1_\delta]^2}
 =\mathbf f(\alpha,\beta,\gamma)
\end{equation*}
by~\eqref{eq:four-point-function}. This gives the four-point limit in Corollary~\ref{cor:explicit-normalization} and hence in Theorem~\ref{thm:completed-three-point-limit}.

\smallskip

It remains to give a sketch of the proof of Theorem~\ref{thm:intro-odd}, which adapts the argument from~\cite{DCKLM} based on the transfer matrix technique of the six-vertex model.

\Needspace{8\baselineskip}
\subsection{Outline of the proof of Theorem~\ref{thm:intro-odd}}
\label{sec:intro-proof-gaussian}

\leavevmode Fix distinct $a,b,z_1,\ldots,z_k\in\mathbb C$ and a lift $\widetilde z_i$ of each $z_i$. Approximate $a,b$ by primal vertices and the $z_i$ by medial face centers, matching lifts by convergence in the $w$-coordinate. Suppressing mesh subscripts on the points, we write 
\begin{equation}
 M_\delta^{(k)}(a,b;\widetilde z_1,\ldots,\widetilde z_k)
 :=\E_{\delta,a\leftrightarrow b}\!\left[\prod_{i=1}^k H_\delta(\widetilde z_i)\right].
 \label{eq:intro-point-moment}
 \postdisplaypenalty=-150
\end{equation}
Odd moments vanish by symmetry of the signs. For even $k$, we will show that
\begin{equation}
 \lim_{\delta\downarrow0}M_\delta^{(k)}(a,b;\widetilde z_1,\ldots,\widetilde z_k)
 =\sum_\pi\prod_{\{i,j\}\in\pi}G_{a,b}(\widetilde z_i,\widetilde z_j),
 \label{eq:intro-wick}
\end{equation}
where $\pi$ runs over the pairings of $\{1,\ldots,k\}$. We adapt the argument of~\cite[Sections~7.1--7.2]{DCKLM} to the conditioned law. Reflection gives the mean-value property when a line separates the variable under consideration from the other observations. We then prove analyticity under translation and use it twice to remove this separation assumption. We recover the point heights from increments along curves winding once around $a$ and deduce harmonicity of the point correlations. Finally, we identify the correlations from their logarithmic singularities and their change of sign under sheet exchange.

We work with increments along paths so that we can reflect and translate them. Moving one branch point may change the conditioning probability, so we normalize instead by the square of a one-arm probability. For $\Lambda_R=[-R,R]^2$ and $R\geq1$, denote the one-arm probability by
\begin{equation*}
 \pi_1(R):=\phi_1\big[0\leftrightarrow\partial\Lambda_{\lfloor R\rfloor}\big].
\end{equation*}
Let $\eta_i$ be a path with a chosen lift from $\widetilde x_i$ to $\widetilde y_i$. Assume the paths lie in pairwise disjoint closed Jordan domains avoiding $a,b$. We consider
\begin{equation}
 \mathcal M_\delta(a,b;\eta_1,\ldots,\eta_k)
 :=\frac{\phi_\delta[a\leftrightarrow b]}{\pi_1(1/\delta)^2}
 \E_{\delta,a\leftrightarrow b}\!\left[\prod_{i=1}^k
 \big(H_\delta(\widetilde y_i)-H_\delta(\widetilde x_i)\big)\right].
 \label{eq:intro-increment-moment}
\end{equation}
The prefactor in~\eqref{eq:intro-increment-moment} ($k=0$) is bounded above and away from zero on compact sets of distinct pairs by~\eqref{eq:two-point-one-arm-comparison}. By Lemma~\ref{lem:reflection-endpoint-continuity}, along a common subsequence, $\mathcal M_\delta$ in~\eqref{eq:intro-increment-moment} converges locally uniformly in the marked points to a limit $\mathcal M$.

In the following four steps, we prove that every subsequential limit $M^{(k)}$ of the point correlations in~\eqref{eq:intro-point-moment} is harmonic in each variable. We then derive the pairing formula~\eqref{eq:intro-wick} and deduce the joint Gaussianity of the limiting height averages, completing the proof of Theorem~\ref{thm:intro-odd}.

\smallskip
\textbf{Step 1: Reflection under a separation assumption.}
Our goal in Steps~1--3 is to prove that $\mathcal M$ is harmonic in $y_1$. To verify the mean-value property at $y_1=u$ as in~\cite[Lemma~7.3]{DCKLM}, take $B_r(u)$ disjoint from $a,b$, the other endpoints and the remaining paths. On the lift containing $\widetilde u$, let $\eta_\theta$ run from $u$ to $s_\theta=u+re^{\img\theta}$ along a radius. Subtracting the value at $u$ from the value at $s_\theta$ cancels $H_\delta(\widetilde x_1)$ in the first increment of~\eqref{eq:intro-increment-moment}, leaving $H_\delta(\widetilde s_\theta)-H_\delta(\widetilde u)$. Thus we make the substitution $x_1=u$, $y_1=s_\theta$, and $\eta_1=\eta_\theta$.
To verify the mean-value property, it therefore suffices to show that
\begin{equation}
 \mathscr D_{\delta,r}:=\frac1{2\pi}\int_0^{2\pi}
 \mathcal M_\delta(a,b;\eta_\theta,\eta_2,\ldots,\eta_k)\,\mathrm d\theta
 \ \xrightarrow[\delta\downarrow0]{}\ \mathscr D_r=0,
 \label{eq:intro-circle-defect}
\end{equation}
where the limit is along the chosen subsequence.

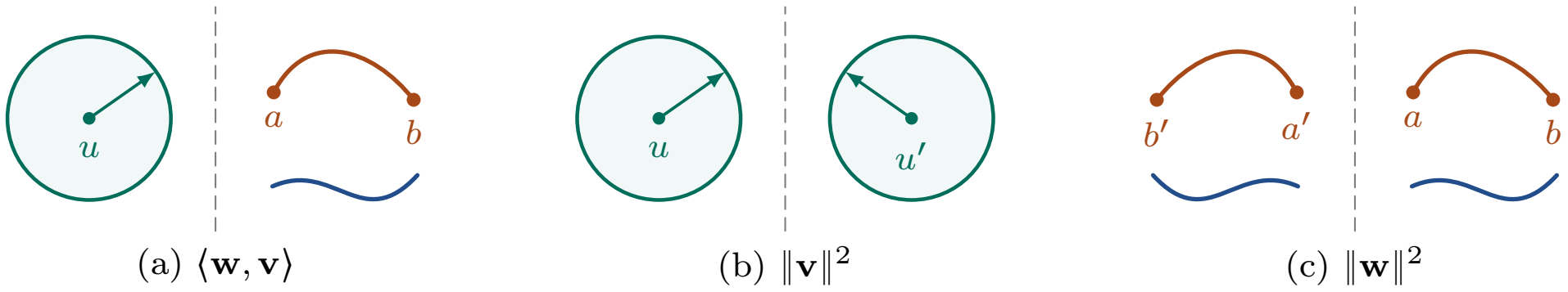
\begin{figure}[!htb]
\centering
\begin{tikzpicture}[x=1cm,y=1cm,line cap=round,line join=round,font=\footnotesize]
 \definecolor{refDisk}{RGB}{0,110,90}
 \definecolor{refCut}{RGB}{166,72,23}
 \definecolor{refPath}{RGB}{33,77,139}
 \foreach \j/\dx in {0/0,1/4.60,2/9.20}{
  \begin{scope}[xshift=\dx cm]
   \draw[black!50,densely dashed] (0,-.85)--(0,.96);
   \foreach \side in {-1,1}{
    \pgfmathtruncatemacro{\itemtype}{int(\j==0 ? (\side==1) : (\j==2))}
    \ifnum\itemtype=0
     \draw[refDisk,fill=refDisk!5,line width=.85pt] (\side*1.02,.06) circle[radius=.66];
     \draw[refDisk,line width=.7pt,-{Latex[length=4.3pt]}] (\side*1.02,.06)--(\side*.48,.44);
     \fill[refDisk] (\side*1.02,.06) circle[radius=1.45pt] node[below=2pt] {\ifnum\side=1 $u'$ \else $u$\fi};
    \else
     \draw[refCut,line width=1pt] (\side*.47,.27) .. controls (\side*.74,.79) and (\side*1.26,.64) .. (\side*1.60,.21);
     \fill[refCut] (\side*.47,.27) circle[radius=1.6pt] node[below=1pt] {\ifnum\side=1 $a$ \else $a'$\fi};
     \fill[refCut] (\side*1.60,.21) circle[radius=1.6pt] node[below=1pt] {\ifnum\side=1 $b$ \else $b'$\fi};
     \draw[refPath,line width=1pt] (\side*.46,-.49) .. controls (\side*.96,-.27) and (\side*1.18,-.89) .. (\side*1.63,-.40);
    \fi
   }
   \node at (0,-1.13) {\ifcase\j (a) $\langle\mathbf w,\mathbf v\rangle$\or (b) $\|\mathbf v\|^2$\or (c) $\|\mathbf w\|^2$\fi};
  \end{scope}
 }
\end{tikzpicture}
\caption{Reflection across the dashed line. The left half contains the circle and a radius. The right half contains the cut from $a$ to $b$ and the other paths. Reflecting the left half removes the cut. Reflecting the right half doubles the number of marked vertices.}
\label{fig:intro-reflection}
\end{figure}

For this step assume that a vertical line separates $B_r(u)$ from $a,b$ and the remaining paths. For each point $z$, write $z'$ for its reflection across this line. Draw the cut from $a$ to $b$ in the half-plane containing them. For each choice of arrows on the line, sum the weights on the two sides separately, including the circular increment on the left and the other increments on the right. This gives two vectors $\mathbf v,\mathbf w$ indexed by the arrows. We first work on a cylinder of transverse period $N$ and then let $N\to\infty$ at fixed mesh. Summing over arrows on the line gives a limit of inner products. Each squared norm glues one side to its reflection (Figure~\ref{fig:intro-reflection}).

Applying Cauchy--Schwarz to the inner product in Figure~\ref{fig:intro-reflection}(a) gives
\begin{equation*}
  |\mathscr D_{\delta,r}|^2
 =\lim_{N\to\infty}
 \frac{|\langle\mathbf w,\mathbf v\rangle|^2}{\pi_1(1/\delta)^4}
 \leq\limsup_{N\to\infty}\bigg[
 \underbrace{\vphantom{\frac{\|\mathbf w\|^2}{\pi_1(1/\delta)^4}}\|\mathbf v\|^2}_{\text{(b)}}\cdot
 \underbrace{\frac{\|\mathbf w\|^2}{\pi_1(1/\delta)^4}}_{\text{(c), normalized}}
 \bigg].
\end{equation*}
In (c), each of $a,b,a',b'$ requires a primal arm to a fixed distance. Thus $\|\mathbf w\|^2\leq C\pi_1(1/\delta)^4$ by~\eqref{eq:both-matrix-vector-bounds}, so the second factor is bounded.

In (b), the reflected configuration has no cut. Thus, as $N\to\infty$, $\|\mathbf v\|^2$ converges to the covariance of the circle-averaged increment of the ordinary height $h_\delta$ with its reflection. By~\eqref{eq:ordinary-reflected-defect-covariance},
\begin{equation*}
 \lim_{N\to\infty}\|\mathbf v\|^2
 =\frac1{(2\pi)^2}\int_0^{2\pi}\!\int_0^{2\pi}
 \E_\delta\!\left[(h_\delta(s_\theta)-h_\delta(u))
 (h_\delta(s_\varphi')-h_\delta(u'))\right]
 \,\mathrm d\theta\,\mathrm d\varphi.
\end{equation*}
The two disks are disjoint, so~\eqref{eq:intro-plane-increments} applies uniformly in $\theta,\varphi$. Together with the bound on~(c), this gives
\begin{equation}
 \begin{aligned}
 |\mathscr D_r|^2
 &\leq C\lim_{\delta\downarrow0}\lim_{N\to\infty}\|\mathbf v\|^2\\
 &=-\frac C{(2\pi)^2\pi^2}\int_0^{2\pi}\!\int_0^{2\pi}
 \log\frac{|s_\theta-s_\varphi'|\,|u-u'|}{|s_\theta-u'|\,|u-s_\varphi'|}
 \,\mathrm d\theta\,\mathrm d\varphi=0.
 \end{aligned}
 \label{eq:intro-reflected-defect}
\end{equation}
Indeed, for $y=s_\varphi'$ or $u'$, the function $z\mapsto\log|z-y|$ is harmonic in a neighborhood of $\overline{B_r(u)}$. By the mean-value property, averaging the logarithm in~\eqref{eq:intro-reflected-defect} over $\theta$ replaces $s_\theta$ by $u$ and gives $\log 1=0$ (see~\eqref{eq:ordinary-circular-defect-norm} and~\eqref{eq:reflection-separated-harmonicity}).

\Needspace{7\baselineskip}
\smallskip
\textbf{Step 2: Analyticity under translation.}
We now allow other observations on the same side of the line as the disk. Adapting~\cite[Lemma~7.4 and proof of Proposition~7.2]{DCKLM} requires a transfer matrix that enforces $a\leftrightarrow b$ even when the line separates $a$ and $b$.

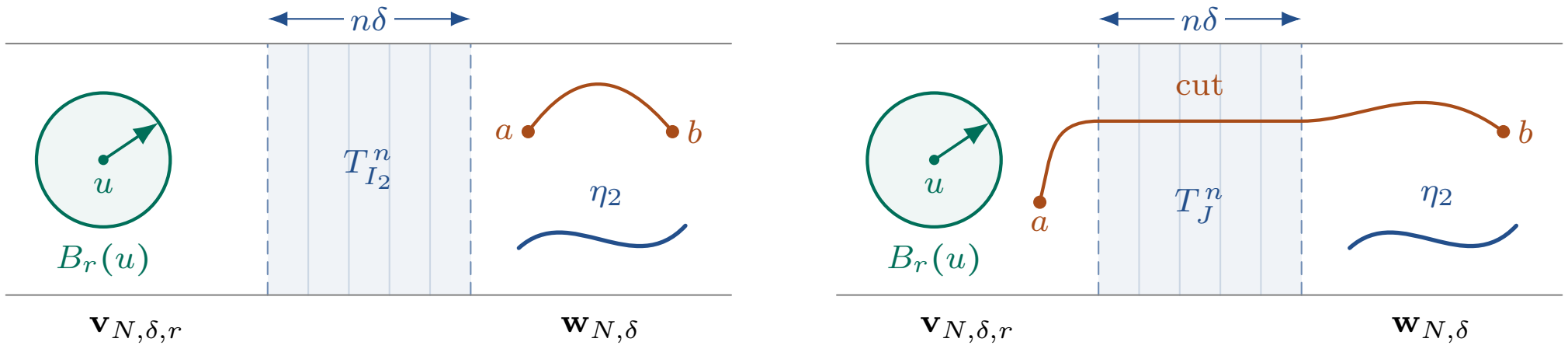
\begin{figure}[!htb]
\centering
\begin{tikzpicture}[x=1cm,y=1cm,font=\footnotesize,line cap=round,line join=round,>=Latex]
 \definecolor{cutink}{RGB}{168,76,25}
 \definecolor{stepink}{RGB}{35,79,139}
 \definecolor{testink}{RGB}{0,111,89}
 \foreach \i/\offset in {0/0,1/7.08}{
  \begin{scope}[xshift=\offset cm]
   \fill[stepink!7] (2.23,-1.07) rectangle (3.96,1.07);
   \foreach \k in {1,...,4}{\draw[stepink!23] ({2.23+.346*\k},-1.07)--++(0,2.14);}
   \draw[stepink!65,densely dashed] (2.23,-1.07)--(2.23,1.07) (3.96,-1.07)--(3.96,1.07);
   \draw[black!47] (0,-1.07)--(6.18,-1.07) (0,1.07)--(6.18,1.07);
   \node at (1.115,-1.37) {$\mathbf v_{N,\delta,r}$};
   \node at (5.07,-1.37) {$\mathbf w_{N,\delta}$};
   \draw[stepink,<->] (2.23,1.28)--(3.96,1.28) node[midway,fill=white,inner sep=1.5pt] {$n\delta$};
   \draw[testink,line width=.8pt,fill=testink!6] (.83,.08) circle (.57);
   \fill[testink] (.83,.08) circle (1.25pt) node[below=1pt] {$u$};
   \draw[testink,->,line width=.7pt] (.83,.08)--++(34:.57);
   \node[testink] at (.83,-.77) {$B_r(u)$};
   \draw[stepink,line width=1pt] (4.37,-.67).. controls (4.81,-.27) and (5.35,-.95)..(5.79,-.48);
   \node[stepink] at (5.12,-.23) {$\eta_2$};
   \ifnum\i=0
    \draw[cutink,thick] (4.45,.32).. controls (4.85,.86) and (5.23,.86)..(5.68,.32);
    \fill[cutink] (4.45,.32) circle (1.6pt) node[left] {$a$};
    \node[stepink] at (3.095,0) {$T_{I_2}^{\,n}$};
    \node at (3.09,-1.92) {(a) Both branch points on the right};
   \else
    \draw[cutink,thick] (1.73,-.28).. controls (1.83,.13) and (1.81,.41)..(2.23,.41)
      --(3.96,.41).. controls (4.52,.41) and (5.01,.82)..(5.68,.32);
    \fill[cutink] (1.73,-.28) circle (1.6pt) node[below] {$a$};
    \node[stepink] at (3.095,-.31) {$T_J^{\,n}$};
    \node[cutink] at (3.095,.72) {cut};
    \node at (3.09,-1.92) {(b) One branch point on each side};
   \fi
   \fill[cutink] (5.68,.32) circle (1.6pt) node[right] {$b$};
  \end{scope}
 }
\end{tikzpicture}
\caption{Translating the right side by $n\delta$ inserts the shaded strip. In (a) the cut stays on the right and the strip carries the ordinary transfer matrix. In (b) the cut runs through the strip, so each step carries the twist $J$. The disk stays fixed in both cases.}
\label{fig:intro-translation-strip}
\end{figure}

Take a vertical line missing the paths and branch points, with the disk strictly to its left. For an integer $n\geq0$, translate the paths and branch points on its right by $(n\delta,0)$, continuing the lifts (Figure~\ref{fig:intro-translation-strip}). Write $a^{(n)},b^{(n)},\eta_i^{(n)}$ for the resulting points and paths, leaving those on the left fixed. The radial path $\eta_\theta$ stays fixed. As in~\eqref{eq:intro-circle-defect}, we define the circle average minus the center value for these data by
\begin{equation*}
 \mathscr D_{\delta,r}(n\delta):=\frac1{2\pi}\int_0^{2\pi}
 \mathcal M_\delta\big(a^{(n)},b^{(n)};\eta_\theta,\eta_2^{(n)},\ldots,\eta_k^{(n)}\big)\,\mathrm d\theta.
\end{equation*}
In particular, $\mathscr D_{\delta,r}(0)=\mathscr D_{\delta,r}$. Denote the subsequential limit of $\mathscr D_{\delta,r}(n\delta)$ as $\delta\downarrow0$ and $n\delta\to\lambda$ by $\mathscr D_r(\lambda)$.

For the ordinary six-vertex transfer matrix, see~\cite[Section~2.1]{Bethe}. In the six-vertex representation, we draw a cut joining $a$ to $b$. Each crossing of the cut acts on the two possible arrow states by $J$ or $J^{-1}$ according to the direction of crossing, where
\begin{equation*}
 J:=\img\begin{pmatrix}0&1\\1&0\end{pmatrix}.
\end{equation*}
A loop separating $a$ from $b$ has algebraic crossing number $\pm1$, so its weight $\tr(J^{\pm1})$ vanishes. Every other loop has crossing number zero and keeps its weight $\tr(I_2)=2$. Thus the cut retains exactly the configurations with $a\leftrightarrow b$. Exchanging the two arrow states reverses the sign of an increment, as required on changing sheets.

\Needspace*{6\baselineskip}
On a cylinder of transverse period $N$, one step of width $\delta$ consists of an odd layer between two even half-layers. Write $T_N$ for its normalized transfer matrix, ordinary ($T_{I_2}$) or twisted ($T_J$) according to Figure~\ref{fig:intro-translation-strip}. Let $\mathbf v_{N,\delta,r}$ encode the observations on the left, including the circular average, and $\mathbf w_{N,\delta}$ those on the right. Summing over the intermediate arrow configurations gives
\begin{equation}
 \mathscr D_{\delta,r}(n\delta)
 =\lim_{N\to\infty}\frac{\langle \mathbf w_{N,\delta},T_N^n \mathbf v_{N,\delta,r}\rangle}{\pi_1(1/\delta)^2},
 \qquad
 \|\mathbf w_{N,\delta}\|\,\|\mathbf v_{N,\delta,r}\|\leq C\pi_1(1/\delta)^2.
 \label{eq:intro-transfer}
\end{equation}
Here $\la\cdot,\cdot\ra$ denotes the Hermitian inner product on $(\mathbb C^2)^{\otimes 2N}$, linear in the second argument.
Each branch point contributes one factor $\pi_1(1/\delta)$ to the norm on its side by reflection (Proposition~\ref{prop:planar-transfer} and Corollary~\ref{cor:reflection-vector-norm}). In Figure~\ref{fig:intro-translation-strip}(a), $\|\mathbf w_{N,\delta}\|\leq C\pi_1(1/\delta)^2$ as in Figure~\ref{fig:intro-reflection}(c), while $\|\mathbf v_{N,\delta,r}\|\leq C$. In Figure~\ref{fig:intro-translation-strip}(b), each norm is bounded by $C\pi_1(1/\delta)$.

In both cases $T_N$ is self-adjoint and $0<T_N\leq I$ by~\eqref{eq:complete-transfer-matrix} and~\eqref{eq:transfer-operator-bound}. For $N=N(\delta)$ to be chosen and $\zeta\in\mathbb C$ with $\operatorname{Re}\zeta>0$, set
\begin{equation*}
 F_\delta(\zeta):=
 \frac{\langle\mathbf w_{N,\delta},T_N^{\zeta/\delta}\mathbf v_{N,\delta,r}\rangle}
 {\pi_1(1/\delta)^2}.
\end{equation*}
On the eigenspace of $T_N$ with eigenvalue $\mu\in(0,1]$, the power $T_N^{\zeta/\delta}$ acts by $\exp((\zeta/\delta)\log\mu)$. Thus $F_\delta$ is holomorphic and $\|T_N^{\zeta/\delta}\|\leq1$, so~\eqref{eq:intro-transfer} gives $|F_\delta(\zeta)|\leq C$. At $\zeta=n\delta$ we recover the matrix coefficient in~\eqref{eq:intro-transfer}. Choose $N(\delta)$ large enough that $|F_\delta(n\delta)-\mathscr D_{\delta,r}(n\delta)|\leq\delta$ for all integers $1\leq n\leq\delta^{-2}$.

By Montel's theorem, along a further subsequence $F_\delta$ converges locally uniformly on the right half-plane to a holomorphic function $F$. For $\lambda>0$, take $n=\lfloor\lambda/\delta\rfloor$. Since $n\delta\to\lambda$, local uniform convergence and the choice of $N$ give
\begin{equation*}
 F(\lambda)=\lim_{\delta\downarrow0}F_\delta(n\delta)
 =\lim_{\delta\downarrow0}\mathscr D_{\delta,r}(n\delta)
 =\mathscr D_r(\lambda).
\end{equation*}
This identifies $F$ with $\mathscr D_r$ on $(0,\infty)$ (Proposition~\ref{prop:separated-harmonicity-analyticity}). By the identity theorem and continuity at zero, we obtain
\begin{equation}
 \mathscr D_r(\lambda)=0\ \text{on a nonempty open interval in }(0,\infty)
 \quad\Longrightarrow\quad \mathscr D_r(0)=0.
 \label{eq:intro-translation-identity-theorem}
\end{equation}

This argument applies in any direction by rotation invariance (Proposition~\ref{prop:reflection-rotation}). For ordinary increments the corresponding result is~\cite[Theorem~4.1]{DCKLM}.
For our conditioned moments, we first replace the point connection by a disk connection and then use the coupling of FK loops in~\cite[Theorem~1.2]{Rotations}. The contributions of the matched loops depend only on the positions of the lifted endpoints relative to the lifted loops.

\Needspace*{9\baselineskip}
\smallskip
\textbf{Step 3: Removing the separation assumption.}
The remaining paths may surround $B_r(u)$, in which case no line separates the disk from all the other observations. To apply Step~1, subdivide each $\eta_i$, $2\leq i\leq k$, into short segments $\eta_{i,1},\ldots,\eta_{i,m_i}$ with their induced lifts. Since the increments along each path telescope,
\begin{equation}
 \mathscr D_r=\sum_{j_2=1}^{m_2}\cdots\sum_{j_k=1}^{m_k}
 \frac1{2\pi}\int_0^{2\pi}
 \mathcal M(a,b;\eta_\theta,\eta_{2,j_2},\ldots,\eta_{k,j_k})\,\mathrm d\theta.
 \label{eq:intro-defect-sum}
\end{equation}
Each term uses just one segment per path. We prove that each term vanishes separately, choosing the line according to the selected segments.

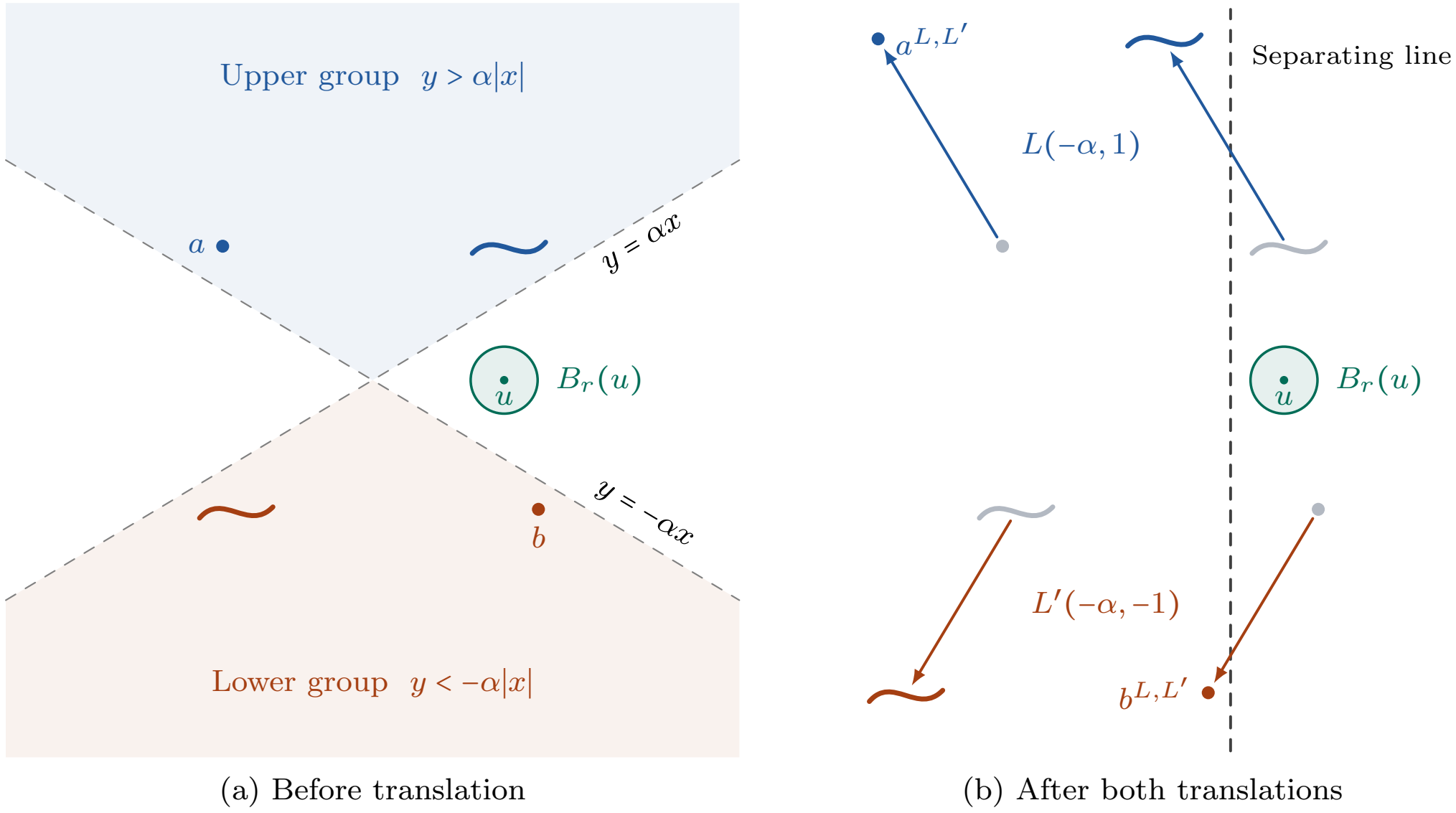
\begin{figure}[!htb]
\centering
\begin{tikzpicture}[x=.735cm,y=.735cm,line cap=round,line join=round,font=\footnotesize]
 \definecolor{diskink}{RGB}{0,109,87}
 \definecolor{moveone}{RGB}{33,88,156}
 \definecolor{movetwo}{RGB}{165,63,18}
 \definecolor{oldpos}{RGB}{179,185,194}
 \tikzset{shiftarrow/.style={line width=.73pt,-{Latex[length=4.3pt,width=3.3pt]},shorten <=2.8pt,shorten >=2.8pt}}
 \newcommand{\fixeddisk}{\filldraw[draw=diskink,fill=diskink!10,line width=.66pt] (1.65,0) circle (.42);
   \fill[diskink] (1.65,0) circle (1.1pt);
   \node[diskink,below=-.5pt] at (1.65,0) {$u$};
   \node[right=1pt,diskink] at (2.08,0) {$B_r(u)$};}
 \newcommand{\upperobservations}[1]{\fill[#1] (-1.88,1.68) circle (1.7pt);
   \draw[#1,line width=1.3pt] (1.25,1.59) .. controls (1.56,1.91) and (1.88,1.39) .. (2.17,1.73);}
 \newcommand{\lowerobservations}[1]{\fill[#1] (2.08,-1.62) circle (1.7pt);
   \draw[#1,line width=1.3pt] (-2.17,-1.73) .. controls (-1.88,-1.39) and (-1.56,-1.91) .. (-1.25,-1.59);}
 \fill[moveone!7] (0,0)--(4.60,2.76)--(4.60,4.73)--(-4.60,4.73)--(-4.60,2.76)--cycle;
 \fill[movetwo!7] (0,0)--(4.60,-2.76)--(4.60,-4.73)--(-4.60,-4.73)--(-4.60,-2.76)--cycle;
 \draw[black!50,dashed] (-4.60,-2.76)--(4.60,2.76) (-4.60,2.76)--(4.60,-2.76);
 \node[moveone] at (0,3.80) {Upper group $\ y>\alpha|x|$};
 \node[movetwo] at (0,-3.80) {Lower group $\ y<-\alpha|x|$};
 \node[rotate=30.964,below=0pt] at (3.25,1.95) {$y=\alpha x$};
 \node[rotate=-30.964,above=0pt] at (3.25,-1.95) {$y=-\alpha x$};
 \upperobservations{moveone}
 \lowerobservations{movetwo}
 \node[moveone,left=1pt] at (-1.88,1.68) {$a$};
 \node[movetwo,below=1pt] at (2.08,-1.62) {$b$};
 \fixeddisk
 \node at (0,-5.16) {(a) Before translation};
 \begin{scope}[shift={(9.78,0)}]
   \fixeddisk
   \upperobservations{oldpos}
   \lowerobservations{oldpos}
   \draw[black!75,dashed,line width=.74pt] (.98,-4.65)--(.98,4.65);
   \node[right=1pt,font=\scriptsize] at (1.03,4.05) {Separating line};
   \draw[shiftarrow,moveone] (-1.88,1.68)-- ++(-1.56,2.60);
   \draw[shiftarrow,moveone] (1.71,1.65)-- ++(-1.56,2.60);
   \draw[shiftarrow,movetwo] (2.08,-1.62)-- ++(-1.38,-2.30);
   \draw[shiftarrow,movetwo] (-1.71,-1.65)-- ++(-1.38,-2.30);
   \begin{scope}[shift={(-1.56,2.60)}]
     \upperobservations{moveone}
     \node[right=1pt,moveone] at (-1.88,1.68) {$a^{L,L'}$};
   \end{scope}
   \begin{scope}[shift={(-1.38,-2.30)}]
     \lowerobservations{movetwo}
     \node[left=1pt,movetwo] at (2.08,-1.62) {$b^{L,L'}$};
   \end{scope}
   \node[moveone] at (-.89,2.94) {$L(-\alpha,1)$};
   \node[movetwo] at (-.58,-2.82) {$L'(-\alpha,-1)$};
   \node at (0,-5.16) {(b) After both translations};
 \end{scope}
\end{tikzpicture}
\caption{The arrows start at the original positions in gray. After both translations, the dashed vertical line separates the fixed disk from all the other observations.}
\label{fig:intro-return}
\end{figure}

Fix one term and choose a line through $u$ avoiding $a,b$ and the selected segments. Indeed, the directions from $u$ to $a,b$ and to one point of each of the $k-1$ segments leave an angular gap of at least $\pi/(k+1)$ modulo $\pi$. If the segments are short enough, the midpoint of the gap gives such a line. Take this line horizontal and place the origin just to the left of $u$. For sufficiently small $\alpha\in(0,1)$, each selected segment and each branch point lies either above both lines $y=\pm\alpha x$ or below both. For all sufficiently small $r$, the disk lies in $|y|<\alpha x$. Translate the two groups of segments and branch points by
\begin{equation*}
 L(-\alpha,1)\quad\text{for }y>\alpha|x|,
 \qquad
 L'(-\alpha,-1)\quad\text{for }y<-\alpha|x|.
\end{equation*}
These are outward normal translations for $y=\alpha x$ and $y=-\alpha x$, respectively, with $L,L'\geq0$ (Figure~\ref{fig:intro-return}). Denote the translated branch points and selected segments by $a^{L,L'},b^{L,L'}$ and $\eta_i^{L,L'}$, continuing their lifts. With the disk fixed, set
\begin{equation*}
 \mathscr D_r(L,L'):=\frac1{2\pi}\int_0^{2\pi}
 \mathcal M\big(a^{L,L'},b^{L,L'};\eta_\theta,\eta_2^{L,L'},\ldots,\eta_k^{L,L'}\big)\,\mathrm d\theta.
\end{equation*}
Thus $\mathscr D_r(0,0)$ is the summand in~\eqref{eq:intro-defect-sum} corresponding to the selected segments.

The upper group stays above $y=-\alpha x$ since its translation increases $y+\alpha x$ by $(1-\alpha^2)L$. Hence we may apply Step~2 in $L'$ for fixed $L$, and similarly in $L$ for fixed $L'$. Both translations move the observations to the left. For some $L_0>0$, a vertical line separates the disk from both groups whenever $L,L'>L_0$. Applying~\eqref{eq:intro-reflected-defect} from Step~1 and then~\eqref{eq:intro-translation-identity-theorem} twice gives
\begin{equation*}
 \underbrace{\mathscr D_r(L,L')=0}_{L,L'>L_0}
 \ \overset{\text{in }L'}{\Longrightarrow}\
 \underbrace{\mathscr D_r(L,0)=0}_{L>L_0}
 \ \overset{\text{in }L}{\Longrightarrow}\
 \mathscr D_r(0,0)=0.
\end{equation*}
Summing over the finitely many choices of segments proves~\eqref{eq:intro-circle-defect} for all sufficiently small $r$.

\Needspace{8\baselineskip}
\smallskip
\textbf{Step 4: From increments to point heights.}
To recover the heights, choose disjoint nested simple closed curves $\gamma_i$ through the respective observation points $z_i$ of~\eqref{eq:intro-point-moment}, each enclosing $a$ and leaving $b$ outside. The lift of $\gamma_i$ starting at $\widetilde z_i$ ends at $\iota\widetilde z_i$ (Figure~\ref{fig:intro-slit}). Subdivide each curve into proper arcs $\eta_{i,1},\ldots,\eta_{i,m_i}$ and write $\Delta_\eta H_\delta$ for the height increment along the induced lift of $\eta$. Since $H_\delta(\iota\widetilde z_i)=-H_\delta(\widetilde z_i)$ by~\eqref{eq:intro-signed-height}, telescoping along the lifted arcs gives
\begin{equation}
 H_\delta(\widetilde z_i)
 =-\frac12\big(H_\delta(\iota\widetilde z_i)-H_\delta(\widetilde z_i)\big)
 =-\frac12\sum_{j=1}^{m_i}\Delta_{\eta_{i,j}}H_\delta.
 \label{eq:intro-recover-height}
\end{equation}
The prefactor in~\eqref{eq:intro-increment-moment} is $\mathcal M_\delta(a,b;\varnothing)=\phi_\delta[a\leftrightarrow b]/\pi_1(1/\delta)^2$, since the product equals one for $k=0$. Substituting~\eqref{eq:intro-recover-height} into~\eqref{eq:intro-point-moment} and expanding the product gives~\eqref{eq:point-moment-increment-representation},
\begin{equation*}
 M_\delta^{(k)}(a,b;\widetilde z_1,\ldots,\widetilde z_k)
 =\left(-\frac12\right)^k
 \frac{\displaystyle\sum_{j_1,\ldots,j_k}
 \mathcal M_\delta(a,b;\eta_{1,j_1},\ldots,\eta_{k,j_k})}
 {\mathcal M_\delta(a,b;\varnothing)}.
\end{equation*}
Each summand uses only one proper arc of each curve. These arcs have disjoint Jordan neighborhoods avoiding $a,b$, as required in~\eqref{eq:intro-increment-moment}. Thus both numerator and denominator converge locally uniformly along our subsequence by Lemma~\ref{lem:reflection-endpoint-continuity}. The denominator stays bounded away from zero by~\eqref{eq:two-point-one-arm-comparison}, giving the limits $M^{(k)}$.

To test harmonicity at $z_1$, use such curves only for $i\geq2$, avoiding a small disk about $z_1$. Put $s_\theta=z_1+re^{\img\theta}$ and let $\eta_\theta$ run from $z_1$ to $s_\theta$ on the local sheet of $\widetilde z_1$. Subtracting the center value from the circle average gives the first increment $H_\delta(\widetilde s_\theta)-H_\delta(\widetilde z_1)$ directly. Applying~\eqref{eq:intro-recover-height} to the other $k-1$ heights and passing to the limit gives
\begin{equation*}
 \begin{aligned}
 &\frac1{2\pi}\int_0^{2\pi}M^{(k)}(a,b;\widetilde s_\theta,\widetilde z_2,\ldots,\widetilde z_k)\,\mathrm d\theta
 -M^{(k)}(a,b;\widetilde z_1,\ldots,\widetilde z_k)\\
 &\quad=\frac{(-1/2)^{k-1}}{\mathcal M(a,b;\varnothing)}
 \sum_{j_2,\ldots,j_k}\frac1{2\pi}\int_0^{2\pi}
 \mathcal M(a,b;\eta_\theta,\eta_{2,j_2},\ldots,\eta_{k,j_k})\,\mathrm d\theta=0.
 \end{aligned}
\end{equation*}
Indeed, each integral in the sum vanishes by~\eqref{eq:intro-circle-defect} with $u=z_1$. This proves that every subsequential limit $M^{(k)}$ of the point correlations defined in~\eqref{eq:intro-point-moment} is harmonic in each variable (Proposition~\ref{prop:reflection-global-harmonicity}, adapted from~\cite[Proposition~7.2]{DCKLM}).

\Needspace{7\baselineskip}
\smallskip
\textbf{From harmonicity to Gaussianity.}
The conclusions below are largely what one would expect from the asymptotic Gaussianity of the height function with covariance~\eqref{eq:intro-cover}. The proofs are somewhat technical but follow closely the arguments of~\cite[Sections~7.2, 8 and~23]{DCKLM}. We therefore restrict ourselves to stating the main estimates and indicating their consequences. Fix $a,b$ and suppress them in $M^{(k)}$. Let $k=2m\geq2$ and set $M^{(0)}=1$.

\emph{(i) Collisions.} Put $x=z_1$, $y=z_2$. By~\eqref{eq:intro-plane-increments} and the RSW estimates in Section~\ref{sec:reflection-fusion}, as $\widetilde x\to\widetilde y$ on the same local sheet (Corollary~\ref{cor:limiting-point-collision}),
\begin{equation}
 M^{(k)}(\widetilde x,\widetilde y,\widetilde z_3,\ldots,\widetilde z_k)
 =-\frac{\log|x-y|}{\pi^2}M^{(k-2)}(\widetilde z_3,\ldots,\widetilde z_k)+O(1).
 \label{eq:intro-point-collision}
\end{equation}
On opposite sheets the sign reverses. These are precisely the singularities of~\eqref{eq:intro-cover}.

\emph{(ii) Wick recursion.} By Step~4 the difference between the two sides below is harmonic off the punctures. By~\eqref{eq:intro-point-collision},~\eqref{eq:point-height-branch-bound} and~\eqref{eq:point-height-infinity-bound}, all punctures are removable. The difference is therefore constant on the covering sphere and odd under sheet exchange, hence zero.
\begin{equation*}
 M^{(k)}(\widetilde z_1,\ldots,\widetilde z_k)
 =\sum_{j=2}^k G_{a,b}(\widetilde z_1,\widetilde z_j)
 M^{(k-2)}\big((\widetilde z_i)_{2\leq i\leq k,\,i\ne j}\big).
\end{equation*}
Iteration gives the pairing formula~\eqref{eq:intro-wick}.

\emph{(iii) Spatial averages.} For $K\subset\mathbb C\setminus\{a,b\}$ compact and almost every $(z_1,\ldots,z_{2m})\in K^{2m}$,~\eqref{eq:point-height-pairing-bound} and~\eqref{eq:pair-loop-log-moments} give
\begin{equation*}
 \left|M_\delta^{(2m)}(a,b;\widetilde z_1,\ldots,\widetilde z_{2m})\right|
 \leq C_m\sum_\pi\prod_{\{i,j\}\in\pi}
 \left(1+\log^+\frac1{|z_i-z_j|}\right).
\end{equation*}
Here $\log^+ t=\max\{\log t,0\}$. Each product is locally integrable since its pairs use disjoint variables. Dominated convergence and Gaussian moment determinacy give Theorem~\ref{thm:intro-odd}.

\Needspace{6\baselineskip}
\subsection{Further remarks}
\label{sec:intro-remarks}

\begingroup\setlength{\parskip}{2pt plus 4pt}
\begin{remark}[The Ashkin--Teller model]
Recall the two signs $\sigma_\delta,\tau_\delta$ and their product $\rho_\delta=\sigma_\delta\tau_\delta$ from Subsection~\ref{sec:intro-model}. Although the joint law of $\sigma_\delta,\tau_\delta,\rho_\delta$ is invariant under permutations, their roles in the Ashkin--Teller description differ.
Two are represented by twist fields, around which the sign of the boson changes, and the third by a vertex operator, see~\cite[Section~3]{Zam} and~\cite[Appendix~C]{GRZ}. This is reflected in our choice of $a,b$ as branch points and of a cosine at $z$. In the conventions of~\cite[(4.2), (4.12), (4.27) and (4.29) in the arXiv version]{NR}, the coefficient for the two distinct basic twist fields and the vertex operator $V_{(0,1)}$ is $\sqrt2\,2^{-1/R^2}$ at compactification radius $R$. At the Potts radius $R=2$ this gives $2^{1/4}$. Numerical studies of the FK three-point ratio include~\cite[Section~5]{PSVD} and~\cite[Table~I and Section~III.D]{LDJS}.

Recall $Q_{12|34}$ from~\eqref{eq:four-pair-event}. By the cluster coloring, with $\rho_i:=\rho_\delta(z_{i,\delta})$ and $\sigma_i$ in~\eqref{eq:four-connected}, we have
\begin{equation*}
 Q_{12|34}=\mu_\delta^{\rm Potts}[\sigma_1\sigma_2\rho_3\rho_4].
\end{equation*} Thus the two branch points correspond to two identical twist fields and the two cosines to two copies of $V_{(0,1)}$. In the coordinates $(0,\eta,1,\infty)$, the mixed correlation predicted by~\cite[Section~3]{Zam} and~\cite[Section~4.6]{PRS} takes the form
\begin{equation}
 \frac{|1+\sqrt{1-\eta}|^{1/2}+|1-\sqrt{1-\eta}|^{1/2}}
 {\sqrt2\,|\eta|^{1/4}|1-\eta|^{1/8}}
 =\frac{1}{|1-\eta|^{1/8}}\sqrt{1+\sqrt{\tfrac{1+|\eta|+|1-\eta|}{2|\eta|}}}.
 \label{eq:four-ashkin-teller}
\end{equation}
The equality follows by squaring. The right side is $\beta^{1/4}$ times the limit in~\eqref{eq:four-mixed}. The two terms on the left correspond to the two choices of relative sign in the mixed conformal blocks of~\cite[(4.30)--(4.35)]{NR} at $R=2$.

Exchanging $\rho_\delta$ and $\tau_\delta$ gives the same correlation in terms of four twist fields with labels $0,0,1,1$ at $R=2$~\cite[(3.9), (4.25)]{NR}.

At the parafermionic point of the Ashkin--Teller model, the joint scaling limit of the polarization field and the height was identified in~\cite[Theorems~1.1 and~1.3]{CK}. The computation of the polarization two-point function in~\cite[Section~1.3]{CK} also uses the Baxter--Kelland--Wu coupling. The mixed correlation studied here requires us to determine how conditioning two points to be connected affects the height correlations in their complement. A Gaussian free field that changes sign under sheet exchange is constructed in~\cite[Section~5.2.2 and Corollary~5.4]{Lupu}. A branched double cover of the disk is used in~\cite[Section~3.2.1 and Lemma~3.15]{AL} to compute a two-point function of twist fields.
\end{remark}

\begin{remark}[Connection probabilities and conformal loop ensembles]
For every $n\geq2$, the normalized probability that $n$ marked vertices belong to the same cluster has a conformally covariant scaling limit in critical site percolation on the triangular lattice~\cite[Theorem~1.1 and Corollary~1.2]{Camia}. For the critical FK-Ising model on the square lattice, this holds for every partition of the $n$ vertices without singletons~\cite[Theorem~1.1 and (1.3)]{CF}. Summing over partitions with even block sizes gives conformal covariance of the Ising spin correlations with free boundary conditions~\cite[Corollary~1.2]{CF}.

The three-point ratio for site percolation and the corresponding ratio for clusters of the conformal loop ensemble $\mathrm{CLE}_\kappa$ were determined in~\cite[Theorems~1.1 and~1.4]{ACSW}. The discussion following Theorem~1.4 in~\cite{ACSW} explains how to obtain the FK-Ising ratio using~\cite[Theorems~2.2 and~2.3]{CCK} and~\cite{CF}. For the analogous three-point ratio for spin clusters in the continuum fuzzy Potts model with $1<q<4$, see~\cite[Theorem~1.2]{CLWZ}.

At $q=4$, convergence of the interfaces to nested $\mathrm{CLE}_4$ and conformal covariance of renormalized connection probabilities were proved in~\cite[Theorem~1.2 and Corollary~1.3]{ADHLM} for simply connected domains with free boundary conditions. For convergence of the interfaces in the full plane, see~\cite[Corollary~1.3]{HM}. In our proof of the three-point formula, conditioning on $a\leftrightarrow b$ leaves only the connection from $z$ to the common cluster to be compared with a disk event.
\end{remark}

\begin{remark}[The continuum constant at $\kappa=4$]
Write $R_{\mathrm{cluster}}(\kappa)$ for the ratio of the three-point cluster Green function to the square root of the product of the two-point cluster Green functions in~\cite[(1.7)]{ACSW}. This convention counts both types of clusters. Giving each Green function weight $1/2$ to select one type multiplies the ratio by $\sqrt2$. This is the same factor as in~\eqref{eq:intro-cancellation}. To deduce the lattice ratio from the continuum formula, one would need to identify the scaling limits of the two- and three-point connection probabilities with the moment densities of the natural cluster measures in~\cite[(1.6)--(1.7)]{ACSW} for one type of cluster, with the same normalization per marked point.

In the imaginary DOZZ formula of~\cite[(1.2) and Theorem~1.4]{ACSW}, the parameter $2/\sqrt\kappa$ equals $1$ and all three charges equal $-1/4$. Evaluating the formula gives $R_{\mathrm{cluster}}(4)=4^{-1/8}$. Thus $\sqrt2\,R_{\mathrm{cluster}}(4)=2^{1/4}$. The two factors agree separately with the lattice comparison in Section~\ref{sec:uniform-onearm} and the Gaussian calculation in Subsection~\ref{sec:vertex-target}.
\end{remark}
\begin{remark}[Fusion of two marked points]
\label{rem:intro-four-fusion}
Let $\mathcal P_3$ and $\mathcal P_4$ denote the three- and four-point limits in Corollary~\ref{cor:explicit-normalization}. For fixed distinct $z_2,z_3,z_4$, we obtain the fusion asymptotic predicted in~\cite[(3.18)--(3.19)]{PRS},
\begin{equation*}
 \lim_{z_1\to z_2}|z_{12}|^{1/8}\mathcal P_4(z_1,z_2,z_3,z_4)
 =2^{1/4}\mathcal P_3(z_2,z_3,z_4).
\end{equation*}
Indeed, put $r=|\eta|$ and $t=|1-\eta|=1+O(r)$. At $(\alpha,\beta,\gamma)=(r,1,t)$, the right sides of~\eqref{eq:four-mixed} and~\eqref{eq:four-single-spin} are both $r^{-1/4}+O(r^{1/4})$. Their leading terms cancel in~\eqref{eq:four-connected}. The other two pairings each contribute $\sqrt2\,r^{-1/8}(1+O(r))$ before division by two. Hence
\begin{equation*}
 \mathbf f(|\eta|,1,|1-\eta|)\sim (2^{1/4})^2|\eta|^{-1/8}
 \qquad\text{as }\eta\to0.
\end{equation*}
Multiplying by $\beta^{-1/4}$ and using $\alpha\beta=|z_{12}z_{34}z_{13}z_{24}|$ gives the assertion.
For critical site percolation on the triangular lattice, the expansion of the four-point function of the density field as two points merge contains a logarithmic term~\cite[Theorem~1.1]{CFope},~\cite[Section~3.1]{CFlog}.
\end{remark}

\begin{remark}[Further insertions]
\label{rem:four-point}
With more insertions the same cover tests a parity condition. Every cluster other than $C_{a\leftrightarrow b}$ must contain an even number of the additional marks. Already at five points this allows the cluster of $a,b$ to contain just one more mark, with the other two forming a separate pair. Even varying $a,b$ gives only ten sums, each containing the all-connected probability and three probabilities of type $3+2$. Adding $t$ to each of the latter and subtracting $3t$ from the former leaves all ten sums unchanged. Thus Proposition~\ref{prop:mixed-spins} computes a family of mixed moments for any number of insertions, while recovering general connectivities requires further information.
\end{remark}
\endgroup

\smallskip
We also mention that, in the critical planar Ising model, spinors on double covers branched at the spin insertions were used in~\cite[Theorem~1.2 and Section~2.1.2]{CHI} to prove conformal invariance of spin correlations. For the scaling limits of correlations of primary fields and the uniqueness of the scaling limit of the magnetization field, see~\cite[Theorem~1.2]{CHIprimary} and~\cite{CGN}, respectively. More recently, the scaling limits of correlations of local spin polynomials were identified with correlations in the $M(4,3)$ minimal model~\cite[Theorem~2.4]{CIK}.

\smallskip
\noindent\textbf{Organization of the paper.}
Section~\ref{sec:setup} gives the loop identities and deduces the two- and three-point limits from the comparison with disk averages and the Gaussian limits, as outlined in Subsection~\ref{sec:proof-structure}. Section~\ref{sec:uniform-onearm} proves the comparison and applies it to several insertions, yielding the four-point limits of Subsection~\ref{sec:intro-four-point}.

The rest of the paper follows the outline in Subsection~\ref{sec:intro-proof-gaussian}. Section~\ref{sec:finite-matrices} establishes the transfer formula used in Steps~1 and~2. Section~\ref{sec:height-increment-bounds} proves the mean-value identity under the separation assumption of Step~1 and analyticity under translation in Step~2. Section~\ref{sec:branch-regularity} gives the moment and continuity estimates needed to pass to subsequential limits. Section~\ref{sec:rotation-harmonicity} establishes rotation invariance and compactness. Subsection~\ref{sec:rotation-global-harmonicity} then carries out the four steps. Step~3 removes the separation assumption and Step~4 gives harmonicity of the point correlations. Section~\ref{sec:reflection-fusion} proves the collision estimate~\eqref{eq:intro-point-collision}. Section~\ref{sec:gaussian-correlations} deduces the Wick formula~\eqref{eq:intro-wick} and proves convergence of the spatial averages, completing the proof of Theorem~\ref{thm:intro-odd}.

\smallskip\noindent\textbf{Acknowledgment.}
HBC acknowledges funding from the NYU Shanghai Start-Up Fund and support from the NYU--ECNU Institute of Mathematical Sciences at NYU Shanghai. 

\smallskip\noindent\textbf{AI usage.}
The proof of the three-point formula was obtained through a series of prompts to ChatGPT (5.6 and 6) in late August and September 2026. From October through December 2026, ChatGPT (6, 6.2, and 6.3) was also used to draft and revise the manuscript and to check and refine parts of the proof. As the manuscript was nearing completion, ChatGPT 6.3 suggested a simple proof of the four-point formula, which is included in the final version.

\section{FK preparation and deduction of the main results}
\label{sec:setup}

We express the conditional probability of a third connection in terms of a height on the double cover. Subsection~\ref{sec:vertex-normalization-cancellation} then deduces the two- and three-point limits from the relative comparison of Proposition~\ref{prop:normalized-point-disk} and the Gaussian limits of Theorem~\ref{thm:separated-reflection-Gaussian} and Corollary~\ref{cor:smeared-reflection-Gaussian}.

\subsection{Lattice and probability conventions}

We retain the notation $\phi_\delta$ for the full-plane law and $\phi:=\phi_1$. If $U\subset\mathbb R^2$ is a domain and $\xi$ is a partition of its lattice boundary, $\phi_{U\cap\delta\mathbb Z^2}^{\xi}$ denotes the corresponding finite-volume measure. When the mesh has been fixed, we write $\phi_U^\xi$ for this measure. Boundary vertices in the same block of $\xi$ are identified when counting clusters. The symbols $0$ and $1$ denote free and wired boundary conditions, respectively. Throughout, $\delta$ denotes the primal mesh. Marked primal vertices belong to $\delta\mathbb Z^2$. The \emph{height-face centers} are the centers of the faces of $\delta\mathbb Z^{2,\times}$ and form the incidence lattice $\delta\mathbb Z^{2,\tssquare}$ of mesh $\delta/\sqrt2$. When $\delta$ is fixed and no ambiguity is possible, we write the positions without a subscript. In every limit statement, the notation $x_\delta$ denotes a point of the specified lattice at scale $\delta$ satisfying the convergence specified in that statement.

For a simple primal circuit $\gamma$, we use $\phi^1_{\operatorname{int}\gamma}$ for the wired law on the vertices on and inside $\gamma$. We hold the circuit edges open and wire all vertices of $\gamma$ together. The random edges are those with relative interiors strictly inside $\gamma$, including edges incident to the circuit. A connection to $\gamma$ ends at any of its vertices. In this domain we count only medial loops inside $\gamma$.

For $x\in\mathbb R^2$ and $0<r<R$, set
\begin{align*}
 B_r(x)&:=\{y\in\mathbb R^2:|y-x|\leq r\}
 \quad\text{and}\quad \Lambda_r(x):=x+[-r,r]^2,\\
 \operatorname{Ann}_x(r,R)&:=\Lambda_R(x)\setminus\Lambda_r(x).
\end{align*}
We omit $x$ when $x=0$. Distances are measured in the embedding $\delta\mathbb Z^2\subset\mathbb R^2$. Thus a Euclidean distance $r$ corresponds to $r/\delta$ lattice spacings. For a set $A\subset\mathbb R^2$, define its primal-vertex discretization by
\begin{equation}
 A_\delta^{\mathrm p}:=\left\{v\in\delta\mathbb Z^2:\bigl(v+[-\delta/2,\delta/2]^2\bigr)\cap A\neq\varnothing\right\}.
 \label{eq:primal-discretization}
\end{equation}
For events written in the form $x\leftrightarrow A$ or $A\leftrightarrow B$, we use the primal-vertex discretization of the set. In particular, we write
\begin{equation*}
 \{x\leftrightarrow A\}:=\{\exists v\in A_\delta^{\mathrm p}:x\leftrightarrow v\}.
\end{equation*}
For disk averages we also use contact with a closed cluster region. The regions are constructed in Subsection~\ref{sec:cluster-regions}, and their contact events are defined in Subsection~\ref{sec:disk-contact}. Balls are Euclidean and boxes are square throughout the paper. For a set or event $A$, write $A^{\complement}$ for its complement in the ambient space under consideration.

Recall from Subsection~\ref{sec:intro-proof-gaussian} that for an integer $N\geq1$ the one-arm probability on the unit lattice is
\begin{equation}
 \pi_1(N):=\phi[0\leftrightarrow\partial\Lambda_N].
 \label{eq:onearm}
\end{equation}
We call $\{v\leftrightarrow\partial\Lambda_R(v)\}$ a one-arm event. When $\pi_1$ is evaluated at a noninteger lattice radius, we round down with a minimum of one. Such rounding changes the comparisons below by a bounded factor. In particular, $\phi_\delta[0\leftrightarrow\partial\Lambda_R]\asymp\pi_1(R/\delta)$. We use $X\asymp Y$ to mean $cY\leq X\leq CY$, with constants independent of the mesh and the scales specified in the assertion.

For a finite graph with vertex set $V$ and edge set $E$, the FK weight of $\omega\subset E$ is proportional to
\begin{equation*}
 2^{|\omega|}4^{k(\omega^\xi)},
\end{equation*}
where $k(\omega^\xi)$ counts clusters after the boundary identifications. Conditional on the exterior edges of a subdomain, the interior has this same law with the boundary partition induced by the exterior. We use this domain Markov property, the FKG inequality, the Russo--Seymour--Welsh crossing estimates, and relative mixing in the forms stated in \cite[Propositions~2.1--2.3]{FK4}. In particular, if $0<d_-\leq|a-b|\leq d_+<\infty$ with $d_-,d_+$ independent of $\delta$, we have
\begin{equation}
 \phi_\delta[a\leftrightarrow b]\asymp\pi_1(|a-b|/\delta)^2.
 \label{eq:two-point-one-arm-comparison}
\end{equation}
The upper bound follows by exposing disjoint endpoint boxes and using the wired one-arm bound. For the lower bound, extend the two arms through a fixed collection of rectangles and surrounding circuits and apply FKG. In a disk or box $D$ of radius $R$, the same comparison holds uniformly over boundary conditions when $|a-b|\geq\eta R$ and $\dist(\{a,b\},\partial D)\geq\eta R$ for fixed $\eta\in(0,1)$. Indeed, we can then fit the two endpoint boxes and the connecting rectangles inside $D$, with aspect ratios bounded in terms of $\eta$.

\subsection{Medial loops, cluster regions, and ordinary loop observables}
\label{sec:cluster-regions}

\leavevmode At each $m\in\delta\mathbb Z^{2,\times}$, the edge of $\delta\mathbb Z^{2,*}$ crossing the primal edge at $m$ is open if and only if the primal edge is closed. To average a height over a Euclidean disk, we need to specify the planar region occupied by each cluster. We do this by resolving the four incident medial edges at every midpoint into two disjoint arcs.

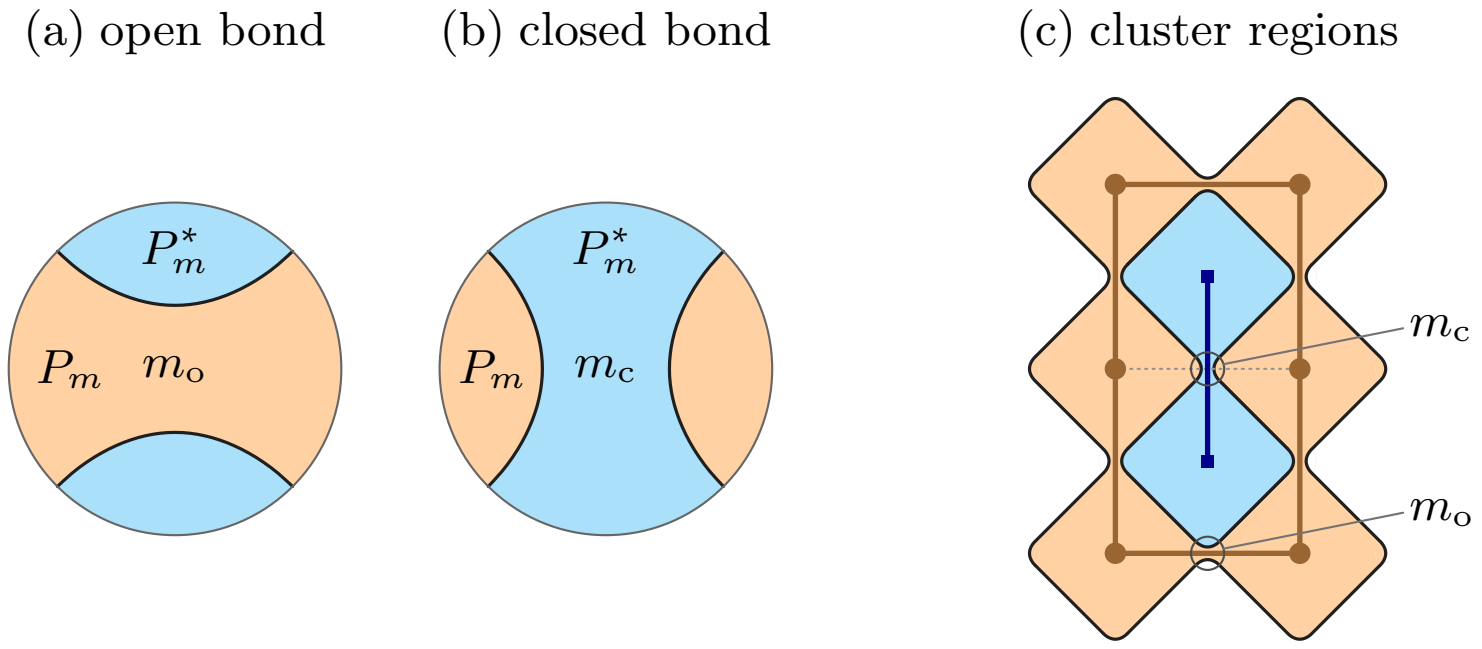
\begin{figure}[!htb]
\centering
\begin{tikzpicture}[font=\small,line join=round,line cap=round]
 \colorlet{regp}{orange!36!white}
 \colorlet{regd}{cyan!30!white}
 \colorlet{regloop}{black!88}
\def\regbranch{plot[smooth] coordinates {
   (0.707107,-0.707107) (0.626798,-0.618718) (0.560368,-0.530330)
   (0.505579,-0.441942) (0.461218,-0.353553) (0.426723,-0.265165)
   (0.401946,-0.176777) (0.386978,-0.088388) (0.381966,0.000000)
   (0.386978,0.088388) (0.401946,0.176777) (0.426723,0.265165)
   (0.461218,0.353553) (0.505579,0.441942) (0.560368,0.530330)
   (0.626798,0.618718) (0.707107,0.707107)}}
 \def\regcap#1#2{\def\regfill{#2}\ifx\regfill\regbase\else
    \begin{scope}[rotate=#1]
     \path[fill=#2] \regbranch arc[start angle=45,end angle=-45,radius=1] -- cycle;
     \draw[regloop,line width=.6pt] \regbranch;
    \end{scope}
   \fi}
\def\regdisk#1#2#3#4{\def\regbase{#2}\fill[#2] (0,0) circle[radius=1];
   \regcap{#1}{#3}\regcap{#1+180}{#4}}
 \foreach \cx/\angle/\basefill/\capfill/\statelabel/\pointlabel in
  {0/90/regp/regd/open/o,2.85/0/regd/regp/closed/c}{
  \begin{scope}[shift={(\cx,0)}]
   \node at (0,2.22) {\textup{(\ifnum\angle=90 a\else b\fi)}\;\statelabel\ bond};
   \begin{scope}[scale=1.10]
    \regdisk{\angle}{\basefill}{\capfill}{\capfill}
    \draw[black!60,thin] (0,0) circle[radius=1];
   \end{scope}
   \node at (0,0) {$m_{\mathrm{\pointlabel}}$};
   \ifnum\angle=90
     \node at (-.69,0) {$P_m$}; \node at (0,.79) {$P_m^*$};
   \else
     \node at (-.75,0) {$P_m$}; \node at (0,.79) {$P_m^*$};
   \fi
  \end{scope}}
 \begin{scope}[shift={(6.22,-1.22)},scale=1.22]
  \node at (.5,2.82) {\textup{(c)}\;cluster regions};
\def\regface#1#2#3{\path[fill=#3,draw=regloop,line width=.6pt]
     (#1+.5,#2)--(#1,#2+.5)--(#1-.5,#2)--(#1,#2-.5)--cycle;}
  \foreach \i in {0,1}{\foreach \j in {0,1,2}{\regface{\i}{\j}{regp}}}
  \foreach \j in {.5,1.5}{\regface{.5}{\j}{regd}}
\def\regat#1#2#3#4#5#6{\begin{scope}[shift={(#1,#2)},scale=.09]
     \regdisk{#3}{#4}{#5}{#6}\end{scope}}
  \foreach \j in {0,1,2}{
    \regat{-.5}{\j}{0}{white}{regp}{white}
    \regat{1.5}{\j}{0}{white}{white}{regp}}
  \foreach \i in {0,1}{
    \regat{\i}{-.5}{90}{white}{regp}{white}
    \regat{\i}{2.5}{90}{white}{white}{regp}}
  \foreach \j in {.5,1.5}{
    \regat{0}{\j}{180}{regp}{white}{regd}
    \regat{1}{\j}{180}{regp}{regd}{white}}
  \regat{.5}{0}{90}{regp}{regd}{white}
  \regat{.5}{1}{0}{regd}{regp}{regp}
  \regat{.5}{2}{90}{regp}{white}{regd}
  \draw[black!42,densely dotted,thin] (0,1)--(1,1);
  \draw[brown!80!black,line width=1pt] (0,0) rectangle (1,2);
  \draw[blue!55!black,line width=1pt] (.5,.5)--(.5,1.5);
  \foreach \i in {0,1}{\foreach \j in {0,1,2}{\fill[brown!80!black] (\i,\j) circle[radius=1.65pt];}}
  \foreach \j in {.5,1.5}{\fill[blue!55!black] (.5,\j) ++(-.035,-.035) rectangle ++(.07,.07);}
  \foreach \j/\letter in {0/o,1/c}{
    \draw[black!70,thin] (.5,\j) circle[radius=.09];
    \draw[black!55,thin] (.585,\j+.025)--(1.56,\j+.22) node[right,inner sep=1pt,text=black] {$m_{\mathrm{\letter}}$};}
 \end{scope}
\end{tikzpicture}
\caption{Two disks of the same configuration, enlarged in (a) and (b). In both, the primal edge is horizontal. Gold denotes $P_m$, blue denotes $P_m^*$, and the dark arcs belong to both sets. Panel (c) shows a primal cluster $C$ consisting of the six open edges of a rectangle and the dual cluster $C^*$ inside it. The closed middle bond at $m_{\mathrm c}$ allows the two dual sites to connect. Including their boundaries, the gold annulus is $\mathscr R_\delta^{\mathrm p}(C)$ and the blue region it surrounds is $\mathscr R_\delta^{\mathrm d}(C^*)$.}
\label{fig:fk-medial-regions}
\end{figure}

Choose $\kappa\in(0,1/10)$ so that the closed disks $\mathcal D_m:=B_{\kappa\delta}(m)$ centered at distinct medial vertices $m$ are disjoint, and fix $\alpha\in(0,1/4)$. If $m$ is the midpoint of a primal edge $e$, let $u_e$ be the unit vector parallel to $e$ and let $u_e^\perp$ be its counterclockwise rotation by $\pi/2$. For both horizontal and vertical bonds, use coordinates in which the disk has unit radius and the primal bond lies along the first coordinate axis. The coordinate map is
\begin{equation*}
 \chi_m:\mathcal D_m\to \overline B_1(0),
 \qquad
 \chi_m(u):=\left(\frac{(u-m)\cdot u_e}{\kappa\delta},
 \frac{(u-m)\cdot u_e^\perp}{\kappa\delta}\right).
\end{equation*}
For $\omega_e\in\{0,1\}$, define the closed subsets $P_m(\omega),P_m^*(\omega)\subset\mathcal D_m$ by
\begin{align*}
 P_m(\omega)&:=\chi_m^{-1}\left(\left\{(x,y)\in\overline B_1(0):
 x^2-y^2\geq(1-2\omega_e)\alpha(1-x^2-y^2)^2\right\}\right),\\
 P_m^*(\omega)&:=\chi_m^{-1}\left(\left\{(x,y)\in\overline B_1(0):
 x^2-y^2\leq(1-2\omega_e)\alpha(1-x^2-y^2)^2\right\}\right).
\end{align*}
When the primal edge is open, the origin belongs to the interior of $P_m$, and the left and right primal sectors join across the disk. When it is closed, the upper and lower dual sectors join through the origin in $P_m^*$. Figure~\ref{fig:fk-medial-regions} shows both cases.
Their common boundary has four endpoints on $\partial\mathcal D_m$, one on each medial edge incident to $m$, and pairs these endpoints without crossings. The pairing is the one selected by the state $\omega_e$. Outside $\bigcup_m\mathcal D_m$, join these boundary arcs by the straight medial-lattice segments. The resulting pairwise disjoint Jordan curves are the medial loops. We denote their collection by $\mathcal L_\delta(\omega)$, or simply $\mathcal L_\delta$, where $\delta$ is the mesh of the primal lattice.

Each connected component of $\mathbb R^2\setminus\bigcup_{\ell\in\mathcal L_\delta}\ell$ contains exactly one primal or one dual FK cluster. For a primal cluster $C$ and a dual cluster $C^*$, define
\begin{equation}
 \mathscr R_\delta^{\mathrm p}(C):=\overline{U_C}
 \qquad\text{and}\qquad
 \mathscr R_\delta^{\mathrm d}(C^*):=\overline{U_{C^*}},
 \label{eq:closed-cluster-regions}
\end{equation}
where $U_C$ and $U_{C^*}$ are the corresponding components of the complement of the medial loops. These closed sets have the same connectivity as $C$ and $C^*$, deformation retract onto the corresponding embedded cluster graphs, and lie at Hausdorff distance at most $C\delta$ from them. Moreover, if $\omega\leq\omega'$ edgewise and $C$ is a primal cluster of $\omega$, then $\mathscr R_\delta^{\mathrm p}(C)$ is contained in $\mathscr R_\delta^{\mathrm p}(C')$, where $C'$ is the primal cluster of $\omega'$ containing $C$. The map that interchanges primal and dual lattices sends $P_m(\omega)$ to $P_m^*(1-\omega)$ after a quarter-turn of the local coordinates.

At criticality all primal and dual clusters are almost surely finite by \cite[Theorem~2]{DST} and planar duality, so the preceding definitions in the full plane are obtained by finite-volume exhaustion.

To recover ordinary height differences from the loops, give the jump into the bounded interior of each loop $\ell$ a sign $\boldsymbol{\epsilon}_\ell$. Conditional on the loops, these signs are independent with
\begin{equation*}
 \mathbb P(\boldsymbol{\epsilon}_\ell=1)=\mathbb P(\boldsymbol{\epsilon}_\ell=-1)=\frac12.
\end{equation*}
Along a path between two faces, entering a loop contributes $\boldsymbol{\epsilon}_\ell$ and leaving it contributes $-\boldsymbol{\epsilon}_\ell$. These contributions telescope for each loop, so their sum depends only on the two faces. Write $h_\delta$ for the resulting height, defined up to an additive constant. We average over the FK configuration and the signs using $\E_\delta$ from~\eqref{eq:intro-six-vertex-expectation}. By the Baxter--Kelland--Wu correspondence at $q=4$ (see the proof of \cite[Theorem~3.1]{FK4}), for any bounded function $F$ of the arrows alone, $\E_\delta[F(\omega^{\rm 6V})]=\int F\,\mathrm d\nu_\delta^{\rm 6V}$. The medial lattice has mesh $\delta/\sqrt2$ and is rotated with respect to the primal lattice. The corresponding constant in the logarithmic kernel cancels when taking differences.

Write $h_\delta^{\rm cell}$ for the extension constant on each medial face and $h_\delta^{\rm reg}$ for the extension constant on each open cluster region. Both agree at the face centers. Values on the respective boundaries are immaterial for area integrals.

To evaluate the characteristic function of a height average, take a compactly supported integrable $F:\mathbb R^2\to\mathbb R$ of integral zero, so that $\int Fh_\delta^{\rm reg}$ is independent of the additive constant. With the loops fixed, averaging the sign of $\ell$ gives one cosine. For the product over the loops we use the notation~\cite[Section~3.1]{FK4}
\begin{equation}
 \mathcal A_F(\mathcal L_\delta):=\prod_{\ell\in\mathcal L_\delta}\cos\left(\int_{\operatorname{int}(\ell)}F(x)\,\mathrm dx\right).
 \label{eq:ordinary-loop-product}
\end{equation}
Here $\operatorname{int}(\ell)$ is the bounded planar component enclosed by $\ell$. Taking the FK expectation therefore gives
\begin{equation*}
 \phi_\delta[\mathcal A_F(\mathcal L_\delta)]
 =\E_\delta\left[\exp\left(\img\int F(x)h_\delta^{\rm reg}(x)\,\mathrm dx\right)\right].
\end{equation*}
The product is defined by finite-volume exhaustion. Loops surrounding the entire support have zero integral and contribute one. For $h_\delta^{\rm cell}$, the same sign average uses the union of the faces whose centers lie inside $\ell$ in place of $\operatorname{int}(\ell)$. For a finite linear combination $F$ of disk indicators with $\int F=0$, the facewise formula of \cite[Theorem~3.1 and Section~3.3, following equation~(3.10)]{FK4} and the extension comparison below give
\begin{equation}
 \lim_{\delta\downarrow0}\phi_\delta[\mathcal A_F(\mathcal L_\delta)]
 =\exp\left(\frac1{2\pi^2}\iint F(x)F(y)\log|x-y|\,\mathrm dx\,\mathrm dy\right).
 \label{eq:ordinary-M-formula}
\end{equation}
Indeed, the ordinary version of \eqref{eq:cluster-region-cell-comparison}, proved in Subsection~\ref{sec:smeared-reflection}, gives $\int F(h_\delta^{\rm reg}-h_\delta^{\rm cell})\to0$ in $L^2$ as $\delta\downarrow0$. The two characteristic functions thus have the same limit.

\subsection{Conditioning two vertices to be connected}
\label{sec:reflection-positive}

Fix distinct $a,b\in\delta\mathbb Z^2$ and sample an FK configuration conditioned on $a\leftrightarrow b$. Write $C_{a\leftrightarrow b}$ for the unique open cluster containing both $a$ and $b$. A third primal vertex $z$ belongs to $C_{a\leftrightarrow b}$ precisely when no medial loop separates it from $C_{a\leftrightarrow b}$. We will give each separating loop an independent sign and add its contribution to the height at $z$. Averaging the cosine of $\pi/2$ times this height will detect the absence of separating loops. To compare heights at several points we must also prescribe how each contribution varies as the observation point moves. In the matrix representation of the conditioning, crossing a cut from $a$ to $b$ exchanges the two arrow labels and hence reverses the sign of a height increment, as in \eqref{eq:local-transport-height-identities}. The double cover records this sign convention geometrically.

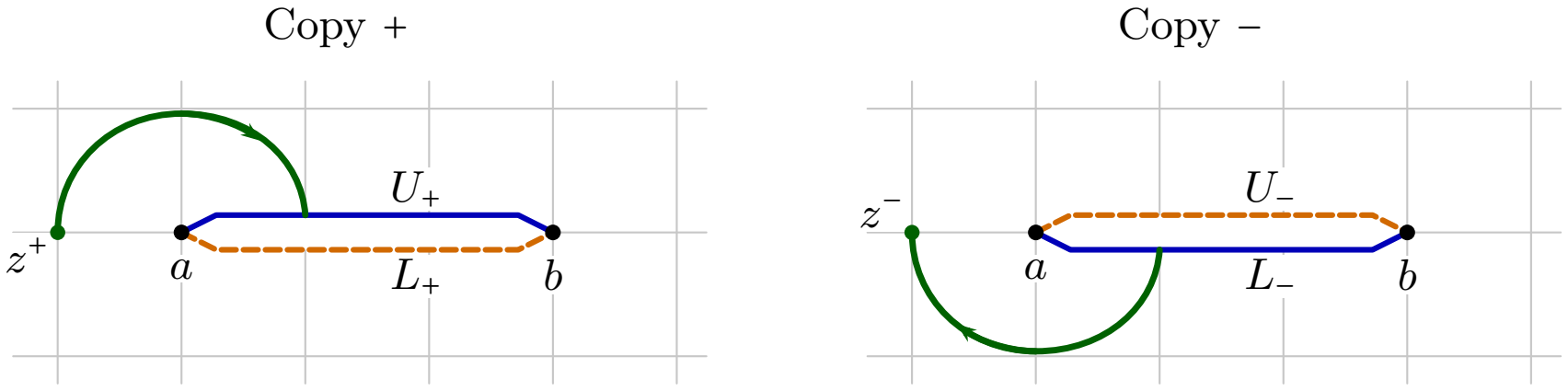
\begin{figure}[!htb]
\centering
\begin{tikzpicture}[x=.89cm,y=.89cm,font=\small,line cap=round,line join=round,
  mesh/.style={draw=black!22,line width=.4pt},
  bankone/.style={draw=blue!72!black,line width=1.15pt},
  banktwo/.style={draw=orange!82!black,line width=1.15pt,dash pattern=on 3pt off 1.5pt},
  walk/.style={draw=green!38!black,line width=1.3pt},
  readwalk/.style={walk,-{Stealth[length=4pt]}},
  coverlabel/.style={inner sep=.8pt,fill=white,font=\small}]
 \foreach \k/\shift/\copysign in {1/0/+,2/6.9/-}{
  \begin{scope}[shift={(\shift,0)}]
   \node at (1.25,1.65) {Copy $\copysign$};
   \foreach \i in {-1,...,4}{\draw[mesh] (\i,-1.22)--(\i,1.22);}
   \foreach \j in {-1,0,1}{\draw[mesh] (-1.36,\j)--(4.24,\j);}
   \fill[white] (0,0)--(.28,.14)--(2.72,.14)--(3,0)--(2.72,-.14)--(.28,-.14)--cycle;
   \ifnum\k=1
     \draw[bankone] (0,0)--(.28,.14)--(2.72,.14)--(3,0);
     \draw[banktwo] (0,0)--(.28,-.14)--(2.72,-.14)--(3,0);
     \draw[walk] (-1,0).. controls (-1,.53) and (-.57,.96)..(0,.96)
          .. controls (.57,.96) and (.97,.59)..(1,.14);
     \draw[readwalk] (0,.96).. controls (.24,.96) and (.48,.86)..(.64,.74);
     \node[coverlabel,anchor=north east] at (-1.02,0) {$z^+$};
   \else
     \draw[banktwo] (0,0)--(.28,.14)--(2.72,.14)--(3,0);
     \draw[bankone] (0,0)--(.28,-.14)--(2.72,-.14)--(3,0);
     \draw[walk] (1,-.14).. controls (.97,-.59) and (.57,-.96)..(0,-.96)
          .. controls (-.57,-.96) and (-1,-.53)..(-1,0);
     \draw[readwalk] (0,-.96).. controls (-.24,-.96) and (-.48,-.86)..(-.64,-.74);
     \node[coverlabel,anchor=south east] at (-1.02,0) {$z^-$};
   \fi
   \node[coverlabel,anchor=south] at (1.90,.17) {$U_{\copysign}$};
   \node[coverlabel,anchor=north] at (1.90,-.17) {$L_{\copysign}$};
   \fill[green!38!black] (-1,0) circle[radius=1.55pt];
   \foreach \i/\vertex in {0/a,3/b}{
      \fill (\i,0) circle[radius=1.6pt];
      \node[coverlabel,anchor=north] at (\i,-.18) {$\vertex$};}
  \end{scope}}
\end{tikzpicture}
\caption{The double cover of the mesh branched at $a,b$. The two banks of the slit are drawn apart. Glue $U_+$ to $L_-$ (solid) and $L_+$ to $U_-$ (dashed). The green path starts at $z^+$, passes from $U_+$ to $L_-$ and ends at $z^-$. Its projection winds once around $a$ and returns to $z$.}
\label{fig:two-sheeted-mesh}
\end{figure}

Choose a simple arc from $a$ to $b$ independently of the FK configuration. Label the two copies of the slit plane $+$ and $-$ and glue opposite banks at matching planar points, as in Figure~\ref{fig:two-sheeted-mesh}. Changing the cut can change the labels $z^\pm$. The two constructions give the same cover once we match the lifts of infinity. Each of $a$ and $b$ has one lift, and every other point has two. A circuit winding once around $a$ and zero times around $b$ exchanges the two lifts of its starting point. The height defined below jumps across the lifted medial loops.

Write $\widehat{\mathbb C}:=\mathbb C\cup\{\infty\}$ for the Riemann sphere. The resulting compactified surface $\Sigma_{a,b}$ and its projection $\mathsf{proj}:\Sigma_{a,b}\to\widehat{\mathbb C}$ have the algebraic description
\begin{equation*}
 \left\{(z,y)\in\mathbb C^2:y^2=(z-a)(z-b)\right\},
 \qquad \mathsf{proj}(z,y):=z,
\end{equation*}
with two points added above infinity. In this description $\iota(z,y)=(z,-y)$. Choose the sign of $y$ so that $y/z$ tends to $1$ at $\infty^+$. Then $w=y/(z-b)$ agrees with~\eqref{eq:intro-cover-coordinate} for the straight slit, since its square is $(z-a)/(z-b)$ and its value at $\infty^+$ is $1$. Over any simply connected open set $U$ avoiding the branch points, $\mathsf{proj}^{-1}(U)$ consists of two components, each mapped homeomorphically onto $U$. We call either component a \emph{local sheet over $U$}.

On $\{a\leftrightarrow b\}$, both branch points lie on the same side of every medial loop $\ell$. Let $D_\ell$ be the component of $\widehat{\mathbb C}\setminus\ell$ containing neither branch point. It is a disk, so its inverse image consists of two disks exchanged by $\iota$. Label them $D_\ell^+$ and $D_\ell^-$ by a fixed measurable rule depending only on $\ell,a,b$. For instance, take the first point in a fixed enumeration of $\mathbb Q^2$ that lies in $D_\ell$ and let $D_\ell^+$ contain the lift with lexicographically larger pair $(\operatorname{Re}y,\operatorname{Im}y)$. Use the same labels for all observations. Given the configuration, choose independent signs $\boldsymbol{\epsilon}_\ell$, each equally likely to be $+1$ or $-1$. Set $\mathscr U_\delta:=\mathbb C\setminus\bigcup_{\ell\in\mathcal L_\delta}\ell$. To make a loop give opposite contributions at the two lifts of the same point, give its two lifted disks opposite coefficients and assign zero outside them. More precisely, we set
\begin{equation}
 d_\ell:\mathsf{proj}^{-1}(\mathscr U_\delta)\to\{-1,0,1\},
 \qquad
 d_\ell(\widetilde z):=\1_{D_\ell^+}(\widetilde z)-\1_{D_\ell^-}(\widetilde z).
 \label{eq:signed-loop-coefficient}
\end{equation}
Adding the signed contributions of the loops gives
\begin{equation}
 H_\delta:\mathsf{proj}^{-1}(\mathscr U_\delta)\to\mathbb Z,
 \qquad
 H_\delta(\widetilde z):=\sum_{\ell\in\mathcal L_\delta}\boldsymbol{\epsilon}_\ell d_\ell(\widetilde z).
 \label{eq:odd-loop-height}
\end{equation}
We call $H_\delta$ the \emph{signed height on the double cover}. It is zero throughout the lift of the region containing $C_{a\leftrightarrow b}$ and constant on each connected component of $\mathsf{proj}^{-1}(\mathscr U_\delta)$. Its jumps specify it everywhere. On entering $D_\ell^+$ across its boundary the height increases by $\boldsymbol{\epsilon}_\ell$, and on entering $D_\ell^-$ it increases by $-\boldsymbol{\epsilon}_\ell$. Leaving either disk reverses the jump. A path passing through a glued bank continues in the same lifted region until it meets a lifted medial loop. Thus one can read the height at $\widetilde z$ by starting at $a$ with height zero and adding the jumps along a path to $\widetilde z$. Each disk entered and later left contributes zero in total, as is expressed by \eqref{eq:signed-loop-coefficient}. At any finite observation point, every contributing loop separates its projection from $a$ and crosses a fixed bounded path joining them. Local finiteness of the mesh makes the sum finite. In particular it is defined at the primal vertices and the height-face centers. Exchanging $D_\ell^+$ and $D_\ell^-$ amounts to negating one symmetric sign and preserves the joint law.

Recall from~\eqref{eq:conditioned-height-expectation} that $\E_{\delta,a\leftrightarrow b}$ averages first over the independent loop signs and then over the FK configuration conditioned on $a\leftrightarrow b$. For an observable $F$ of the configuration alone this gives $\E_{\delta,a\leftrightarrow b}[F]=\phi_\delta[F\mid a\leftrightarrow b]$.

Since $d_\ell(\iota\widetilde z)=-d_\ell(\widetilde z)$ for each loop, the height satisfies
\begin{equation}
 H_\delta(\iota\widetilde z)=-H_\delta(\widetilde z).
 \label{eq:height-oddness}
\end{equation}
This fixes the additive constant. The one-point cosine does not depend on the choice of lift, since cosine is even. To see where the lift enters a joint observation, fix the configuration and average the signs at two points. Independence gives
\begin{equation*}
 \mathbb E_{\boldsymbol{\epsilon}}\!\left[H_\delta(\widetilde z)H_\delta(\widetilde z')\mid\omega\right]
 =\sum_{\ell\in\mathcal L_\delta} d_\ell(\widetilde z)d_\ell(\widetilde z').
\end{equation*}
A loop contributes $+1$ if both observations are in the same lifted disk, $-1$ if one is in each of its two lifted disks, and zero otherwise. Exchanging one lift reverses every nonzero contribution.

The involution $\iota$ leaves the projected point $z$ fixed. The Euclidean reflection used in Subsection~\ref{sec:matrix-reflection} acts on the projected lattice itself. There a block of observations is reflected across a slice, and gluing it to the reflected, conjugated block gives the squared vector norm in \eqref{eq:finite-reflected-functional-norm}.

\begin{proposition}[The exact three-point identity]
\label{prop:exact-plane-vertex}
For a third primal vertex $z$ and either choice of sign, we have
\begin{equation}
 \frac{\phi_\delta[a\leftrightarrow z\leftrightarrow b]}{\phi_\delta[a\leftrightarrow b]}
 =\E_{\delta,a\leftrightarrow b}\left[\cos\left(\frac\pi2H_\delta(z^\pm)\right)\right].
 \label{eq:exact-plane-vertex}
\end{equation}
\end{proposition}

\begin{proof}
Let $N_{a,b;z}$ be the number of loops separating $z$ from both $a$ and $b$. Conditional on $\mathcal L_\delta$, independence of the signs in \eqref{eq:odd-loop-height} gives, for every $t\in\mathbb R$,
\begin{equation*}
 \E_{\delta,a\leftrightarrow b}\left[e^{\img tH_\delta(z^\pm)}\mid\mathcal L_\delta\right]
 =(\cos t)^{N_{a,b;z}}.
\end{equation*}
At $t=\pi/2$ this is $\1_{\{N_{a,b;z}=0\}}$, with the empty product equal to one. On $\{a\leftrightarrow b\}$, let $C_{a\leftrightarrow b}$ be the open cluster containing $a,b$. If $z\in C_{a\leftrightarrow b}$, no medial loop separates $z$ from $a,b$. If $z\notin C_{a\leftrightarrow b}$, then the component of $\mathbb R^2\setminus\bigcup_{\ell\in\mathcal L_\delta}\ell$ containing $z$ is different from the component containing $C_{a\leftrightarrow b}$. A loop on the adjacency path between these components separates $z$ from both $a$ and $b$. We conclude that
\begin{equation*}
 \{N_{a,b;z}=0\}\cap \{a\leftrightarrow b\}
 =\{a,z,b\text{ belong to one open cluster}\}.
\end{equation*}
Averaging proves \eqref{eq:exact-plane-vertex}. The expectation is real by symmetry of the signs, and the cosine is unchanged by \eqref{eq:height-oddness}.
\end{proof}

\subsection{The Gaussian limits on the double cover}
\label{sec:Gaussian-limit-statement}

We state the correlation limit that will be proved in Section~\ref{sec:gaussian-correlations}. Its discrete expectations are defined by \eqref{eq:conditioned-height-expectation}. Its spatial-average consequence, Corollary~\ref{cor:smeared-reflection-Gaussian}, is the Gaussian input used in the deduction of the main theorem. Neither statement is an application of the full-plane theorem to a branched cover.

Recall the coordinate $w:\Sigma_{a,b}\to\widehat{\mathbb C}$ from~\eqref{eq:intro-cover-coordinate}, normalized by $w(\infty^+)=1$. Solving $w^2=(z-a)/(z-b)$ for the projection gives
\begin{equation}
 z=\frac{b w^2-a}{w^2-1}.
 \label{eq:cover-projection-in-w}
\end{equation}
The coordinate $w$ identifies the cover with the Riemann sphere. By \eqref{eq:cover-projection-in-w}, the branch points have coordinates $0,\infty$, whereas the two points above planar infinity have coordinates $1,-1$. Near $w=\infty$ the local coordinate is $1/w$.

The limiting covariance must change sign when either lift is exchanged. In the coordinate $w$ this suggests subtracting the ordinary logarithmic kernel evaluated at $-w'$ from the same kernel evaluated at $w'$, where $w':=w(\widetilde z')$. To exclude both singularities, put
\begin{equation*}
 \mathcal D_{a,b}^{(2)}
 :=\{(\widetilde z,\widetilde z')\in\Sigma_{a,b}^2:
 \widetilde z'\notin\{\widetilde z,\iota\widetilde z\}\}.
\end{equation*}
Define $G_{a,b}:\mathcal D_{a,b}^{(2)}\to\mathbb R$ by
\begin{equation}
G_{a,b}(\widetilde z,\widetilde z')
:=\frac1{\pi^2}\log\left|\frac{w(\widetilde z)+w(\widetilde z')}{w(\widetilde z)-w(\widetilde z')}\right|.
\label{eq:explicit-reflection-Green}
\end{equation}
The values at $w=\infty$ or $w'=\infty$ are defined by continuous extension. For even $k$, its Wick function is the sum over all pairings $\pi$ of $\{1,\ldots,k\}$ of $\prod_{\{i,j\}\in\pi}G_{a,b}(\widetilde z_i,\widetilde z_j)$; for odd $k$ it is zero. This defines the term ``Gaussian correlation'' without treating the continuum GFF as a pointwise random function.

\begin{theorem}[Separated correlations on the double cover]
\label{thm:separated-reflection-Gaussian}
Fix distinct points $a,b,z_1,\ldots,z_k\in\mathbb R^2$. Take primal vertices $a_\delta,b_\delta$ tending to $a,b$ and medial face centers $z_{i,\delta}\in\delta\mathbb Z^{2,\tssquare}$ tending to $z_i$. Choose the lifts so that $w_\delta(\widetilde z_{i,\delta})\to w(\widetilde z_i)$ with $w_\delta$ given by~\eqref{eq:intro-cover-coordinate} for $a_\delta,b_\delta$. For the signed height~\eqref{eq:odd-loop-height} under the law in~\eqref{eq:conditioned-height-expectation}, we have
\begin{equation}
\lim_{\delta\downarrow0}\E_{\delta,a_\delta\leftrightarrow b_\delta}\left[\prod_{i=1}^kH_\delta(\widetilde z_{i,\delta})\right]
=\begin{cases}
\displaystyle\sum_\pi\prod_{\{i,j\}\in\pi}G_{a,b}(\widetilde z_i,\widetilde z_j),&k\text{ even},\\
0,&k\text{ odd}.
\end{cases}
\label{eq:reflection-Wick-limit}
\end{equation}
Convergence is uniform on compact sets of distinct configurations, with the sheet choices continued locally. The same conclusion holds for products of increments. For each factor replaced by $H_\delta(\widetilde z_{i,\delta})-H_\delta(\widetilde z'_{i,\delta})$, take the difference of the right-hand side of~\eqref{eq:reflection-Wick-limit} at $\widetilde z_i$ and $\widetilde z'_i$, keeping the other arguments fixed. We require all limiting projections, including those of the additional points, to be pairwise distinct and different from $a,b$.
\end{theorem}

The proof of Theorem~\ref{thm:separated-reflection-Gaussian} is given in Subsection~\ref{sec:Gaussian-uniqueness-proof}. It uses the compactness and harmonicity of Proposition~\ref{prop:reflection-global-harmonicity} and the collision formula in Corollary~\ref{cor:limiting-point-collision}.

Theorem~\ref{thm:separated-reflection-Gaussian} describes products of heights at distinct points. The point-to-disk comparison in Proposition~\ref{prop:normalized-point-disk} uses the law of the height averaged over a disk of fixed radius. We therefore integrate the same signed height from \eqref{eq:odd-loop-height} on one local sheet. In passing from point correlations to moments of averages one must bound contributions from nearby integration points. Subsection~\ref{sec:smeared-reflection} supplies the integrable bound used for this passage.

Fix a bounded open set $U\subset\mathbb C$ whose closure avoids $a,b$, and choose a continuous lift $z\mapsto\widetilde z$ on $U$. For $z\in\delta\mathbb Z^{2,\tssquare}$, extend the value at the chosen lift of $z$ constantly over its lifted medial face whenever the face lies in $U$. For a bounded measurable $f:U\to\mathbb R$ with compact support in $U$, define
\begin{equation}
 H_\delta(f):=\int_U f(z)H_\delta(\widetilde z)\,\mathrm dz.
 \label{eq:reflection-smearing}
\end{equation}
For $z=x+\img y$, the measure $\mathrm dz=\mathrm dx\,\mathrm dy$ is ordinary planar area. The sheet fixes the integrand. In particular, for a disk $B\Subset U$ and $f=\mathbf1_B/|B|$, the value of $H_\delta(f)$ is the area average over the chosen lift of $B$. If $Q$ ranges over the height cells and $z_Q$ denotes the center of $Q$, then we have
\begin{equation*}
 H_\delta(f)=\sum_{Q:\,Q\cap\operatorname{supp}f\ne\varnothing}
 H_\delta(\widetilde z_Q)\int_{Q\cap U}f(z)\,\mathrm dz.
\end{equation*}
For all sufficiently small $\delta$, the cells that meet $\operatorname{supp} f$ lie in $U$. For a second function $g$ in a chart $V$, the lift over $V$ can be chosen separately.

\begin{corollary}[Gaussian limits for spatial averages]
\label{cor:smeared-reflection-Gaussian}
Under the hypotheses and with the normalization of Theorem~\ref{thm:separated-reflection-Gaussian}, every finite collection of the averages \eqref{eq:reflection-smearing} converges jointly in law, and in all joint moments, to centered Gaussian variables, denoted by $H(f)$. Their covariance is
\begin{equation}
 \operatorname{Cov}(H(f),H(g))
 =\int_U\int_V f(z)g(z')G_{a,b}(\widetilde z,\widetilde z')\,\mathrm dz'\,\mathrm dz.
 \label{eq:smeared-reflection-covariance}
\end{equation}
The conclusion includes uniform disk averages and is unchanged when the discrete height is extended constantly within each open primal or dual cluster region, with arbitrary values on the interfaces. It also holds along convergent sequences of distinct branch points and disk centers, with the disk radii fixed and the chosen disks staying away from the branch points. The limiting averages agree on overlapping charts and change sign when the sheet is exchanged.
\end{corollary}

We write $H$ for this centered Gaussian family of linear functionals and $\int fH$ for $H(f)$. We use $\mathbb E$ for its Gaussian expectation and $\E_{\delta,a\leftrightarrow b}$ for the discrete expectation in~\eqref{eq:conditioned-height-expectation}.

The proof of Corollary~\ref{cor:smeared-reflection-Gaussian}, including the extension comparison and the assertion about moving disk centers, is given in Subsection~\ref{sec:smeared-reflection}. The same extension comparison applies to the ordinary height in \eqref{eq:ordinary-M-formula}.

\subsection{The point-to-disk comparison used in the deduction}
\label{sec:point-disk-statement}

\leavevmode For a primal vertex $z$ and radius $\varepsilon>0$, the disk in~\eqref{eq:intro-disk-observables} has center
\begin{equation}
 c:=z+(\delta/4,\delta/4).
 \label{eq:quarter-cell-center}
\end{equation}
To keep the frequency $\pi/2$ of the point identity \eqref{eq:exact-plane-vertex}, multiply the uniform probability density on this disk by $\pi/2$. The resulting profile is
\begin{equation}
 F_{\varepsilon,c}(x):=\frac1{2\varepsilon^2}\mathbf1_{B_\varepsilon(c)}(x).
 \label{eq:normalization-disk-profile}
\end{equation}
Thus $\int_{\mathbb R^2} F_{\varepsilon,c}(x)\,\mathrm dx=\pi/2$. In the following disk observables, use the extension of the height that is constant on each open cluster region from Subsection~\ref{sec:cluster-regions}. Corollary~\ref{cor:smeared-reflection-Gaussian} applies to this extension.

For distinct $a,z,b\in\delta\mathbb Z^2$ with $B_\varepsilon(c)\cap\{a,b\}=\varnothing$, choose one continuous lift of the disk. Denote the conditional cosine expectation in~\eqref{eq:intro-disk-observables} by $\Psi_\delta(\varepsilon;a,z,b)$. Symmetry of the signs gives
\begin{equation}
 \Psi_\delta(\varepsilon;a,z,b)
 =\E_{\delta,a\leftrightarrow b}\left[
 \exp\left(\img\int_{\mathbb R^2}F_{\varepsilon,c}(x)
 H_\delta(\widetilde x)\,\mathrm dx\right)\right].
 \label{eq:reflection-smeared-expectation}
\end{equation}
Exchanging the lift negates the integral by~\eqref{eq:height-oddness} and hence leaves the expectation unchanged.

For distinct primal vertices $x,y$ and their respective centers $c_x,c_y$ given by~\eqref{eq:quarter-cell-center}, write $A_\delta(x,y)$ for the ordinary cosine expectation in~\eqref{eq:intro-disk-observables}, suppressing $\varepsilon$. Averaging the orientations as in~\eqref{eq:ordinary-loop-product} gives
\begin{equation}
 A_\delta(x,y)
 =\phi_\delta\!\left[\mathcal A_{F_{\varepsilon,c_x}-F_{\varepsilon,c_y}}(\mathcal L_\delta)\right].
 \label{eq:ordinary-disk-observable}
\end{equation}

\begin{proposition}[Normalized point-to-disk comparisons]
\label{prop:normalized-point-disk}
There are constants $C>1$ and $\vartheta>0$ such that, for every $d>0$, $\delta\leq\varepsilon/C$, and $\varepsilon\leq d/C$, the following assertions hold.

For primal vertices $a,z,b$ with minimum pairwise distance at least $d$, recall from \eqref{eq:normalized-three-point-definition} that
\begin{equation*}
 R_{3,\delta}(a,z,b)=\frac{\phi_\delta[a\leftrightarrow z\leftrightarrow b]}{\sqrt{\phi_\delta[a\leftrightarrow z]\,\phi_\delta[z\leftrightarrow b]\,\phi_\delta[a\leftrightarrow b]}}.
\end{equation*}
This normalized three-point probability satisfies
\begin{equation}
 R_{3,\delta}(a,z,b)
 =\sqrt2\,\Psi_\delta(\varepsilon;a,z,b)
 \left(\frac{A_\delta(a,b)}{A_\delta(a,z)A_\delta(z,b)}\right)^{1/2}
 \bigl(1+O((\varepsilon/d)^{\vartheta})\bigr).
 \label{eq:fully-smeared-three-point-ratio}
\end{equation}
For two primal pairs $(x,y)$ and $(u,v)$ with $|x-y|,|u-v|\geq d$, we have
\begin{equation}
 \frac{\phi_\delta[x\leftrightarrow y]}{\phi_\delta[u\leftrightarrow v]}
 =\frac{A_\delta(x,y)}{A_\delta(u,v)}
 \bigl(1+O((\varepsilon/d)^{\vartheta})\bigr).
 \label{eq:normalized-pair-disk-comparison}
\end{equation}
The relative-error constants are uniform on compact sets of distinct triples and distinct pairs, respectively.
\end{proposition}

Section~\ref{sec:uniform-onearm} proves Proposition~\ref{prop:normalized-point-disk}. The local point-to-disk and loop factors are defined in \eqref{eq:offcenter-point-normalization} and \eqref{eq:typed-local-factors}, respectively, and cancel before \eqref{eq:fully-smeared-three-point-ratio}--\eqref{eq:normalized-pair-disk-comparison} are obtained. No asymptotic value of either factor is part of this proposition.

\subsection{The Gaussian disk integrals}
\label{sec:vertex-target}

Let $h$ denote the ordinary Gaussian distribution of Theorem~\ref{thm:DCKLM-full-plane-input}, defined modulo constants, and let $H$ be the centered Gaussian family in Corollary~\ref{cor:smeared-reflection-Gaussian}. We compute the continuum expectations corresponding to the two types of disk observables in \eqref{eq:fully-smeared-three-point-ratio}. The ordinary covariance is $-\pi^{-2}\log|x-y|$, up to an additive constant that disappears for functions with integral zero. Fix $u\in B_1(0)$ and set $r:=|u|$. The angular mean-value identity for the logarithm gives
\begin{equation*}
 \frac1\pi\int_{B_1(0)}\log|u-v|\,\mathrm dv
 =2\int_0^1 t\log\max\{r,t\}\,\mathrm dt.
\end{equation*}
Splitting the integral at $t=r$ gives
\begin{align*}
 2\int_0^1 t\log\max\{r,t\}\,\mathrm dt
 &=2\int_0^r t\log r\,\mathrm dt+2\int_r^1t\log t\,\mathrm dt\\
 &=r^2\log r+\left[t^2\log t-\frac{t^2}{2}\right]_{t=r}^{t=1}
 =\frac{r^2-1}{2}.
\end{align*}
Averaging this identity over $u\in B_1(0)$ yields
\begin{align*}
 \frac1{\pi^2}\iint_{B_1(0)\times B_1(0)}\log|u-v|\,\mathrm du\,\mathrm dv
 &=\frac1\pi\int_{B_1(0)}\frac{|u|^2-1}{2}\,\mathrm du\\
 &=\int_0^1(r^2-1)r\,\mathrm dr=-\frac14.
\end{align*}
After the change of variables $x=z+\varepsilon u$ and $y=z+\varepsilon v$, we obtain
\begin{equation}
 \frac1{\pi^2\varepsilon^4}
 \iint_{B_\varepsilon(z)\times B_\varepsilon(z)}
 \log|x-y|\,\mathrm dx\,\mathrm dy
 =\log\varepsilon-\frac14.
 \label{eq:disk-self-integral}
\end{equation}
For two disjoint disks, the corresponding cross integral is $\log|z-z'|$: apply the mean-value property of $\log|x-y|$ successively in the two disks. Since $\int F_{\varepsilon,z}=\pi/2$, the covariance $-\pi^{-2}\log|x-y|$ and \eqref{eq:disk-self-integral} give
\begin{align*}
 \operatorname{Var}\left(\int(F_{\varepsilon,z}-F_{\varepsilon,z'})h\right)
 &=-\frac1{\pi^2}\iint
 (F_{\varepsilon,z}-F_{\varepsilon,z'})(x)
 (F_{\varepsilon,z}-F_{\varepsilon,z'})(y)
 \log|x-y|\,\mathrm dx\,\mathrm dy\\
 &=-\frac12\left(\log\varepsilon-\frac14\right)
 +\frac12\log|z-z'|\\
 &=\frac12\log\frac{|z-z'|}{\varepsilon}+\frac18.
\end{align*}
A centered Gaussian variable of variance $v$ has characteristic function $\exp(-v/2)$ at argument one. Applying this identity to the preceding variance gives
\begin{equation}
 \mathbb E\left[\exp\left(\img\int_{\mathbb R^2}
 (F_{\varepsilon,z}-F_{\varepsilon,z'})(x)h(x)\,\mathrm dx\right)\right]
 =\exp(-1/16)\left(\frac{\varepsilon}{|z-z'|}\right)^{1/4}.
 \label{eq:exact-continuum-dipole-average}
\end{equation}
This equality is exact for disjoint round disks.

For the Gaussian field on the double cover, recall
\begin{equation*}
 G_{a,b}(\widetilde z,\widetilde z')
 =\frac1{\pi^2}\log\left|
 \frac{w(\widetilde z)+w(\widetilde z')}{w(\widetilde z)-w(\widetilde z')}\right|,
 \qquad w(\widetilde z)^2=\frac{z-a}{z-b},
\end{equation*}
from \eqref{eq:explicit-reflection-Green}. Since $w'(z)/w(z)=(a-b)/(2(z-a)(z-b))$ on a local sheet, we have
\begin{align*}
 \lim_{z'\to z}\left(G_{a,b}(\widetilde z,\widetilde z')
 +\frac1{\pi^2}\log|z-z'|\right)
 &=\frac1{\pi^2}\log\left|\frac{2w(z)}{w'(z)}\right|\\
 &=\frac1{\pi^2}\log\frac{4|z-a||z-b|}{|a-b|}.
\end{align*}
Choose the branch of $w$ on a neighborhood of $B_\varepsilon(z)$ avoiding $a,b$. On the product of two copies of this disk the function
\begin{equation*}
 (x,y)\longmapsto \frac{(w(x)+w(y))(x-y)}{w(x)-w(y)}
\end{equation*}
extends holomorphically across $x=y$, with value $2w(x)/w'(x)$ there. It has no zeros since $w^2$ is injective and neither $w$ nor $w'$ vanishes. Its log modulus is therefore harmonic in each variable. Applying the disk mean-value property twice evaluates the regular part of the kernel at $(z,z)$. Together with \eqref{eq:disk-self-integral}, this gives
\begin{equation*}
 \operatorname{Var}\left(\int F_{\varepsilon,z}H\right)
 =\frac14\log\frac{4|z-a||z-b|}{\varepsilon|a-b|}
 +\frac1{16}.
\end{equation*}
It follows that
\begin{equation}
 \mathbb E\exp\left(\img\int F_{\varepsilon,z}H\right)
 =\exp(-1/32)\varepsilon^{1/8}
 \left(\frac{|a-b|}{4|z-a||z-b|}\right)^{1/8}.
 \label{eq:computed-reflection-disk-average}
\end{equation}
This identity is exact for every disk $B_\varepsilon(z)$ avoiding $a,b$. The factors $\exp(-1/16)$ and $\exp(-1/32)$ come from the same disk self-integral and will cancel.

\subsection[Deduction of the two- and three-point limits]{Deduction of the two- and three-point limits}
\label{sec:vertex-normalization-cancellation}

We now deduce the two- and three-point limits from Corollary~\ref{cor:smeared-reflection-Gaussian}, Proposition~\ref{prop:normalized-point-disk}, and the ordinary full-plane input \eqref{eq:ordinary-M-formula}. The proofs of the two stated results are deferred to Sections~\ref{sec:uniform-onearm} and~\ref{sec:gaussian-correlations}; the deduction below does not use any further property of their proofs.

\begin{proof}[Proof of the three-point limit in Theorem~\ref{thm:completed-three-point-limit}]
\emph{Step 1. The limit at a fixed averaging radius.} Let $a_\delta,z_\delta,b_\delta$ converge to distinct $a,z,b\in\mathbb C$, and fix a positive lower bound $d$ on their pairwise distances for all sufficiently small $\delta$. Keep $\varepsilon>0$ fixed and sufficiently small relative to $d$. By \eqref{eq:reflection-smeared-expectation}, $\Psi_\delta$ is the characteristic function at argument one of the signed height integrated against $F_{\varepsilon,z_\delta+(\delta/4,\delta/4)}$ on one lift of the disk. The disk center converges to $z$. Under the conditioning $a_\delta\leftrightarrow b_\delta$, Corollary~\ref{cor:smeared-reflection-Gaussian} gives convergence in law of this integral to $\int F_{\varepsilon,z}H$, also for the cluster-region extension used here. Applying the bounded continuous function $t\mapsto e^{\img t}$ gives
\begin{equation}
 \lim_{\delta\downarrow0}\Psi_\delta(\varepsilon;a_\delta,z_\delta,b_\delta)
 =\mathbb E\left[\exp\left(\img\int F_{\varepsilon,z}H\right)\right].
 \label{eq:fixed-radius-cover-expectation}
\end{equation}

For the ordinary factors, take primal vertices $u_\delta,v_\delta$ converging to $u,v$ with $|u-v|>2\varepsilon$. Let $c_{u_\delta},c_{v_\delta}$ be their centers in~\eqref{eq:quarter-cell-center}. In~\eqref{eq:ordinary-disk-observable} the profile $F_\delta:=F_{\varepsilon,c_{u_\delta}}-F_{\varepsilon,c_{v_\delta}}$ converges almost everywhere to $F:=F_{\varepsilon,u}-F_{\varepsilon,v}$. Both have integral zero. We apply~\eqref{eq:ordinary-M-formula}, with the moving centers justified in Subsection~\ref{sec:smeared-reflection}. In the expansion of $F(x)F(y)$, each of the two integrals over a disk against itself contributes $(\pi/2)^2(\log\varepsilon-1/4)$ by~\eqref{eq:disk-self-integral}. Each cross term contributes $-(\pi/2)^2\log|u-v|$ by the mean-value property. Adding the four terms gives
\begin{equation}
 \lim_{\delta\downarrow0}A_\delta(u_\delta,v_\delta)
 =\exp\!\left(\tfrac14(\log\varepsilon-\tfrac14-\log|u-v|)\right)
 =\exp(-1/16)\left(\frac{\varepsilon}{|u-v|}\right)^{1/4}.
 \label{eq:fixed-radius-ordinary-expectation}
\end{equation}
We use this limit for $(u,v)\in\{(a,b),(a,z),(b,z)\}$.

All the limiting expectations are strictly positive. Define
\begin{equation}
 L_\varepsilon
 :=\sqrt2\,\exp(1/32)\varepsilon^{-1/8}
 \left(\frac{|a-z||z-b|}{|a-b|}\right)^{1/8}
 \mathbb E\left[\exp\left(\img\int F_{\varepsilon,z}H\right)\right].
 \label{eq:fixed-radius-limit-value}
\end{equation}
Substituting \eqref{eq:fixed-radius-cover-expectation}--\eqref{eq:fixed-radius-ordinary-expectation} into \eqref{eq:fully-smeared-three-point-ratio} gives
\begin{equation}
 \begin{split}
 (1-C(\varepsilon/d)^{\vartheta})L_\varepsilon
 &\leq\liminf_{\delta\downarrow0}R_{3,\delta}(a_\delta,z_\delta,b_\delta)\\
 &\leq\limsup_{\delta\downarrow0}R_{3,\delta}(a_\delta,z_\delta,b_\delta)
 \leq(1+C(\varepsilon/d)^{\vartheta})L_\varepsilon.
 \end{split}
 \label{eq:fixed-radius-three-point-trap}
\end{equation}
The relative error is bounded rather than sent to zero at this step; no limit of that error as $\delta\downarrow0$ is assumed.

\smallskip
\noindent\emph{Step 2. The limit as the averaging radius tends to zero.} By \eqref{eq:fixed-radius-limit-value} and \eqref{eq:computed-reflection-disk-average}, we obtain
\begin{align*}
 L_\varepsilon
 &=\sqrt2\,\exp(1/32)\varepsilon^{-1/8}
 \left(\frac{|a-z||z-b|}{|a-b|}\right)^{1/8}
 \exp(-1/32)\varepsilon^{1/8}
 \left(\frac{|a-b|}{4|z-a||z-b|}\right)^{1/8}\\
 &=\sqrt2\,4^{-1/8}=2^{1/4}.
\end{align*}
The disk self-integral constants, powers of $\varepsilon$, and all distances cancel. Letting $\varepsilon\downarrow0$ in \eqref{eq:fixed-radius-three-point-trap} proves
\begin{equation}
 \lim_{\delta\downarrow0}R_{3,\delta}(a_\delta,z_\delta,b_\delta)=2^{1/4}.
 \label{eq:completed-three-point-ratio}
\end{equation}
Thus the mesh limit is obtained from fixed-radius upper and lower bounds; no choice $\varepsilon=\varepsilon(\delta)$ is used.

For local uniformity, a counterexample sequence in a compact set of distinct triples has a subsequence converging to a distinct limiting triple. The estimates in Proposition~\ref{prop:normalized-point-disk} are uniform on this compact set, and Corollary~\ref{cor:smeared-reflection-Gaussian} applies along this moving sequence. Inequality~\eqref{eq:fixed-radius-three-point-trap}, followed by $\varepsilon\downarrow0$, then gives \eqref{eq:completed-three-point-ratio} on the subsequence, a contradiction.
\end{proof}

\begin{proof}[Proof of the two- and three-point limits in Corollary~\ref{cor:explicit-normalization}]
Apply \eqref{eq:normalized-pair-disk-comparison} to $(x_\delta,y_\delta)$ and $(0_\delta,1_\delta)$ approaching $(x,y)$ and $(0,1)$, with a common radius and offset. At fixed $\varepsilon$, \eqref{eq:fixed-radius-ordinary-expectation} gives the ratio of Gaussian limits as
\begin{equation*}
 \frac{\exp(-1/16)(\varepsilon/|x-y|)^{1/4}}
 {\exp(-1/16)\varepsilon^{1/4}}=|x-y|^{-1/4}.
\end{equation*}
The relative error in \eqref{eq:normalized-pair-disk-comparison} tends to zero as $\varepsilon\downarrow0$, proving
\begin{equation*}
 \lim_{\delta\downarrow0}
 \frac{\phi_\delta[x_\delta\leftrightarrow y_\delta]}{\phi_\delta[0_\delta\leftrightarrow1_\delta]}
 =|x-y|^{-1/4}.
\end{equation*}
The estimates in \eqref{eq:normalized-pair-disk-comparison} and the limits in \eqref{eq:fixed-radius-ordinary-expectation} are uniform on compact sets of distinct pairs; taking the mesh limit at fixed radius and then the radius limit gives local uniformity. Multiplying \eqref{eq:completed-three-point-ratio} by the square root of the three normalized pair probabilities proves the three-point assertion.
\end{proof}

Section~\ref{sec:uniform-onearm} proves Proposition~\ref{prop:normalized-point-disk} using only finite-mesh FK estimates. From Section~\ref{sec:finite-matrices} onwards, the remaining arguments establish Theorem~\ref{thm:separated-reflection-Gaussian} and Corollary~\ref{cor:smeared-reflection-Gaussian}.

\section{Relative point-to-disk comparison}
\label{sec:uniform-onearm}

An open circuit around a disk separates the cost of reaching a marked vertex inside it from the choice of a distant target. We first quantify this observation for connections to sets of vertices. Proposition~\ref{prop:proved-exterior-replacement} gives a relative error for exterior observables, as needed for the rotation argument in Section~\ref{sec:rotation-harmonicity}. For Proposition~\ref{prop:normalized-point-disk} we then consider contact with the closed cluster regions of \eqref{eq:closed-cluster-regions}. Conditionally on contact, we estimate both the probability of reaching the marked vertex and the mean of the disk's cosine product. Both local factors will cancel against their counterparts in the two-point functions.

In a finite domain $U$ with boundary partition $\xi$, a boundary target $S$ is a union of blocks of $\xi$. In $A\leftrightarrow S$ the path starts in $A_\delta^{\mathrm p}$ from \eqref{eq:primal-discretization} and may use the identifications in $\xi$. When the target lies outside $U$, reveal the exterior edges. Two vertices of the lattice boundary $\partial_\delta U$ belong to the same block if they are connected through this exterior, including any prescribed outer identifications. The target in $U$ is then the union of the blocks connected to the original target through the exterior.

We use the crossing estimates and quasi-multiplicativity of the one-arm probability from \cite[Theorem~2.1 and Proposition~2.3]{DCM}. In particular, extending an arm across an annulus of fixed aspect ratio costs at most a constant factor, and the probability of an arm from a vertex to distance $r$ is comparable to $\pi_1(r/\delta)$ from \eqref{eq:onearm}. Inscribed and circumscribed squares give these estimates for disks. We also use relative mixing \cite[Proposition~2.9, (2.6) and (Mix)]{DCM}. For $R/r$ sufficiently large, changing the boundary partition on a graph containing $B_R$ changes the probability of any event $I$ on the edges in $B_r$ by a relative error at most $C_{\mathrm{mix}}(r/R)^{c_{\mathrm{mix}}}$. If $D\supset B_{2R}$ and $O$ is an event on the edges outside $B_R$, then we have
\begin{equation}
\left|\phi_D^\xi[I\cap O]-\phi_D^\xi[I]\phi_D^\xi[O]\right|
\leq C_{\mathrm{mix}}(r/R)^{c_{\mathrm{mix}}}\phi_D^\xi[I]\phi_D^\xi[O].
\label{eq:ordinary-relative-mixing}
\end{equation}
The constants are uniform in the mesh, the partition and the target.

\subsection{A circuit coupling under a one-arm condition}

We couple two configurations conditioned on arms to different targets. Once we find a common open circuit surrounding $B_t$, the condition inside reduces in both samples to an arm from $B_\eta$ to that circuit.

\begin{lemma}
\label{lem:uniform-onearm-TV}
There are $C,c>0$ with the following property. Let $\delta\leq\eta\leq t$ and $L\geq Ct$. For $j=1,2$, let $\xi_j$ be a boundary partition of $B_L$, and let $S_j$ be a union of blocks of $\xi_j$ such that $\phi_{B_L}^{\xi_j}[B_\eta\leftrightarrow S_j]>0$. On the edges meeting $B_t$, the total variation distance between the two laws
\begin{equation*}
 \phi_{B_L}^{\xi_j}[\,\cdot\mid B_\eta\leftrightarrow S_j],\qquad j=1,2,
\end{equation*}
is at most $C(t/L)^c$. The same bound holds for domains $D_j\supset B_L$, boundary partitions $\xi_j$ of $D_j$, and targets $S_j\subset D_j\setminus B_L$ with $\phi_{D_j}^{\xi_j}[B_\eta\leftrightarrow S_j]>0$.
\end{lemma}

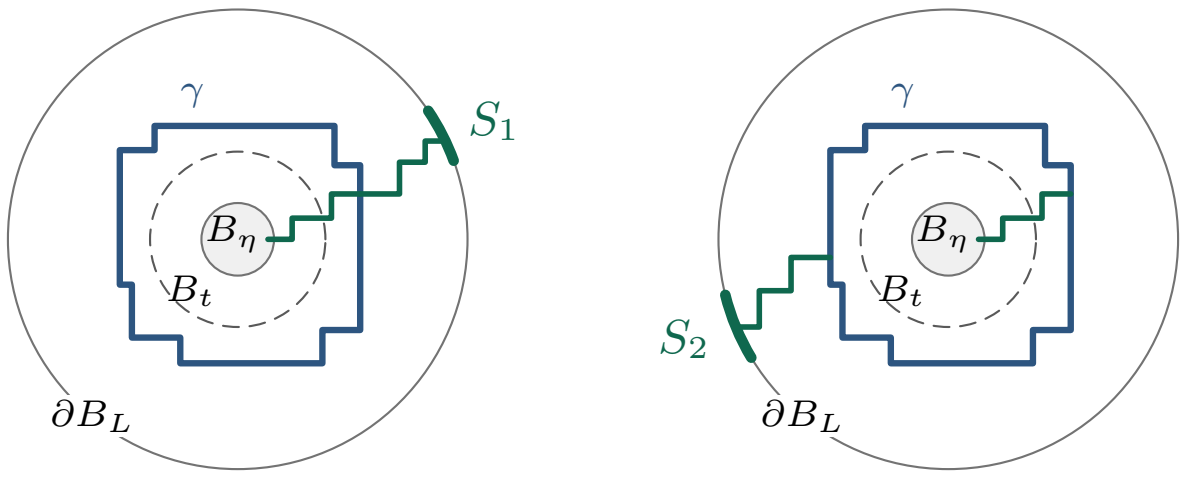
\begin{figure}[!htb]
\centering
\begin{tikzpicture}[x=1cm,y=1cm,line cap=round,line join=round,font=\small]
  \definecolor{circblue}{RGB}{45,85,128}
  \definecolor{armgreen}{RGB}{15,104,78}
  \foreach \k/\x in {1/0,2/4.7}{
   \begin{scope}[shift={(\x,0)}]
    \draw[black!55] (0,0) circle (1.52);
    \draw[black!65,densely dashed] (0,0) circle (.58);
    \filldraw[fill=black!6,draw=black!55] (0,0) circle (.24);
    \node[font=\scriptsize] at (-.035,.035) {$B_\eta$};
    \node[font=\scriptsize] at (-.31,-.34) {$B_t$};
    \node[font=\scriptsize,fill=white,inner sep=1pt] at (-.96,-1.17) {$\partial B_L$};
    \draw[circblue,line width=1.2pt] (-.70,-.65)--(-.38,-.65)--(-.38,-.82)
     --(.56,-.82)--(.56,-.60)--(.81,-.60)--(.81,.49)--(.64,.49)
     --(.64,.75)--(-.55,.75)--(-.55,.59)--(-.78,.59)--(-.78,-.30)
     --(-.70,-.30)--cycle;
    \node[circblue,anchor=south,font=\scriptsize] at (-.30,.75) {$\gamma$};
    \draw[armgreen,line width=1.05pt] (.20,0)--(.36,0)--(.36,.14)--(.62,.14)--(.62,.30)--(.81,.30);
    \ifnum\k=1
     \draw[armgreen,line width=1.05pt] (.81,.30)--(1.07,.30)--(1.07,.51)--(1.24,.51)--(1.24,.65)--(1.37,.65);
     \draw[armgreen,line width=2pt] (20:1.52) arc[start angle=20,end angle=34,radius=1.52];
     \node[armgreen,anchor=west] at (1.40,.78) {$S_1$};
    \else
     \draw[armgreen,line width=1.05pt] (-.78,-.12)--(-1.04,-.12)--(-1.04,-.34)--(-1.25,-.34)--(-1.25,-.58)--(-1.41,-.58);
     \draw[armgreen,line width=2pt] (194:1.52) arc[start angle=194,end angle=211,radius=1.52];
     \node[armgreen,anchor=east] at (-1.45,-.66) {$S_2$};
    \fi
   \end{scope}}
\end{tikzpicture}
\caption{A successful coupling in Lemma~\ref{lem:uniform-onearm-TV}. The two samples have the same open circuit $\gamma$ and the same configuration inside it. Only one arm from $B_\eta$ to $\gamma$ is drawn. Outside $\gamma$, the arms reach their respective targets and may leave the circuit at different vertices.}
\label{fig:common-arm-circuit}
\end{figure}

\begin{proof}
\emph{The law of a circuit in one annulus.}
Fix $\xi,S$ on $B_L$ and write $A:=\{B_\eta\leftrightarrow S\}$. We seek a circuit at distance $r:=L/M$ from the origin. Fix $M$ large enough that relative mixing between $B_{3r}$ and the exterior of $B_{L/16}$ has error at most $1/2$. Suppose $r\geq 8t$. Let $\Gamma$ be the innermost open circuit in $B_{2r}\setminus B_r$ surrounding $B_r$, with $\Gamma:=\varnothing$ if there is none. Its value is determined by the annulus. Moreover, to check $\Gamma=\gamma$ for a given circuit $\gamma$ it suffices to inspect the edges on and inside $\gamma$. Indeed, if another surrounding circuit enters the interior of $\gamma$, the two together contain a surrounding circuit enclosing a strictly smaller region inside $\gamma$.

For each nonempty $\gamma$, let $F_\gamma:=\{\Gamma=\gamma,\ B_\eta\leftrightarrow\gamma\}$. On this event the circuit wires its vertices. By the domain Markov property, given any interior realizing $F_\gamma$, the probability of an exterior connection from $\gamma$ to $S$ is the same wired exterior probability $\rho^\xi(\gamma)$ with outer partition $\xi$. Every arm to $S$ must meet $\gamma$, so
\begin{equation}
 \phi_{B_L}^\xi[\Gamma=\gamma\mid A]
 =\frac{\phi_{B_L}^\xi[F_\gamma]\,\rho^\xi(\gamma)}{\phi_{B_L}^\xi[A]} .
 \label{eq:circuit-factorization}
\end{equation}

\emph{A common part of the circuit laws.}
To compare the laws in \eqref{eq:circuit-factorization} for different $\xi,S$, consider the law of $\Gamma$ under free boundary conditions given that $\Gamma$ exists and is reached by $B_\eta$. Since the $F_\gamma$ are disjoint, this distribution is given by
\begin{equation*}
 Z=\sum_{\gamma\ne\varnothing}\phi_{B_L}^0[F_\gamma],
 \qquad
 m(\gamma)=\frac{\phi_{B_L}^0[F_\gamma]}{Z}\quad(\gamma\ne\varnothing),
 \qquad m(\varnothing)=0 .
\end{equation*}
To estimate $Z$, write $I:=\{B_\eta\leftrightarrow\partial B_{r/2}\}$. An arm from $B_\eta$ to $\partial B_{3r}$ and an open circuit surrounding $B_r$ in $B_{2r}\setminus B_r$ imply one of the events $F_\gamma$. By FKG, fixed-ratio arm extension, the crossing estimate and then relative mixing, we obtain
\begin{equation}
 Z\geq c\phi_{B_L}^0[I]\geq c'\phi_{B_L}^\xi[I]>0 .
 \label{eq:circuit-reference-mass}
\end{equation}
The same boundary-condition comparison gives $\phi_{B_L}^\xi[F_\gamma]\geq c\phi_{B_L}^0[F_\gamma]$ for every $\gamma$.

Let $O$ be the event of a connection from $\partial B_{L/8}$ to $S$ outside $B_{L/16}$. As $A\subset I\cap O$, \eqref{eq:ordinary-relative-mixing} gives
\begin{equation*}
 \phi_{B_L}^\xi[A]\leq C\phi_{B_L}^\xi[I]\phi_{B_L}^\xi[O].
\end{equation*}
To bound $\rho^\xi(\gamma)$ from below in terms of $\phi_{B_L}^\xi[O]$, work in the wired exterior of $\gamma$. Require $O$, an open path from $\gamma$ to $\partial B_{L/2}$, and an open circuit surrounding $B_{L/4}$ in $B_{3L/8}\setminus B_{L/4}$. The circuit joins the two paths. Wiring $\gamma$ dominates every partition induced by its interior, so the probability of $O$ is at least $\phi_{B_L}^\xi[O]$. For the same reason the radial path has probability at least that of an arm from $B_r$ to $\partial B_{L/2}$ in $B_L$, since such an arm must cross $\gamma$. The ratio $L/r=M$ is fixed, so the crossing estimates and FKG for these three increasing events give $\rho^\xi(\gamma)\geq c\phi_{B_L}^\xi[O]$.

In \eqref{eq:circuit-factorization} the factor $\phi_{B_L}^\xi[O]$ cancels. By \eqref{eq:circuit-reference-mass}, there is a constant $\kappa\in(0,1)$ independent of $\xi,S$ such that
\begin{equation}
 \phi_{B_L}^\xi[\Gamma=\gamma\mid A]\geq\kappa m(\gamma)
 \qquad\text{for every possible value of $\Gamma$.}
 \label{eq:circuit-common-minorant}
\end{equation}

\emph{Coupling and restarting.}
Write $m_j$ for the law of $\Gamma$ under $\phi_{B_L}^{\xi_j}[\,\cdot\mid B_\eta\leftrightarrow S_j]$. With probability $\kappa$, draw a single circuit $\gamma$ from $m$ and use it in both samples. Conditional on this circuit and the arm event, the interior in either sample has wired FK law conditioned on $F_\gamma$. Indeed, the exterior factor $\rho^{\xi_j}(\gamma)$ in \eqref{eq:circuit-factorization} cancels on conditioning. Thus we can draw the interior once for both samples and complete each exterior with its own conditional law, as in Figure~\ref{fig:common-arm-circuit}.

On failure, draw the two circuit values independently with respective laws
\begin{equation*}
 \frac{m_j(\gamma)-\kappa m(\gamma)}{1-\kappa},\qquad j=1,2,
\end{equation*}
including $\gamma=\varnothing$. These are probability laws by \eqref{eq:circuit-common-minorant}. For each sample independently, draw the edges exterior to $B_{r/2}$ from its arm-conditioned law given the selected circuit value. The exposed edges determine the circuit value. Thus the reweighting on failure multiplies all configurations with a given exterior by the same factor, leaving the conditional law inside $B_{r/2}$ unchanged. By the domain Markov property this is FK with the partition induced by that exterior, conditioned on an arm from $B_\eta$ to the blocks connected to $S_j$ through the exterior.

We can therefore repeat the construction, dividing the outer radius by $2M$ after each failure. As long as the current radius is at least $8Mt$, success gives agreement on all edges meeting $B_t$. There are $n\geq c_1\log(L/t)-C_1$ available attempts, each with conditional success probability $\kappa$. If all attempts fail, complete each sample according to its remaining conditional law. Thus under the coupling $\mathbb P$, the probability of disagreement satisfies
\begin{equation}
 \mathbb P[\omega_1|_{B_t}\ne\omega_2|_{B_t}]
 \leq (1-\kappa)^{n}\leq C(t/L)^c ,
 \label{eq:circuit-coupling-disagreement}
\end{equation}
where $\omega|_{B_t}$ denotes the states of the edges meeting $B_t$. This bounds the total variation distance. For $D_j\supset B_L$, first sample the exteriors of $B_L$ under the two conditioned laws. The bound for the induced partitions and targets is uniform, so it holds after averaging over the exteriors.
\end{proof}

\subsection{The cost of replacing one disk by its center}

Given an arm from $B_\eta$ to a distant target, we ask how likely it is that the origin itself reaches the target. For $\delta\leq\eta$ we define the reference value by taking the limit
\begin{equation}
\varepsilon_\delta(\eta)
:=\lim_{R\to\infty}
\phi_\delta[0\leftrightarrow\partial B_R\mid B_\eta\leftrightarrow\partial B_R].
\label{eq:canonical-epsilon}
\end{equation}

\begin{proposition}
\label{prop:uniform-circuit-onearm}
The limit in \eqref{eq:canonical-epsilon} exists and is comparable to $\pi_1(\eta/\delta)$. There are $C,c>0$ such that, for every lattice point $a$ and every open circuit $\gamma$ surrounding $B_s(a)$ with $s\geq C\eta$, the relative error satisfies
\begin{equation}
\left|
\frac{\phi^1_{\operatorname{int}\gamma}[a\leftrightarrow\gamma]}
{\varepsilon_\delta(\eta)\,
\phi^1_{\operatorname{int}\gamma}[B_\eta(a)\leftrightarrow\gamma]}-1
\right|\leq C(\eta/s)^c.
\label{eq:proved-UC}
\end{equation}
The same estimate holds for the ratio of the point and disk connection probabilities to any target at distance at least $s$ in the domains and boundary conditions of Lemma~\ref{lem:uniform-onearm-TV}, whenever the disk connection has positive probability.
\end{proposition}

\begin{proof}
By translation take $a=0$. Let $\mu:=\phi_D^\xi$ with $D\supset B_s$, and fix a target $S$ outside $B_s$ such that $A:=\{B_\eta\leftrightarrow S\}$ has positive probability. Since $\{0\leftrightarrow S\}\subset A$, the ratio of the two connection probabilities is $\rho(\mu,S):=\mu[0\leftrightarrow S\mid A]$.

Reveal all edges except those with both endpoints in the discretized disk $B_\eta$. This determines $A$. If $0$ reaches $S$, it must also reach $\partial B_\eta$ inside the disk. For $s\geq 2\eta$, the domain Markov property and comparison with wired boundary conditions bound the probability of this interior arm by $C\pi_1(\eta/\delta)$ for every revealed exterior. Averaging over the exteriors realizing $A$ gives the same upper bound for $\rho(\mu,S)$.

For $s\geq8\eta$, require in addition to $A$ an arm from $0$ to $\partial B_{5\eta}$ and an open circuit surrounding $B_{3\eta}$ in $B_{4\eta}\setminus B_{3\eta}$. Both arms meet the circuit, so $0\leftrightarrow S$. By FKG the conditional probability of the two additional events given $A$ is bounded below by the product of their probabilities, at least $c\pi_1(\eta/\delta)$ by arm extension and the crossing estimate. For bounded $\eta/\delta$ it suffices to open a fixed tree joining the vertices of the discretized disk, at uniformly positive cost by finite energy and FKG. Thus, uniformly in $D,\xi,S$ and $s\geq8\eta$, we obtain
\begin{equation}
 c\pi_1(\eta/\delta)\leq\rho(\mu,S)\leq C\pi_1(\eta/\delta).
 \label{eq:local-ratio-bound}
\end{equation}

To compare two such ratios, put $t:=\sqrt{\eta s}$ and take $s/\eta$ sufficiently large. Lemma~\ref{lem:uniform-onearm-TV} compares the conditioned laws inside $B_t$, whereas the connection to $S$ may use edges far outside this disk. We localize the comparison by looking for an open circuit surrounding $B_{2\eta}$ in $B_{t/2}\setminus B_{2\eta}$. Write $H$ for the event that such a circuit exists. On $H$, discover the outermost such circuit $\gamma$ from outside and reveal its exterior. Then $A$ is equivalent to an exterior connection from $\gamma$ to $S$ and an interior connection from $B_\eta$ to $\gamma$. Since the discovery uses only edges on and outside $\gamma$, the domain Markov property gives the wired law inside. Given the exterior and $A$, the probability that $0$ reaches $S$ is therefore
\begin{equation*}
 u(\gamma):=
 \phi^1_{\operatorname{int}\gamma}[0\leftrightarrow\gamma\mid B_\eta\leftrightarrow\gamma]
 =
 \frac{\phi^1_{\operatorname{int}\gamma}[0\leftrightarrow\gamma]}
      {\phi^1_{\operatorname{int}\gamma}[B_\eta\leftrightarrow\gamma]}.
\end{equation*}

For a configuration $x$ on the edges meeting $B_t$, let $g(x):=u(\gamma)$ if the search in $x$ finds $\gamma$, and $g(x):=0$ otherwise. The configuration $x$ determines $\gamma$, and the wired probability $u(\gamma)$ depends only on this circuit. Thus neither the outer domain $D$, its partition $\xi$, nor the target $S$ enters the definition of $g$. Each possible $\gamma$ surrounds $B_{2\eta}$, so the upper bound at distance $2\eta$ gives $0\leq g\leq C\pi_1(\eta/\delta)$. Averaging over the exterior of the discovered circuit yields
\begin{equation*}
 \rho(\mu,S)=
 \underbrace{\mathbb E_{\mu}\bigl[g(\omega|_{B_t})\mid A\bigr]}_{\displaystyle\mu[0\leftrightarrow S,H\mid A]}
 +\mu[0\leftrightarrow S,H^{\complement}\mid A].
\end{equation*}

Between radii $2\eta$ and $t/2$ we can place at least $c\log(t/\eta)-C$ disjoint annuli of fixed aspect ratio. In each, given the previously exposed annuli, the domain Markov property and uniform crossings give probability at least $c_*>0$ of an open surrounding circuit. Hence $\mu[H^{\complement}]\leq C(\eta/t)^{c_0}$. Since $\{0\leftrightarrow S\}\subset A$ and both $\{0\leftrightarrow S\}$ and $H$ are increasing, FKG gives
\begin{equation}
 \mu[0\leftrightarrow S,H^{\complement}\mid A]
 =\rho(\mu,S)\,\mu[H^{\complement}\mid 0\leftrightarrow S]
 \leq\rho(\mu,S)\,\mu[H^{\complement}].
 \label{eq:point-ratio-failure}
\end{equation}
Thus the contribution from $H^{\complement}$ is at most $C\pi_1(\eta/\delta)(\eta/t)^{c_0}$ by \eqref{eq:local-ratio-bound}.

For two choices $(\mu_j,S_j)$, let $\nu_j:=\mu_j[\,\cdot\mid B_\eta\leftrightarrow S_j]$. Couple the local configurations $X_j:=\omega_j|_{B_t}$ under $\nu_j$ by Lemma~\ref{lem:uniform-onearm-TV}, and denote the coupling by $\mathbb Q$. Since $g(X_1)=g(X_2)$ on $\{X_1=X_2\}$, we have
\begin{align*}
 \bigl|\nu_1[0\leftrightarrow S_1,H]-\nu_2[0\leftrightarrow S_2,H]\bigr|
 &=\bigl|\mathbb E_{\mathbb Q}[g(X_1)-g(X_2)]\bigr|\\
 &\leq C\pi_1(\eta/\delta)\,\mathbb Q[X_1\ne X_2]
 \leq C\pi_1(\eta/\delta)(t/s)^c .
\end{align*}
Adding the bounds from \eqref{eq:point-ratio-failure} for the two contributions on $H^{\complement}$ gives
\begin{equation}
 |\rho(\mu_1,S_1)-\rho(\mu_2,S_2)|
 \leq C\pi_1(\eta/\delta)\bigl((t/s)^c+(\eta/t)^{c_0}\bigr).
 \label{eq:comparison-two-arm-ratios}
\end{equation}
This also applies in the full plane by conditioning on the exterior of $B_s$ under each arm-conditioned law, as in Lemma~\ref{lem:uniform-onearm-TV}.

With $t=\sqrt{\eta s}$, the right-hand side of \eqref{eq:comparison-two-arm-ratios} is bounded by $C\pi_1(\eta/\delta)(\eta/s)^{c_1}$, where $c_1:=\tfrac12\min(c,c_0)$. Taking $\mu_1=\mu_2=\phi_\delta$, $S_1=\partial B_R$, $S_2=\partial B_{R'}$ and $s=\min(R,R')/2$ proves the Cauchy criterion in \eqref{eq:canonical-epsilon}. By \eqref{eq:local-ratio-bound}, $\varepsilon_\delta(\eta)\asymp\pi_1(\eta/\delta)$. Comparing a fixed $(\mu,S)$ with $(\phi_\delta,\partial B_R)$ for $R>2s$ and letting $R\to\infty$ now gives
\begin{equation*}
 |\rho(\mu,S)-\varepsilon_\delta(\eta)|
 \leq C\pi_1(\eta/\delta)(\eta/s)^{c_1}
 \leq C'\varepsilon_\delta(\eta)(\eta/s)^{c_1}.
\end{equation*}
Dividing by $\varepsilon_\delta(\eta)$ gives the relative estimate for every such target. Choosing $D=\operatorname{int}\gamma$ with wired boundary and $S=\gamma$, and translating back to $a$, gives \eqref{eq:proved-UC}.
\end{proof}

\subsection{Replacing both endpoints in an exterior observable}

We now replace $a$ and $b$ by disks in succession. In Section~\ref{sec:rotation-harmonicity} we shall divide by the small probability scale $\pi_1(1/\delta)^2$, so we need an error proportional to $\phi_\delta[a\leftrightarrow b]$.

\begin{proposition}
\label{prop:proved-exterior-replacement}
Let $a,b$ be lattice points, and let $B_r(a),B_r(b)$ be disjoint with fixed positive separation relative to $r$. There are $C,c>0$ such that, for $\delta\leq\eta\leq r/C$ and every bounded complex function $F$ of the edges outside these two balls, the following estimate holds
\begin{align}
&\left|\phi_\delta[\1_{\{a\leftrightarrow b\}}F]
-\varepsilon_\delta(\eta)^2
\phi_\delta[\1_{\{B_\eta(a)\leftrightarrow B_\eta(b)\}}F]\right|\notag\\
&\hspace{35pt}\leq C(\eta/r)^c\|F\|_\infty\phi_\delta[a\leftrightarrow b].
\label{eq:proved-exterior-replacement}
\end{align}
\end{proposition}

\begin{proof}
Let $J$ be an event determined by the edges outside the two $r$-balls. First reveal all edges exterior to $B_r(a)$. They determine $J$ and partition the lattice boundary of $B_r(a)$ into blocks of vertices joined by open exterior paths. Write $\xi$ for this partition. If an exterior path joins the boundary to $b$, let $S$ be the block of all vertices so joined. Otherwise put $S:=\varnothing$. With the vertices of each block identified, a connection from $a$ to $b$ is equivalent to an interior connection from $a$ to $S$. The same equivalence holds with $B_\eta(a)$ in place of $a$.

The conditional law inside $B_r(a)$ is $\phi_{B_r(a)}^\xi$. Proposition~\ref{prop:uniform-circuit-onearm} with $s=r/2$ gives, uniformly in the revealed exterior,
\begin{subequations}
\begin{equation}
\phi_{B_r(a)}^\xi[a\leftrightarrow S]
=\varepsilon_\delta(\eta)\phi_{B_r(a)}^\xi[B_\eta(a)\leftrightarrow S]
\bigl(1+O((\eta/r)^c)\bigr).
\label{eq:proved-target-replacement}
\end{equation}
If the disk cannot reach $S$, both sides vanish. Multiplying \eqref{eq:proved-target-replacement} by $\1_J$ and integrating over the exterior gives
\begin{equation}
 \phi_\delta[a\leftrightarrow b,J]
 =\varepsilon_\delta(\eta)\phi_\delta[B_\eta(a)\leftrightarrow b,J]
 \bigl(1+O((\eta/r)^c)\bigr).
 \label{eq:replace-exterior-a}
\end{equation}
Now condition on the exterior of $B_r(b)$. The target is the union of all boundary blocks joined through this exterior to some vertex of the discretized disk $B_\eta(a)$. Applying \eqref{eq:proved-target-replacement} at $b$ with this target and integrating against $\1_J$ yields
\begin{equation}
 \phi_\delta[B_\eta(a)\leftrightarrow b,J]
 =\varepsilon_\delta(\eta)\phi_\delta[B_\eta(a)\leftrightarrow B_\eta(b),J]
 \bigl(1+O((\eta/r)^c)\bigr).
 \label{eq:replace-exterior-b}
\end{equation}
\end{subequations}
To pass to a complex observable, define finite measures on the exterior events by $P(J)=\phi_\delta[a\leftrightarrow b,J]$ and $Q(J)=\varepsilon_\delta(\eta)^2\phi_\delta[B_\eta(a)\leftrightarrow B_\eta(b),J]$. Substituting \eqref{eq:replace-exterior-b} into \eqref{eq:replace-exterior-a} gives
\begin{equation*}
 (1-e)Q(J)\leq P(J)\leq(1+e)Q(J),
 \qquad e=C_1(\eta/r)^c,
\end{equation*}
for every $J$. Take $C$ in $\eta\leq r/C$ sufficiently large that $e\leq1/2$. Taking $J=\Omega$ in the lower bound gives $Q(\Omega)\leq 2P(\Omega)$. The two bounds for arbitrary $J$ give $|dP/dQ-1|\leq e$ almost everywhere under $Q$. Integrating against $F$ gives
\begin{equation*}
 \left|\int F\,dP-\int F\,dQ\right|
 \leq e\|F\|_\infty Q(\Omega)
 \leq 2e\|F\|_\infty\phi_\delta[a\leftrightarrow b],
\end{equation*}
as claimed.
\end{proof}

\subsection{A bound for medial-loop crossings}
\label{sec:medial-crossing-counts}

We need to count loop excursions locally, even after the edge states far from the excursion have been revealed. For an open set $D\subset\mathbb R^2$, let the exterior sigma-field be
\begin{equation}
 \mathcal F_\delta^{\mathrm{out}}(D)
 :=\sigma\bigl(\omega_e:e\text{ is a primal edge of }\delta\mathbb Z^2\text{ not contained in }D\bigr).
 \label{eq:exterior-sigma-field-definition}
\end{equation}
Let $U\subset V\subset V^+$ be bounded subsets of $\mathbb R^2$, with $U$ compact, $V,V^+$ open, and
\begin{equation*}
 \dist(U,V^{\complement})>0
 \qquad\text{and}\qquad
 \dist(\overline V,(V^+)^{\complement})>0.
\end{equation*}
An excursion is a connected component of $\ell\cap V$ whose closure meets $\partial V$. We count those that visit $U$, with each excursion counted separately even if several belong to the same loop. We denote this count by
\begin{equation}
 N_\delta(U,V)
 :=\sum_{\ell\in\mathcal L_\delta}
 \#\left\{\gamma:\gamma\text{ is a connected component of }\ell\cap V,
 \ \gamma\cap U\neq\varnothing,
 \ \overline\gamma\cap\partial V\neq\varnothing\right\}.
 \label{eq:medial-crossing-count-definition}
\end{equation}
For concentric disks each such excursion crosses the annulus between $U$ and $\partial V$. We require an estimate uniform in the edges revealed outside $V^+$.

\begin{lemma}
\label{lem:buffered-FK-interface-count}
There are $c,C>0$, depending only on the sets and their separation distances, such that
\begin{equation*}
 \phi_\delta[N_\delta(U,V)\geq n\mid\mathcal F_\delta^{\mathrm{out}}(V^+)]
 \leq Ce^{-cn}
 \qquad (n\in\mathbb N\cup\{0\}).
\end{equation*}
The estimate is uniform in the mesh and the induced planar boundary partition. Consequently, for every $\alpha\in[1,\infty)$, the conditional moments satisfy
\begin{equation}
 \phi_\delta[N_\delta(U,V)^{\alpha}\mid\mathcal F_\delta^{\mathrm{out}}(V^+)]\leq C_{\alpha}.
 \label{eq:buffered-FK-interface-moment}
\end{equation}
The same constants apply after simultaneous translation and dilation of $(U,V,V^+,\delta)$ and in an annular domain containing $V^+$.
\end{lemma}

\begin{proof}
Cover $U$ by boxes $\Lambda_r(x_j)$, $1\leq j\leq J$, with $\Lambda_{9r}(x_j)\subset V$. Assign each excursion to the first box it meets. Since it reaches $\partial V$, it contains an arc crossing $\operatorname{Ann}_{x_j}(r,8r)$. Follow the excursion from the box towards $\partial V$ until it first hits $\partial\Lambda_{8r}(x_j)$. Retain the arc from its last visit to $\partial\Lambda_r(x_j)$ up to that hit. The retained arcs are disjoint. For bounded $r/\delta$, only a bounded number of medial segments and local arcs meet $\partial\Lambda_{4r}(x_j)$, each in a bounded number of points. This bounds the number of excursions deterministically.

Suppose now $r/\delta$ is large. Fix $j$ and let $m$ be the number of selected arcs in its annulus. For $m\geq1$ the arcs divide the annulus into $m$ sectors. Orient each arc outwards and follow its right side, thus choosing one side in each sector. The adjacent vertices on that side form a primal or dual open walk, since consecutive vertices coincide or are joined by an open edge of the corresponding lattice. Every walk crosses the smaller annulus $\operatorname{Ann}_{x_j}(2r,4r)$. Two walks of the same type in different sectors cannot be connected there. An open path between them would have to cross a medial arc, since it cannot go around either endpoint inside this smaller annulus. Thus, counting clusters using only edges of the smaller annulus, we have
\begin{equation}
 m\leq X_j:=\#\{\text{primal crossing clusters}\}
       +\#\{\text{dual crossing clusters}\}.
 \label{eq:interface-sector-injection}
\end{equation}

The proof of \cite[Lemma~3.2, (3.2)--(3.3)]{DCM} bounds the probability of at least $k+1$ primal crossing clusters given at least $k$ by $1-c$, uniformly in the exterior partition. Indeed, after exploring the first $k$ clusters, a dual path blocking further crossings has conditional probability at least $c$ by the crossing estimate. Duality gives the same bound for dual clusters. Conditioning first on the exterior of $\Lambda_{9r}(x_j)$ and then averaging given $\mathcal F_\delta^{\mathrm{out}}(V^+)$ gives an exponential tail for $X_j$. By \eqref{eq:interface-sector-injection}, $N_\delta(U,V)\leq\sum_{j=1}^J X_j$, so
\begin{align*}
 \phi_\delta\left[N_\delta(U,V)\geq n\mid\mathcal F_\delta^{\mathrm{out}}(V^+)\right]
 &\leq\sum_{j=1}^J
 \phi_\delta\left[X_j\geq n/J\mid\mathcal F_\delta^{\mathrm{out}}(V^+)\right]\\
 &\leq JC_0\exp(-c_0n/J).
\end{align*}
Summing the tail with weights $n^{\alpha}-(n-1)^{\alpha}$, $n\geq1$, gives \eqref{eq:buffered-FK-interface-moment}.
\end{proof}

\begin{remark}[Counting loops by excursions]
\label{rem:loop-cover}
Let $K\subset B_R(y)$ and $d>0$. At each point $x$ of a square grid of spacing $d/16$, take concentric disks $U_x,V_x,V_x^+$ of radii $d/16,d/8,d/4$, respectively, with $U_x$ closed and the other two open. Retain the points $x$ for which $U_x$ meets $K$. These $U_x$ cover $K$, and the retained points lie in $B_{R+d/16}(y)$, so there are at most $C(1+R/d)^2$ of them. A loop of diameter at least $d$ meeting $U_x$ must leave $V_x$, whose diameter is $d/4$. It therefore contributes an excursion to $N_\delta(U_x,V_x)$. Summing over the retained points gives
\begin{equation}
 \#\{\ell\in\mathcal L_\delta:\ell\cap K\ne\varnothing,\ \diam(\ell)\geq d\}
 \leq\sum_x N_\delta(U_x,V_x).
 \label{eq:loop-cover}
\end{equation}
By Lemma~\ref{lem:buffered-FK-interface-count} the moment bound \eqref{eq:buffered-FK-interface-moment} is uniform in $x,d$ and $\delta$.
\end{remark}

\subsection{Disk contact and the primal--dual symmetry}
\label{sec:disk-contact}

The point identity \eqref{eq:exact-plane-vertex} detects membership in the cluster of $a,b$. For a disk average, the analogous event is contact with its closed region. Throughout the rest of the section, $z$ is a primal vertex, $c=z+(\delta/4,\delta/4)$ as in \eqref{eq:quarter-cell-center}, and $\varepsilon\geq C_0\delta$, with $C_0$ a sufficiently large absolute constant. In the error estimates we allow the positive exponent $\vartheta$ to decrease from line to line.

For a primal target $S$ outside $B_\varepsilon(c)$, write
\begin{equation*}
 J_{\varepsilon,c}(S):=\{\exists\text{ a primal cluster }C:\ C\leftrightarrow S,\ \mathscr R_\delta^{\mathrm p}(C)\cap B_\varepsilon(c)\ne\varnothing\}.
\end{equation*}
In particular, $J_{\varepsilon,c}(\partial B_L(c))$ is the disk contact event denoted by $B_\varepsilon(z)\leftrightarrow\partial B_L(z)$ with the shift suppressed in Subsection~\ref{sec:proof-structure}. We use $J_{\varepsilon,c}$ here to distinguish contact from an arm starting at a vertex of the disk. Here and below the regions are those of \eqref{eq:closed-cluster-regions}. In a finite domain, contact is tested using the pieces of the region in the disk, and connections to $S$ take account of the boundary partition. The inclusion of primal regions under opening edges makes $J_{\varepsilon,c}(S)$ increasing. On $\{a\leftrightarrow b\}$, write $K_{a,b}^\delta:=\mathscr R_\delta^{\mathrm p}(C_{a\leftrightarrow b})$. For two disjoint disks centered at $c_k=z_k+(\delta/4,\delta/4)$, $k=i,j$, let $E^+_\varepsilon(i,j)$ be the event that some primal cluster region meets both disks, and define $E^-_\varepsilon(i,j)$ using dual regions.

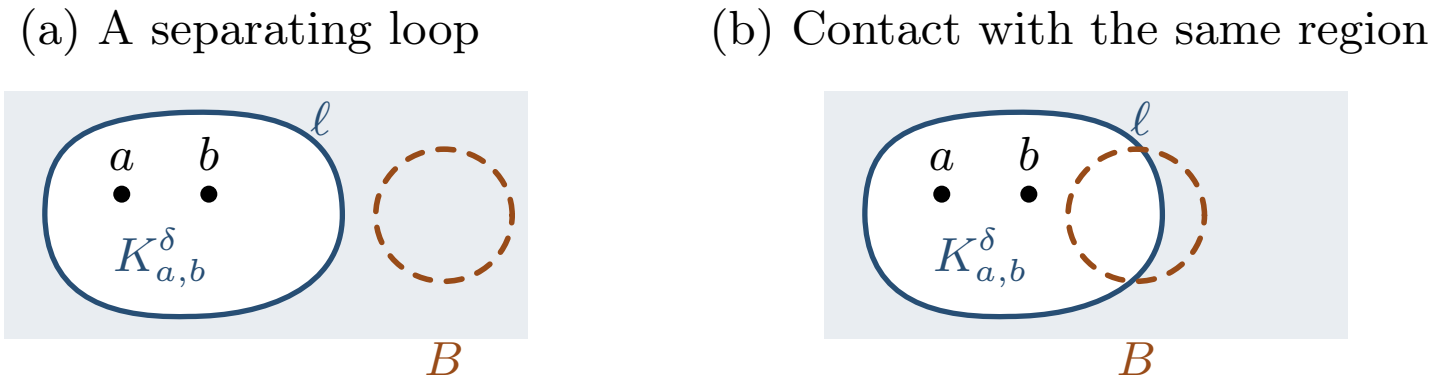
\begin{figure}[htbp]
\centering
\begin{tikzpicture}[x=.96cm,y=.93cm,line cap=round,line join=round,font=\small]
\definecolor{contactInk}{RGB}{39,78,116}
\definecolor{contactDisk}{RGB}{152,75,24}
\foreach \off/\where/\head in {0/2.38/{(a) A separating loop},5.65/1.50/{(b) Contact with the same region}}{
 \begin{scope}[shift={(\off,0)}]
  \node at (1.04,1.30) {\head};
  \fill[contactInk!10] (-.65,-.88) rectangle (2.96,.88);
  \draw[contactInk,line width=1pt,fill=white]
   (1.68,0) .. controls (1.68,.67) and (1.14,.75) .. (.56,.73)
   .. controls (-.20,.69) and (-.37,.44) .. (-.37,0)
   .. controls (-.36,-.51) and (-.03,-.74) .. (.62,-.72)
   .. controls (1.15,-.72) and (1.68,-.52) .. cycle;
  \node[contactInk] at (.43,-.30) {$K_{a,b}^{\delta}$};
  \foreach \x/\lab in {.16/a,.76/b}{
    \fill (\x,.15) circle (1.6pt) node[above=1pt] {$\lab$};}
  \draw[contactDisk,line width=1.05pt,dashed] (\where,0) circle (.47);
  \node[contactDisk] at (\where,-1.02) {$B$};
  \node[contactInk] at (1.53,.69) {$\ell$};
 \end{scope}}
\end{tikzpicture}
\caption{Erasing factors for loops that meet the disk $B$. The solid curve bounds the white cluster region containing $a,b$. In (a) the curve separates that region from the disk and its retained factor is zero. In (b) the disk meets the region. The drawn loop crosses the disk, so its factor is omitted. Its contribution to the full product can be strictly between zero and one.}
\label{fig:disk-contact-erasure}
\end{figure}

When the disk avoids $a,b$, choose one of its lifts. On $\{a\leftrightarrow b\}$, averaging the independent signs in \eqref{eq:odd-loop-height} gives
\begin{equation}
 \begin{split}
 &\mathbb E_{\boldsymbol{\epsilon}}\left[
 \exp\left(\img\int_{\mathbb R^2}F_{\varepsilon,c}(x)H_\delta(\widetilde x)\,\mathrm dx\right)
 \,\middle|\,\omega\right]\\
 &\qquad=\prod_{\ell\in\mathcal L_\delta}
 \cos\left(\int_{\mathbb R^2}F_{\varepsilon,c}(x)d_\ell(\widetilde x)\,\mathrm dx\right).
 \end{split}
 \label{eq:conditioned-disk-loop-product}
\end{equation}
The conditional mean of the product given $a\leftrightarrow b$ is $\Psi_\delta(\varepsilon;a,z,b)$ from \eqref{eq:reflection-smeared-expectation}. To isolate the contact event, first omit the factors from loops meeting the disk, as in Figure~\ref{fig:disk-contact-erasure}. We do the same for the ordinary two-disk observable. For a single disk in a wired domain we use \eqref{eq:ordinary-loop-product} with $F=F_{\varepsilon,c}$, without subtracting a second profile.

\begin{lemma}
\label{lem:reflection-one-disk-erasure}
On $\{a\leftrightarrow b\}$ for the first product, and without conditioning for the second, we have
\begin{align}
 \prod_{\ell:\,\ell\cap B_\varepsilon(c)=\varnothing}
 \cos\left(\int F_{\varepsilon,c}(x)d_\ell(\widetilde x)\,\mathrm dx\right)
 &=\1_{\{B_\varepsilon(c)\cap K_{a,b}^\delta\neq\varnothing\}},
 \label{eq:erased-reflection-indicator}\\
 \prod_{\ell:\,\ell\cap(B_\varepsilon(c_i)\cup B_\varepsilon(c_j))=\varnothing}
 \cos\left(\int_{\operatorname{int}(\ell)}(F_{\varepsilon,c_i}-F_{\varepsilon,c_j})\right)
 &=\1_{E^+_\varepsilon(i,j)\cup E^-_\varepsilon(i,j)}.
 \label{eq:erased-ordinary-indicator}
\end{align}
In each case the full product is nonnegative and bounded by the same indicator. For the loops in a finite wired domain $D$ containing $B_\varepsilon(c)$, we have
\begin{equation}
 0\leq\mathcal A_{F_{\varepsilon,c}}(\mathcal L_\delta)
 \leq\1_{J_{\varepsilon,c}(\partial D)}.
 \label{eq:wired-disk-product-support}
\end{equation}
\end{lemma}

\begin{proof}
For a loop missing the disk, $d_\ell$ is constant on its chosen lift. It is zero if the disk lies on the side of $a,b$ and $\pm1$ otherwise. Since $\int F_{\varepsilon,c}=\pi/2$, the cosine vanishes exactly when the loop separates the disk from $a,b$. In the two-disk case the difference of the integrals is $\pm\pi/2$ if the loop separates the disks and zero otherwise.

The graph with one vertex per cluster region and one edge per loop between adjacent regions is a tree. Indeed, any two regions are joined by following a bounded path crossing finitely many loops, and each loop separates the regions on its two sides. The regions meeting a disk form a connected subtree, since paths inside the disk pass through adjacent regions. At tangency both closed regions meet the disk. Thus $K_{a,b}^\delta$ lies outside the subtree exactly when a loop disjoint from the disk separates it from $a,b$. Similarly, two such subtrees are disjoint exactly when a loop missing both disks separates them. A common vertex is a primal or dual region meeting both disks. This proves \eqref{eq:erased-reflection-indicator} and \eqref{eq:erased-ordinary-indicator}.

In a wired domain the same argument with the boundary cluster gives a zero factor if its region misses the disk. All omitted angles lie in $[-\pi/2,\pi/2]$, so restoring their cosines can only decrease the products. This also gives \eqref{eq:wired-disk-product-support}.
\end{proof}

By~\eqref{eq:quarter-cell-center}, the half-turn $x\mapsto c_i+c_j-x$ sends the dual lattice onto the primal lattice and exchanges the disks. Combined with FK duality it exchanges $E^+_\varepsilon(i,j)$ and $E^-_\varepsilon(i,j)$ and preserves the ordinary two-disk product, since the profile difference changes sign. In particular, self-duality gives
\begin{equation}
 \phi_\delta[E^+_\varepsilon(i,j)]
 =\phi_\delta[E^-_\varepsilon(i,j)].
 \label{eq:exact-two-disk-type-equality}
\end{equation}
These events may overlap. In Proposition~\ref{prop:ordinary-dipole-calibration} we separate their contributions by requiring circuits around the disks.

\subsection{The point-to-disk factor}

In \eqref{eq:canonical-epsilon} the arm starts at a vertex of the discretized disk. The cosine product instead detects contact of a cluster region with the disk centered at $c$ in~\eqref{eq:quarter-cell-center}. We therefore need the cost of reaching $z$ under this contact condition. If an open circuit $\gamma$ surrounds the disk and separates it from $S$, then we have
\begin{equation}
 J_{\varepsilon,c}(S)
 =J_{\varepsilon,c}(\gamma)\cap\{\gamma\leftrightarrow S\}.
 \label{eq:cluster-region-arm-factorization}
\end{equation}
This factorization lets us use the circuit coupling. To define a reference law for the edges near the disk, take $L>2\varepsilon$ and set
\begin{equation*}
 \nu^{+,L}_{\delta,\varepsilon,c}
 :=\phi_\delta\bigl[\,\cdot\mid J_{\varepsilon,c}(\partial B_L(c))\bigr].
\end{equation*}
The superscript $+$ denotes primal contact. At fixed $\delta,\varepsilon$, the cost of replacing contact by connection to $z$ will be
\begin{equation}
 \mathbf e^\delta(\varepsilon)
 :=\lim_{L\to\infty}
 \phi_\delta\left[z\leftrightarrow\partial B_L(c)
 \ \middle|\ J_{\varepsilon,c}(\partial B_L(c))\right],
 \qquad c=z+(\delta/4,\delta/4),
 \label{eq:offcenter-point-normalization}
\end{equation}
provided the limit exists. By translation invariance this quantity is independent of $z$.

\begin{lemma}
\label{lem:cluster-region-onearm-extension}
Lemma~\ref{lem:uniform-onearm-TV} holds with $B_\eta\leftrightarrow S_j$ replaced by $J_{\varepsilon,c}(S_j)$ and inner radius $\varepsilon$ about $c$. In particular, the restrictions of $\nu^{+,L}_{\delta,\varepsilon,c}$ to any fixed disk converge in total variation as $L\to\infty$. Denote the resulting IIC law by $\nu^+_{\delta,\varepsilon,c}$. In the notation of Subsection~\ref{sec:proof-structure} this is $\phi_\delta[\,\cdot\mid B_\varepsilon(c)\leftrightarrow\infty]$. The limit in \eqref{eq:offcenter-point-normalization} exists and satisfies $\mathbf e^\delta(\varepsilon)=\nu^+_{\delta,\varepsilon,c}[z\leftrightarrow\infty]\asymp\pi_1(\varepsilon/\delta)$. Uniformly for $s\geq C\varepsilon$, $D\supset B_s(c)$, boundary partitions $\xi$ and targets $S$ outside $B_s(c)$, we have
\begin{equation}
 \left|\phi_D^\xi[z\leftrightarrow S]
 -\mathbf e^\delta(\varepsilon)\phi_D^\xi[J_{\varepsilon,c}(S)]\right|
 \leq C(\varepsilon/s)^{\vartheta}\mathbf e^\delta(\varepsilon)
 \phi_D^\xi[J_{\varepsilon,c}(S)].
 \label{eq:cluster-region-relative-point-replacement}
\end{equation}
\end{lemma}

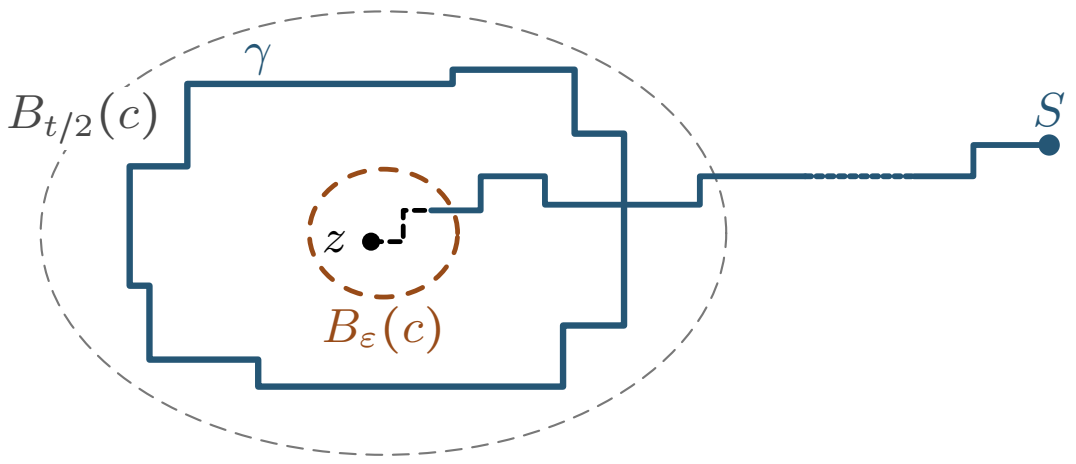
\begin{figure}[htbp]
\centering
\begin{tikzpicture}[x=1.09cm,y=.94cm,line cap=round,line join=round,font=\small]
\definecolor{armInk}{RGB}{37,86,117}
\definecolor{armDisk}{RGB}{152,75,24}
\draw[black!53,densely dashed] (0,0) circle[x radius=2.08,y radius=1.56];
\node[black!72,fill=white,inner sep=1pt] at (-1.82,.81) {$B_{t/2}(c)$};
\draw[armDisk,dashed,line width=.9pt] (0,0) circle (.45);
\node[armDisk] at (0,-.68) {$B_\varepsilon(c)$};
\draw[armInk,line width=1.2pt]
 (-1.54,.47)--(-1.19,.47)--(-1.19,1.05)--(.42,1.05)--(.42,1.15)--(1.16,1.15)
 --(1.16,.70)--(1.46,.70)--(1.46,-.65)--(1.09,-.65)--(1.09,-1.08)
 --(-.76,-1.08)--(-.76,-.89)--(-1.42,-.89)--(-1.42,-.37)--(-1.54,-.37)--cycle;
\node[armInk] at (-.76,1.22) {$\gamma$};
\draw[armInk,line width=1.1pt] (.29,.16)--(.59,.16)--(.59,.40)--(.98,.40)
 --(.98,.20)--(1.46,.20)--(1.92,.20)--(1.92,.40)--(2.56,.40);
\draw[armInk,densely dotted,line width=1.1pt] (2.56,.40)--(3.22,.40);
\draw[armInk,line width=1.1pt] (3.22,.40)--(3.58,.40)--(3.58,.62)--(4.04,.62);
\fill[armInk] (4.04,.62) circle (2pt) node[above] {$S$};
\draw[black,dash pattern=on 2pt off 1.5pt,line width=.9pt]
 (-.075,-.06)--(.12,-.06)--(.12,.16)--(.29,.16);
\fill (-.075,-.06) circle (1.7pt) node[left=1pt] {$z$};
\end{tikzpicture}
\caption{An open arm from the disk to $S$ passes through $\gamma$. Given contact with $S$ and the exterior of $\gamma$, the probability that $z$ reaches $S$ is the probability that $z$ reaches $\gamma$ in its wired interior conditioned on contact. The dashed path illustrates one possible connection.}
\label{fig:disk-contact-arm}
\end{figure}

\begin{proof}
Since $|z-c|=\delta/(2\sqrt2)$ and each region lies within $O(\delta)$ of its cluster, we have
\begin{equation*}
 \{B_{\varepsilon/2}(z)\leftrightarrow S\}
 \subset J_{\varepsilon,c}(S)
 \subset\{B_{2\varepsilon}(z)\leftrightarrow S\}.
\end{equation*}
In \eqref{eq:circuit-factorization}, replace $F_\gamma$ by $\{\Gamma=\gamma\}\cap J_{\varepsilon,c}(\gamma)$. By \eqref{eq:cluster-region-arm-factorization} the exterior factor $\rho^\xi(\gamma)$ is unchanged. In \eqref{eq:circuit-reference-mass} use an arm from $B_{\varepsilon/2}(z)$ to $\partial B_{3r}(c)$ to ensure contact with the circuit. For the denominator of \eqref{eq:circuit-factorization}, contact with $S$ implies an arm from $B_{2\varepsilon}(z)$ to $\partial B_{r/2}(c)$. Fixed-ratio arm extension compares the probabilities of these two arms. This gives \eqref{eq:circuit-common-minorant}, and the coupling can be restarted as before because the choice of circuit is determined by its annulus. By \eqref{eq:circuit-coupling-disagreement}, the restrictions to $B_t(c)$ for two target radii $L_1,L_2\geq Ct$ differ in total variation by at most $C(t/\min\{L_1,L_2\})^\vartheta$. Hence they converge, with consistent limits for nested disks.

For $s\geq20\varepsilon$ and positive contact probability, the inclusions above bound the ratio of point and contact probabilities between the point-to-ball ratios at radii $2\varepsilon$ and $\varepsilon/2$. Thus \eqref{eq:local-ratio-bound} and fixed-ratio arm extension give
\begin{equation}
 R(D,\xi,S):=\frac{\phi_D^\xi[z\leftrightarrow S]}{\phi_D^\xi[J_{\varepsilon,c}(S)]}
 \asymp\pi_1(\varepsilon/\delta).
 \label{eq:point-contact-ratio-bound}
\end{equation}
To compare two such ratios, take $t:=\sqrt{\varepsilon s}$ and search from outside for the outermost open circuit $\gamma$ surrounding $B_{20\varepsilon}(c)$ inside $B_{t/2}(c)$, as in Figure~\ref{fig:disk-contact-arm}. On success, condition on the discovered exterior and contact with $S$. The probability of $z\leftrightarrow S$ is then $R(\operatorname{int}\gamma,1,\gamma)$ by \eqref{eq:cluster-region-arm-factorization}. Use this function of $\gamma$, extended by zero on failure, in the proof of \eqref{eq:comparison-two-arm-ratios}. The coupling just proved bounds the probability of disagreement by $C(t/s)^\vartheta$. The failure probability is at most $C(\varepsilon/t)^\vartheta$ by annular crossings, and \eqref{eq:point-ratio-failure} applies since $z\leftrightarrow S$ implies contact. With \eqref{eq:point-contact-ratio-bound}, these give
\begin{equation*}
 |R(D_1,\xi_1,S_1)-R(D_2,\xi_2,S_2)|
 \leq C\pi_1(\varepsilon/\delta)
 \bigl((t/s)^\vartheta+(\varepsilon/t)^\vartheta\bigr).
\end{equation*}
Taking two circular targets tending to infinity proves existence in \eqref{eq:offcenter-point-normalization} by the Cauchy criterion. Keeping one target fixed and sending the other to infinity gives \eqref{eq:cluster-region-relative-point-replacement} after decreasing $\vartheta$, since both scale ratios equal $\sqrt{\varepsilon/s}$. If contact has probability zero, both terms vanish.

To identify the point factor under the limiting law, take $L>2t$ and $t>16\varepsilon$. On $J_{\varepsilon,c}(\partial B_L(c))$, an open circuit around $B_{2\varepsilon}(c)$ in $B_{t/2}(c)$ meets both the arm witnessing contact and any arm from $z$ to $\partial B_t(c)$. Hence, by the annular crossing bounds and FKG applied to the increasing contact event,
\begin{equation*}
 0\leq\nu^{+,L}_{\delta,\varepsilon,c}[z\leftrightarrow\partial B_t(c)]
 -\nu^{+,L}_{\delta,\varepsilon,c}[z\leftrightarrow\partial B_L(c)]
 \leq C(\varepsilon/t)^\vartheta.
\end{equation*}
First let $L\to\infty$. The first event is local and the second probability tends to $\mathbf e^\delta(\varepsilon)$ by~\eqref{eq:offcenter-point-normalization}. Now let $t\to\infty$. The first event decreases to $\{z\leftrightarrow\infty\}$, which proves the identity.
\end{proof}

\subsection{The local loop factor}

We next estimate the mean weight contributed by loops meeting the disk under the same contact condition. For the analogous factor under a primal or dual arm condition, see~\cite[Lemma~3.3 and Proposition~3.5]{FK4}. Here we write
\begin{equation}
 \mathbf c^\delta(\varepsilon)
 :=\nu^+_{\delta,\varepsilon,c}
 \bigl[\mathcal A_{F_{\varepsilon,c}}(\mathcal L_\delta)\bigr].
 \label{eq:typed-local-factors}
\end{equation}
Under $\nu^+_{\delta,\varepsilon,c}$ every bounded disk is almost surely surrounded by open circuits at arbitrarily large radii. Indeed, in $n$ disjoint annuli of fixed aspect ratio, RSW bounds the probability of finding no such circuit by $(1-c_1)^n$ for some $c_1>0$. This bound persists under the increasing contact condition by FKG and passes to the local limit. Thus every medial strand closes. The product is the decreasing limit over loops contained in $B_t(c)$ as $t\to\infty$, since each cosine lies in $[0,1]$. Translation invariance again removes the dependence on $z$. We need a positive lower bound to turn an absolute error in this mean into a relative one.

\begin{lemma}
\label{lem:positive-primal-local-factor}
There are constants $c_*>0$ and $C<\infty$ such that, for $\delta\leq\varepsilon/C$, the local factor satisfies
\begin{equation}
 c_*\leq\mathbf c^\delta(\varepsilon)\leq1.
 \label{eq:positive-primal-local-factor}
\end{equation}
\end{lemma}

\begin{proof}
Under $\nu^+_{\delta,\varepsilon,c}$ the disk has contact with an infinite cluster. Indeed, for any fixed $R>2\varepsilon$ contact with $\partial B_R(c)$ can be checked up to the first visit to that boundary, so it has probability one by local convergence. Only finitely many cluster regions meet the disk at fixed mesh. A loop enclosing the entire disk would separate this cluster from infinity. Thus every loop with nonzero angle
\begin{equation*}
 t_\ell:=\int_{\operatorname{int}(\ell)} F_{\varepsilon,c}
 =\frac{|\operatorname{int}(\ell)\cap B_\varepsilon(c)|}{2\varepsilon^2}
\end{equation*}
meets the disk.

We first find an event of positive probability on which every cosine is bounded away from zero. Let $A$ be the event that two open primal circuits surrounding $c$, one in $B_{3\varepsilon/4}(c)\setminus B_{\varepsilon/2}(c)$ and the other in $B_{3\varepsilon}(c)\setminus B_{2\varepsilon}(c)$, are joined by an open path inside $B_{3\varepsilon}(c)$. RSW and FKG give $\nu^+_{\delta,\varepsilon,c}(A)\geq c_0>0$ by conditioning first on contact with $\partial B_L(c)$ and then letting $L\to\infty$. On $A$ the arm from the disk crosses the outer circuit, so both circuits belong to an infinite cluster. Any loop meeting the disk lies inside the outer circuit. Its bounded interior either lies inside the inner circuit or misses $B_{\varepsilon/2}(c)$, since the loop cannot separate the inner circuit from infinity. Thus $t_\ell\leq3\pi/8$ on $A$.

To bound the sum of $t_\ell^2$ we compare local events under the conditioned and ordinary laws. For every event $I$ determined by edges in $B_{4\varepsilon}(c)$, we have
\begin{equation}
 \nu^+_{\delta,\varepsilon,c}(I)\leq C\phi_\delta[I].
 \label{eq:typed-IIC-local-density}
\end{equation}
Indeed, choose $M$ large enough for \eqref{eq:ordinary-relative-mixing} between $B_{4\varepsilon}(c)$ and the exterior of $B_{M\varepsilon}(c)$. For $L>4M\varepsilon$, contact with $\partial B_L(c)$ implies an arm from $\partial B_{2M\varepsilon}(c)$ to $\partial B_L(c)$ in this exterior. Call this event $O_L$. For a lower bound on the contact probability, it suffices to require an arm from $B_{\varepsilon/2}(z)$ to $\partial B_L(c)$. By relative mixing and fixed-ratio arm extension, we obtain
\begin{equation*}
 \nu^{+,L}_{\delta,\varepsilon,c}(I)
 \leq \frac{\phi_\delta[I\cap O_L]}{\phi_\delta[B_{\varepsilon/2}(z)\leftrightarrow\partial B_L(c)]}
 \leq \frac{C\phi_\delta[I]\phi_\delta[O_L]}{c_M\phi_\delta[O_L]}.
\end{equation*}
Letting $L\to\infty$ gives \eqref{eq:typed-IIC-local-density}.

For $0<d\leq\varepsilon$, apply Remark~\ref{rem:loop-cover} to $K=B_{3\varepsilon}(c)$. The estimate \eqref{eq:loop-cover} gives
\begin{equation*}
 \#\{\ell\subset K:\diam(\ell)\geq d\}
 \leq \sum_x N_\delta(U_x,V_x),
\end{equation*}
with at most $C(1+3\varepsilon/d)^2\leq C'(\varepsilon/d)^2$ centers $x$. Each loop on the left meets an inner disk $U_x$ and leaves $V_x$, since $\diam(V_x)=d/4$.

To compute $N_\delta(U_x,V_x)$, trace the arcs inside $V_x$ and count those meeting $U_x$ whose closures reach $\partial V_x$. How they join outside $V_x$ is immaterial, since distinct excursions of the same loop are counted separately. By Subsection~\ref{sec:cluster-regions}, only the arcs in the disks $\mathcal D_m=B_{\kappa\delta}(m)$ depend on the edge states. It thus suffices to inspect the primal edges whose midpoint disks meet $V_x$. Each such edge lies in $B_{d/8+\delta}(x)$, since $\kappa+1/2<1$. As $|x-c|\leq3\varepsilon+d/16$, this enlarged disk lies in $B_{4\varepsilon}(c)$.

We may therefore apply \eqref{eq:typed-IIC-local-density} to $\{N_\delta(U_x,V_x)\geq n\}$ for every $n\geq1$. Summing over $n$ gives
\begin{align*}
 \nu^+_{\delta,\varepsilon,c}[N_\delta(U_x,V_x)]
 &=\sum_{n\geq1}
 \nu^+_{\delta,\varepsilon,c}[N_\delta(U_x,V_x)\geq n]\\
 &\leq C\sum_{n\geq1}
 \phi_\delta[N_\delta(U_x,V_x)\geq n]\\
 &=C\phi_\delta[N_\delta(U_x,V_x)]
 \leq C'.
\end{align*}
The last bound is Lemma~\ref{lem:buffered-FK-interface-count}, after taking expectations in \eqref{eq:buffered-FK-interface-moment} with $\alpha=1$. It is uniform in $x,d,\delta$ since $U_x,V_x,V_x^+$ have radii $d/16,d/8,d/4$. Thus the expected number of loops in $K$ of diameter at least $d$ is at most $C(\varepsilon/d)^2$.

For $d=2^{-j-1}\varepsilon$, $j\geq0$, the expected number with diameter in $(d,2d]$ is at most $C4^j$. Each encloses area at most $\pi d^2$ by the isodiametric inequality, so $t_\ell\leq C4^{-j}$. Taking $d=\varepsilon$ bounds the expected number of larger loops by a constant, and $t_\ell\leq\pi/2$ for every loop. Summing over the diameter ranges gives
\begin{equation*}
 \nu^+_{\delta,\varepsilon,c}
 \left[\sum_{\ell\subset K}t_\ell^2\right]
 \leq C\left(1+\sum_{j\geq0}4^j16^{-j}\right)\leq C'.
\end{equation*}
By Markov's inequality, with probability at least $c_0/2$ the event $A$ occurs and $\sum_{\ell\subset K}t_\ell^2\leq2C'/c_0$. On this intersection all nonzero angles come from loops in $K$ and lie in $[0,3\pi/8]$, where $-\log\cos t\leq Ct^2$. Consequently $\mathbf c^\delta(\varepsilon)\geq(c_0/2)\exp(-2CC'/c_0)$.
\end{proof}

To use this factor in a finite domain, let $\gamma$ be an open primal circuit surrounding $B_s(c)$ and put $D:=\operatorname{int}(\gamma)$.

\begin{lemma}
\label{lem:wired-smeared-local-factor}
For $s\geq C\varepsilon$ and $\delta\leq\varepsilon/C$, we have
\begin{equation}
 \phi_D^1\bigl[\mathcal A_{F_{\varepsilon,c}}(\mathcal L_\delta)\bigr]
 =\mathbf c^\delta(\varepsilon)
 \phi_D^1[J_{\varepsilon,c}(\gamma)]
 \bigl(1+O((\varepsilon/s)^{\vartheta})\bigr),
 \label{eq:wired-smeared-local-factor}
\end{equation}
uniformly in the shape of $\gamma$.
\end{lemma}

\begin{proof}
By \eqref{eq:wired-disk-product-support} the product is zero off $J_{\varepsilon,c}(\gamma)$. Compare the laws $\phi_D^1[\,\cdot\mid J_{\varepsilon,c}(\gamma)]$ and $\nu^+_{\delta,\varepsilon,c}$. In either law every loop with nonzero angle meets the disk. For $8\varepsilon\leq t\leq s$, a loop meeting $B_\varepsilon(c)$ and leaving $B_t(c)$ rules out an open primal circuit surrounding $B_{2\varepsilon}(c)$ inside $B_{t/2}(c)$. RSW in disjoint annuli and FKG for the increasing contact condition bound the probability of such a loop by $C(\varepsilon/t)^\vartheta$ under either law, using local convergence for the circuit event in the second law.

Keep only loops contained in $B_t(c)$. Their product is determined by edges in $B_{t+\delta}(c)$, so Lemma~\ref{lem:cluster-region-onearm-extension} compares its two means. Adding the two truncation errors gives
\begin{equation*}
 \left|\phi_D^1[\mathcal A_{F_{\varepsilon,c}}(\mathcal L_\delta)\mid J_{\varepsilon,c}(\gamma)]
       -\mathbf c^\delta(\varepsilon)\right|
 \leq 2C(\varepsilon/t)^\vartheta+C(t/s)^\vartheta
\end{equation*}
for $8\varepsilon\leq t\leq s/C$. Taking $t=\sqrt{\varepsilon s}$ and using \eqref{eq:positive-primal-local-factor} yields \eqref{eq:wired-smeared-local-factor} after decreasing $\vartheta$.
\end{proof}

\subsection{Comparison with three-point connectivity}
\label{sec:single-charge-factorization}

The two local factors correspond to different ways of testing the same contact event
\begin{equation*}
 E_\varepsilon(a,z,b):=\{a\leftrightarrow b,\ B_\varepsilon(c)\cap K_{a,b}^\delta\ne\varnothing\}.
\end{equation*}
The disk observable uses $\mathbf c^\delta(\varepsilon)$, while connection to the vertex $z$ uses $\mathbf e^\delta(\varepsilon)$.

\begin{proposition}
\label{prop:reflection-single-charge-factorization}
If $B_{4r}(c)$ avoids $a,b$, then, uniformly for $\delta\leq\varepsilon/C$ and $\varepsilon\leq r/C$, the following two estimates hold
\begin{align}
 \Psi_\delta(\varepsilon;a,z,b)
 &=\mathbf c^\delta(\varepsilon)
 \frac{\phi_\delta[E_\varepsilon(a,z,b)]}{\phi_\delta[a\leftrightarrow b]}
 \bigl(1+O((\varepsilon/r)^{\vartheta})\bigr),
 \label{eq:reflection-disk-factorization}\\
 \frac{\phi_\delta[a\leftrightarrow z\leftrightarrow b]}{\phi_\delta[a\leftrightarrow b]}
 &=\mathbf e^\delta(\varepsilon)
 \frac{\phi_\delta[E_\varepsilon(a,z,b)]}{\phi_\delta[a\leftrightarrow b]}
 \bigl(1+O((\varepsilon/r)^{\vartheta})\bigr).
 \label{eq:point-reflection-disk-replacement}
\end{align}
\end{proposition}

\begin{proof}
Set $s:=\sqrt{\varepsilon r}$. Let $H$ be the event that there is an open primal circuit surrounding $B_s(c)$ inside $B_r(c)$. By FKG and the annular crossing estimate, for every increasing event $A$, we obtain
\begin{equation}
 \phi_\delta[A\cap H^{\complement}]
 \leq\phi_\delta[A]\phi_\delta[H^{\complement}]
 \leq C(s/r)^{\vartheta}\phi_\delta[A].
 \label{eq:relative-circuit-failure-vertex}
\end{equation}
On $H$ discover the outermost such circuit $\gamma$ from outside and reveal its exterior. Contact in $E_\varepsilon(a,z,b)$ requires both $a$ and $b$ to reach $\gamma$ in the exterior. Otherwise the three-point event is also impossible, and the product in \eqref{eq:conditioned-disk-loop-product}, taken to be zero off $\{a\leftrightarrow b\}$, vanishes by \eqref{eq:erased-reflection-indicator}.

Suppose both vertices reach $\gamma$. The exterior loops then have zero angle on the disk. The interior $D=\operatorname{int}(\gamma)$ contains no branch point, so on the chosen lift each interior loop contributes the ordinary cosine, by evenness. The domain Markov property gives wired FK in $D$. Thus the conditional means of the product and the three-point indicator are
\begin{equation*}
 \phi_D^1[\mathcal A_{F_{\varepsilon,c}}(\mathcal L_\delta)]
 \qquad\text{and}\qquad
 \phi_D^1[z\leftrightarrow\gamma].
\end{equation*}
By \eqref{eq:wired-smeared-local-factor} and \eqref{eq:cluster-region-relative-point-replacement}, these are the conditional contact probability $\phi_D^1[J_{\varepsilon,c}(\gamma)]$ times the respective factors $\mathbf c^\delta(\varepsilon)$ and $\mathbf e^\delta(\varepsilon)$, up to relative errors $O((\varepsilon/s)^\vartheta)$.

Average over the exterior. To remove $H$, apply \eqref{eq:relative-circuit-failure-vertex} separately to $E_\varepsilon(a,z,b)$ and $\{a\leftrightarrow z\leftrightarrow b\}$. This keeps the error relative even when $\mathbf e^\delta(\varepsilon)$ is small. The omitted product is bounded by the contact indicator by Lemma~\ref{lem:reflection-one-disk-erasure}, so \eqref{eq:positive-primal-local-factor} makes its error relative as well. Dividing by $\phi_\delta[a\leftrightarrow b]$ gives \eqref{eq:reflection-disk-factorization} and \eqref{eq:point-reflection-disk-replacement}, since $\varepsilon/s=s/r=\sqrt{\varepsilon/r}$.
\end{proof}

\subsection{Two-point calibration}
\label{sec:two-point-calibration}

By \eqref{eq:erased-ordinary-indicator}, the ordinary two-disk product can be nonzero on either primal or dual contact. The two contributions are equal, while the point connection requires a primal cluster.

\begin{proposition}
\label{prop:ordinary-dipole-calibration}
For $|z_i-z_j|\geq d>0$, $\delta\leq\varepsilon/C$, and $\varepsilon\leq d/C$, we have
\begin{align}
 \phi_\delta\left[\mathcal A_{F_{\varepsilon,c_i}-F_{\varepsilon,c_j}}(\mathcal L_\delta)\right]
 &=2\mathbf c^\delta(\varepsilon)^2
 \phi_\delta[E^+_\varepsilon(i,j)]
 \bigl(1+O((\varepsilon/d)^{\vartheta})\bigr),
 \label{eq:dipole-calibration-b}\\
 \phi_\delta[z_i\leftrightarrow z_j]
 &=\mathbf e^\delta(\varepsilon)^2
 \phi_\delta[E^+_\varepsilon(i,j)]
 \bigl(1+O((\varepsilon/d)^{\vartheta})\bigr).
 \label{eq:dipole-calibration-g}
\end{align}
The errors are uniform on compact sets of distinct pairs. In particular, we obtain
\begin{equation}
 \phi_\delta[z_i\leftrightarrow z_j]
 =\frac{\mathbf e^\delta(\varepsilon)^2}{2\mathbf c^\delta(\varepsilon)^2}
 \phi_\delta\left[\mathcal A_{F_{\varepsilon,c_i}-F_{\varepsilon,c_j}}(\mathcal L_\delta)\right]
 \bigl(1+O((\varepsilon/d)^{\vartheta})\bigr).
 \label{eq:dipole-calibration-final}
\end{equation}
\end{proposition}

\begin{proof}
Take $r:=d/10$ and $s:=\sqrt{\varepsilon r}$. Let $H^+$ be the event that for $k=i,j$ an open primal circuit surrounds $B_s(c_k)$ inside $B_r(c_k)$. Define $H^-$ using dual circuits. Applying \eqref{eq:relative-circuit-failure-vertex} at the two centers, in the primal or dual configuration respectively, gives
\begin{equation}
 \phi_\delta[E^\pm_\varepsilon(i,j)\cap(H^\pm)^{\complement}]
 \leq C(s/r)^{\vartheta}\phi_\delta[E^\pm_\varepsilon(i,j)].
 \label{eq:dipole-relative-circuit-failure}
\end{equation}
A primal circuit around either disk prevents a dual cluster from meeting both disks. Hence $E^+_\varepsilon(i,j)\cap H^+$ and $E^-_\varepsilon(i,j)\cap H^-$ are disjoint. The symmetry giving \eqref{eq:exact-two-disk-type-equality} exchanges these two events and preserves the product. By \eqref{eq:erased-ordinary-indicator} and \eqref{eq:dipole-relative-circuit-failure}, the contribution outside their union, including the possible overlap of $E^+_\varepsilon(i,j)$ and $E^-_\varepsilon(i,j)$, is at most $C(s/r)^\vartheta\phi_\delta[E^+_\varepsilon(i,j)]$.

On $H^+$ reveal the two outermost primal circuits and their exterior. Both $E^+_\varepsilon(i,j)$ and $z_i\leftrightarrow z_j$ require the circuits to be joined in this exterior. Given such a connection, each exterior loop encloses both disks or neither, so its angle is zero. The two interiors have independent wired laws by the domain Markov property. Contact now requires the wired cluster in each interior to meet its disk. As in the one-disk proof, apply \eqref{eq:wired-smeared-local-factor} and \eqref{eq:cluster-region-relative-point-replacement} in each interior and integrate. The primal contribution to the ordinary product is
\begin{equation*}
 \mathbf c^\delta(\varepsilon)^2
 \phi_\delta[E^+_\varepsilon(i,j)\cap H^+]
 \bigl(1+O((\varepsilon/s)^{\vartheta})\bigr).
\end{equation*}
Doubling it and using \eqref{eq:dipole-relative-circuit-failure} and \eqref{eq:positive-primal-local-factor} gives \eqref{eq:dipole-calibration-b}. The point comparison gives
\begin{equation*}
 \phi_\delta[z_i\leftrightarrow z_j,H^+]
 =\mathbf e^\delta(\varepsilon)^2
 \phi_\delta[E^+_\varepsilon(i,j),H^+]
 \bigl(1+O((\varepsilon/s)^{\vartheta})\bigr).
\end{equation*}
Use \eqref{eq:relative-circuit-failure-vertex} for $z_i\leftrightarrow z_j$ at each disk and \eqref{eq:dipole-relative-circuit-failure} for $E^+_\varepsilon(i,j)$ to remove $H^+$. Since $\varepsilon/s=s/r=\sqrt{\varepsilon/r}$, this proves \eqref{eq:dipole-calibration-g} after decreasing $\vartheta$. Division gives \eqref{eq:dipole-calibration-final}.
\end{proof}

\begin{proof}[Proof of Proposition~\ref{prop:normalized-point-disk}]
For a triple with minimum pairwise distance at least $d$, take $r=d/10$ in Proposition~\ref{prop:reflection-single-charge-factorization}. Dividing \eqref{eq:point-reflection-disk-replacement} by \eqref{eq:reflection-disk-factorization} gives
\begin{equation}
 \frac{\phi_\delta[a\leftrightarrow z\leftrightarrow b]}{\phi_\delta[a\leftrightarrow b]}
 =\frac{\mathbf e^\delta(\varepsilon)}{\mathbf c^\delta(\varepsilon)}
 \Psi_\delta(\varepsilon;a,z,b)
 \bigl(1+O((\varepsilon/d)^{\vartheta})\bigr).
 \label{eq:reflection-micro-smear-ratio}
\end{equation}
By \eqref{eq:normalized-three-point-definition}, we have
\begin{equation*}
 R_{3,\delta}(a,z,b)
 =\frac{\phi_\delta[a\leftrightarrow z\leftrightarrow b]}{\phi_\delta[a\leftrightarrow b]}
 \left(\frac{\phi_\delta[a\leftrightarrow b]}
 {\phi_\delta[a\leftrightarrow z]\phi_\delta[z\leftrightarrow b]}\right)^{1/2}.
\end{equation*}
Apply \eqref{eq:dipole-calibration-final} to each pair and substitute \eqref{eq:reflection-micro-smear-ratio}. The product of the local factors is
\begin{equation*}
 \frac{\mathbf e^\delta(\varepsilon)}{\mathbf c^\delta(\varepsilon)}
 \left(\frac{2\mathbf c^\delta(\varepsilon)^2}
 {\mathbf e^\delta(\varepsilon)^2}\right)^{1/2}=\sqrt2,
\end{equation*}
which gives \eqref{eq:fully-smeared-three-point-ratio} by~\eqref{eq:ordinary-disk-observable} and the symmetry $A_\delta(x,y)=A_\delta(y,x)$. By choosing $C$ large enough in $\varepsilon\leq d/C$ the relative errors are bounded by $1/2$, so taking quotients and square roots preserves their order.

In the quotient of \eqref{eq:dipole-calibration-final} for the pairs $(x,y)$ and $(u,v)$, the common factor $\mathbf e^\delta(\varepsilon)^2/(2\mathbf c^\delta(\varepsilon)^2)$ cancels. By~\eqref{eq:ordinary-disk-observable} this gives~\eqref{eq:normalized-pair-disk-comparison}.
\end{proof}
\subsection{Several cosine insertions}
\label{sec:mixed-spin-proof}

We prove~\eqref{eq:four-quotient} and complete the argument of Subsection~\ref{sec:intro-four-point}. The comparison for two disks works for any fixed number of disjoint disks.

Fix $m\geq1$ and pairwise distinct $a,b,z_1,\ldots,z_m\in\mathbb C$. In lattice expressions we suppress the mesh subscripts on the primal approximants. Let $F_m$ be the event that $a\leftrightarrow b$ and every cluster other than $C_{a\leftrightarrow b}$ contains an even number of the $z_i$. With $S_{m,\delta}=\sigma_\delta$ for even $m$ and $S_{m,\delta}=\tau_\delta$ for odd $m$, we have
\begin{equation}
 \mu_\delta^{\rm Potts}\!\left[\sigma_\delta(a)S_{m,\delta}(b)\prod_{i=1}^m\rho_\delta(z_i)\right]
 =\phi_\delta[F_m]
 =\phi_\delta[a\leftrightarrow b]\,
 \E_{\delta,a\leftrightarrow b}\!\left[\prod_{i=1}^m
 \cos\!\left(\tfrac\pi2 H_\delta(\widetilde z_i)\right)\right].
 \label{eq:mixed-spin-identity}
\end{equation}
Indeed, $\sigma_\delta$ and $\rho_\delta$ are independent signs on each cluster and $\tau_\delta=\sigma_\delta\rho_\delta$. Averaging first over $\sigma_\delta$ forces $a\leftrightarrow b$, and averaging over $\rho_\delta$ imposes the parity condition. For the second equality, each cosine is a constant sign on its primal cluster and equals one on $C_{a\leftrightarrow b}$. If the parity condition fails, root the tree of cluster regions at $C_{a\leftrightarrow b}$ as in Lemma~\ref{lem:reflection-one-disk-erasure}. Choose a cluster with an odd number of marks at maximal distance from the root, excluding the root. Its descendants all have even counts. Flipping the sign of the loop separating the chosen cluster from its parent changes the sign of the cosine at every mark in this subtree. Their number is odd, so the sign average vanishes.

\begin{proposition}
\label{prop:mixed-spins}
For each $i$, choose either square root $w_i$ of $(z_i-a)/(z_i-b)$. Locally uniformly on distinct tuples,
\begin{equation}
 \lim_{\delta\downarrow0}
 \frac{\phi_\delta[F_m]\,\phi_\delta[a\leftrightarrow b]^{m-1}}
 {\prod_{i=1}^m\phi_\delta[a\leftrightarrow z_i\leftrightarrow b]}
 =\frac1{2^m}\sum_{s\in\{-1,1\}^m}
 \prod_{i<j}\left|\frac{w_i-w_j}{w_i+w_j}\right|^{s_i s_j/4}.
 \label{eq:mixed-spin-limit}
\end{equation}
\end{proposition}

Changing $w_i$ to $-w_i$ permutes the summands by $s_i\mapsto-s_i$.

\begin{proof}
Fix a compact set of distinct tuples and choose $r>0$ so that all mutual distances exceed $10r$. Write $A=\{a\leftrightarrow b\}$, $c_i=z_i+(\delta/4,\delta/4)$ and $B_i=B_\varepsilon(c_i)$. Let $\overline H_{z_i}$ be the corresponding disk averages from Subsection~\ref{sec:proof-structure}. We first show that for $\delta\leq\varepsilon/C$ and $\varepsilon\leq r/C$,
\begin{equation}
 \frac{\phi_\delta[F_m]}{\phi_\delta[A]}
 =\left(\frac{\mathbf e^\delta(\varepsilon)}{\mathbf c^\delta(\varepsilon)}\right)^m
 \E_{\delta,a\leftrightarrow b}\!\left[\prod_{i=1}^m
 \cos\!\left(\tfrac\pi2\overline H_{z_i}\right)\right]
 \bigl(1+O((\varepsilon/r)^\vartheta)\bigr).
 \label{eq:mixed-spin-replacement}
\end{equation}

Set $s=\sqrt{\varepsilon r}$, taking $C$ large enough that $9\varepsilon<s<r/8$. Let $H$ be the event that, for each $i$, an open primal circuit surrounds $B_s(c_i)$ inside $B_r(c_i)$. On $H$ reveal the outermost such circuits $\gamma_i$ and their common exterior. The exterior determines $A$, since a path through an interior can be rerouted along its circuit. It also determines whether each cluster other than $C_{a\leftrightarrow b}$ contains an even number of the $\gamma_i$. Let $D$ be the event that $A\cap H$ and this parity condition hold and, in each interior, the closed region of the wired boundary cluster meets $B_i$.

Given the exterior, the interiors have independent wired laws. On $A\cap H$, $F_m$ requires each $z_i$ to reach $\gamma_i$, since otherwise its cluster contains no other mark. When all reach, the exterior parity condition suffices. For the disk product, the height on each lifted circuit is an even integer. Averaging the interior signs thus leaves the cosine at the circuit times the ordinary wired loop product in~\eqref{eq:wired-smeared-local-factor}. Applying the sign argument of~\eqref{eq:mixed-spin-identity} to one vertex of each circuit gives the same parity condition after averaging the exterior signs. Applying~\eqref{eq:cluster-region-relative-point-replacement} and~\eqref{eq:wired-smeared-local-factor} in the interiors gives
\begin{align*}
 \phi_\delta[F_m\cap H]
 &=\mathbf e^\delta(\varepsilon)^m\,\phi_\delta[D]\bigl(1+O((\varepsilon/s)^\vartheta)\bigr),\\
 \phi_\delta[A]\,\E_{\delta,a\leftrightarrow b}\!\left[\1_H\prod_{i=1}^m
 \cos\!\left(\tfrac\pi2\overline H_{z_i}\right)\right]
 &=\mathbf c^\delta(\varepsilon)^m\,\phi_\delta[D]\bigl(1+O((\varepsilon/s)^\vartheta)\bigr).
\end{align*}

Since merging clusters preserves the parity condition, $F_m$ is increasing. Hence~\eqref{eq:relative-circuit-failure-vertex} removes $H$ in the first line. For the second line, suppose an open dual circuit surrounds $B_i$ inside $B_r(c_i)$. It encloses neither branch point. On a chosen lift, loops outside this circuit contribute its height, an odd integer, throughout the interior. The remaining contribution to $\overline H_{z_i}$ is symmetric and uses only interior signs, which affect no other disk. Averaging these signs gives zero for the product of cosines. By planar duality the sign average can be nonzero only if every $B_{3\varepsilon}(c_i)$ has a primal arm to $\partial B_{r/2}(c_i)$. Denote by $B$ the intersection of these arm events with $A$.

We have $\phi_\delta[D]\geq c\phi_\delta[B]$. Indeed, around each $c_i$ add a primal circuit between radii $4\varepsilon$ and $8\varepsilon$ and a crossing from $B_{\varepsilon/2}(c_i)$ to radius $9\varepsilon$. These join each arm to its disk. Around each $c_i$ and $a$ add circuits between radii $r/8$ and $r/4$, joined by rectangle crossings of bounded aspect ratio. Each arm and the path from $a$ to $b$ meet this connected set. Thus $H$ holds. The paths from the small disks to $a$ must cross the $\gamma_i$, so all circuits belong to $C_{a\leftrightarrow b}$ and $D$ holds. By RSW and FKG the additional crossings and circuits have probability bounded below given $B$. Thus the omitted contribution in the second line is bounded in absolute value by
\begin{equation*}
 \phi_\delta[B\cap H^{\complement}]
 \leq C(s/r)^\vartheta\phi_\delta[B]
 \leq C'(s/r)^\vartheta\phi_\delta[D].
\end{equation*}
Using~\eqref{eq:positive-primal-local-factor} and decreasing $\vartheta$ gives~\eqref{eq:mixed-spin-replacement}.

Divide~\eqref{eq:mixed-spin-replacement} by the $m$ one-point comparisons~\eqref{eq:reflection-micro-smear-ratio}. At fixed $\varepsilon$, the cosines are bounded and continuous, so Corollary~\ref{cor:smeared-reflection-Gaussian} gives the limit of the cosine quotient. Write $Y_i$ for $\pi/2$ times the limiting disk average. Expanding the cosines and canceling the diagonal terms in the Gaussian characteristic function gives
\begin{equation*}
 \frac{\E[\prod_i\cos Y_i]}{\prod_i\E[\cos Y_i]}
 =2^{-m}\sum_{u\in\{-1,1\}^m}
 \exp\!\left(-\sum_{i<j}u_i u_j\operatorname{Cov}(Y_i,Y_j)\right).
\end{equation*}
For $i\ne j$, the kernel~\eqref{eq:intro-cover} is harmonic in each variable on the two disjoint disks. Thus
\begin{equation*}
 \operatorname{Cov}(Y_i,Y_j)=\tfrac{\pi^2}{4}G_{a,b}(\widetilde z_i,\widetilde z_j)
 =\tfrac14\log\left|\frac{w_i+w_j}{w_i-w_j}\right|.
\end{equation*}
This gives the right side of~\eqref{eq:mixed-spin-limit} for every sufficiently small $\varepsilon$. Letting $\varepsilon\downarrow0$ removes the relative error. The same argument along every convergent sequence in the compact set gives local uniformity.
\end{proof}

\begin{proof}[Proof of the four-point assertions in Theorem~\ref{thm:completed-three-point-limit} and Corollary~\ref{cor:explicit-normalization}]
Use the notation of Subsection~\ref{sec:intro-four-point}. Take $a=z_1$, $b=z_2$ and apply Proposition~\ref{prop:mixed-spins} with the two additional marks $x=z_3$ and $y=z_4$. Then $F_2=\{a\leftrightarrow b,\,x\leftrightarrow y\}$. For $w_x^2=(x-a)/(x-b)$ and $w_y^2=(y-a)/(y-b)$, put
\begin{equation*}
 t:=\tfrac14\log\left|\frac{w_x+w_y}{w_x-w_y}\right|.
\end{equation*}
The four terms in~\eqref{eq:mixed-spin-limit} average to $\cosh t$. By~\eqref{eq:intro-cover}, $t=\pi^2G_{a,b}(\widetilde x,\widetilde y)/4$ for the corresponding lifts. Since
\begin{equation*}
 \cosh(4t)=\frac{|w_x|^2+|w_y|^2}{|w_x^2-w_y^2|}=\frac{\beta+\gamma}{\alpha},
 \qquad
 \cosh(2t)=\sqrt{\frac{\alpha+\beta+\gamma}{2\alpha}},
\end{equation*}
a second application of the half-angle identity gives~\eqref{eq:four-quotient}.

The two- and three-point limits proved in Subsection~\ref{sec:vertex-normalization-cancellation} now give~\eqref{eq:four-mixed} as in Subsection~\ref{sec:intro-four-point}. By~\eqref{eq:four-connected} and~\eqref{eq:four-single-spin}, $P_{1234}/\phi_\delta[0_\delta\leftrightarrow1_\delta]^2$ converges to $\mathbf f(\alpha,\beta,\gamma)$. Subtracting this limit from~\eqref{eq:four-mixed} proves~\eqref{eq:four-two-clusters}. Finally,
\begin{equation*}
 \lim_{\delta\downarrow0}\prod_{1\leq i<j\leq4}\left(\frac{P_{ij}}{\phi_\delta[0_\delta\leftrightarrow1_\delta]}\right)^{1/3}
 =(\alpha\beta\gamma)^{-1/12}.
\end{equation*}
Dividing gives the asserted limit of $R_{4,\delta}$. The convergence is locally uniform by Proposition~\ref{prop:mixed-spins}, Subsection~\ref{sec:vertex-normalization-cancellation} and~\cite[Theorem~2.2]{CX}, since the limiting denominators are positive on compact sets of distinct quadruples.
\end{proof}

\section{A transfer formula for the conditioned height}
\label{sec:finite-matrices}

It remains to prove the Gaussian limits used in Subsection~\ref{sec:vertex-normalization-cancellation}. We first address harmonicity in one height variable. Subtracting the height at the center of a disk from its circular average leaves only height differences inside the disk. If a vertical line separates the disk from all other observations, including $a,b$, reflection will reduce the problem to the ordinary covariance of Theorem~\ref{thm:DCKLM-full-plane-input}. To treat an arbitrary configuration in Section~\ref{sec:rotation-harmonicity}, we need to know how correlations vary when all the observations on one side of a line are translated together.

Let $a,b$ be distinct primal vertices. Fix $k\geq0$. For $1\le i\le k$, take an oriented piecewise smooth path $\eta_i$ in the complement of $a,b$ joining two height-face centers $x_i,y_i\in\delta\mathbb Z^{2,\tssquare}$, with a prescribed lift from $\widetilde x_i$ to $\widetilde y_i$ on $\Sigma_{a,b}$. Write
\begin{equation}
 \mathcal M_\delta(a,b;\eta_1,\ldots,\eta_k)
 :=\frac{\phi_\delta[a\leftrightarrow b]}{\pi_1(1/\delta)^2}
 \E_{\delta,a\leftrightarrow b}\!\left[\prod_{i=1}^k
 (H_\delta(\widetilde y_i)-H_\delta(\widetilde x_i))\right].
 \label{eq:normalized-pair-height-increment}
\end{equation}
As in~\eqref{eq:conditioned-height-expectation}, $\E_{\delta,a\leftrightarrow b}$ averages over the FK configuration given $a\leftrightarrow b$ and the independent loop signs. The paths locate the increments, whose values depend only on their lifted endpoints. We keep the event $a\leftrightarrow b$ inside the FK average because its probability changes when we move just one branch point. By \eqref{eq:two-point-one-arm-comparison} and fixed-ratio arm extension, $\pi_1(1/\delta)^2$ is comparable to this probability on compact sets of distinct $a,b$, and stays fixed throughout the translation.

Let $\nu$ be a unit vector along a coordinate axis. Choose a line of primal sites perpendicular to $\nu$, at a fixed positive distance from $a,b$ and the paths. Take $\delta$ small enough compared with that distance. Call the half-plane towards which $\nu$ points the right half-plane. For an integer $n\geq0$ translate all points and paths in this half-plane by $n\delta\nu$, continuing their lifts along the displacement. Denote the resulting value of \eqref{eq:normalized-pair-height-increment} by $\mathcal M_{\delta,n}$.

\begin{proposition}[Translation of height increments]
\label{prop:planar-transfer}
At fixed mesh, for each sufficiently large transverse period $N$ there are vectors $\mathbf v_{N,\delta},\mathbf w_{N,\delta}$ and a positive definite self-adjoint contraction $T_N$ on $(\mathbb C^2)^{\otimes 2N}$, independent of $n$, such that
\begin{equation}
 \mathcal M_{\delta,n}
 =\lim_{N\to\infty}
 \frac{\langle \mathbf w_{N,\delta},T_N^n \mathbf v_{N,\delta}\rangle}{\pi_1(1/\delta)^2}.
 \label{eq:separated-matrix-coefficient}
\end{equation}
The choice of $T_N$ depends only on whether the line separates $a$ from $b$. For fixed $N$, the squared norms $\|\mathbf v_{N,\delta}\|^2$ and $\|\mathbf w_{N,\delta}\|^2$ are obtained by reflecting the left and right halves, respectively. In each case one glues the chosen half to its reflection along the line, evaluates the normalized FK observable on the doubled cylinder and sends the two ends to infinity.
\end{proposition}

We encode the connection by a cut from $a$ to $b$ and read the height differences along the $\eta_i$. When the line separates $a$ and $b$, the added strip must carry the cut. This accounts for the two transfer matrices. The reflected observable is given explicitly in \eqref{eq:finite-reflected-functional-norm}. Section~\ref{sec:height-increment-bounds} uses it to bound the two vectors separately before replacing $n$ by a complex parameter.

\subsection{Arrow configurations and one transfer step}
\label{sec:row-vector-space}

For $q=4$ the two orientations of a closed strand account for its loop weight $\sqrt q=2$. We shall use these same two choices for the independent sign of each loop in \eqref{eq:odd-loop-height}. To sum over orientations one column at a time, we record only the arrows where a vertical line cuts the medial lattice.

\paragraph{The arrows on a slice.}
Unwrap the cylinder of circumference $N\geq1$ and draw its longitudinal coordinate $x$ increasing to the right. In lattice units the primal sites are $(m,j)$, with $m$ an integer and $j\in\mathbb Z/N\mathbb Z$. The sites with fixed $j$ form a longitudinal \emph{row}, and the sites with fixed $m$ form a transverse \emph{ring}. The medial vertices are the bond midpoints, obtained from $\mathbb Z^{2,\times}$ by identifying points differing by an integer multiple of $(0,N)$. Those at $x=m$ form an \emph{even column}, one midpoint for each transverse bond in the ring. Those at $x=m+1/2$ form an \emph{odd column}, one midpoint for each longitudinal bond to the next ring.

A \emph{slice} is a vertical line between successive medial columns. It cuts $2N$ medial edges. Number the intersections $h=0,\ldots,2N-1$ downwards from the periodic seam. Position $h$ is a \emph{slot}. As the slice moves, the medial edges occupying the same slot trace its \emph{index line}, continuing through each vertex in the same numbered position. The six colored lines in Figure~\ref{fig:matrix-slice-cut}(a) illustrate these positions for $N=3$. The FK state at a vertex will determine how its four incident legs are joined into strands.

On the edge in slot $h$, set $\alpha_h:=0$ if the arrow points towards increasing $x$ and $\alpha_h:=1$ if it points towards decreasing $x$. The \emph{slice word} $\alpha:=(\alpha_0,\ldots,\alpha_{2N-1})$ records all $2N$ arrows. With $e_0,e_1$ the standard basis of $\mathbb C^2$, we use the orthonormal basis
\begin{equation*}
 e_\alpha=e_{\alpha_0}\otimes\cdots\otimes e_{\alpha_{2N-1}}
 \quad\text{of}\quad (\mathbb C^2)^{\otimes 2N}.
\end{equation*}
The inner product is linear in its second argument. In a matrix entry $B_{\beta,\alpha}$ the column $\alpha$ gives the input and the row $\beta$ the output.
Most operations involve only one or two of these arrows. A matrix $A$ acting on slot $j$ is embedded as $A^{(j)}:=I_2^{\otimes j}\otimes A\otimes I_2^{\otimes(2N-j-1)}$. On two slots write $e_{st}:=e_s\otimes e_t$ for the state with respective bits $s,t\in\{0,1\}$. For a two-slot matrix $B$, write $B_{j,k}$ for its action on the ordered pair $(j,k)$. Its entry on the full slice is
\begin{equation*}
 (B_{j,k})_{\beta,\alpha}
 =B_{(\beta_j,\beta_k),(\alpha_j,\alpha_k)}
   \prod_{h\notin\{j,k\}}\1_{\{\beta_h=\alpha_h\}} .
\end{equation*}
Actions on distinct slots combine by tensor product. Successive matrices multiply in the order of application from right to left, summing over the word on their common slice.

\paragraph{The two pairings at one bond.}
At a medial vertex, two neighboring slots enter from the left and two leave on the right. In the first pairing each input is joined to the output in the same slot by a \emph{through strand}. Its arrow keeps the same direction at the two ends, so the matrix of the pairing is $I_4$. In the second pairing one strand joins the two inputs and the other joins the two outputs. Each strand makes a \emph{turn}. Following an arrow around either turn, we meet one leg pointing to the right and one pointing to the left. Thus its pair of bits is $01$ or $10$.

The coefficients of $01$ and $10$ must be compatible with a cut, an oriented curve joining two marked vertices along which the sheets of the double cover are exchanged. On a single slot the matrices for exchanging and reading the arrow bit are
\begin{equation*}
 \sigma_x=\begin{pmatrix}0&1\\1&0\end{pmatrix},\qquad
 \sigma_z=\begin{pmatrix}1&0\\0&-1\end{pmatrix}.
\end{equation*}
The height reading of bit $u$ is $(-1)^u$, the eigenvalue of $\sigma_z$ on $e_u$. At a cut we need to exchange the two bits and retain the sign of the loop weight when several cuts occur after reflection. We use $J=\img\sigma_x$, so $Je_u=\img e_{1-u}$. For instance, a loop crossing each of two cuts once in the same sense has matrix $J^2=-I_2$. Its trace divided by the ordinary loop weight $2$ is $-1$. The corresponding factor for $\sigma_x^2=I_2$ would be $+1$.

Deform a short piece of cut from just beyond the tip of a turn to just across its two legs. In the transfer direction both legs cross the deformed cut in the same sense, giving $J\otimes J$ for one choice of cut orientation. A walk around the turn crosses the cut once in each sense and returns to its initial sheet with phase $1$. Thus, for the two drawings to assign the same coefficient to each pair of exterior bits, $J\otimes J$ must fix the turn tensor. Since $J\otimes J$ takes $e_{01}$ to $-e_{10}$ and $e_{10}$ to $-e_{01}$, the invariant vectors on the two allowed patterns are multiples of $e_{01}-e_{10}$. We choose squared norm $2$ for the ordinary loop weight and use the corresponding unit vector for an end arc,
\begin{equation*}
 \mathbf q=e_{01}-e_{10},\qquad \mathbf s=\mathbf q/\sqrt{2}.
\end{equation*}
Read the turn pairing from left to right. The left arc evaluates the two input bits against the row $\mathbf q^*$, giving $1$ on $01$, $-1$ on $10$, and zero otherwise. The right arc supplies the output column $\mathbf q$. The pairing therefore sends $e_{01}$ to $\mathbf q$, $e_{10}$ to $-\mathbf q$, and $e_{00},e_{11}$ to zero. Summing its matrix $e$ with the through pairing gives the local matrix $L$,
\begin{equation}
 e:=\mathbf q\mathbf q^*=2\mathbf s\mathbf s^*=I_4-P,
 \qquad L:=I_4+e=2I_4-P,
 \label{eq:singlet-local-operator}
\end{equation}
where $P$ interchanges the two slots, so $I_4-P$ has exactly the action just computed. Joining two turn pairings closes one loop between them. This gives the ordinary loop weight $2$, since
\begin{equation}
 e^2=\mathbf q(\mathbf q^*\mathbf q)\mathbf q^*=2e .
 \label{eq:local-square-relation}
\end{equation}
We will also use the identities
\begin{equation}
 (J\otimes J)\mathbf s=\mathbf s,\qquad
 (\sigma_z\otimes I_2)\mathbf s=-(I_2\otimes\sigma_z)\mathbf s,\qquad
 J^{-1}\sigma_zJ=-\sigma_z .
 \label{eq:local-transport-height-identities}
\end{equation}
The first gives $(J\otimes I_2)\mathbf s=(I_2\otimes J^{-1})\mathbf s$. The second records the opposite arrow bits on the two legs of a turn. The third says that exchanging the bit reverses its height reading.

\begin{figure}[!htb]
\centering
\begin{tikzpicture}[scale=.85,transform shape,x=1cm,y=1cm,>=stealth,line cap=round,line join=round,
  heading/.style={font=\small\bfseries,inner sep=1pt},
  rowtext/.style={anchor=west,inner sep=0pt},
  interface/.style={draw={rgb,255:red,53;green,84;blue,123},line width=1.25pt}]
  \definecolor{primalregion}{RGB}{250,231,199}
  \definecolor{primalink}{RGB}{65,57,47}
  \node[heading] at (5.12,1.87) {Choose $I$};
  \node[heading] at (9.48,1.87) {Choose $e$};
  \node[font=\small] at (5.12,1.43) {two through strands};
  \node[font=\small] at (9.48,1.43) {two turns};
  \node[rowtext,font=\small] at (.03,1.87) {Transfer direction};
  \draw[->,line width=.65pt,black!70] (.04,1.43)--(1.84,1.43) node[right] {$x$};
  \node[rowtext,heading] at (.03,.21) {Even layer};
  \node[rowtext,font=\small] at (.03,-.21) {Transverse edge};
  \node[rowtext,heading] at (.03,-3.00) {Odd layer};
  \node[rowtext,font=\small] at (.03,-3.42) {Longitudinal edge};
\def\upperarc{(-1,1)--(-.25,.25) .. controls (-.105,.105) and (.105,.105) .. (.25,.25)--(1,1)}
  \foreach \cx/\cy/\pairangle/\bondangle/\state in {
    5.12/0/0/90/0,9.48/0/90/90/1,5.12/-3.21/0/0/1,9.48/-3.21/90/0/0} {
    \begin{scope}[shift={(\cx,\cy)},x=1.09cm,y=1.09cm]
      \ifnum\state=1
        \fill[primalregion] (-1,-1) rectangle (1,1);
      \fi
      \foreach \opp in {0,180} {
        \begin{scope}[rotate={\pairangle+\opp}]
          \ifnum\state=1
            \fill[white] \upperarc --cycle;
          \else
            \fill[primalregion] \upperarc --cycle;
          \fi
        \end{scope}
      }
      \draw[black!19,line width=.35pt] (-1,-1) rectangle (1,1);
      \foreach \opp in {0,180} {
        \begin{scope}[rotate={\pairangle+\opp}]
          \draw[interface] \upperarc;
        \end{scope}
      }
      \begin{scope}[rotate=\bondangle]
        \ifnum\state=1 \draw[primalink,line width=1.45pt] (-1,0)--(1,0);\fi
        \foreach \xx in {-1,1} {\fill[primalink] (\xx,0) circle[radius=2.15pt];}
      \end{scope}
    \end{scope}
    \ifnum\state=1
      \node[font=\small\bfseries] at (\cx,{\cy-1.43}) {Open};
    \else
      \node[font=\small\bfseries] at (\cx,{\cy-1.43}) {Closed};
    \fi
  }
  \begin{scope}[shift={(.05,-5.35)},font=\footnotesize]
    \draw[primalink,line width=1.1pt] (0,0)--(.57,0);
    \foreach \xx in {0,.57} {\fill[primalink] (\xx,0) circle[radius=1.6pt];}
    \node[right] at (.67,0) {open primal edge};
    \filldraw[fill=primalregion,draw=black!20,line width=.35pt] (3.83,-.12) rectangle (4.18,.12);
    \node[right] at (4.26,0) {primal neighborhood};
    \draw[interface] (8.07,0)--(8.62,0);
    \node[right] at (8.70,0) {medial strand};
  \end{scope}
\end{tikzpicture}
\caption{The two terms of $I_4+e$ at one edge, with transfer from left to right. The dots are primal sites. Opening the bond joins their shaded neighborhoods. The blue boundary then passes along opposite sides of the open bond. The direction of the bond determines whether this pairing is $I_4$ or $e$.}
\label{fig:fk-local-pairings}
\end{figure}
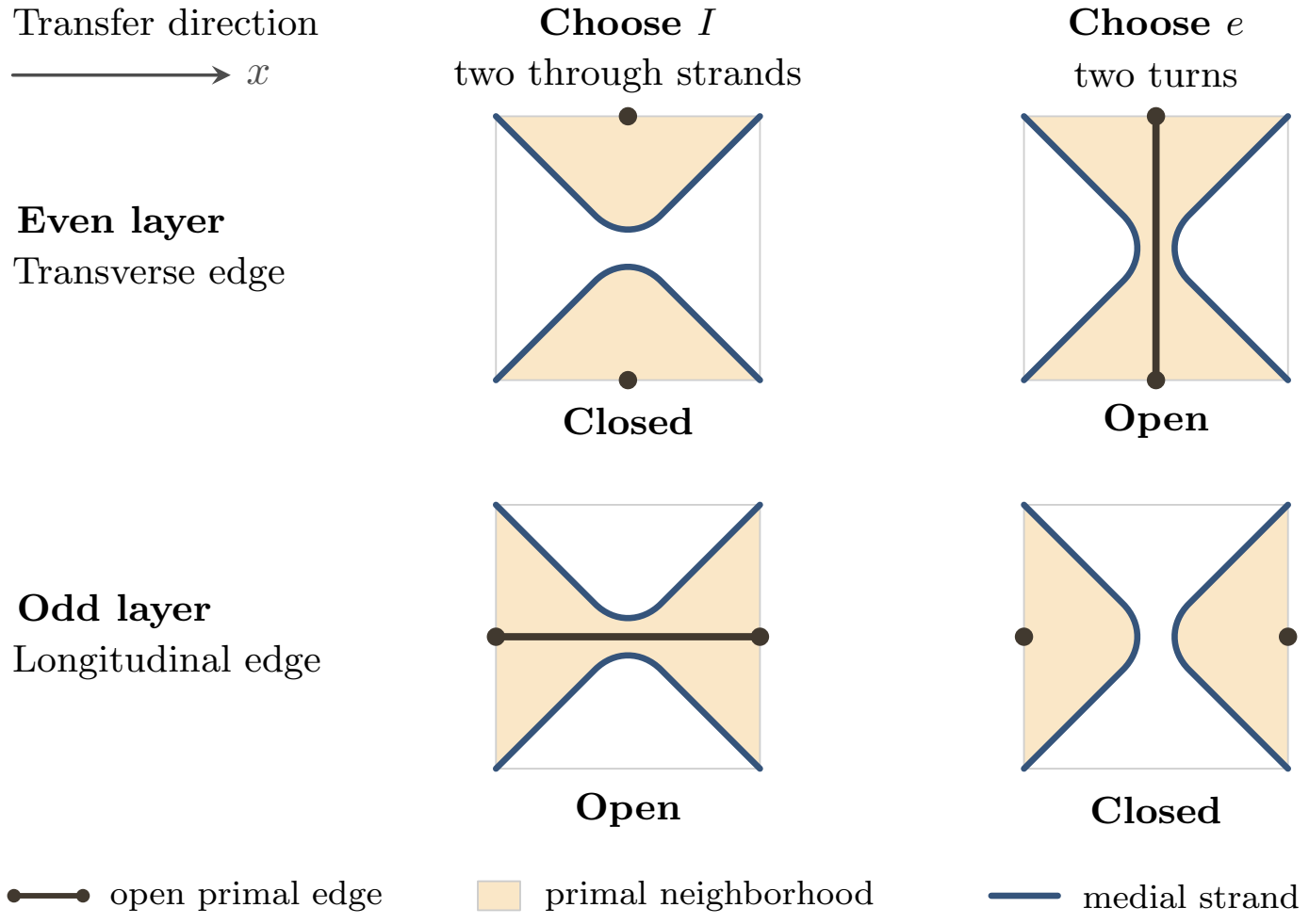

Figure~\ref{fig:fk-local-pairings} gives the FK edge state for each pairing. The strands run along the boundary of the primal cluster neighborhoods. An open transverse bond has a turn on either side, whereas an open longitudinal bond has a through strand above and below it. Closing the bond selects the other pairing in each case. Expanding a product of local factors therefore chooses one pairing at each bond midpoint.

\paragraph{The two layers and the half-step.}
In one column the $N$ active pairs of slots are disjoint. The product of its local matrices is the \emph{layer} for that column. An even column couples $(2j,2j+1)$ and an odd column couples $(2j+1,2j+2)$, with all indices taken modulo $2N$. The last odd pair is $(2N-1,0)$ across the periodic seam. We shall need both ordinary transfer and transfer with a cut running along this seam. Only the last odd factor distinguishes them. Put
\begin{equation*}
 E_j^{\mathrm e}:=e_{2j,2j+1}\quad(0\le j<N),\qquad
 E_j^{\mathrm o}(\tau):=
 \begin{cases}
 e_{2j+1,2j+2}, &0\le j<N-1,\\
 \tau^{(0)}e_{2N-1,0}(\tau^{(0)})^*, &j=N-1 .
 \end{cases}
\end{equation*}
The ordinary choice is $\tau=I_2$. For $\tau=J$, the cut crosses slot $0$ on both sides of the seam vertex, as in Figure~\ref{fig:cap-cut-seam}. On the ordered pair $(2N-1,0)$, the ordinary factor is $I_4+\mathbf q\mathbf q^*$, while the twisted factor is $I_4+(e_{00}-e_{11})(e_{00}-e_{11})^*$, since $(I_2\otimes J)\mathbf q=\img(e_{00}-e_{11})$.

For the spectral argument we need a positive self-adjoint transfer matrix. We therefore place one odd layer between two identical positive halves of an even layer. Joining two successive steps must give one full even layer at their common slice. The matrix for either half is consequently the positive square root $A_{\mathrm e}^{1/2}$ of the even layer $A_{\mathrm e}$. With $I$ the identity on the full slice, put
\begin{equation}
 A_{\mathrm e}:=\prod_{j=0}^{N-1}(I+E_j^{\mathrm e}),\qquad
 A_{\mathrm o}(\tau):=\prod_{j=0}^{N-1}(I+E_j^{\mathrm o}(\tau)),\qquad
 H_\tau:=A_{\mathrm e}^{1/2}A_{\mathrm o}(\tau)A_{\mathrm e}^{1/2}.
 \label{eq:complete-transfer-matrix}
\end{equation}
The order within a layer is arbitrary because its factors act on disjoint slots. For example, when $N=2$ the even layer is $(L\otimes I_4)(I_4\otimes L)=L\otimes L$. Since $L$ has eigenvalues $1$ and $3$ and the seam conjugation is unitary, both layers are positive definite. For nonzero $v$, the vector $A_{\mathrm e}^{1/2}v$ is nonzero and
$\langle v,H_\tau v\rangle=\langle A_{\mathrm e}^{1/2}v,A_{\mathrm o}(\tau)A_{\mathrm e}^{1/2}v\rangle>0$.

The half-layer also factors over the even pairs. By \eqref{eq:local-square-relation}, $(I_4+ce)^2=I_4+(2c+2c^2)e$, so $L^{1/2}=I_4+\tfrac{\sqrt3-1}{2}e$. In the slot order $0,\ldots,2N-1$, we obtain
\begin{equation}
 A_{\mathrm e}^{1/2}=(L^{1/2})^{\otimes N}
 =\prod_{j=0}^{N-1}(L^{1/2})_{2j,2j+1}
 =\prod_{j=0}^{N-1}\left(I+\frac{\sqrt3-1}{2}E_j^{\mathrm e}\right).
 \label{eq:even-positive-square-root}
\end{equation}
In a product of $m\geq1$ steps, consecutive half-layers at each interior even column combine to give its full layer,
\begin{equation}
 H_\tau^m=A_{\mathrm e}^{1/2}A_{\mathrm o}(\tau)(A_{\mathrm e}A_{\mathrm o}(\tau))^{m-1}A_{\mathrm e}^{1/2}.
 \label{eq:complete-transfer-power-factors}
\end{equation}
\subsection{Cuts and transport around a loop}
\label{sec:cut-insertions}

The cut from $a$ to $b$ tells us where to insert the bit exchange $J$. The edges it crosses are fixed before the FK configuration is sampled. Which of these crossings lie on the same loop depends on the pairings. We allow several cuts because reflecting the half containing both $a$ and $b$ produces a second cut.

Pair $r$ distinct primal vertices $a_1,\ldots,a_r$, with $r$ even and possibly zero. Join each pair by an oriented simple piecewise smooth curve, using a planar chart on the capped cylinder. Choose the curves disjoint and transverse to the medial edges. We draw the cuts and the paths reading heights outside the small disks $\mathcal D_m$ of Subsection~\ref{sec:cluster-regions}, so every crossing lies on a fixed edge segment. At mesh $\delta$ this can be arranged by local detours of order $\delta$ around the midpoints, keeping endpoints and lifts fixed. Write
\begin{align}
 \Gamma&:=\{\gamma_1,\ldots,\gamma_{r/2}\},\notag\\
 \gamma_j&:[0,1]\to\mathbb C,
 \qquad \gamma_j(0)=a_{2j-1},\quad \gamma_j(1)=a_{2j}.
 \label{eq:pairing-curve-family}
\end{align}
For one cut write $\Gamma_{a,b}$ for the curve and also for its singleton family in subscripts. The empty family gives the ordinary transfer product.

At a crossing $\zeta$, let $j(\zeta)$ be the slot number of the medial edge. Read this edge in increasing $x$, the direction of matrix application. Put $\varsigma_\Gamma(\zeta):=+1$ if the edge passes from the right side of the oriented cut to its left, and $-1$ at the reverse crossing. The inserted matrix on the full slice is
\begin{equation}
 J_{\zeta}:=\bigl(J^{\varsigma_\Gamma(\zeta)}\bigr)^{(j(\zeta))}.
 \label{eq:crossing-transport-insertion}
\end{equation}
In particular, if $u$ and $v$ are the arrow bits immediately before and after $\zeta$ on this edge, its factor $\1_{\{v=u\}}$ in the transfer product becomes
$\langle e_v,J^{\varsigma_\Gamma(\zeta)}e_u\rangle
=\varsigma_\Gamma(\zeta)\img\,\1_{\{v=1-u\}}$.
Thus the cut flips that one bit and supplies the phase $+\img$ or $-\img$. All other slots at this insertion carry the identity.

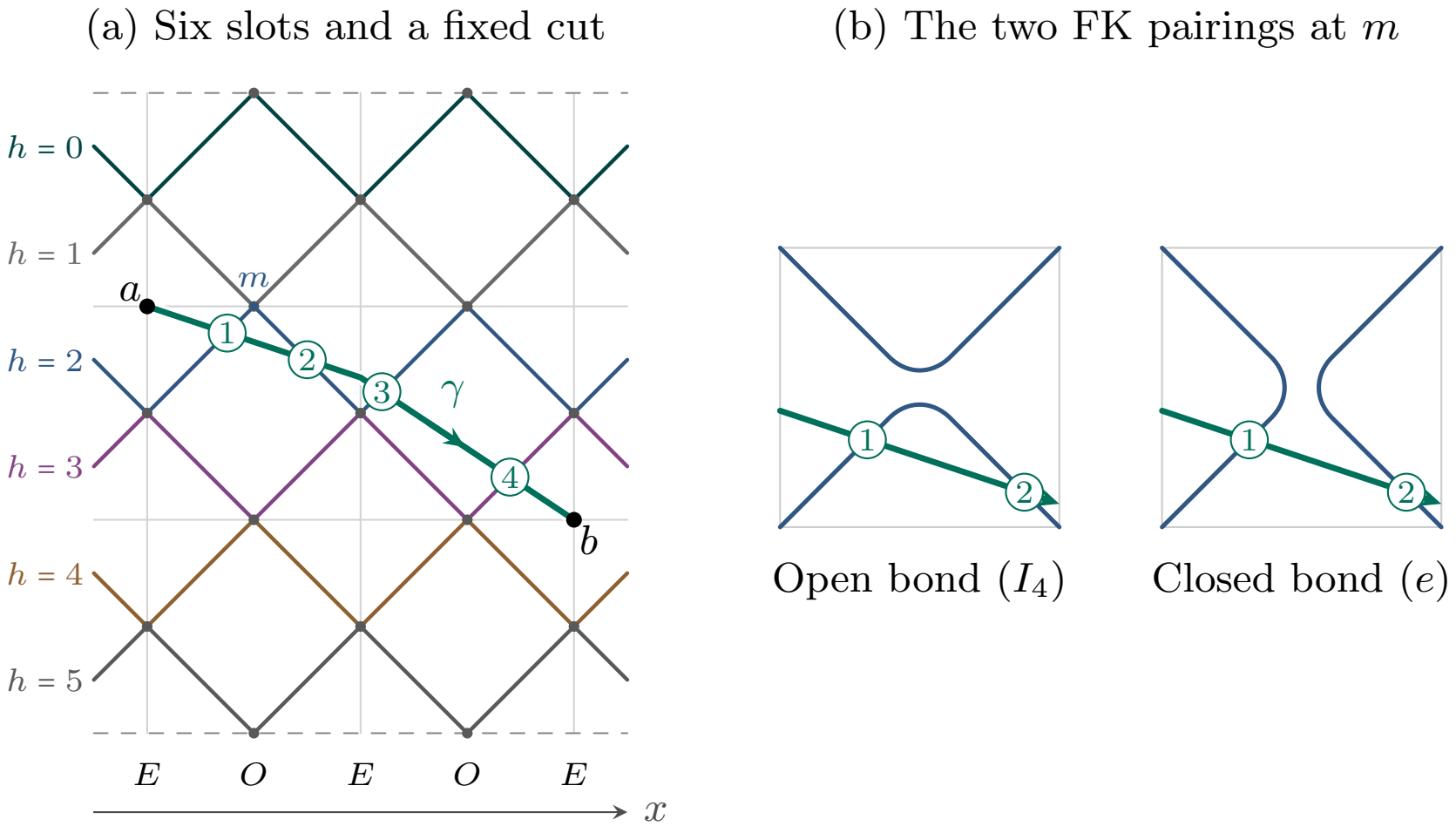
\begin{figure}[!htb]
\centering
\begin{tikzpicture}[x=1.62cm,y=1.62cm,line cap=round,line join=round,
  xinglabel/.style={circle,draw=cutGreen,fill=white,text=cutGreen,inner sep=0pt,minimum size=8pt,font=\scriptsize},
  slit/.style={draw=cutGreen,line width=1.30pt},
  segment/.style={draw=slotBlue,line width=.95pt}]
 \definecolor{cutGreen}{RGB}{0,112,91}
 \definecolor{slotBlue}{RGB}{48,87,132}
 \definecolor{slotPurple}{RGB}{130,67,132}
 \node[font=\small] at (.93,1.30) {(a) Six slots and a fixed cut};
 \foreach \x in {0,1,2}{\draw[black!17,thin] (\x,-2)--(\x,1);}
 \foreach \y in {0,-1}{\draw[black!17,thin] (-.25,\y)--(2.25,\y);}
 \foreach \y in {1,-2}{\draw[black!45,dashed,thin] (-.25,\y)--(2.25,\y);}
 \foreach \h/\base/\s/\ink in
  {0/.5/1/teal!53!black,1/.5/-1/gray!83!black,2/-.5/1/slotBlue,
   3/-.5/-1/slotPurple,4/-1.5/1/brown!75!black,5/-1.5/-1/gray!70!black}{
  \draw[\ink,line width=.83pt] (-.25,{\base+.25*\s})
   \foreach \x in {0,.5,1,1.5,2}{ --(\x,{\base+\s*abs(\x-round(\x))}) }
   --(2.25,{\base+.25*\s});
  \node[anchor=east,font=\scriptsize,text=\ink,inner sep=2pt] at (-.25,{\base+.25*\s}) {$h=\h$};
 }
 \foreach \x in {0,1,2}{\foreach \y in {.5,-.5,-1.5}{\fill[black!65] (\x,\y) circle[radius=1.15pt];}}
 \foreach \x in {.5,1.5}{\foreach \y in {1,0,-1,-2}{\fill[black!65] (\x,\y) circle[radius=1.15pt];}}
 \draw[slit,preaction={draw=white,line width=2.7pt}] (0,0)--(1,-1/3)--(2,-1);
 \draw[slit,-{Stealth[length=4.6pt,width=4pt]}] (1.32,-.546667)--(1.49,-.66);
 \node[text=cutGreen,font=\small,anchor=south west,inner sep=1pt] at (1.35,-.50) {$\gamma$};
 \fill (0,0) circle[radius=1.7pt] (2,-1) circle[radius=1.7pt];
 \node[anchor=south east,font=\small,inner sep=1pt] at (0,0) {$a$};
 \node[anchor=north west,font=\small,inner sep=1pt] at (2,-1) {$b$};
 \fill[slotBlue] (.5,0) ++(-.018,-.018) rectangle ++(.036,.036);
 \node[above,text=slotBlue,font=\scriptsize,inner sep=.4pt] at (.5,.08) {$m$};
 \foreach \n/\xx/\yy in {1/.375/-.125,2/.75/-.25,3/1.1/-.4,4/1.7/-.8}{
   \node[xinglabel] at (\xx,\yy) {\n};}
 \foreach \x/\which in {0/E,.5/O,1/E,1.5/O,2/E}
   {\node[font=\scriptsize] at (\x,-2.19) {$\which$};}
 \draw[->,>=stealth,black!70] (-.25,-2.37)--(2.25,-2.37) node[right,font=\small] {$x$};
 \node[font=\small] at (4.54,1.30) {(b) The two FK pairings at $m$};
 \foreach \cx/\which in {3.62/0,5.41/1}{
  \begin{scope}[shift={(\cx,-.38)},x=1.06cm,y=1.06cm]
   \draw[black!20,thin] (-1,-1) rectangle (1,1);
   \def\arcpath{(-1,1)--(-.22,.22) .. controls (-.09,.09) and (.09,.09) .. (.22,.22)--(1,1)}
   \foreach \op in {0,180}{
    \begin{scope}[rotate={90*\which+\op}]
     \draw[segment] \arcpath;
    \end{scope}}
   \draw[slit,-{Stealth[length=4.6pt,width=4pt]}] (-1,-.16667)--(1,-.83333);
   \node[xinglabel] at (-.375,-.375) {1};
   \node[xinglabel] at (.75,-.75) {2};
   \ifnum\which=0
    \node[font=\small] at (0,-1.39) {Open bond ($I_4$)};
   \else
    \node[font=\small] at (0,-1.39) {Closed bond ($e$)};
   \fi
  \end{scope}}
\end{tikzpicture}
\caption{The cut and the FK pairings on the unit lattice. In (a), the green cut from $a=(0,0)$ to $b=(2,-1)$ bends at $(1,-1/3)$. The circles number its crossings with the index lines in increasing $x$. Panel (b) enlarges the odd vertex $m=(1/2,0)$ between crossings $1$ and $2$. The two drawings show the pairings when its primal bond is open and when it is closed.}
\label{fig:matrix-slice-cut}
\end{figure}

For instance, in Figure~\ref{fig:matrix-slice-cut}(a), the slot numbers and crossing signs in increasing $x$ are $(2,+),(2,-),(2,+),(3,+)$. The letters E and O under the drawing indicate full even and odd columns, with matrices $A_{\mathrm e}$ and $A_{\mathrm o}(I_2)$ from \eqref{eq:complete-transfer-matrix}. Write $J_h:=J^{(h)}$. The portion from the first to the second crossing gives $J_2^{-1}A_{\mathrm o}(I_2)J_2$, since $J_2$ acts before the odd column through $m$ and $J_2^{-1}$ acts after it. Reading all five columns from left to right gives the matrix product
\begin{equation*}
 A_{\mathrm e}J_3A_{\mathrm o}(I_2)J_2A_{\mathrm e}J_2^{-1}A_{\mathrm o}(I_2)J_2 A_{\mathrm e} .
\end{equation*}
The cut fixes the two circled crossings $1,2$ in both pictures in panel~(b). When the bond at $m$ is open, the strand through crossing $1$ continues to crossing $2$. When the bond is closed, the strand through crossing $1$ turns back to the left, and crossing $2$ lies on the strand turning back to the right.

The insertions in \eqref{eq:crossing-transport-insertion} are fixed before any FK edges are chosen. To compute the trace on each closed strand, we use the basis from the proof of Proposition~\ref{prop:caps}. On an odd pair $(2j+1,2j+2)$, with indices taken modulo $2N$, write $e=(-\mathbf q)(-\mathbf q)^*$. This changes neither the matrix nor the coefficient of any configuration. Act by $W:=\sigma_x\sigma_z$ on even slots and by $I_2$ on odd slots. Then we have
\begin{equation*}
 (W\otimes I_2)\mathbf q=(I_2\otimes W)(-\mathbf q)=e_{00}+e_{11}.
\end{equation*}
Thus, apart from the scalar normalization at the caps, each turn identifies the two bits with coefficient one. Through strands preserve the bit as well. This convention accounts for the signs of the two parts of an odd turn before we sum over the bits on individual loops.

Orient a closed strand $\ell$ in increasing $x$ on odd slots and decreasing $x$ on even slots. This is consistent because a turn reverses the horizontal direction and changes parity. On an odd slot we read each cut insertion as it stands. On an even slot $WJW^{-1}=J^{-1}$, and transposing this matrix to traverse the slot backwards leaves it unchanged. Likewise $W\sigma_z W^{-1}=-\sigma_z$ accounts for the reversal of a height reading. Thus a crossing $\zeta$ of $\ell$ with $\gamma$ contributes $J^{\operatorname{sgn}_{\zeta}(\ell,\gamma)}$, with sign $+1$ if $\ell$ passes from the right bank of $\gamma$ to its left, and $-1$ otherwise. Starting from a medial edge away from the cuts, the product around $\ell$ is
\begin{equation}
 \tau_\Gamma(\ell):=\prod_{\gamma\in\Gamma}\prod_{\zeta\in\ell\cap\gamma}
 J^{\operatorname{sgn}_{\zeta}(\ell,\gamma)} .
 \label{eq:loop-transport-product}
\end{equation}
All factors are powers of $J$, and the empty product is $I_2$.

In this basis, at the starting edge the returning arrow bit must equal the initial bit $u$. Summing the two possible choices gives the loop weight $\sum_{u=0}^1\langle e_u,\tau_\Gamma(\ell)e_u\rangle=\operatorname{tr}\tau_\Gamma(\ell)$. An odd number of cut crossings exchanges the two bits and gives trace zero. An even number gives $I_2$ or $-I_2$, since $J^2=-I_2$. Thus only the configurations in
\begin{equation}
 E_\Gamma:=\{\tau_\Gamma(\ell)\in\{I_2,-I_2\}\text{ for every medial loop }\ell\}
 \label{eq:pairing-curve-even-event}
\end{equation}
contribute. On this event, dividing each trace by the ordinary loop weight $2$ leaves a sign. Their product is
\begin{equation}
 s_\Gamma(\omega):=\prod_{\ell\in\mathcal L_\delta}\tfrac12\operatorname{tr}\tau_\Gamma(\ell)\in\{-1,1\},
 \label{eq:pairing-curve-sign}
\end{equation}
where $\mathcal L_\delta$ is the loop family of $\omega$, with $\delta=1$ in lattice units. Reversing the orientation of a loop inverts its transport and preserves the trace.

For a single cut $\gamma$ from $a$ to $b$, orient $\ell$ counterclockwise in a planar chart. An exit of $\gamma$ from the interior of $\ell$ contributes $+1$, and an entry contributes $-1$. Summing these contributions gives
\begin{equation}
 \sum_{\zeta\in\ell\cap\gamma}\operatorname{sgn}_{\zeta}(\ell,\gamma)
 =\1_{\operatorname{int}(\ell)}(a)-\1_{\operatorname{int}(\ell)}(b)\in\{-1,0,1\}.
 \label{eq:one-pair-signed-intersection}
\end{equation}
If $a$ and $b$ are connected, no loop separates them. Otherwise the boundary of the thickened cluster of $a$ has a component separating them. We conclude that
\begin{equation*}
 E_{\Gamma_{a,b}}=\{a\leftrightarrow b\},
 \qquad s_{\Gamma_{a,b}}=1\quad\text{on } E_{\Gamma_{a,b}}.
\end{equation*}
Thus the trace enforces exactly the event appearing in \eqref{eq:normalized-pair-height-increment}.

\subsection{The FK partition sum on a capped cylinder}
\label{sec:finite-FK-graph}

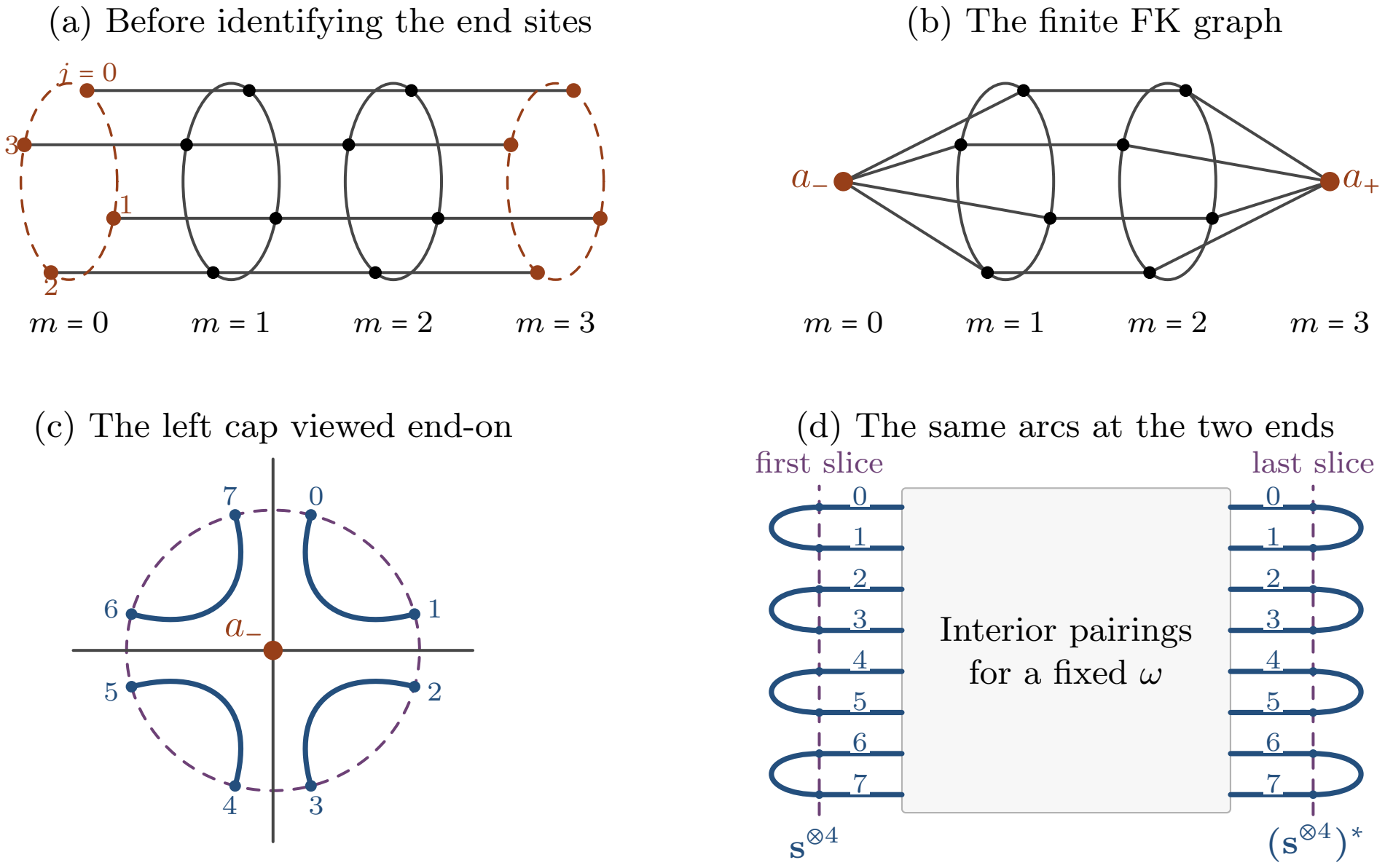
\begin{figure}[!htb]
\centering
\begin{tikzpicture}[x=.95cm,y=.91cm,line cap=round,line join=round,
  bond/.style={draw=black!72,line width=.75pt},
  strand/.style={draw=edgecolor,line width=1.35pt},
  head/.style={font=\small,anchor=center},
  slotnum/.style={text=edgecolor,font=\scriptsize,inner sep=.5pt,fill=white}]
  \definecolor{edgecolor}{RGB}{36,79,125}
  \definecolor{capink}{RGB}{151,63,25}
  \definecolor{sliceink}{RGB}{109,65,118}
\foreach \off/\identified in {0/0,7.4/1} {
    \begin{scope}[shift={(\off,0)}]
      \ifnum\identified=0
        \node[head] at (3.45,1.58) {(a) Before identifying the end sites};
      \else
        \node[head] at (3.45,1.58) {(b) The finite FK graph};
      \fi
      \foreach \j/\ang in {0/68,1/-22,2/-112,3/158} {
        \foreach \t in {0,...,3} {
          \coordinate (v\t-\j) at ({1.05+1.55*\t+.46*cos(\ang)},{.98*sin(\ang)});
        }
        \draw[bond] (v1-\j)--(v2-\j);
        \ifnum\identified=0
          \draw[bond] (v0-\j)--(v1-\j) (v2-\j)--(v3-\j);
        \else
          \draw[bond] (1.05,0)--(v1-\j) (v2-\j)--(5.7,0);
        \fi
      }
      \foreach \t in {1,2} {
        \draw[bond] ({1.05+1.55*\t},0) ellipse[x radius=.46,y radius=.98];
        \foreach \j in {0,...,3} {\fill (v\t-\j) circle[radius=1.65pt];}
      }
      \ifnum\identified=0
        \foreach \t in {0,3} {
          \draw[capink,dashed,line width=.65pt] ({1.05+1.55*\t},0)
            ellipse[x radius=.46,y radius=.98];
          \foreach \j in {0,...,3} {\fill[capink] (v\t-\j) circle[radius=1.9pt];}
        }
        \node[above,font=\scriptsize,text=capink,inner sep=1pt] at (v0-0) {$j=0$};
        \node[above right,font=\scriptsize,text=capink,inner sep=1pt] at (v0-1) {$1$};
        \node[below,font=\scriptsize,text=capink,inner sep=1pt] at (v0-2) {$2$};
        \node[left,font=\scriptsize,text=capink,inner sep=1pt] at (v0-3) {$3$};
      \else
        \foreach \x/\name/\side in {1.05/a_-/left,5.7/a_+/right} {
          \fill[capink] (\x,0) circle[radius=2.5pt];
          \node[\side,text=capink,inner sep=3pt] at (\x,0) {$\name$};
        }
      \fi
      \foreach \t in {0,...,3}
        {\node[font=\footnotesize] at ({1.05+1.55*\t},-1.40) {$m=\t$};}
    \end{scope}
  }
\begin{scope}[shift={(3.0,-4.68)}]
    \node[head] at (0,2.22) {(c) The left cap viewed end-on};
    \draw[sliceink,dashed,line width=.75pt] (0,0) circle[radius=1.40];
    \foreach \ang in {90,0,-90,180} {\draw[bond] (0,0)--(\ang:1.91);}
    \fill[capink] (0,0) circle[radius=2.5pt];
    \node[above left,inner sep=2pt,text=capink] at (0,0) {$a_-$};
    \foreach \pair in {0,...,3} {
      \pgfmathsetmacro{\upang}{75-90*\pair}
      \pgfmathsetmacro{\lowang}{15-90*\pair}
      \draw[strand] (\upang:1.40) .. controls (\upang:.59) and (\lowang:.59) .. (\lowang:1.40);
      \foreach \increment/\ang in {0/\upang,1/\lowang} {
        \pgfmathtruncatemacro{\slot}{2*\pair+\increment}
        \fill[edgecolor] (\ang:1.40) circle[radius=1.5pt];
        \node[slotnum] at (\ang:1.60) {$\slot$};
      }
    }
  \end{scope}
  \begin{scope}[shift={(7.1,-4.68)}]
    \node[head] at (3.47,2.22) {(d) The same arcs at the two ends};
    \filldraw[draw=black!30,fill=black!3,rounded corners=1pt] (1.91,-1.62) rectangle (5.05,1.62);
    \node[align=center,font=\small] at (3.48,0) {Interior pairings\\for a fixed $\omega$};
    \foreach \x/\name in {1.12/first,5.84/last} {
      \draw[sliceink,dashed,line width=.75pt] (\x,-1.64)--(\x,1.64);
      \node[above,font=\footnotesize,text=sliceink] at (\x,1.64) {\name\ slice};
    }
    \foreach \pair in {0,...,3} {
      \pgfmathsetmacro{\yt}{1.43-.82*\pair}
      \pgfmathsetmacro{\yb}{\yt-.41}
      \draw[strand] (1.91,\yt)--(1.12,\yt)
        .. controls (.51,\yt) and (.51,\yb) .. (1.12,\yb)--(1.91,\yb);
      \draw[strand] (5.05,\yt)--(5.84,\yt)
        .. controls (6.45,\yt) and (6.45,\yb) .. (5.84,\yb)--(5.05,\yb);
      \foreach \add/\yy in {0/\yt,1/\yb} {
        \pgfmathtruncatemacro{\h}{2*\pair+\add}
        \foreach \xx in {1.12,5.84} {\fill[edgecolor] (\xx,\yy) circle[radius=1.1pt];}
        \node[slotnum,above,inner sep=.5pt] at (1.51,\yy) {$\h$};
        \node[slotnum,above,inner sep=.5pt] at (5.46,\yy) {$\h$};
      }
    }
    \node[font=\small,text=edgecolor] at (1.08,-1.92) {$\mathbf s^{\otimes 4}$};
    \node[font=\small,text=edgecolor] at (5.87,-1.92) {$(\mathbf s^{\otimes 4})^*$};
  \end{scope}
\end{tikzpicture}
\caption{The capped cylinder with $N=4$ and $M=3$. Each dashed end circle in (a) contracts to one vertex in (b). All solid bonds survive in (b), including the four bonds incident to each cap. In (c) the gray lines are those four primal bonds at $a_-$, and the dashed purple circle is the first slice viewed end-on. Each blue medial arc lies between two successive bonds and meets the slice twice. Opening the circle between slots $7$ and $0$ gives the left side of (d).}
\label{fig:finite-caps}
\end{figure}

To compare the matrix coefficients with FK probabilities we first close all the strands. A cap at either end does this without identifying the two ends with one another. It also allows us to check the transfer across a strip carrying a single cut, the case in which the line of Proposition~\ref{prop:planar-transfer} separates the branch points. See Figure~\ref{fig:finite-caps}. For $N,M\geq1$ take the rings $m=0,\ldots,M$ with $j\in\mathbb Z_N:=\mathbb Z/N\mathbb Z$. Include the bonds
\begin{equation*}
 \begin{aligned}
 h_{m,j}&=\{(m,j-1),(m,j)\} &&(1\leq m<M),\\
 v_{m,j}&=\{(m,j),(m+1,j)\} &&(0\leq m<M).
 \end{aligned}
\end{equation*}
Collapse the rings $0,M$ to separate vertices $a_-,a_+$, respectively. This embeds the graph $G_{N,M}$ in a sphere. It has $(M-1)N+2$ vertices, and its edge multiset $E_{N,M}$ retains all $(2M-1)N$ bonds, including parallel edges and any self-loops. Successive rings are at distance $\delta$ in the original lattice.

Let $\phi_{N,M}$ be the critical FK measure on this graph. An open-edge configuration $\omega\subset E_{N,M}$ with $k(\omega)$ connected components, including isolated vertices, has probability proportional to $2^{|\omega|}4^{k(\omega)}$.

At $a_-$, the sector between two successive primal bonds contains a medial arc with both legs directed back into the strip. Opening the first slice between slots $2N-1$ and $0$ displays these arcs on the disjoint pairs $(0,1),(2,3),\ldots,(2N-2,2N-1)$, as in Figure~\ref{fig:finite-caps}(c,d). The arcs at $a_-$ create the two outgoing arrow bits in each pair and their reflections at $a_+$ accept the corresponding incoming bits.

Each of these disjoint arcs contributes its normalized turn tensor $\mathbf s$. Their joint tensor is
\begin{equation}
 \mathbf s^{\otimes N}=2^{-N/2}\bigotimes_{r=0}^{N-1}(e_0\otimes e_1-e_1\otimes e_0).
 \label{eq:boundary-vector-s}
\end{equation}
The left cap supplies this unit column and the right cap its adjoint row. In every word with nonzero coefficient, precisely one bit in each pair is $1$. This observation will be used when the caps are sent to infinity.

\begin{proposition}[Finite FK matching]
\label{prop:caps}
For the vector $\mathbf s^{\otimes N}\in\mathbb C^{\{0,1\}^{2N}}$ defined in \eqref{eq:boundary-vector-s}, the matrix coefficient without a cut is
\begin{equation}
 \left\langle \mathbf s^{\otimes N},H_{I_2}^M\mathbf s^{\otimes N}\right\rangle
 =3^N2^{-MN-2}\sum_{\omega\subset E_{N,M}}2^{|\omega|}4^{k(\omega)}.
 \label{eq:capmatching}
\end{equation}
Inserting the cut and dividing by the preceding matrix coefficient gives
\begin{equation}
 \frac{\left\langle \mathbf s^{\otimes N},H_J^M\mathbf s^{\otimes N}\right\rangle}
 {\left\langle \mathbf s^{\otimes N},H_{I_2}^M\mathbf s^{\otimes N}\right\rangle}
 =\phi_{N,M}[a_-\leftrightarrow a_+].
 \label{eq:two-cap-connection}
\end{equation}
\end{proposition}

\begin{proof}
\emph{From the transfer product to FK configurations.}
Since $e\mathbf s=2\mathbf s$, we have $L^{1/2}\mathbf s=\sqrt3\,\mathbf s$ for $L=I_4+e$. Applying the $N$ factors of the even half-layer in \eqref{eq:even-positive-square-root} gives
\begin{equation}
 A_{\mathrm e}^{1/2}\mathbf s^{\otimes N}
 =3^{N/2}\mathbf s^{\otimes N}.
 \label{eq:Ae-boundary-vector}
\end{equation}

Applying \eqref{eq:Ae-boundary-vector} at both ends leaves a factor $3^N$. By \eqref{eq:complete-transfer-power-factors}, the remaining $M$ odd layers and $M-1$ even layers contain one factor $I+e_{j,k}$ for each bond. Figure~\ref{fig:row-slot-bonds} shows the respective slots. Enumerate the bonds in order of increasing longitudinal coordinate, ordering disjoint pairs within a column arbitrarily. For the $t$th bond with active slots $(j,k)$, put
\begin{equation*}
 D_t(\omega)=
 \begin{cases}
 e_{j,k},&\text{for an open transverse or a closed longitudinal bond},\\
 I,&\text{otherwise}.
 \end{cases}
\end{equation*}
This is the rule of Figure~\ref{fig:fk-local-pairings}. Each term in the expansion now corresponds to exactly one configuration $\omega$. With $K:=(2M-1)N$ and $\mathcal T(\omega):=D_K(\omega)\cdots D_1(\omega)$ we obtain
\begin{equation}
 \left\langle \mathbf s^{\otimes N},H_{I_2}^M\mathbf s^{\otimes N}\right\rangle
 =3^N\sum_{\omega\subset E_{N,M}}
 \left\langle \mathbf s^{\otimes N},\mathcal T(\omega)\mathbf s^{\otimes N}\right\rangle.
 \label{eq:cap-omega-expansion}
\end{equation}

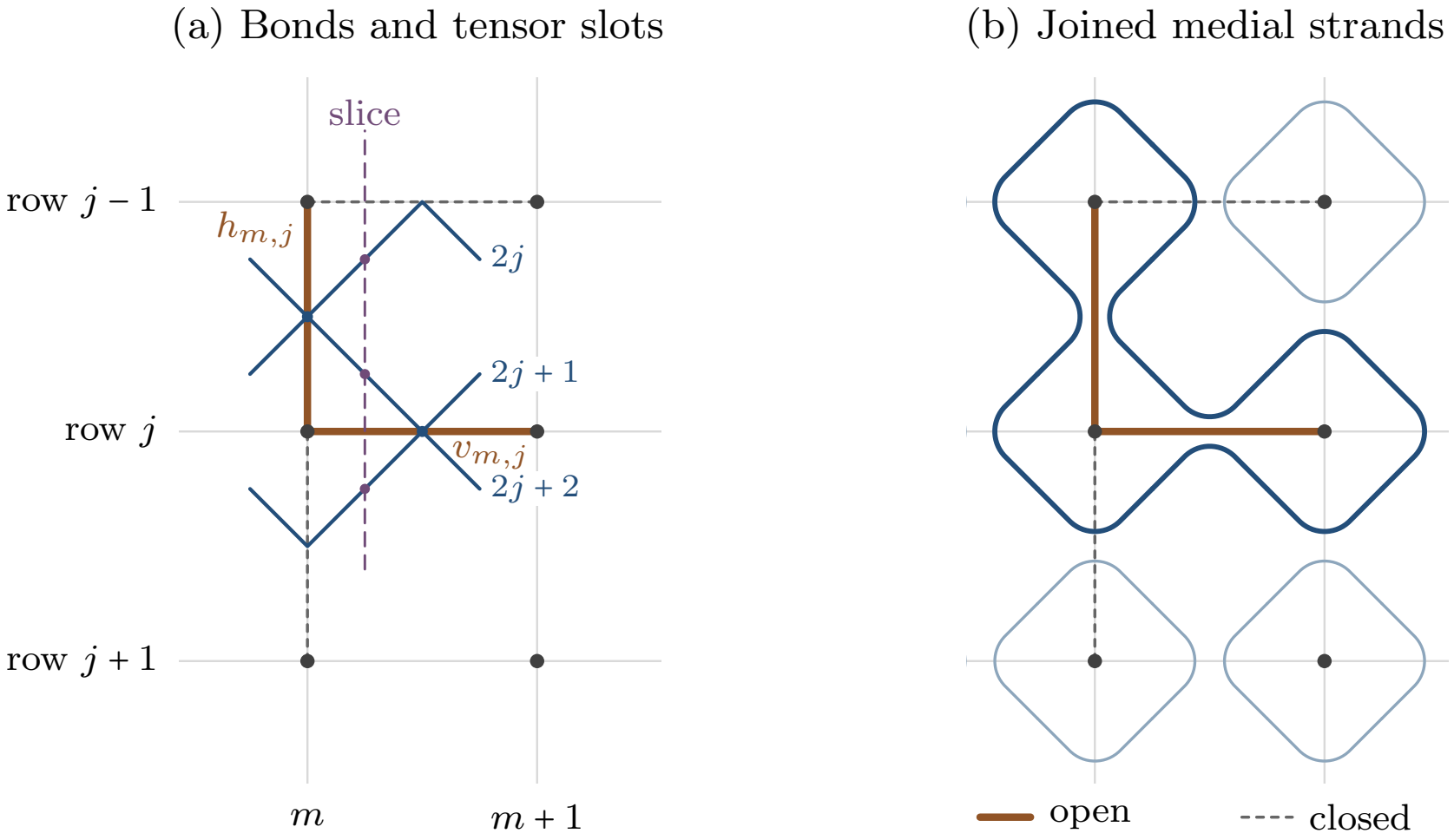
\begin{figure}[!htb]
\centering
\begin{tikzpicture}[x=1.75cm,y=1.75cm,font=\small,line cap=round,line join=round]
 \definecolor{bondink}{RGB}{145,84,38}
 \definecolor{medink}{RGB}{35,78,122}
 \definecolor{othermed}{RGB}{141,166,188}
 \definecolor{sliceink}{RGB}{112,75,120}
 \tikzset{bond/.style={draw=bondink,line width=1.6pt},
  closedbond/.style={draw=black!60,line width=.65pt,dash pattern=on 1.5pt off 1.7pt},
  indexedge/.style={draw=medink,line width=.8pt},
  clusteredge/.style={draw=medink,line width=1.1pt},
  otheredge/.style={draw=othermed,line width=.63pt},
  slotlabel/.style={text=medink,fill=white,inner sep=.7pt,anchor=west,font=\scriptsize}}
\def\partialstrand#1#2#3#4{\begin{scope}[shift={(#1,#2)},rotate=#3]
        \draw[#4] (-.25,.25)--(-.11,.11)
           arc[start angle=225,end angle=315,radius=.155563492] --(.25,.25);
       \end{scope}}
\foreach \panel/\offset in {0/0,1/6.0}{
  \begin{scope}[xshift=\offset cm]
   \node at (.48,1.76) {\ifnum\panel=0 (a) Bonds and tensor slots\else (b) Joined medial strands\fi};
   \begin{scope}
    \clip (-.56,-1.53) rectangle (1.54,1.54);
    \foreach \i in {0,1}{\draw[black!15,line width=.45pt] (\i,-1.55)--(\i,1.55);}
    \foreach \j in {-1,0,1}{\draw[black!15,line width=.45pt] (-.56,\j)--(1.55,\j);}
    \draw[closedbond] (0,-1)--(0,0) (0,1)--(1,1);
    \draw[bond] (0,1)--(0,0)--(1,0);
    \ifnum\panel=0
     \draw[sliceink,densely dashed,line width=.55pt] (.25,-.60)--(.25,1.31);
     \draw[indexedge] (-.25,.75)--(0,.50)--(.50,1)--(.75,.75);
     \draw[indexedge] (-.25,.25)--(0,.50)--(.50,0)--(.75,.25);
     \draw[indexedge] (-.25,-.25)--(0,-.50)--(.50,0)--(.75,-.25);
     \foreach \y/\h in {.75/{2j},.25/{2j+1},-.25/{2j+2}}{
        \fill[sliceink] (.25,\y) circle[radius=1.1pt];
        \node[slotlabel] at (.78,\y) {$\h$};}
     \foreach \x/\y in {0/.5,.5/0}{\fill[medink] (\x,\y) circle[radius=1.2pt];}
    \else
\foreach \i in {-1,0,1,2}{\foreach \j in {-2,-1,0,1,2}{
       \pgfmathtruncatemacro{\opened}{(\i==0)&&(\j==0)}
       \pgfmathtruncatemacro{\leftactive}{((\i==0)&&((\j==0)||(\j==1)))||((\i==1)&&(\j==0))}
       \pgfmathtruncatemacro{\rightactive}{((\i==-1)&&((\j==0)||(\j==1)))||((\i==0)&&(\j==0))}
       \ifnum\opened=1
         \partialstrand{\i+.5}{\j}{0}{clusteredge}\partialstrand{\i+.5}{\j}{180}{clusteredge}
       \else
         \ifnum\leftactive=1 \def\penL{clusteredge}\else \def\penL{otheredge}\fi
         \ifnum\rightactive=1 \def\penR{clusteredge}\else \def\penR{otheredge}\fi
         \partialstrand{\i+.5}{\j}{90}{\penL}\partialstrand{\i+.5}{\j}{270}{\penR}
       \fi
       \pgfmathtruncatemacro{\belowactive}{\leftactive}
       \pgfmathtruncatemacro{\aboveactive}{((\i==0)&&((\j==-1)||(\j==0)))||((\i==1)&&(\j==-1))}
       \ifnum\opened=1
         \partialstrand{\i}{\j+.5}{90}{clusteredge}\partialstrand{\i}{\j+.5}{270}{clusteredge}
       \else
         \ifnum\belowactive=1 \def\penB{clusteredge}\else \def\penB{otheredge}\fi
         \ifnum\aboveactive=1 \def\penA{clusteredge}\else \def\penA{otheredge}\fi
         \partialstrand{\i}{\j+.5}{180}{\penB}\partialstrand{\i}{\j+.5}{0}{\penA}
       \fi}}
    \fi
    \foreach \i in {0,1}{\foreach \j in {-1,0,1}{\fill[black!75] (\i,\j) circle[radius=1.55pt];}}
   \end{scope}
   \ifnum\panel=0
    \foreach \y/\name in {1/{j-1},0/{j},-1/{j+1}}{\node[anchor=east,font=\footnotesize] at (-.58,\y) {row $\name$};}
    \node[text=bondink,font=\footnotesize,anchor=east,inner sep=1pt] at (-.02,.88) {$h_{m,j}$};
    \node[text=bondink,font=\footnotesize,anchor=north,inner sep=1pt] at (.80,-.019) {$v_{m,j}$};
    \node[text=sliceink,font=\footnotesize,above,inner sep=1pt] at (.25,1.31) {slice};
    \node[font=\footnotesize] at (0,-1.68) {$m$};
    \node[font=\footnotesize] at (1,-1.68) {$m+1$};
   \else
    \draw[bond] (-.50,-1.68)--(-.28,-1.68) node[right,font=\footnotesize,text=black] {open};
    \draw[closedbond] (.64,-1.68)--(.86,-1.68) node[right,font=\footnotesize,text=black] {closed};
   \fi
  \end{scope}}
\end{tikzpicture}
\caption{The same part of the square lattice before and after joining the medial strands. In (a) the transverse bond $h_{m,j}$ joins rows $j-1$ and $j$ on ring $m$. Slots $2j$ and $2j+1$ meet at its midpoint. Slots $2j+1$ and $2j+2$ meet at the midpoint of the longitudinal bond $v_{m,j}$. The dashed slice meets all three slots. In (b) the two solid bonds are open and all other bonds in the patch are closed. The dark loop surrounds the three sites joined by the open bonds. At $h_{m,j}$ it turns on each side ($e$), and along $v_{m,j}$ it passes above and below ($I$). The dotted bonds $h_{m,j+1}$ and $v_{m,j-1}$ give $I$ and $e$, respectively.}
\label{fig:row-slot-bonds}
\end{figure}

\smallskip
\noindent\emph{From the arrow sum to the FK weight.}
Fix $\omega$. Its thickened graph $\mathcal N(\omega)$ is the union of the vertex disks and the strips along its open bonds. Choose the disks and strips small enough that only the prescribed incidences occur. The pairings above trace the boundary of this neighborhood, including the arcs at both caps. Thus the closed strands are exactly the components of $\partial\mathcal N(\omega)$. Let $\ell(\omega)$ be their number. In Figure~\ref{fig:finite-eight-slots}, the cluster of six open edges has two boundary loops and the eight isolated vertices have one apiece, giving $\ell(\omega)=10$.

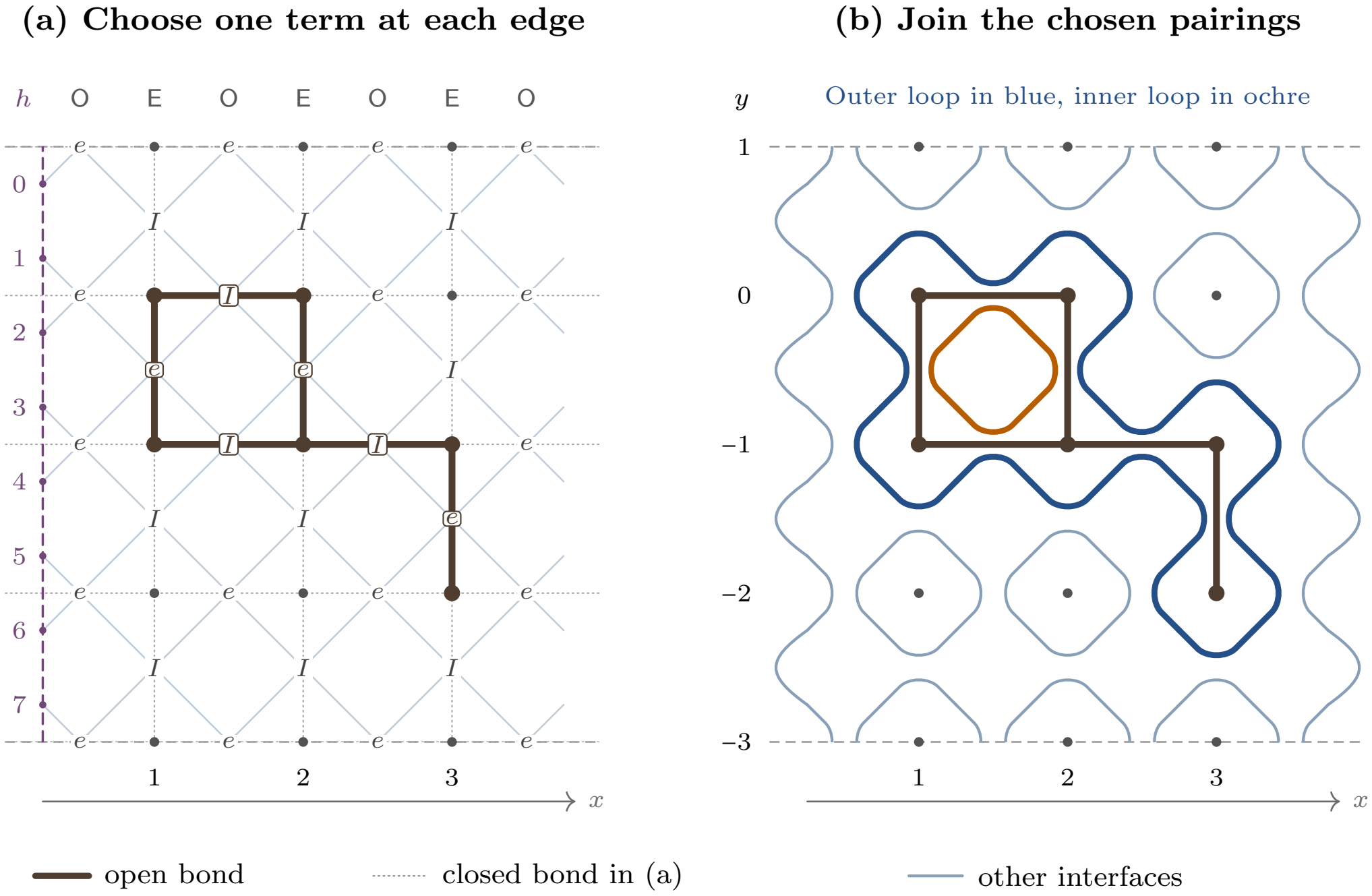
\begin{figure}[!htb]\centering

\begin{tikzpicture}[x=1.46cm,y=1.46cm,line cap=round,line join=round,
    legend/.style={font=\footnotesize,anchor=west,inner sep=0pt},
    rulelabel/.style={font=\scriptsize,fill=white,inner sep=.55pt,text=black!74}]
  \definecolor{openbond}{HTML}{4F3E2F}
  \definecolor{loopink}{HTML}{244F88}
  \definecolor{quietloop}{HTML}{879FB7}
  \definecolor{slicepurple}{HTML}{704776}
  \def\openbonds{\draw[openbond,line width=1.9pt] (1,0)--(2,0)--(2,-1)--(1,-1)--cycle (2,-1)--(3,-1)--(3,-2);}
  \def\sites{
    \foreach \x in {1,2,3} \foreach \y in {-3,...,1}
      \fill[black!68] (\x,\y) circle[radius=1.35pt];
    \foreach \x/\y in {1/0,2/0,2/-1,1/-1,3/-1,3/-2}
      \fill[openbond] (\x,\y) circle[radius=2.25pt];}
\def\strand#1#2#3#4{\begin{scope}[shift={(#1,#2)},rotate=#3]
    \draw[#4] (-.25,.25)--(-.13,.13)
      .. controls (-.067,.067) and (.067,.067) .. (.13,.13)--(.25,.25);
    \end{scope}}
  \tikzset{regular/.style={quietloop,line width=.8pt},
           selected/.style={loopink,line width=1.65pt},
           innerloop/.style={orange!72!black,line width=1.55pt}}
  \foreach \panel/\offset in {0/0,1/7.5}{
    \begin{scope}[xshift=\offset cm]
      \ifnum\panel=0
        \node[font=\small\bfseries] at (2,1.84) {(a) Choose one term at each edge};
      \else
        \node[font=\small\bfseries] at (2,1.84) {(b) Join the chosen pairings};
      \fi
      \ifnum\panel=0
        \foreach \i in {1,...,7}{
          \ifodd\i \def\layer{O}\else \def\layer{E}\fi
          \node[font=\scriptsize\sffamily,text=black!65] at ({\i/2},1.33) {\layer};}
      \else
        \node[font=\scriptsize,text=loopink] at (2,1.33) {Outer loop in blue, inner loop in ochre};
      \fi
      \foreach \y in {1,-3}
        \draw[black!44,dash pattern=on 2.5pt off 2pt,line width=.45pt] (0,\y)--(4,\y);
      \begin{scope}
        \clip (-.03,-3) rectangle (4.03,1);
        \ifnum\panel=0
          \foreach \x in {1,2,3} \draw[black!34,densely dotted] (\x,-3)--(\x,1);
          \foreach \y in {-2,-1,0,1,-3} \draw[black!34,densely dotted] (0,\y)--(4,\y);
          \foreach \i in {1,...,7}{
            \ifodd\i \def\top{1}\else \def\top{.5}\fi
            \foreach \j in {-1,...,4}{
              \begin{scope}[shift={({\i/2},{\top-\j})}]
                \draw[quietloop!53,line width=.48pt] (-.25,-.25)--(.25,.25)
                                                        (-.25,.25)--(.25,-.25);
              \end{scope}}}
          \draw[slicepurple,densely dashed,line width=.65pt] (.25,-3)--(.25,1);
        \fi
        \openbonds
        \ifnum\panel=1
\strand{0.5}{-3}{90}{regular}
          \strand{0.5}{1}{90}{regular}
          \strand{0.5}{-3}{270}{regular}
          \strand{0.5}{1}{270}{regular}
          \strand{0.5}{0}{90}{regular}
          \strand{0.5}{0}{270}{selected}
          \strand{0.5}{-1}{90}{regular}
          \strand{0.5}{-1}{270}{selected}
          \strand{0.5}{-2}{90}{regular}
          \strand{0.5}{-2}{270}{regular}
          \strand{1}{0.5}{0}{regular}
          \strand{1}{0.5}{180}{selected}
          \strand{1}{-0.5}{90}{selected}
          \strand{1}{-0.5}{270}{innerloop}
          \strand{1}{-1.5}{0}{selected}
          \strand{1}{-1.5}{180}{regular}
          \strand{1}{-2.5}{0}{regular}
          \strand{1}{-2.5}{180}{regular}
          \strand{1.5}{-3}{90}{regular}
          \strand{1.5}{1}{90}{regular}
          \strand{1.5}{-3}{270}{regular}
          \strand{1.5}{1}{270}{regular}
          \strand{1.5}{0}{0}{selected}
          \strand{1.5}{0}{180}{innerloop}
          \strand{1.5}{-1}{0}{innerloop}
          \strand{1.5}{-1}{180}{selected}
          \strand{1.5}{-2}{90}{regular}
          \strand{1.5}{-2}{270}{regular}
          \strand{2}{0.5}{0}{regular}
          \strand{2}{0.5}{180}{selected}
          \strand{2}{-0.5}{90}{innerloop}
          \strand{2}{-0.5}{270}{selected}
          \strand{2}{-1.5}{0}{selected}
          \strand{2}{-1.5}{180}{regular}
          \strand{2}{-2.5}{0}{regular}
          \strand{2}{-2.5}{180}{regular}
          \strand{2.5}{-3}{90}{regular}
          \strand{2.5}{1}{90}{regular}
          \strand{2.5}{-3}{270}{regular}
          \strand{2.5}{1}{270}{regular}
          \strand{2.5}{0}{90}{selected}
          \strand{2.5}{0}{270}{regular}
          \strand{2.5}{-1}{0}{selected}
          \strand{2.5}{-1}{180}{selected}
          \strand{2.5}{-2}{90}{regular}
          \strand{2.5}{-2}{270}{selected}
          \strand{3}{0.5}{0}{regular}
          \strand{3}{0.5}{180}{regular}
          \strand{3}{-0.5}{0}{regular}
          \strand{3}{-0.5}{180}{selected}
          \strand{3}{-1.5}{90}{selected}
          \strand{3}{-1.5}{270}{selected}
          \strand{3}{-2.5}{0}{selected}
          \strand{3}{-2.5}{180}{regular}
          \strand{3.5}{-3}{90}{regular}
          \strand{3.5}{1}{90}{regular}
          \strand{3.5}{-3}{270}{regular}
          \strand{3.5}{1}{270}{regular}
          \strand{3.5}{0}{90}{regular}
          \strand{3.5}{0}{270}{regular}
          \strand{3.5}{-1}{90}{selected}
          \strand{3.5}{-1}{270}{regular}
          \strand{3.5}{-2}{90}{selected}
          \strand{3.5}{-2}{270}{regular}
          \foreach \y in {.5,-.5,-1.5,-2.5}{
            \draw[regular] (.25,{\y+.25}) .. controls (-.03,{\y+.05}) and (-.03,{\y-.05}) .. (.25,{\y-.25});
            \draw[regular] (3.75,{\y+.25}) .. controls (4.03,{\y+.05}) and (4.03,{\y-.05}) .. (3.75,{\y-.25});}
        \fi
      \end{scope}
      \sites
      \ifnum\panel=0
        \foreach \i in {1,...,7}{
          \ifodd\i \def\top{1}\def\last{4}\else \def\top{.5}\def\last{3}\fi
          \foreach \j in {0,...,\last}{
            \pgfmathtruncatemacro{\markopen}{(\i==3 && (\j==1 || \j==2))||((\i==2 || \i==4) && \j==1)||(\i==5 && \j==2)||(\i==6 && \j==2)}
            \ifodd\i \def\symbolchoice{e}\else \def\symbolchoice{I}\fi
            \ifnum\markopen=1
              \ifodd\i \def\symbolchoice{I}\else \def\symbolchoice{e}\fi
              \node[rulelabel,draw=openbond,rounded corners=1pt,text=openbond] at ({\i/2},{\top-\j}) {$\symbolchoice$};
            \else
              \node[rulelabel] at ({\i/2},{\top-\j}) {$\symbolchoice$};
            \fi}}
        \foreach \h in {0,...,7}{
          \pgfmathsetmacro{\yy}{.75-.5*\h}
          \fill[slicepurple] (.25,\yy) circle[radius=1pt];
          \node[font=\scriptsize,text=slicepurple,anchor=east,inner sep=1pt] at (.17,\yy) {\h};}
        \node[font=\scriptsize,text=slicepurple] at (.12,1.33) {$h$};
      \fi
      \ifnum\panel=1
        \node[font=\scriptsize] at (-.19,1.30) {$y$};
        \foreach \yy in {-3,...,1}
          \node[font=\scriptsize,anchor=east,inner sep=0pt] at (-.12,\yy) {$\yy$};
      \fi
      \foreach \t in {1,2,3}{\node[font=\scriptsize] at (\t,-3.24) {$\t$};}
      \draw[->,black!58,line width=.5pt] (.25,-3.4)--(3.83,-3.4) node[right,font=\scriptsize] {$x$};
    \end{scope}}
  \begin{scope}[shift={(.2,-3.9)}]
    \draw[openbond,line width=1.75pt] (0,0)--(.36,0);
    \node[legend] at (.46,0) {open bond};
    \draw[black!45,densely dotted] (2.27,0)--(2.63,0);
    \node[legend] at (2.73,0) {closed bond in (a)};
    \draw[regular] (5.87,0)--(6.23,0);
    \node[legend] at (6.33,0) {other interfaces};
  \end{scope}
\end{tikzpicture}
\caption{One term for $N=M=4$, with transfer from left to right. The coordinate $y$ represents the row $j=-y\pmod 4$, so the top and bottom rows coincide. In (a) each midpoint carries its selection $I$ or $e$; O and E identify odd and even columns. The six boxed choices are the four open edges of a square and the two open edges of its branch. The slice at $x=1/4$ displays the eight slot numbers. In (b) the selected strands have been joined, including the arcs at the two caps. The outer boundary of the six-site cluster surrounds both sides of the branch; its inner boundary surrounds a single face.}
\label{fig:finite-eight-slots}
\end{figure}

The choice of $\omega$ fixes the pairings but leaves the arrows to be summed. Write $\mathbf q_{uv}:=\langle e_{uv},\mathbf q\rangle$ and $Q(\xi):=\prod_{j=0}^{N-1}\mathbf q_{\xi_{2j}\xi_{2j+1}}$. Thus $Q$ is the coefficient of the unnormalized cap vector $\mathbf q^{\otimes N}$. The two unit cap vectors contribute an additional factor $2^{-N}$. With $\xi_0$ the input word and $\xi_t$ the word just after $D_t=D_t(\omega)$, the sum is
\begin{equation*}
 \langle\mathbf q^{\otimes N},\mathcal T(\omega)\mathbf q^{\otimes N}\rangle
 =\sum_{\xi_0,\ldots,\xi_K}
   \overline{Q(\xi_K)}\,\biggl(\prod_{t=1}^K (D_t)_{\xi_t,\xi_{t-1}}\biggr)Q(\xi_0).
\end{equation*}

Here $\xi_t$ supplies the same bits to the output of $D_t$ and the input of $D_{t+1}$. The two factors $Q$ join the pairs of legs at the caps. A through strand transmits its bit unchanged, while each turn requires opposite bits on its two legs.

To count the compatible assignments, choose a basis in which the two allowed bit patterns at a turn have the same coefficient. Set $r:=e_{01}+e_{10}$. Since $\sigma_z e_u=(-1)^u e_u$,
\begin{equation*}
 (\sigma_z\otimes I_2)\mathbf q=e_{01}+e_{10}=r,
 \qquad
 (I_2\otimes\sigma_z)\mathbf q=-e_{01}-e_{10}=-r.
\end{equation*}

Every active pair contains one even slot. Applying $\sigma_z$ on all the even slots at once therefore uses the same basis at every midpoint and at both caps. On the full slice this change of basis is
\begin{equation*}
 G_N:=(\sigma_z\otimes I_2)^{\otimes N},
 \qquad G_N e_\xi=(-1)^{\sum_{j=0}^{N-1}\xi_{2j}}e_\xi .
\end{equation*}

The even slot comes first on $(2j,2j+1)$ and second on $(2j+1,2j+2)$, including the cyclic pair $(2N-1,0)$. Hence $G_N$ conjugates $e=\mathbf q\mathbf q^*$ to $rr^*$ on either pair, since the overall sign $-1$ on the odd pairs cancels in the outer product. Every cap arc occupies an even pair, so $G_N\mathbf q^{\otimes N}=r^{\otimes N}$. Insert $G_N^*G_N=I$ between successive factors to obtain
\begin{equation*}
 \langle\mathbf q^{\otimes N},\mathcal T(\omega)\mathbf q^{\otimes N}\rangle
 =\langle r^{\otimes N},(G_ND_KG_N^*)\cdots(G_ND_1G_N^*)r^{\otimes N}\rangle.
\end{equation*}

Every compatible assignment on the right now contributes one. To count them, exchange the bits $0$ and $1$ on every even slot. This preserves equality along a through strand. It changes opposite bits into equal bits across a turn or cap arc, since exactly one leg is even. The new bit is therefore constant along each closed loop. Conversely, choosing either bit on each loop and undoing the exchanges recovers one compatible assignment. There are $2^{\ell(\omega)}$ choices, so restoring the normalization of both caps gives
\begin{equation}
 \left\langle \mathbf s^{\otimes N},\mathcal T(\omega)\mathbf s^{\otimes N}\right\rangle
 =2^{-N}2^{\ell(\omega)}.
 \label{eq:omega-matrix-weight}
\end{equation}

For Figure~\ref{fig:finite-eight-slots} this is $2^{10-4}=64$.

To count the loops, thicken each open cluster $\C$ as in Figure~\ref{fig:finite-eight-slots}(b). The thickening retracts onto $\C$, so its Euler characteristic is $|V(\C)|-|E(\C)|$. It lies in the sphere, and capping each of its $j_{\C}$ boundary curves with a disk gives a sphere. Hence $|V(\C)|-|E(\C)|+j_{\C}=2$. Each medial loop is a boundary curve of exactly one thickened primal cluster, so $\ell(\omega)=\sum_{\C}j_{\C}$. Summation over the clusters gives
\begin{align}
 \ell(\omega)
 &=2k(\omega)+|\omega|-|V(G_{N,M})|\notag\\
 &=2k(\omega)+|\omega|-((M-1)N+2).
 \label{eq:Euler-loop-count}
\end{align}

Inserting \eqref{eq:omega-matrix-weight} into \eqref{eq:cap-omega-expansion} and then using \eqref{eq:Euler-loop-count} yields
\begin{equation*}
 \left\langle\mathbf s^{\otimes N},H_{I_2}^M\mathbf s^{\otimes N}\right\rangle
 =3^N2^{-N}\sum_{\omega\subset E_{N,M}}2^{\ell(\omega)}
 =3^N2^{-MN-2}\sum_{\omega\subset E_{N,M}}2^{|\omega|}4^{k(\omega)}.
\end{equation*}
This proves \eqref{eq:capmatching}.

\smallskip
\noindent\emph{The cut between the caps.}
Orient $\gamma$ from $a_-$ to $a_+$ along row $j=N-1$, displaced slightly towards slot $0$ as in Figure~\ref{fig:cap-cut-seam}(a). The slot-$0$ index line, followed in increasing $x$, crosses to the left bank before each cyclic odd midpoint and returns to the right bank after it. The insertion rule \eqref{eq:crossing-transport-insertion} therefore replaces its local factor by
\begin{equation*}
 (J^{(0)})^{-1}(I+e_{2N-1,0})J^{(0)}
 =I+J^{(0)}e_{2N-1,0}(J^{(0)})^*=I+E_{N-1}^{\mathrm o}(J).
\end{equation*}

Here $J=\img\sigma_x$ and $J^{-1}=-J=J^*$. These are all the cut crossings. The transfer matrix for the entire cylinder with this cut is consequently $H_J^M$.

\begin{figure}[!htb]
\centering
\begin{tikzpicture}[line cap=round,line join=round,font=\small]
 \definecolor{smcut}{RGB}{0,112,91}
 \definecolor{smzero}{RGB}{32,82,128}
 \definecolor{smlast}{RGB}{104,80,126}
 \tikzset{smcirc/.style={draw=smcut,fill=white,line width=.8pt},
   smarrow/.style={-{Stealth[length=3.8pt]},line width=1.05pt}}
 \begin{scope}[x=2.06cm,y=1.68cm]
  \node at (1.5,1.04) {(a) Cut from cap to cap, $M=3$};
  \foreach \u in {0,3}{\draw[black!50,dashed] (\u,-.86)--(\u,.67);}
  \foreach \u in {1,2}{\draw[black!15] (\u,-.55)--(\u,.55);}
  \draw[black!45] (0,0)--(3,0);
  \foreach \u in {0,...,2}{
   \draw[smlast,line width=1.1pt] (\u,.5)--(\u+.5,0)--(\u+1,.5);
   \draw[smzero,line width=1.1pt] (\u,-.5)--(\u+.5,0)--(\u+1,-.5);
   \fill[black] (\u+.5,0) circle[radius=1.2pt];}
  \draw[smcut,line width=1.05pt] (0,-.19)--(3,-.19);
  \draw[smcut,smarrow] (1.88,-.19)--(2.09,-.19);
  \foreach \u in {0,...,2}{
   \draw[smcirc] (\u+.31,-.19) circle[radius=1.6pt];
   \draw[smcirc] (\u+.69,-.19) circle[radius=1.6pt];}
  \foreach \u/\cap in {0/-,3/+}{
   \fill[smcut] (\u,-.19) circle[radius=2pt];
   \node[below,fill=white,inner sep=1pt] at (\u,-.64) {$a_{\cap}$};}
  \node[smlast,above] at (1,.52) {$h=2N-1$};
  \node[smzero,below] at (1,-.52) {$h=0$};
  \node[smcut,above,inner sep=1.1pt] at (2.09,-.18) {$\gamma$};
  \node[below,font=\scriptsize] at (.28,-.235) {$J$};
  \node[below,font=\scriptsize] at (.76,-.235) {$J^{-1}$};
  \draw[black!70,smarrow] (1.25,-.91)--(1.76,-.91) node[right] {$x$};
 \end{scope}
 \begin{scope}[shift={(9.23cm,0)},x=1.44cm,y=1.44cm]
  \node at (0,1.22) {(b) Turn pairing at one odd vertex};
  \draw[smcut,line width=.95pt] (-1.17,-.36)--(1.18,-.36);
  \draw[smcut,smarrow] (.69,-.36)--(.95,-.36);
  \foreach \sgn in {-1,1}{
   \begin{scope}[xscale=\sgn]
    \draw[smzero,line width=1.15pt] (1,.89)--(.20,.09)
       .. controls (.136,.026) and (.136,-.026) .. (.20,-.09)--(1,-.89);
   \end{scope}}
  \draw[orange!80!black,-{Stealth[length=4.8pt,width=3.8pt]},line width=1pt] (-.82,.71)--(-.62,.51);
  \draw[orange!80!black,-{Stealth[length=4.8pt,width=3.8pt]},line width=1pt] (-.56,-.45)--(-.78,-.67);
  \draw[orange!80!black,-{Stealth[length=4.8pt,width=3.8pt]},line width=1pt] (.80,-.69)--(.61,-.50);
  \draw[orange!80!black,-{Stealth[length=4.8pt,width=3.8pt]},line width=1pt] (.60,.49)--(.79,.68);
  \foreach \u in {-.47,.47}{\draw[smcirc] (\u,-.36) circle[radius=1.9pt];}
  \node[smcut,right,inner sep=.5pt] at (1.20,-.36) {$\gamma$};
  \node[above,inner sep=1pt] at (-.51,-.32) {$J$};
  \node[above,inner sep=1pt] at (.55,-.32) {$J^{-1}$};
  \node[font=\scriptsize] at (0,-1.11) {Orange arrows follow the strands.};
 \end{scope}
\end{tikzpicture}
\caption{(a) A neighborhood of row $j=N-1$, unwrapped across the periodic seam. Each dashed end is contracted to its indicated cap. The cut runs just below the row and crosses only slot $0$. At each odd vertex the two circles indicate where the cut crosses slot $0$. In increasing $x$ the corresponding insertions are $J$ and $J^{-1}$. In the through pairing both crossings lie on one local strand and their product is $J^{-1}J=I_2$. (b) In the turn pairing each local strand meets the cut once. Both orange arrows pass through their respective crossings in decreasing $x$. The matrix along the left arrow is therefore $J^{-1}$ and the matrix along the right arrow is $J$.}
\label{fig:cap-cut-seam}
\end{figure}
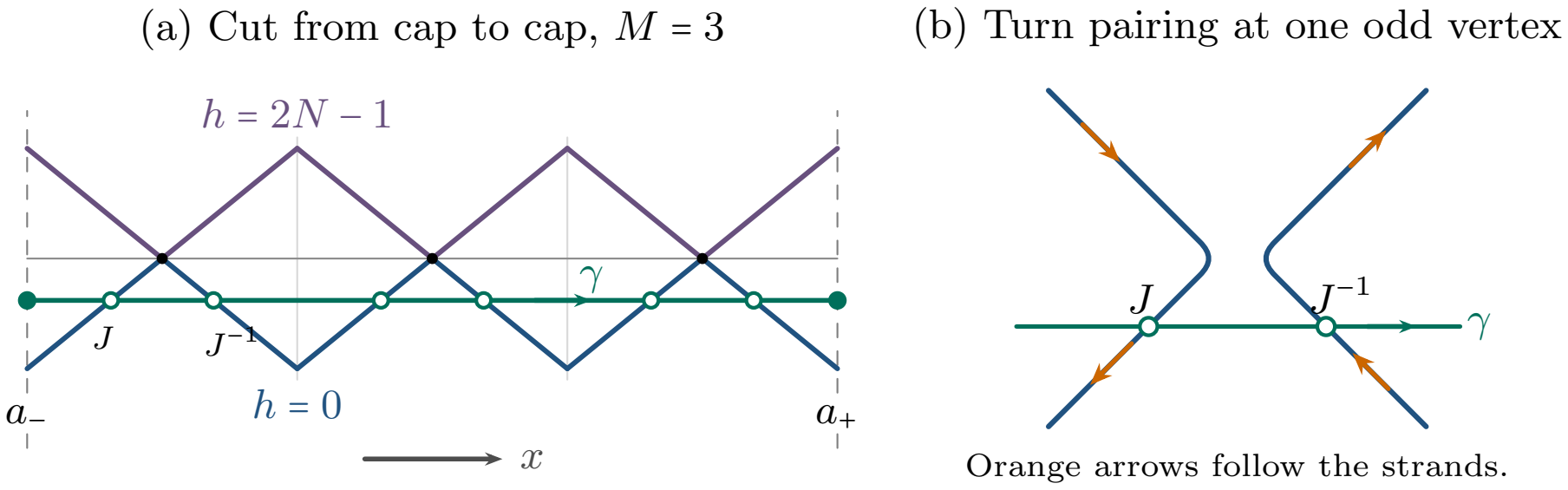

To check that the change of basis gives the same crossing signs as \eqref{eq:loop-transport-product}, use the following orientation. Orient a strand in increasing $x$ on odd slots and decreasing $x$ on even slots. This direction extends through every turn, which reverses the horizontal direction and changes the slot parity. On an even slot the change of basis followed by the bit exchange acts by $\sigma_x\sigma_z$, and $(\sigma_x\sigma_z)J(\sigma_x\sigma_z)^{-1}=J^{-1}$. Traversing that slot backwards transposes the resulting matrix, which is symmetric. On an odd slot both the basis and the reading direction are unchanged. Thus each crossing contributes $J$ or $J^{-1}$ according to the direction in which the oriented loop crosses the cut, as in \eqref{eq:loop-transport-product}.

By \eqref{eq:one-pair-signed-intersection} with $a=a_-$ and $b=a_+$, the cut retains the weight in \eqref{eq:omega-matrix-weight} precisely when the caps are connected and gives zero otherwise. Dividing by \eqref{eq:capmatching} proves \eqref{eq:two-cap-connection}.
\end{proof}

\subsection{Reading the height increments on a strip}
\label{sec:observable-matrix-elements}
\label{sec:height-observable-identification}

In \eqref{eq:normalized-pair-height-increment} the connection is accompanied by a product of increments. To read them in a strip of $i'-i$ steps we keep the two boundary words fixed and sum only over the words inside. Start from the product \eqref{eq:complete-transfer-power-factors} with $\tau=I_2$, keeping the two outer half-layers. Insert $J_{\zeta}$ as in \eqref{eq:crossing-transport-insertion} wherever a cut crosses a medial edge of the strip. Between consecutive columns read the crossings in increasing $x$ along each edge. Operations on distinct slots commute. Call the resulting factors $B_1,\ldots,B_{n}$ in order of application.

Let $\xi_s$ be the word after $B_s$ and let $\xi_0$ be the input. For an observable $F$ of the arrows, weight each term of the matrix product by its value on this sequence. The resulting operator has matrix elements~\cite[Section~11, equations~(187)--(189)]{DCKLM}
\begin{equation}
 \left\langle e_\beta,o_{ii'}^{\Gamma,F}e_\alpha\right\rangle
 =\sum_{\xi_1,\ldots,\xi_{n-1}\in\{0,1\}^{2N}}
 F(\xi_0,\ldots,\xi_{n})
 \prod_{s=1}^{n}(B_s)_{\xi_s,\xi_{s-1}},
 \qquad \xi_0=\alpha,\quad\xi_{n}=\beta .
 \label{eq:observable-operator-definition}
\end{equation}
For example, $F=(-1)^{(\xi_s)_h}$ inserts $\sigma_z^{(h)}$ immediately after $B_s$. With $F=1$ and no cuts we recover $o_{ii'}^{\varnothing,1}=H_{I_2}^{i'-i}$. Suppose $F_1,F_2$ read only physical legs and hence are independent of the intermediate word between the two half-layers at the join. Summing over this word gives
\begin{equation*}
 o_{ii''}^{\Gamma_1\cup\Gamma_2,F_1F_2}
 =o_{i'i''}^{\Gamma_2,F_2}\,o_{ii'}^{\Gamma_1,F_1}.
\end{equation*}
Cut portions meeting at the common boundary are joined with matching orientations. The two adjacent half-layers recombine into the full even layer at the common boundary by \eqref{eq:complete-transfer-power-factors}.

\paragraph{From an increment to the arrows.}
For a single cut, the signed disks in \eqref{eq:signed-loop-coefficient} give
\begin{equation}
 H_\delta(\widetilde y)-H_\delta(\widetilde x)
 =\sum_{\ell\in\mathcal L_\delta}\boldsymbol{\epsilon}_\ell c_{\widetilde x,\widetilde y}(\ell),
 \qquad
 c_{\widetilde x,\widetilde y}(\ell):=d_\ell(\widetilde y)-d_\ell(\widetilde x).
 \label{eq:height-increment-loop-coefficient-definition}
\end{equation}
To express this difference through individual edges, take an oriented path
\begin{equation}
 \eta:[0,1]\longrightarrow\mathbb C\setminus\{a,b\},
 \qquad \eta(0)=x,\qquad \eta(1)=y,
 \label{eq:auxiliary-height-path}
\end{equation}
whose lift starts at $\widetilde x$ and ends at $\widetilde y$. Every time the lift crosses a boundary of $D_\ell^+$ or $D_\ell^-$, record the jump of $d_\ell$. Their sum telescopes to \eqref{eq:height-increment-loop-coefficient-definition}. In particular the increment depends only on its lifted endpoints. For $k$ increments choose such paths $\eta_1,\ldots,\eta_k$ in general position. They avoid medial vertices and cross medial edges transversely, away from crossings of the cuts with those edges.

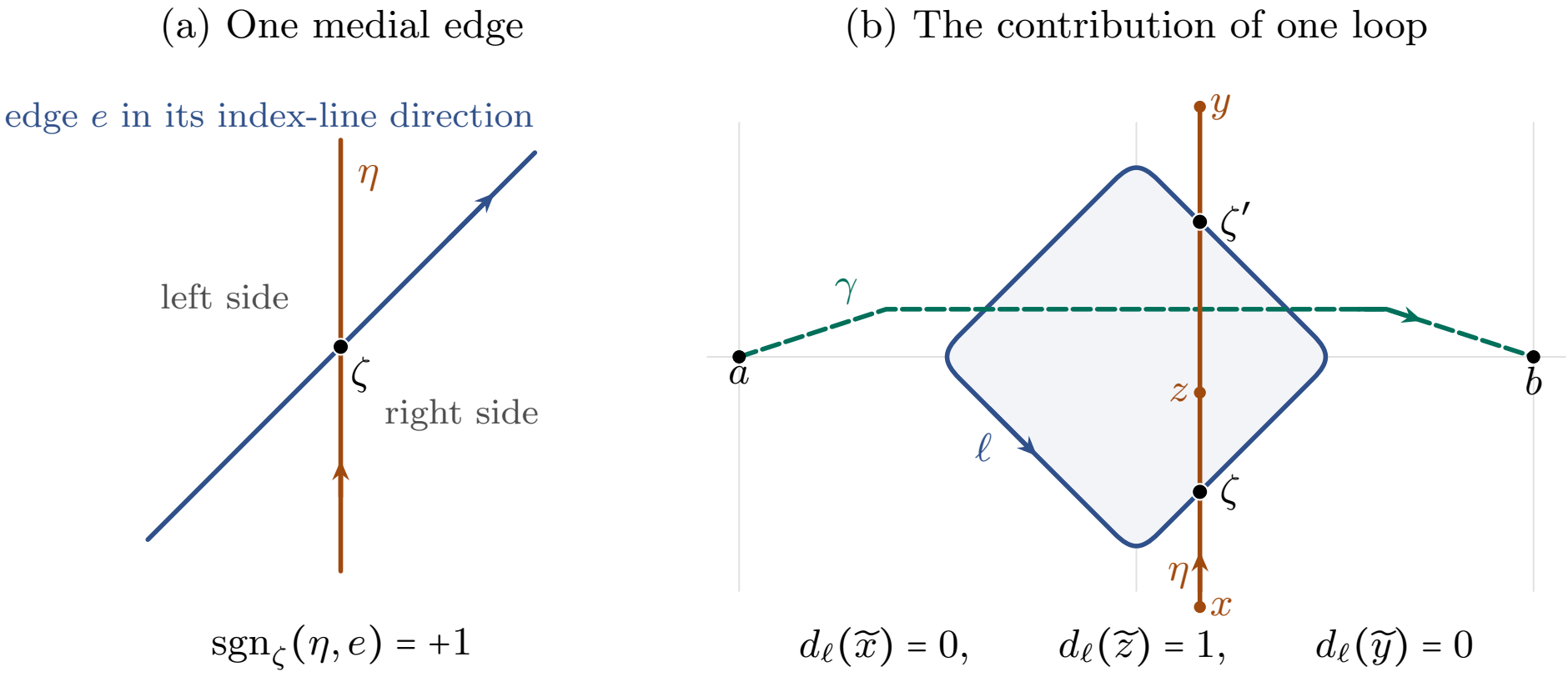
\begin{figure}[!htb]
\centering
\begin{tikzpicture}[line cap=round,line join=round,font=\small,
  heightedge/.style={draw=heightBlue,line width=1.05pt},
  heightpath/.style={draw=heightOchre,line width=1.05pt},
  heightcut/.style={draw=heightGreen,line width=1.05pt,dash pattern=on 4pt off 1.5pt},
  heightarrow/.style={-{Stealth[length=4.5pt,width=3.8pt]}},
  heightpoint/.style={circle,fill=black,draw=white,line width=.4pt,inner sep=0pt,minimum size=3.6pt}]
 \definecolor{heightBlue}{RGB}{47,80,138}
 \definecolor{heightOchre}{RGB}{160,74,15}
 \definecolor{heightGreen}{RGB}{0,112,91}
 \begin{scope}[x=1cm,y=1cm]
  \node at (1.85,2.61) {(a) One medial edge};
  \draw[heightedge] (.31,-1.45)--(3.38,1.62);
  \draw[heightedge,heightarrow] (2.70,.94)--(3.06,1.30);
  \node[text=heightBlue,anchor=south east,font=\footnotesize] at (3.50,1.65) {edge $e$ in its index-line direction};
  \draw[heightpath] (1.84,-1.70)--(1.84,1.72);
  \draw[heightpath,heightarrow] (1.84,-1.11)--(1.84,-.82);
  \node[text=heightOchre,anchor=west] at (1.85,1.42) {$\eta$};
  \node[heightpoint] at (1.84,.08) {};
  \node[anchor=north west,inner sep=2pt] at (1.84,.08) {$\zeta$};
  \node[text=black!70,font=\footnotesize] at (.92,.48) {left side};
  \node[text=black!70,font=\footnotesize] at (2.80,-.46) {right side};
  \node at (1.85,-2.30) {$\operatorname{sgn}_{\zeta}(\eta,e)=+1$};
 \end{scope}
 \begin{scope}[shift={(8.15,0)},x=3.15cm,y=3.15cm]
  \node at (0,.83) {(b) The contribution of one loop};
\foreach \xx in {-1,0,1}{\draw[black!12,line width=.36pt] (\xx,-.59)--(\xx,.59);}
  \draw[black!12,line width=.36pt] (-1.08,0)--(1.08,0);
  \def\heightloop{(.055,-.445)--(.445,-.055)
    .. controls (.487,-.013) and (.487,.013) .. (.445,.055)
    --(.055,.445) .. controls (.013,.487) and (-.013,.487) .. (-.055,.445)
    --(-.445,.055) .. controls (-.487,.013) and (-.487,-.013) .. (-.445,-.055)
    --(-.055,-.445) .. controls (-.013,-.487) and (.013,-.487) .. (.055,-.445)--cycle}
  \path[fill=heightBlue!6] \heightloop;
  \draw[heightedge] \heightloop;
  \draw[heightedge,heightarrow] (-.37,-.13)--(-.25,-.25);
  \node[text=heightBlue,anchor=north east,inner sep=1pt] at (-.35,-.18) {$\ell$};
  \draw[heightcut] (-1,0)--(-.63,.12)--(.63,.12)--(1,0);
  \draw[draw=heightGreen,line width=1.05pt,heightarrow] (.56,.12)--(.63,.12)--(.72,.091);
  \node[text=heightGreen,anchor=south,inner sep=1pt] at (-.73,.12) {$\gamma$};
  \foreach \xx/\nm in {-1/a,1/b}{
   \fill (\xx,0) circle[radius=1.5pt];
   \node[below,inner sep=2pt] at (\xx,0) {$\nm$};}
  \draw[heightpath] (.16,-.63)--(.16,.63);
  \draw[heightpath,heightarrow] (.16,-.59)--(.16,-.49);
  \node[text=heightOchre,anchor=east,inner sep=2.1pt] at (.16,-.55) {$\eta$};
  \foreach \yy/\nm in {-.63/x,.63/y}{
   \fill[heightOchre] (.16,\yy) circle[radius=1.35pt];
   \node[text=heightOchre,anchor=west,inner sep=2.1pt] at (.16,\yy) {$\nm$};}
  \fill[heightOchre] (.16,-.09) circle[radius=1.35pt];
  \node[text=heightOchre,anchor=east,inner sep=2.1pt] at (.16,-.09) {$z$};
  \foreach \yy/\nm in {-.34/{\zeta},.34/{\zeta'}}{
   \node[heightpoint] at (.16,\yy) {};
   \node[anchor=west,inner sep=2.5pt] at (.18,\yy) {$\nm$};}
  \node at (0,-.73) {$d_\ell(\widetilde x)=0,\qquad d_\ell(\widetilde z)=1,\qquad d_\ell(\widetilde y)=0$};
 \end{scope}
\end{tikzpicture}
\caption[Crossings of a directed medial edge and a lifted loop]{Panel (a) shows a positive crossing of a directed medial edge. On the reference copy, bit $0$ contributes $+1$ and bit $1$ contributes $-1$. In (b), the lifted path enters $D_\ell^+$ at $\zeta$ on the reference copy. The loop contributes $+\boldsymbol{\epsilon}_\ell$ from $\widetilde x$ to $\widetilde z$. At the exit $\zeta'$, the path has crossed the cut once, and so has the counterclockwise arc of $\ell$ from $\zeta$ to $\zeta'$. These two sign changes cancel in $\theta\chi_\ell$. The lift leaves the same disk $D_\ell^+$, so the loop contributes zero in total from $\widetilde x$ to $\widetilde y$.}
\label{fig:height-path-readings}
\end{figure}

At a crossing $\zeta$ of $\eta_i$ with an edge $e$, orient $e$ in the direction of matrix application. Let $\operatorname{sgn}_{\zeta}(\eta_i,e):=+1$ if the path crosses from the right of $e$ to its left and $-1$ in the reverse direction, as in Figure~\ref{fig:height-path-readings}(a). Orienting the arrow on $e$ in the opposite direction reverses its height contribution. For a sequence of slice words $\xi=(\xi_0,\ldots,\xi_{n})$ in \eqref{eq:observable-operator-definition}, let $u_\xi(\zeta)$ be the arrow bit at $\zeta$. If $\zeta$ lies on slot $j(\zeta)$ between $B_s$ and $B_{s+1}$, this bit is $(\xi_s)_{j(\zeta)}$. The signed reading in the reference copy is therefore $\operatorname{sgn}_{\zeta}(\eta_i,e)(-1)^{u_\xi(\zeta)}$.

The lift of $\eta_i$ determines on which sheet to read the arrow at $\zeta$. Let $\theta_i(\zeta)$ be $+1$ on the reference copy of the slit plane and $-1$ on the other copy. Following $\eta_i$ from its prescribed initial lift, this sign changes each time the path crosses the slit. For ordinary increments set $\theta_i\equiv1$. For several cuts prescribe the initial sheet sign and reverse it at every crossing with a cut. In the estimates of Section~\ref{sec:height-increment-bounds} the observation paths avoid the cuts, so each sign is constant along its path. For a polynomial $P$ in $k$ variables put
\begin{equation*}
 \Delta_i(\xi)=\sum_e\sum_{\zeta\in\eta_i\cap e}
   \theta_i(\zeta)\operatorname{sgn}_{\zeta}(\eta_i,e)(-1)^{u_\xi(\zeta)},
 \qquad
 F(\xi)=P\bigl(\Delta_1(\xi),\ldots,\Delta_k(\xi)\bigr).
\end{equation*}
Here the sum is over the medial edges crossed by $\eta_i$, counting each crossing. Since $\sigma_z e_u=(-1)^u e_u$, a single summand inserts $\theta_i(\zeta)\operatorname{sgn}_{\zeta}(\eta_i,e)\sigma_z^{(j(\zeta))}$ into the transfer product. For instance, $F=\Delta_1\Delta_2$ sums over a choice of one crossing on each path, with a diagonal insertion at each of the two chosen crossings.

\paragraph{The contribution of one loop.}
The matrix in \eqref{eq:observable-operator-definition} sums over all slice words. Expand the local factors into pairings and fix one configuration $\omega$ in $E_\Gamma$, so that each resulting loop crosses the cuts an even number of times. The pairings determine which readings lie on the same loop. On each such loop the initial arrow bit may still take either value. Give $\ell$ an orientation and choose a starting point $\zeta_0$ away from the cuts. On an edge traversed against the index-line direction, expressing the arrow relative to the loop interchanges $0$ and $1$. The crossing sign of $\eta_i$ also reverses, so the product read at that crossing is unchanged. A cut crossing makes one further sign change because $J\sigma_zJ^{-1}=-\sigma_z$ by \eqref{eq:local-transport-height-identities}. Starting with a fixed sign $\chi_\ell(\zeta_0)$, the sign carried to $\zeta$ along the oriented subarc $\ell[\zeta_0,\zeta]$ and the coefficient of this loop in the $i$th increment are consequently
\begin{equation}
 \chi_\ell(\zeta)=\chi_\ell(\zeta_0)(-1)^{\#(\ell[\zeta_0,\zeta]\cap\Gamma)},
 \qquad
 c_i(\ell)=\sum_{\zeta\in\eta_i\cap\ell}
 \theta_i(\zeta)\operatorname{sgn}_{\zeta}(\eta_i,\ell)\chi_\ell(\zeta).
 \label{eq:general-local-crossing-coefficient}
\end{equation}
Here $\operatorname{sgn}_{\zeta}(\eta_i,\ell)$ uses the orientation of $\ell$, and the exponent counts crossings of all cuts on the subarc. On $E_\Gamma$ the transported sign returns to its starting value after one circuit.

For a single cut on $a\leftrightarrow b$, orient $\ell$ with $D_\ell$ on its left. Choose $\chi_\ell(\zeta_0):=+1$ if the reference copy at $\zeta_0$ borders $D_\ell^+$ and $-1$ if it borders $D_\ell^-$. Then $\theta_i(\zeta)\chi_\ell(\zeta)$ tells which of these two lifted disks borders the lifted path at $\zeta$, and the crossing sign tells whether the path enters or exits that disk. Each term of \eqref{eq:general-local-crossing-coefficient} is exactly the jump of $d_\ell=\mathbf1_{D_\ell^+}-\mathbf1_{D_\ell^-}$ from \eqref{eq:signed-loop-coefficient}. Thus $c_i(\ell)=c_{\widetilde x_i,\widetilde y_i}(\ell)$ in \eqref{eq:height-increment-loop-coefficient-definition}. Figure~\ref{fig:height-path-readings}(b) follows a single lifted path through both jumps.

With no cuts, orient each loop with its interior on the left and take $\chi_\ell(\zeta_0)=1$. Then \eqref{eq:general-local-crossing-coefficient} counts entrances minus exits, as in the ordinary height of Subsection~\ref{sec:cluster-regions}. With several cuts take $\chi_\ell(\zeta_0)=1$ and use the prescribed local signs $\theta_i$. In each case the two arrow bits at the starting point of a loop give the two choices of a common sign $\boldsymbol{\epsilon}_\ell$ for all readings on that loop. Consequently the FK expression for $F$ is $P$ evaluated at the $k$ signed sums $\sum_\ell\boldsymbol{\epsilon}_\ell c_i(\ell)$. We write $\mathbb E_{\boldsymbol{\epsilon}}[F\mid\omega]$ for its average over independent symmetric loop signs at fixed $\omega$. Changing the choice of initial sign on a loop interchanges the two terms in this average.

\paragraph{The finite-volume identity.}
Summing the two boundary words of $o_{0M}^{\Gamma,F}$ against the cap vectors closes the strands at both ends of the cylinder. To convert the configuration weights into FK probabilities, divide by the ordinary cap coefficient from \eqref{eq:capmatching}. The resulting scalar is
\begin{equation}
 \mathcal C_{N,M,\Gamma}[F]
 :=\frac{\langle\mathbf s^{\otimes N},o_{0M}^{\Gamma,F}\mathbf s^{\otimes N}\rangle}
 {\langle\mathbf s^{\otimes N},H_{I_2}^M\mathbf s^{\otimes N}\rangle}.
 \label{eq:finite-normalized-matrix-functional}
\end{equation}
In particular $\mathcal C_{N,M,\varnothing}[1]=1$. For a single cut the same denominator leaves the probability of the connection in the answer.

\begin{lemma}
\label{lem:positive-pair-height-identification}
For every polynomial observable $F=P(\Delta_1,\ldots,\Delta_k)$ constructed above, we have
\begin{equation}
 \mathcal C_{N,M,\Gamma}[F]
 =\phi_{N,M}\!\left[\1_{E_\Gamma}s_\Gamma(\omega)\,
 \mathbb E_{\boldsymbol{\epsilon}}[F\mid\omega]\right],
 \label{eq:finite-observable-loop-functional}
\end{equation}
where $s_\Gamma$ is the product of the normalized loop traces in \eqref{eq:pairing-curve-sign}, and the integrand is taken to be zero off $E_\Gamma$. In particular, if $\Gamma$ consists of one cut joining primal vertices $a,b$, then we have
\begin{equation}
 \mathcal C_{N,M,\Gamma}[F]=\phi_{N,M}[a\leftrightarrow b]\,
 \phi_{N,M}\!\left[\left.\mathbb E_{\boldsymbol{\epsilon}}[F\mid\omega]\,\right|\,a\leftrightarrow b\right].
 \label{eq:finite-two-endpoint-height-functional}
\end{equation}
Here the arguments of $P$ on the right are the signed height differences $H_\delta(\widetilde y_i)-H_\delta(\widetilde x_i)$.
\end{lemma}

\begin{proof}
By linearity take a monomial in the increments. For each occurrence of $\Delta_i$, select one crossing of $\eta_i$ in its defining sum. The selected height insertions and all cut insertions lie on physical medial edges, away from the vertices. Thus the two half-factors at an interior even vertex recombine, and the exterior half-layers act on the cap vectors as in Proposition~\ref{prop:caps}. Expand the remaining full factors into pairings. For each resulting FK configuration $\omega$, sum over the two initial bits on each loop in the basis used in \eqref{eq:loop-transport-product}. Suppose $d$ of the chosen readings lie on $\ell$. Move their $\sigma_z$ factors to the starting point using \eqref{eq:local-transport-height-identities}. On $E_\Gamma$ the signs picked up by these moves, together with the path and sheet signs, give precisely the factors of \eqref{eq:general-local-crossing-coefficient}, up to the choice of the initial sign at $\zeta_0$. After the signs have been taken out, the trace relative to the ordinary loop weight $2$ is
\begin{equation*}
 \frac12\tr\!\left(\tau_\Gamma(\ell)\sigma_z^d\right)
 =\begin{cases}
 0,&\tau_\Gamma(\ell)=\pm J,\\
 \bigl(\frac12\tr\tau_\Gamma(\ell)\bigr)\mathbb E_{\boldsymbol{\epsilon}}[\boldsymbol{\epsilon}_\ell^d],
    &\tau_\Gamma(\ell)=\pm I_2.
 \end{cases}
\end{equation*}
Indeed, $J\sigma_z^d$ has zero diagonal and $\tfrac12\tr\sigma_z^d=(1+(-1)^d)/2$. A loop with odd cut parity therefore gives zero. On $E_\Gamma$, multiplication over the loops gives $s_\Gamma(\omega)$ times the average of the chosen readings over independent symmetric loop signs. Summing over the choices of readings restores $F$. In the numerator and denominator of \eqref{eq:finite-normalized-matrix-functional} the ordinary weight of $\omega$ is proportional to $2^{\ell(\omega)}$ by \eqref{eq:omega-matrix-weight}. The common factor cancels, giving
\begin{equation*}
 \mathcal C_{N,M,\Gamma}[F]
 =\frac{\sum_{\omega\in E_\Gamma}2^{\ell(\omega)}s_\Gamma(\omega)
              \mathbb E_{\boldsymbol{\epsilon}}[F\mid\omega]}
             {\sum_{\omega\subset E_{N,M}}2^{\ell(\omega)}} .
\end{equation*}
By \eqref{eq:capmatching} the normalized weights are $\phi_{N,M}[\omega]$, proving \eqref{eq:finite-observable-loop-functional}.

For a single cut, \eqref{eq:one-pair-signed-intersection} restricts the sum to $a\leftrightarrow b$ with sign $+1$. The identification of $c_i(\ell)$ with the jumps in \eqref{eq:height-increment-loop-coefficient-definition} gives \eqref{eq:finite-two-endpoint-height-functional}.
\end{proof}

\subsection{The cap limit and the spectral bound}
\label{sec:transfer-bounds}

First keep the circumference fixed and move the left cap away from an observable. Adding $n$ ordinary steps to its left changes the incoming vector from $\mathbf s^{\otimes N}$ to $H_{I_2}^n\mathbf s^{\otimes N}$. Let $\lambda_0$ be the largest eigenvalue of $H_{I_2}$ on the full slice space, and put $T_\tau:=\lambda_0^{-1}H_\tau$ for $\tau\in\{I_2,J\}$~\cite[(194)]{DCKLM}. This normalization gives a limit for the incoming vector. When two observables are separated by a strip, it also bounds the operator for that strip uniformly in its length.

The ordinary transfer preserves the number of ones in a word. In particular it preserves the subspace with exactly $N$ ones containing the cap vector \eqref{eq:boundary-vector-s}. A single $J^{(h)}$ changes that number by one, so the bound in the intervening strip must hold on the full space.

\begin{lemma}
\label{lem:transfer-operator-bound}
At fixed $N$, there is a unit eigenvector $v_0$ of $H_{I_2}$ with eigenvalue $\lambda_0$ and $\langle v_0,\mathbf s^{\otimes N}\rangle>0$ such that
\begin{equation}
 \lim_{n\to\infty}\lambda_0^{-n}H_{I_2}^n\mathbf s^{\otimes N}
 =\langle v_0,\mathbf s^{\otimes N}\rangle v_0.
 \label{eq:untwisted-cap-limit}
\end{equation}
On the full slice space, both normalized transfer matrices satisfy
\begin{equation}
 0<T_{I_2}\le I,\qquad 0<T_J\le I.
 \label{eq:transfer-operator-bound}
\end{equation}
Equivalently, $0<\langle u,T_\tau u\rangle\le\|u\|^2$ for every nonzero $u$ and either choice of $\tau$.
\end{lemma}

\begin{proof}
\emph{The sector with $N$ ones.}
Recall the change of basis $G_N=\prod_{j=0}^{N-1}\sigma_z^{(2j)}$ used to count the arrow assignments in \eqref{eq:omega-matrix-weight}. On either type of neighboring pair, conjugation by $G_N$ takes $\mathbf q\mathbf q^*$ to $rr^*$ with $r=e_{01}+e_{10}$. On the twisted pair $(2N-1,0)$, the factor $I_2\otimes J$ first takes $\mathbf q$ to $\img(e_{00}-e_{11})$. The factor $I_2\otimes\sigma_z$ of $G_N$ then takes this vector to $\img(e_{00}+e_{11})$. The two-slot factors of \eqref{eq:complete-transfer-matrix} therefore have the following matrices after the change of basis, in the order $00,01,10,11$,
\begin{equation}
 \underbrace{\begin{pmatrix}1&0&0&0\\0&2&1&0\\0&1&2&0\\0&0&0&1\end{pmatrix}}_{\text{ordinary pair}}
 \qquad\text{and}\qquad
 \underbrace{\begin{pmatrix}2&0&0&1\\0&1&0&0\\0&0&1&0\\1&0&0&2\end{pmatrix}}_{\text{twisted seam}}.
 \label{eq:reflection-positive-local}
\end{equation}
The ordinary half-layer uses $I_4+\frac{\sqrt3-1}{2}rr^*$ on each even pair by \eqref{eq:even-positive-square-root}. In particular every local factor of $G_NH_{I_2}G_N$ has nonnegative entries and positive diagonal. To exchange $01$ and $10$ at any neighboring pair, choose the corresponding off-diagonal entry in one factor on that pair and a diagonal entry in every other factor. The resulting contribution to the full matrix entry is positive. These exchanges connect all slice words with exactly $N$ ones. Perron--Frobenius gives a simple largest eigenvalue on this sector and a unit eigenvector $v_0$ of $H_{I_2}$ such that $G_Nv_0$ has strictly positive coordinates there. The vector $G_N\mathbf s^{\otimes N}=2^{-N/2}r^{\otimes N}$ is nonzero with nonnegative coordinates, so $\langle v_0,\mathbf s^{\otimes N}\rangle>0$.

\smallskip
\noindent\emph{Passage to the full slice space.}
It remains to show that the largest eigenvalue on the full slice is attained in the sector with $N$ ones. We shall move an eigenvector into this sector without changing its eigenvalue. Let
\begin{equation*}
 S_z=\frac12\sum_{j=0}^{2N-1}\sigma_z^{(j)},\qquad
 S_+=\sum_{j=0}^{2N-1}(e_0e_1^*)^{(j)},\qquad S_-=S_+^* .
\end{equation*}
On $e_\alpha$, the eigenvalue of $S_z$ is $N-\sum_j\alpha_j$. Each nonzero summand of $S_+e_\alpha$ replaces one $1$ by $0$, and each nonzero summand of $S_-e_\alpha$ replaces one $0$ by $1$. Permuting the slots only reindexes the terms in these sums. Since the ordinary local factors and their square roots are linear combinations of the identity and a swap by \eqref{eq:singlet-local-operator} and \eqref{eq:even-positive-square-root}, $H_{I_2}$ commutes with all three operators. Summands on different slots commute, and the one-slot identity $e_0e_0^*-e_1e_1^*=\sigma_z$ gives $S_+S_--S_-S_+=2S_z$.

Fix an eigenvalue $\lambda$ of $H_{I_2}$. Its eigenspace is invariant under $S_z$, whose self-adjoint restriction has a unit eigenvector $v$. Write $S_zv=mv$. If $m>0$, then we have
\begin{equation*}
 \|S_-v\|^2-\|S_+v\|^2=2m\|v\|^2>0.
\end{equation*}
Thus $S_-v$ is a nonzero eigenvector for the same $\lambda$, with $S_z$-eigenvalue $m-1$. If $m<0$, the same identity gives $S_+v\ne0$, with $S_z$-eigenvalue $m+1$. Iteration reaches $\ker S_z$, the sector with $N$ ones. Its largest eigenvalue is therefore $\lambda_0$. Since $\mathbf s^{\otimes N}\in\ker S_z$, expand it in an orthonormal eigenbasis $v_0,\ldots,v_{d-1}$ of this sector, with corresponding eigenvalues $\lambda_j$. Then the spectral decomposition gives
\begin{equation*}
 T_{I_2}^{n}\mathbf s^{\otimes N}
 =\langle v_0,\mathbf s^{\otimes N}\rangle v_0
 +\sum_{j=1}^{d-1}(\lambda_j/\lambda_0)^n
       \langle v_j,\mathbf s^{\otimes N}\rangle v_j .
\end{equation*}
Positive definiteness and simplicity of the largest eigenvalue in this sector give $0<\lambda_j/\lambda_0<1$ for $j\ge1$. The sum over $j\ge1$ therefore tends to zero as $n\to\infty$, proving \eqref{eq:untwisted-cap-limit}.

\smallskip
\noindent\emph{Comparison with the twisted matrix.}
To compare entries, diagonalize $\sigma_x$ with the real unitary
\begin{equation*}
 U=\frac1{\sqrt2}\begin{pmatrix}1&1\\-1&1\end{pmatrix},\qquad
 \mathcal U_N=U^{\otimes 2N}.
\end{equation*}
Since $(U\otimes U)\mathbf q=\mathbf q$ and $U\sigma_x U^*=\sigma_z$, conjugation by $\mathcal U_N$ fixes the ordinary factors and changes the twist to $\img\sigma_z$. After conjugating also by $G_N$, the ordinary local matrix on the seam is the first matrix of \eqref{eq:reflection-positive-local}. Its twisted counterpart agrees on the diagonal and changes the sign of each entry exchanging $01$ and $10$. Indeed $I_2\otimes\img\sigma_z$ takes $r$ to $-\img\mathbf q$. All other factors are entrywise nonnegative. The triangle inequality for entries of a product gives the entrywise bound
\begin{equation}
 \bigl|G_N\mathcal U_N H_J\mathcal U_N^*G_N\bigr|\le G_NH_{I_2}G_N.
 \label{eq:twisted-entrywise-comparison}
\end{equation}
Write $C:=G_N\mathcal U_N H_J\mathcal U_N^*G_N$ and $B:=G_NH_{I_2}G_N$. For any vector $u$, set $|u|_\alpha:=|u_\alpha|$. Applying \eqref{eq:twisted-entrywise-comparison} to the entries of the quadratic form gives
\begin{equation*}
 |\langle u,Cu\rangle|\le\langle |u|,B|u|\rangle\le\lambda_0\|u\|^2 .
\end{equation*}
The second inequality is the Rayleigh bound for $B$, applied to $|u|$, which has the same norm as $u$. Unitary conjugation transfers this bound to $H_J$. Both $H_J$ and $H_{I_2}$ are positive definite by \eqref{eq:complete-transfer-matrix}. This proves \eqref{eq:transfer-operator-bound}.
\end{proof}

\subsection{Reflection and the separation of two observable blocks}
\label{sec:matrix-reflection}

To complete the proof of Proposition~\ref{prop:planar-transfer}, we first identify the two norms. Choose coordinates with the transfer direction $\nu$ along the cylinder and use the line and reflection
\begin{equation}
 \mathfrak l_{\nu,c}:=\{x:x\cdot\nu=c\},\qquad
 \mathsf r_{\nu,c}(x):=x-2(x\cdot\nu-c)\nu .
 \label{eq:euclidean-reflection-map}
\end{equation}
Take the line at a boundary between complete steps. A parallel line at positive distance from the marked points and paths can be moved by $O(\delta)$ to such a boundary for all sufficiently small meshes.

\paragraph{Reflection.}
Let $\mathcal A:=o_{ii'}^{\Gamma,F}$ describe a strip of $m:=i'-i$ steps on the left, ending at this line. In the reflected strip read the words in reverse order and conjugate the weights. Reversing the sum in \eqref{eq:observable-operator-definition} interchanges the input and output words. Thus the reflected strip has matrix $\mathcal A^*$, since
\begin{equation}
 (B_{n}\cdots B_1)^*=B_1^*\cdots B_{n}^*.
 \label{eq:reflection-matrix-adjoint}
\end{equation}

\begin{figure}[!htb]
\centering
\begin{tikzpicture}[x=1cm,y=1cm,line cap=round,line join=round,font=\small,
 reflarrow/.style={-{Stealth[length=4.7pt,width=3.9pt]},line width=1pt},
 refledge/.style={reflarrow,draw=blue!52!black},
 reflcut/.style={reflarrow,draw=teal!75!black},
 reflpath/.style={reflarrow,draw=orange!65!black}]
 \node at (2.85,1.63) {(a) Reflection at a slice};
 \draw[densely dashed,black!65] (2.85,-1.06)--(2.85,1.18);
 \draw[refledge] (.10,-.51)--(2.48,.56);
 \draw[refledge] (3.22,.56)--(5.60,-.51);
 \draw[reflcut] (.74,.64)--(.74,-.74);
 \draw[reflcut] (4.96,-.74)--(4.96,.64);
 \draw[reflpath] (1.93,-.67)--(1.93,.93);
 \draw[reflpath] (3.77,-.67)--(3.77,.93);
 \node[above,text=teal!75!black] at (.74,.64) {cut};
 \node[above,text=teal!75!black] at (4.96,.64) {cut};
 \node[above,text=orange!65!black] at (1.93,.93) {$\eta$};
 \node[above,text=orange!65!black] at (3.77,.93) {$\mathsf r\circ\eta$};
 \foreach \xx/\lab in {.74/J,1.93/\sigma_z,3.77/\sigma_z,4.96/J^{-1}}{
   \node at (\xx,-1.01) {$\lab$};}
 \begin{scope}[shift={(6.50,0)}]
  \node at (3.02,1.63) {(b) Two observable blocks};
  \fill[blue!6] (0,-.52) rectangle (1.70,.52);
  \fill[blue!6] (4.32,-.52) rectangle (6.02,.52);
  \foreach \xx in {2.13,2.56,3.76}{\draw[black!30] (\xx,-.52)--(\xx,.52);}
  \draw[black!70] (0,-.52) rectangle (6.02,.52);
  \foreach \xx in {1.70,4.32}{\draw[black!70] (\xx,-.52)--(\xx,.52);}
  \node at (.85,0) {$\mathcal A_{\mathrm L}$};
  \node at (3.10,0) {$\cdots$};
  \node at (5.17,0) {$\mathcal A_{\mathrm R}^{*}$};
  \node at (3.01,.95) {$n$ steps};
  \draw[<->,>=stealth,black!75] (1.70,-.80)--(4.32,-.80)
    node[midway,fill=white,inner sep=2pt] {$n\delta$};
 \end{scope}
 \draw[-{Stealth[length=4.7pt,width=3.9pt]},black!70] (5.02,-1.52)--(7.55,-1.52)
    node[right,font=\footnotesize] {transfer direction};
\end{tikzpicture}
\caption{(a) The blue arrows orient a medial edge and its reflected image in the transfer direction. The cut reverses its orientation under reflection, so its insertion changes from $J$ to $J^{-1}$. The height path keeps its endpoint order, giving $\sigma_z$ on both sides for the sheet sign $+1$. (b) Read from left to right. The intervening strip contributes $H_\tau^n$ between the two blocks.}
\label{fig:reflected-and-separated-blocks}
\end{figure}
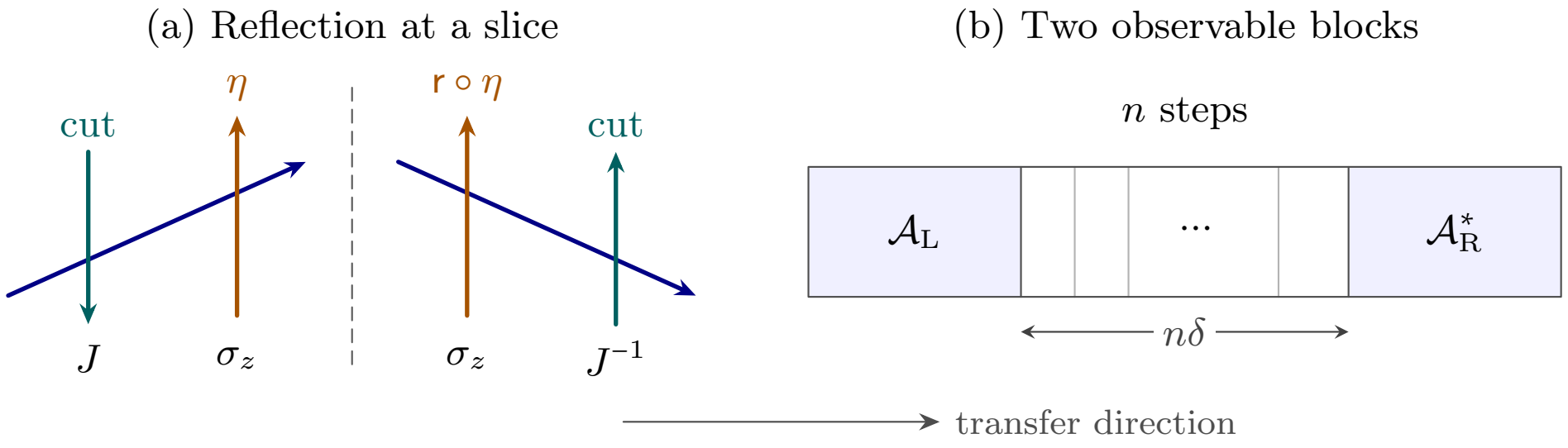

Figure~\ref{fig:reflected-and-separated-blocks}(a) shows the two crossing conventions under reflection. Reflection of the plane reverses crossing signs. Directing the reflected medial edge in increasing transfer direction reverses them once more. Thus a reflected path $\mathsf r\circ\eta$ with its original endpoint order has the same crossing sign. Retain its sheet sign as well, so its real diagonal height insertion is unchanged~\cite[Remark~4.13 and (43)]{DCKLM}. For a cut we need the adjoint $(J^{\pm1})^*=J^{\mp1}$. We therefore reverse the reflected cut, orienting it by $t\mapsto\mathsf r(\gamma(1-t))$. Its crossing exponent changes sign, as required by \eqref{eq:reflection-matrix-adjoint}.

\paragraph{The squared norm as an FK observable.}
Write $\Gamma^{\rm ref}$ for the cuts in the strip and their oppositely oriented reflections, joining portions that meet on the line. Write $F^{\rm ref}$ for the product of $F$ and its reflected complex conjugate. Summing over the common word gives the matrix $\mathcal A^*\mathcal A$ for the two strips together. Its quadratic form at $u$ equals $\|\mathcal A u\|^2$. For an ordinary increment the two factors are $h_\delta(y)-h_\delta(x)$ and $h_\delta(\mathsf r_{\nu,c} y)-h_\delta(\mathsf r_{\nu,c} x)$. For several cuts the readings are given by \eqref{eq:general-local-crossing-coefficient}.

Append $l\ge0$ ordinary steps between the cap and the input of $\mathcal A$. The doubled strip now has $2(m+l)$ full steps. To obtain the normalized FK functional of \eqref{eq:finite-normalized-matrix-functional} after gluing, divide the outgoing vector by the square root of the ordinary cap coefficient for that length. Thus put
\begin{equation}
 v^{(l)}(\mathcal A):=
 \frac{\mathcal A H_{I_2}^l\mathbf s^{\otimes N}}
 {\langle\mathbf s^{\otimes N},H_{I_2}^{2(m+l)}\mathbf s^{\otimes N}\rangle^{1/2}}.
 \label{eq:finite-half-vector-normalization}
\end{equation}
Indeed, applying the quadratic form to $u=H_{I_2}^l\mathbf s^{\otimes N}$ closes both ends against the cap vectors. The denominator in the squared norm is exactly the ordinary weight on this doubled cylinder. Thus \eqref{eq:finite-normalized-matrix-functional} gives
\begin{equation}
 \|v^{(l)}(\mathcal A)\|^2=\mathcal C_{N,2(m+l),\Gamma^{\rm ref}}[F^{\rm ref}].
 \label{eq:finite-reflected-functional-norm}
\end{equation}
By Lemma~\ref{lem:positive-pair-height-identification} this is an FK expectation with the sign $s_{\Gamma^{\rm ref}}$. In particular, reflecting a block containing both $a$ and $b$ introduces four marked vertices. Its norm estimate will require four one-arm factors before taking the square root.

\paragraph{Removing the caps.}
Keep $N$ and $m$ fixed. By \eqref{eq:untwisted-cap-limit}, the numerator of \eqref{eq:finite-half-vector-normalization} divided by $\lambda_0^l$ tends to $\langle v_0,\mathbf s^{\otimes N}\rangle\mathcal A v_0$. Its denominator divided by $\lambda_0^{m+l}$ tends to $\langle v_0,\mathbf s^{\otimes N}\rangle>0$. Their common overlap cancels, so
\begin{equation}
 v(\mathcal A):=\lim_{l\to\infty}v^{(l)}(\mathcal A)
 =\lambda_0^{-m}\mathcal A v_0 .
 \label{eq:vacuum-half-vector-normalization}
\end{equation}

\paragraph{Passage to the plane.}
For the planar loop family of Subsection~\ref{sec:cluster-regions} put
\begin{equation}
 \mathcal C_{\delta,\Gamma}[F]
 :=\phi_\delta\left[
 \1_{E_\Gamma}s_\Gamma(\omega)\,
 \mathbb E_{\boldsymbol{\epsilon}}[F\mid\omega]
 \right].
 \label{eq:planar-normalized-matrix-functional}
\end{equation}
Only finitely many medial edges are crossed by the prescribed cuts and paths. For no cuts this is the ordinary height expectation. For one cut, \eqref{eq:one-pair-signed-intersection} and the interpretation of the readings give
\begin{equation}
 \mathcal C_{\delta,\Gamma_{a,b}}[F]
 =\phi_\delta[a\leftrightarrow b]\,\E_{\delta,a\leftrightarrow b}[F].
 \label{eq:two-endpoint-planar-functional}
\end{equation}
In particular, taking the product of the $k$ increments and dividing by $\pi_1(1/\delta)^2$ recovers \eqref{eq:normalized-pair-height-increment}.

At fixed $\delta$, keep the paths and cuts in a fixed box. Append $l$ ordinary steps at each end of a strip of length $m$ containing this box. Then we obtain
\begin{equation}
 \lim_{N\to\infty}\lim_{l\to\infty}\mathcal C_{N,m+2l,\Gamma}[F]
 =\mathcal C_{\delta,\Gamma}[F].
 \label{eq:plane-exhaustion}
\end{equation}
The inner limit exists by \eqref{eq:untwisted-cap-limit}. To identify the outer limit, trace the loops through the crossed edges until they close or leave a larger box. If they close, their pairings determine the integrand in \eqref{eq:finite-observable-loop-functional}. Both this test and the event that a loop leaves the box are local. The boundary comparison preceding \eqref{eq:ordinary-relative-mixing} gives convergence on this box to the planar law, uniformly in the exterior once a sufficiently large surrounding box embeds in the cylinder. Under $\phi_\delta$ the finitely many loops being traced are almost surely bounded by Subsection~\ref{sec:cluster-regions}. The probability of exiting therefore tends to zero as the box grows. Since the integrands are bounded at fixed mesh by the number of path crossings and the polynomial $P$, this proves \eqref{eq:plane-exhaustion}.

\begin{proof}[Proof of Proposition~\ref{prop:planar-transfer}]
Use the two strips of Figure~\ref{fig:reflected-and-separated-blocks}(b). Their lengths $m_{\mathrm L},m_{\mathrm R}$ are chosen so that each contains the marked vertices and observation paths on its side of the line. If $a,b$ are on the same side, draw the cut on that side and set $\tau=I_2$. Otherwise draw the cut across the line once and continue it through the inserted strip parallel to $\nu$, as in Figure~\ref{fig:cap-cut-seam}. We may choose the origin of the cyclic row numbering along this continuation. The conjugation at each odd column is then precisely that of \eqref{eq:complete-transfer-matrix}, so $\tau=J$. Reversing the cut gives the same conjugation since $J^{-1}=-J$. In either case the intervening strip contributes $H_\tau^n$. The two end strips and their local sheet labels stay fixed as $n$ varies.

Read the left strip towards the separating line and denote its matrix by $\mathcal A_{\mathrm L}$. Write $\mathcal A_{\mathrm R}^*$ for the matrix of the right strip read in the same transfer direction, so $\mathcal A_{\mathrm R}$ reads it towards the line with conjugated weights. Define
\begin{equation}
 \mathbf v_{N,\delta}:=\lambda_0^{-m_{\mathrm L}}\mathcal A_{\mathrm L}v_0
 \qquad\text{and}\qquad
 \mathbf w_{N,\delta}:=\lambda_0^{-m_{\mathrm R}}\mathcal A_{\mathrm R}v_0.
 \label{eq:left-right-matrix-vectors}
\end{equation}
These are the two vectors of \eqref{eq:vacuum-half-vector-normalization}. Their squared norms are given by the cap limit of \eqref{eq:finite-reflected-functional-norm}.

Append $l$ ordinary steps on each side and put $m:=m_{\mathrm L}+n+m_{\mathrm R}$. After dividing numerator and denominator of \eqref{eq:finite-normalized-matrix-functional} by $\lambda_0^{m+2l}$, \eqref{eq:untwisted-cap-limit} supplies the same squared overlap $|\langle v_0,\mathbf s^{\otimes N}\rangle|^2$ in both. Cancelling it leaves
\begin{equation}
 \lambda_0^{-m}\langle v_0,\mathcal A_{\mathrm R}^*H_\tau^n\mathcal A_{\mathrm L}v_0\rangle
 =\langle \mathbf w_{N,\delta},T_\tau^n \mathbf v_{N,\delta}\rangle .
 \label{eq:translated-two-block-coefficient}
\end{equation}
Now let $N\to\infty$. Equations~\eqref{eq:plane-exhaustion} and \eqref{eq:two-endpoint-planar-functional} identify this limit with $\pi_1(1/\delta)^2\mathcal M_{\delta,n}$. Lemma~\ref{lem:transfer-operator-bound} gives $0<T_\tau\le I$, proving the proposition with $T_N=T_\tau$.
\end{proof}

\section{Height-increment bounds and analyticity of correlations}
\label{sec:height-increment-bounds}

In \eqref{eq:separated-matrix-coefficient}, the contraction controls the dependence on $n$. To bound the quotient uniformly in the mesh, we still need to recover one factor $\pi_1(1/\delta)$ for each of $a,b$ from the two vectors. Reflection doubles the number of marked vertices on each side. We shall see that each such vertex must have an open arm and that the remaining factors are bounded by the excursion counts of Lemma~\ref{lem:buffered-FK-interface-count}.

\subsection{The one-arm factors in a reflected moment}

Consider $r$ marked vertices and their cuts $\Gamma$ as in \eqref{eq:pairing-curve-family}. We use the functional \eqref{eq:planar-normalized-matrix-functional} and its finite version \eqref{eq:finite-observable-loop-functional}. In both, a height difference denotes the signed sum along its specified path in \eqref{eq:general-local-crossing-coefficient}. With no cut it is an ordinary increment, and with one cut it is the increment on $\Sigma_{a,b}$ from \eqref{eq:height-increment-loop-coefficient-definition}. Several cuts occur only in the reflected estimates.

Fix $R>0$ and $\eta>0$. If $r>0$, assume that the marked primal vertices $a_1,\ldots,a_r$ satisfy
\begin{equation*}
 \min_{u\neq v}|a_u-a_v|\geq\eta R
 \qquad\text{and}\qquad
 \diam\{a_1,\ldots,a_r\}\leq\eta^{-1}R.
\end{equation*}
For each increment, choose a path $\eta_i$ between height-face centers $x_i,y_i\in\delta\mathbb Z^{2,\tssquare}$, for $1\leq i\leq k$. In the single-cut case, choose its lift to join $\widetilde x_i$ to $\widetilde y_i$ as in \eqref{eq:auxiliary-height-path}. Choose a compact neighborhood $U_i$ and open Jordan domains $V_i,V_i^+$ with
\begin{equation*}
 \eta_i([0,1])\subset U_i\Subset V_i\Subset V_i^+.
\end{equation*}
After rescaling by $R$, the gaps from $U_i$ to $\partial V_i$ and from $\overline V_i$ to $\partial V_i^+$ are bounded below by positive constants. The $\overline V_i^+$ are pairwise disjoint, miss the cuts and stay a positive rescaled distance from the marked vertices. We count visits to $U_i$ by excursions inside $V_i$ because successive crossings of $\eta_i$ by the same excursion cancel in pairs. In the notation of \eqref{eq:medial-crossing-count-definition}, put
\begin{equation}
 \begin{split}
 n_i(\ell)&:=\#\{\gamma:\gamma\text{ is a component of }\ell\cap V_i,\
    \gamma\cap U_i\ne\varnothing,\ \overline\gamma\cap\partial V_i\ne\varnothing\},\\
 N_i&:=\sum_{\ell\in\mathcal L_\delta} n_i(\ell)=N_\delta(U_i,V_i).
 \end{split}
 \label{eq:individual-loop-crossing-counts}
\end{equation}
When $r>0$, choose radii $s_j>0$ so that the squares $\Lambda_{s_j}(a_j)$ are pairwise disjoint, avoid $\bigcup_i\overline V_i^+$, and satisfy
\begin{equation}
 0<\min_{1\leq j\leq r}\frac{s_j}{R}
 \leq\max_{1\leq j\leq r}\frac{s_j}{R}<\infty,
 \label{eq:moment-endpoint-squares}
\end{equation}
with both bounds fixed independently of $\delta$. The separation assumptions permit these choices. In a finite graph, require all these squares and the neighborhoods $V_i^+$ to embed without boundary identifications.

\begin{proposition}[Loop coefficients and normalized moments]
\label{prop:reflection-height-increment-moment}
Under the preceding assumptions, on $E_\Gamma$ the coefficients satisfy
\begin{equation}
 \ell\not\subset V_i
 \quad\Longrightarrow\quad |c_i(\ell)|\leq n_i(\ell).
 \label{eq:loop-coefficient-crossing-bound}
\end{equation}
For every subfamily $\mathcal L_\delta'\subset\mathcal L_\delta$ chosen from $\omega$ before sampling the signs, on $E_\Gamma$ we have
\begin{equation}
 \left|\mathbb E_{\boldsymbol{\epsilon}}\!\left[
   \prod_{i=1}^k\left(\sum_{\ell\in\mathcal L_\delta'}\boldsymbol{\epsilon}_\ell c_i(\ell)\right)
   \,\middle|\,\omega\right]\right|
 \leq\prod_{i=1}^kN_i.
 \label{eq:reflection-orientation-bound}
\end{equation}
Moreover, the moment of the increments satisfies
\begin{equation}
 \left|\mathcal C_{\delta,\Gamma}\!\left[
  \prod_{i=1}^k\bigl(H_\delta(\widetilde y_i)-H_\delta(\widetilde x_i)\bigr)
  \right]\right|
 \leq C\pi_1(R/\delta)^r.
 \label{eq:reflection-height-increment-moment}
\end{equation}
The constant depends only on $r,k,\eta$ and the normalized neighborhoods, and is independent of $\delta$. The same estimate holds with the finite-volume functional $\mathcal C_{N,M,\Gamma}$ in place of $\mathcal C_{\delta,\Gamma}$, provided the neighborhoods and the squares specified in \eqref{eq:moment-endpoint-squares} embed in $G_{N,M}$ without boundary identifications; the constant is uniform in the induced boundary partitions. The sign average and the functional vanish for odd $k$. Empty products equal one.
\end{proposition}

\begin{proof}
\emph{Step 1. The contribution of an excursion.} Suppose $\ell\not\subset V_i$. Each component $\gamma$ of $\ell\cap V_i$ that meets $\eta_i$ reaches $\overline U_i$ and has both ends on $\partial V_i$. Close it by a boundary arc of $V_i$ if its ends are distinct. If they coincide, its closure is already a Jordan curve. Let $D_\gamma$ be the bounded region so obtained. The closing arc misses $\eta_i$. Since $V_i$ contains no cut, both the sheet sign of the path and the transported sign on $\gamma$ are constant. Counting entries into $D_\gamma$ minus exits, we find that $\gamma$ contributes
\begin{equation*}
 \pm\bigl(\1_{D_\gamma}(y_i)-\1_{D_\gamma}(x_i)\bigr)
\end{equation*}
to \eqref{eq:general-local-crossing-coefficient}. Its absolute contribution is at most one. Summing gives \eqref{eq:loop-coefficient-crossing-bound}, including the case of an empty sum.

Independence and symmetry of the signs give
\begin{equation}
 \mathbb E_{\boldsymbol{\epsilon}}\!\left[
 \prod_{i=1}^k\left(\sum_{\ell\in\mathcal L_\delta'}\boldsymbol{\epsilon}_\ell c_i(\ell)\right)
 \,\middle|\,\omega\right]
 =\sum_{\substack{f:\{1,\ldots,k\}\to\mathcal L_\delta'\\
                    |f^{-1}(\ell)|\text{ even for every }\ell}}
    \prod_{i=1}^k c_i(f(i)).
 \label{eq:reflection-loop-expansion}
\end{equation}
In a nonzero summand, every selected loop occurs for at least two indices. It therefore meets two of the disjoint $U_i$ and exits the corresponding $V_i$. Taking absolute values, applying \eqref{eq:loop-coefficient-crossing-bound}, and then dropping the even-multiplicity restriction give
\begin{equation*}
 \sum_{\substack{f:\{1,\ldots,k\}\to\mathcal L_\delta'\\
                    |f^{-1}(\ell)|\text{ even for every }\ell}}
       \prod_i|c_i(f(i))|
 \leq\sum_{f:\{1,\ldots,k\}\to\mathcal L_\delta'}\prod_i n_i(f(i))
 =\prod_i\sum_{\ell\in\mathcal L_\delta'}n_i(\ell)
 \leq\prod_iN_i.
\end{equation*}
This proves \eqref{eq:reflection-orientation-bound}. For odd $k$, the sum in \eqref{eq:reflection-loop-expansion} is empty.

\emph{Step 2. Crossing counts with an exterior event.} For $k\geq1$, if $A\in\bigcap_{i=1}^k\mathcal F_\delta^{\mathrm{out}}(V_i^+)$ and $\alpha\geq1$, then we have
\begin{align}
 \phi_\delta\!\left[\1_A\left(\prod_{i=1}^kN_i\right)^{\alpha}\right]
 &\stackref{\leq}{\text{H\"older}}
   \prod_{i=1}^k\phi_\delta[\1_A N_i^{k\alpha}]^{1/k}\notag\\
 &\stackref{\leq}{\eqref{eq:buffered-FK-interface-moment}}
   C_{\alpha}\phi_\delta[A].
 \label{eq:crossing-moments-exterior-event}
\end{align}
This proof allows overlapping neighborhoods, provided $A$ is exterior to every $V_i^+$. By Lemma~\ref{lem:buffered-FK-interface-count}, the constant is uniform under separate translations and dilations of the triples with shapes and normalized gaps fixed.

\emph{Step 3. Retain the one-arm factors.} Use the squares in \eqref{eq:moment-endpoint-squares} and set
\begin{equation*}
 A:=\bigcap_{j=1}^r\{a_j\leftrightarrow\partial\Lambda_{s_j}(a_j)\}.
\end{equation*}
If one arm fails, the outer boundary of that cluster separates exactly one marked vertex from the others, so $E_\Gamma\subset A$. The wired one-arm upper bound, applied successively in the disjoint squares, gives $\phi_\delta[A]\leq C\pi_1(R/\delta)^r$ uniformly in the boundary conditions~\cite[Propositions~2.3 and~2.9]{DCM}. Since $A$ is exterior to each $V_i^+$, we can apply~\eqref{eq:crossing-moments-exterior-event} with $\alpha=1$ for $k\geq1$. This gives
\begin{equation*}
 \left|\mathcal C_{\delta,\Gamma}\!\left[
 \prod_{i=1}^k\bigl(H_\delta(\widetilde y_i)-H_\delta(\widetilde x_i)\bigr)
 \right]\right|
 \stackref{\leq}{\eqref{eq:reflection-orientation-bound}}
   \phi_\delta[\1_A\prod_iN_i]\stackref{\leq}{\eqref{eq:crossing-moments-exterior-event}}
   C\phi_\delta[A]\leq C\pi_1(R/\delta)^r.
\end{equation*}
For $r=0$ take $A$ to be the whole space, and for $k=0$ use only the bound on $\phi_\delta[A]$. The conditional crossing and wired arm estimates are uniform in the boundary partitions induced from the exterior, which proves the finite-volume assertion as well.
\end{proof}

\begin{corollary}[Crossing moments under a connection]
\label{cor:conditioned-crossing-moments}
Fix distinct primal vertices $a,b$ and $r_0>0$ such that $B_{2r_0}(a)$ and $B_{2r_0}(b)$ are disjoint. Let $U_i\Subset V_i\Subset V_i^+$, $i\in\{1,\ldots,k\}$, be triples as in \eqref{eq:medial-crossing-count-definition}, with
\begin{equation*}
 \left(B_{2r_0}(a)\cup B_{2r_0}(b)\right)\cap\bigcup_i\overline V_i^+=\varnothing.
\end{equation*}
For every $\alpha\geq1$ and all sufficiently small $\delta$, we have
\begin{equation}
 \E_{\delta,a\leftrightarrow b}\!\left[\left(\prod_{i=1}^kN_\delta(U_i,V_i)\right)^{\alpha}\right]
 \leq C_{\alpha}.
 \label{eq:conditioned-far-counts}
\end{equation}
The expectation is \eqref{eq:conditioned-height-expectation}. The constant is uniform on compact sets of distinct $a,b$ and fixed positive $r_0$, and for independent translations and dilations of the triples with shapes and normalized gaps fixed, provided they avoid these endpoint disks. In particular, their diameters need not have a positive lower bound.
\end{corollary}

\begin{proof}
Write $N_i:=N_\delta(U_i,V_i)$, using \eqref{eq:medial-crossing-count-definition}, and let $A:=\{a\leftrightarrow\partial B_{r_0}(a)\}\cap\{b\leftrightarrow\partial B_{r_0}(b)\}$. Then $\{a\leftrightarrow b\}\subset A$, and $A$ is measurable outside every $V_i^+$. The wired arm upper bounds in the two disjoint disks and \eqref{eq:two-point-one-arm-comparison}, with fixed-ratio arm extension, give
\begin{equation*}
 \phi_\delta[A]\leq C\pi_1(r_0/\delta)^2
 \leq C'\phi_\delta[a\leftrightarrow b].
\end{equation*}
Consequently, we obtain
\begin{align*}
 \E_{\delta,a\leftrightarrow b}\!\left[\left(\prod_iN_i\right)^{\alpha}\right]
 &\stackref{\leq}{\eqref{eq:conditioned-height-expectation}}
 \frac{\phi_\delta[\1_A(\prod_iN_i)^{\alpha}]}{\phi_\delta[a\leftrightarrow b]}\\
 &\stackref{\leq}{\eqref{eq:crossing-moments-exterior-event}}
 C_{\alpha}\frac{\phi_\delta[A]}{\phi_\delta[a\leftrightarrow b]}
 \leq C'_{\alpha}.
\end{align*}
The constants for the triples enter only through \eqref{eq:crossing-moments-exterior-event}, which proves the stated scale uniformity.
\end{proof}

\subsection{Bounds for the two vectors}
\label{sec:matrix-vector-bounds}

Return to the two strips in Proposition~\ref{prop:planar-transfer}. For $\sigma\in\{\mathrm L,\mathrm R\}$ let $r_\sigma$ be the number of marked vertices on side $\sigma$, and $m_\sigma,\mathcal A_\sigma$ the length and inward matrix of that strip as in \eqref{eq:left-right-matrix-vectors}. Thus $(r_{\mathrm L},r_{\mathrm R})$ is $(2,0)$, $(1,1)$ or $(0,2)$ for a single cut. We also allow an ordinary observable with no marked vertices. Only the cut joining two separated branch points needs to meet the line.

\begin{corollary}[Bounds for both matrix vectors]
\label{cor:reflection-vector-norm}
For each $\sigma\in\{\mathrm L,\mathrm R\}$, suppose that the reflected data of $\mathcal A_\sigma^*\mathcal A_\sigma$ satisfy the assumptions of Proposition~\ref{prop:reflection-height-increment-moment} at Euclidean scale $R>0$. Then the two vectors satisfy
\begin{equation}
 \|\mathbf v_{N,\delta}\|\leq C\pi_1(R/\delta)^{r_{\mathrm L}}
 \qquad\text{and}\qquad
 \|\mathbf w_{N,\delta}\|\leq C\pi_1(R/\delta)^{r_{\mathrm R}}.
 \label{eq:both-matrix-vector-bounds}
\end{equation}
The constants are uniform in the number of appended unmodified copies and in $N$ whenever the neighborhoods and endpoint boxes in that proposition embed without boundary identifications. The conclusion also holds for finite linear combinations on the same block, with the bound multiplied by the sum of the absolute coefficients.
\end{corollary}

\begin{proof}
Fix a side $\sigma$ and write $\Gamma_\sigma^{\rm ref},F_\sigma^{\rm ref}$ for the cuts and weight on the doubled strip. Its $2r_\sigma$ marked vertices are distinct. By \eqref{eq:finite-reflected-functional-norm} and the finite-volume bound \eqref{eq:reflection-height-increment-moment}, we obtain
\begin{align}
 \|v^{(l)}(\mathcal A_\sigma)\|^2
 &=\mathcal C_{N,2(m_\sigma+l),\Gamma_\sigma^{\rm ref}}[F_\sigma^{\rm ref}]
 \leq C\pi_1(R/\delta)^{2r_\sigma},\notag\\
 \|\lambda_0^{-m_\sigma}\mathcal A_\sigma v_0\|^2
 &\stackref{=}{\eqref{eq:vacuum-half-vector-normalization}}
 \lim_{l\to\infty}\|v^{(l)}(\mathcal A_\sigma)\|^2
 \leq C\pi_1(R/\delta)^{2r_\sigma}.
 \label{eq:reflected-vector-bound-calculation}
\end{align}
Taking square roots gives \eqref{eq:both-matrix-vector-bounds}. The triangle inequality treats linear combinations. In particular, the product of the bounds for a single cut has exactly the two arm factors in the denominator of \eqref{eq:separated-matrix-coefficient}.
\end{proof}

\subsection{Analyticity of correlations under translation}
\label{sec:analytic-translated-correlations}

Fix the reference scale $R=1$ in \eqref{eq:both-matrix-vector-bounds}. To compare correlations as the distance between the two blocks varies, divide by the one-arm factor for each endpoint supplied by that bound. For a real separation $\lambda>0$, put $r:=r_{\mathrm L}+r_{\mathrm R}$ and set
\begin{equation}
 G_{N,\delta}(\lambda)
 :=\frac{\langle \mathbf w_{N,\delta},T_\tau^{\lfloor\lambda/\delta\rfloor}\mathbf v_{N,\delta}\rangle}
 {\pi_1(1/\delta)^r}.
 \label{eq:reflection-gap}
\end{equation}
For $r=2$ the limit of $G_{N,\delta}(\lambda)$ in \eqref{eq:reflection-gap} as $N\to\infty$ is the translated correlation in \eqref{eq:separated-matrix-coefficient}, with displacement $\delta\lfloor\lambda/\delta\rfloor$.

To obtain a holomorphic interpolation at the lattice distances, replace each integer power of an eigenvalue of $T_\tau$ by the corresponding complex power. For $\zeta\in\mathbb H:=\{\zeta\in\mathbb C:\operatorname{Re}\zeta>0\}$, set
\begin{equation}
 \begin{split}
 F_{N,\delta}(\zeta)
 &:=\frac{\langle \mathbf w_{N,\delta},T_\tau^{\zeta/\delta}\mathbf v_{N,\delta}\rangle}
 {\pi_1(1/\delta)^r},\\
 T_\tau^{\zeta/\delta}
 &:=\sum_{\mu\in\operatorname{Spec}(T_\tau)}
       \exp\left(\frac\zeta\delta\log\mu\right)P_\mu.
 \end{split}
 \label{eq:complex-transfer-interpolation}
\end{equation}
Here $P_\mu$ is the orthogonal projection onto the $\mu$-eigenspace. Lemma~\ref{lem:transfer-operator-bound} gives $0<\mu\leq1$, so we use the real logarithm. At $\zeta=n\delta$ we recover precisely the $n$ steps in \eqref{eq:translated-two-block-coefficient}.

The second use of reflection concerns a disk $B_\rho(z_0)$ on one side of a line. Fix $\rho>0$, a lattice direction $\nu$ as in Proposition~\ref{prop:planar-transfer}, the paths $\eta_2,\ldots,\eta_k$ and a cut $\Gamma=\Gamma_{a,b}$ with the separated neighborhoods of Proposition~\ref{prop:reflection-height-increment-moment}. Let $S$ be the union of the cut and the closed neighborhoods $\overline V_i^+$, $2\leq i\leq k$. Assume that, for some $c\in\mathbb R$ and $t>0$ independent of the mesh,
\begin{equation}
 \max_{u\in B_{\rho+t}(z_0)}u\cdot\nu<c
 \qquad\text{and}\qquad
 \min_{x\in S}x\cdot\nu>c.
 \label{eq:line-separation-hypothesis}
\end{equation}
Choose one lift of the enlarged disk. We test the mean-value property for the first increment in \eqref{eq:normalized-pair-height-increment}, varying its terminal point in this lift. Subtracting its value at the center cancels its initial height, wherever its initial point lies. Thus, with $s_\theta:=z_0+\rho e^{\img\theta}$, the difference of the circle average and the center value is
\begin{equation}
 \frac{1}{2\pi\,\pi_1(1/\delta)^2}\int_0^{2\pi}
 \mathcal C_{\delta,\Gamma}\!\left[
 (H_\delta(\widetilde s_\theta)-H_\delta(\widetilde z_0))
 \prod_{i=2}^k (H_\delta(\widetilde y_i)-H_\delta(\widetilde x_i))\right]
 \,\mathrm d\theta .
 \label{eq:separated-mean-value-defect}
\end{equation}
We use the facewise constant extension for points off the lattice. Each tested increment now has a path entirely inside the enlarged disk. This is the geometric separation needed in the following proposition.

\begin{proposition}[Analyticity and a circular mean-value identity]
\label{prop:separated-harmonicity-analyticity}
Assume the uniform geometric bounds of Corollary~\ref{cor:reflection-vector-norm}. For linear combinations depending on the mesh or the period, assume also that the sums of the absolute coefficients are uniformly bounded on each side.
\begin{enumerate}
\item The functions $F_{N,\delta}$ in \eqref{eq:complex-transfer-interpolation} are holomorphic on $\mathbb H$ and satisfy $\sup_{\zeta\in\mathbb H}|F_{N,\delta}(\zeta)|\leq C$, uniformly in the admissible finite graphs. For every real $\varepsilon>0$ and $\delta\leq\varepsilon/2$, the interpolation error satisfies
\begin{equation}
 \sup_{\lambda\in[\varepsilon,\infty)}
 |G_{N,\delta}(\lambda)-F_{N,\delta}(\lambda)|
 \leq\frac{2C\delta}{e\varepsilon}.
 \label{eq:discrete-continuous-gap-error}
\end{equation}
Every sequence of these functions has a subsequence converging uniformly on compact subsets of $\mathbb H$ to a holomorphic function. If $F_{N_j,\delta_j}$ has such a limit $F$ and $\delta_j\downarrow0$, then $G_{N_j,\delta_j}$ converges to $F|_{(0,\infty)}$ uniformly on compact real intervals in $(0,\infty)$.
\item Under \eqref{eq:line-separation-hypothesis}, the expression in \eqref{eq:separated-mean-value-defect} tends to zero as $\delta\downarrow0$. In particular, every locally uniform limit $M$ of the correlation as a function of the terminal point on this lift satisfies
\begin{equation}
 M(z_0)=\frac1{2\pi}\int_0^{2\pi}
 M(z_0+\rho e^{\img\theta})\,\mathrm d\theta.
 \label{eq:line-separated-mean-value}
\end{equation}
\end{enumerate}
\end{proposition}

\begin{proof}
\emph{Step 1. Holomorphic interpolation.} The sum in \eqref{eq:complex-transfer-interpolation} is finite and entire. On $\mathbb H$ the spectral theorem gives $\|T_\tau^{\zeta/\delta}\|=\max_\mu\mu^{\operatorname{Re}\zeta/\delta}\leq1$. Thus Cauchy--Schwarz and \eqref{eq:both-matrix-vector-bounds} give
\begin{equation*}
 |F_{N,\delta}(\zeta)|\leq
 \frac{\|\mathbf w_{N,\delta}\|\|\mathbf v_{N,\delta}\|}{\pi_1(1/\delta)^{r_{\mathrm L}+r_{\mathrm R}}}
 \leq C .
\end{equation*}

\noindent\emph{Step 2. The real-axis comparison and subsequential convergence.} For real $\lambda\geq\varepsilon$, set $n:=\lfloor\lambda/\delta\rfloor$. Writing $\mu=e^{-t}$, $t\geq0$, gives
\begin{align*}
 |G_{N,\delta}(\lambda)-F_{N,\delta}(\lambda)|
 &\leq C\sup_{t\geq0}e^{-nt}
 \bigl(1-e^{-(\lambda/\delta-n)t}\bigr)\\
 &\leq C\sup_{t\geq0}te^{-nt}
 =\frac C{en}\leq\frac{2C\delta}{e\varepsilon}.
\end{align*}
Here $0\leq\lambda/\delta-n<1$ and $n\geq\lambda/(2\delta)$, because $\delta\leq\varepsilon/2$. This proves \eqref{eq:discrete-continuous-gap-error}.

Montel's theorem now gives the claimed subsequences. By \eqref{eq:discrete-continuous-gap-error} the real functions $G_{N,\delta}$ have the same limit on compact subintervals of $(0,\infty)$ as $\delta\downarrow0$.

\smallskip
\noindent\emph{Step 3. A matrix for the ordinary circular height difference.} To compare the value at $z_0$ with its circular mean, first form that difference for the ordinary height $h_\delta$ of Section~\ref{sec:cluster-regions}. Put
\begin{equation}
 X_{\delta,\rho}(z_0)
 :=\frac1{2\pi}\int_0^{2\pi}
       (h_\delta(z_0+\rho e^{\img\theta})-h_\delta(z_0))\,\mathrm d\theta.
 \label{eq:circular-height-defect}
\end{equation}
This is a finite linear combination of local height differences at each fixed mesh. Explicitly, for each height cell $Q$ meeting the circle, with center $z_Q$, set
\begin{equation*}
 a_{\delta,\rho}(Q):=\frac1{2\pi}
 \bigl|\{\theta\in[0,2\pi):z_0+\rho e^{\img\theta}\in Q\}\bigr|.
\end{equation*}
The bars denote one-dimensional Lebesgue measure in $\theta$; these coefficients are nonnegative and sum to one. By linearity, the same circle weights give the operator for this height difference. Its vector on one side of the reflection line will bound the difference between the corresponding signed-height correlations. Choose one block $[i,i']$ containing the paths, put $m:=i'-i$, and set
\begin{equation}
 \begin{split}
 \mathcal A_{N,\delta,\rho}
 &:=\sum_Q a_{\delta,\rho}(Q)
       o_{ii'}^{\varnothing,\,h_\delta(z_Q)-h_\delta(z_0)},\\
 \xi_{N,\delta,\rho}
 &:=\lambda_0^{-m}\mathcal A_{N,\delta,\rho}v_0.
 \end{split}
 \label{eq:circular-observable-matrix}
\end{equation}
Each summand is the operator of \eqref{eq:observable-operator-definition} on the same block. Since $\sum_Q a_{\delta,\rho}(Q)=1$, the triangle-inequality bound in Corollary~\ref{cor:reflection-vector-norm} applies without an extra factor equal to the number of cells.

Let $\mathsf r_\delta$ be reflection in a parallel lattice line within $O(\delta)$ of $\mathfrak l_{\nu,c}$. By \eqref{eq:line-separation-hypothesis}, the two enlarged disks are disjoint. Choose reflected height cells consistently if the center lies on a cell boundary. The circle meets cell boundaries only on a set of angles of measure zero. Applying \eqref{eq:finite-reflected-functional-norm} and \eqref{eq:plane-exhaustion} to the finite sum in \eqref{eq:circular-observable-matrix} gives
\begin{equation}
 \begin{split}
 \lim_{N\to\infty}\|\xi_{N,\delta,\rho}\|^2
 =\frac1{(2\pi)^2}\int_0^{2\pi}\!\int_0^{2\pi}
 \E_\delta\bigl[&
 (h_\delta(z_0+\rho e^{\img\theta})-h_\delta(z_0))\\
 &\times(h_\delta(\mathsf r_\delta(z_0+\rho e^{\img\varphi}))
          -h_\delta(\mathsf r_\delta z_0))\bigr]
 \,\mathrm d\theta\,\mathrm d\varphi.
 \end{split}
 \label{eq:ordinary-reflected-defect-covariance}
\end{equation}
To compute its mesh limit, write $s:=z_0+\rho e^{\img\theta}$, $t:=z_0+\rho e^{\img\varphi}$, and $\mathsf r:=\mathsf r_{\nu,c}$. The four points $s,z_0,\mathsf r(t),\mathsf r(z_0)$ stay separated. Theorem~\ref{thm:DCKLM-full-plane-input} therefore gives, uniformly in $\theta,\varphi$, the limiting covariance
\begin{equation*}
 -\frac1{\pi^2}\left(
 \log|s-\mathsf r(t)|-\log|s-\mathsf r(z_0)|
 -\log|z_0-\mathsf r(t)|+\log|z_0-\mathsf r(z_0)|\right).
\end{equation*}
For every $u\in\mathsf r(B_\rho(z_0))$, the function $s\mapsto\log|s-u|$ is harmonic on a neighborhood of $B_\rho(z_0)$, and hence
\begin{equation*}
 \frac1{2\pi}\int_0^{2\pi}\log|z_0+\rho e^{\img\theta}-u|\,\mathrm d\theta
 =\log|z_0-u|.
\end{equation*}
The inner average of the covariance is zero. Uniform convergence in \eqref{eq:ordinary-reflected-defect-covariance} now proves
\begin{equation}
 \lim_{\delta\downarrow0}\lim_{N\to\infty}
       \|\xi_{N,\delta,\rho}\|^2=0.
 \label{eq:ordinary-circular-defect-norm}
\end{equation}
This is the ordinary covariance argument of \cite[Lemma~7.3, equations~(140)--(144)]{DCKLM}.

\smallskip
\noindent\emph{Step 4. The conditioned correlation.} Choose the reference sheet to agree with the lift of the test disk, keeping the prescribed lifts of all other observations. The cut is entirely on the other side, so the matrix for the first difference averaged in \eqref{eq:separated-mean-value-defect} is precisely the ordinary matrix in \eqref{eq:circular-observable-matrix}. The remaining paths and both marked vertices give the right vector $\mathbf w_{N,\delta}$ of \eqref{eq:left-right-matrix-vectors}. Proposition~\ref{prop:planar-transfer} at $n=0$, applied to the finite sum over cells, identifies \eqref{eq:separated-mean-value-defect} with the $N\to\infty$ limit of their inner product divided by $\pi_1(1/\delta)^2$. By Corollary~\ref{cor:reflection-vector-norm}, we have
\begin{equation}
 \frac{|\langle \mathbf w_{N,\delta},\xi_{N,\delta,\rho}\rangle|}{\pi_1(1/\delta)^2}
 \leq\frac{\|\mathbf w_{N,\delta}\|}{\pi_1(1/\delta)^2}\,\|\xi_{N,\delta,\rho}\|
 \leq C\|\xi_{N,\delta,\rho}\|.
 \label{eq:reflection-separated-harmonicity}
\end{equation}
In \eqref{eq:reflection-separated-harmonicity}, first let $N\to\infty$ and then $\delta\downarrow0$. Equation~\eqref{eq:ordinary-circular-defect-norm} gives the vanishing of the defect. Locally uniform convergence allows passage to the limit at the center and on the circle, proving \eqref{eq:line-separated-mean-value}.
\end{proof}

\section{Moment bounds and continuity of the signed height}
\label{sec:branch-regularity}

The interpolation in Section~\ref{sec:height-increment-bounds} controls a positive translation distance. To return to the original configuration we need continuity at distance zero. We also need the behavior of the moments near $a,b$ and infinity for the uniqueness argument in Section~\ref{sec:gaussian-correlations}.

At pairwise distinct projected points $a,b,z_1,\ldots,z_k$ with the conventions of Section~\ref{sec:setup}, put
\begin{equation}
 M_\delta^{(k)}(a,b;\widetilde z_1,\ldots,\widetilde z_k)
 :=\E_{\delta,a\leftrightarrow b}\!\left[\prod_{i=1}^kH_\delta(\widetilde z_i)\right]
 \qquad\text{and}\qquad M_\delta^{(0)}(a,b):=1.
 \label{eq:conditional-point-moments}
\end{equation}
We continue the lifts in local charts when taking limits. These are the moments in \eqref{eq:reflection-Wick-limit}.

\subsection{Moments of loops with a fixed positive lower bound on diameter}

The input is Corollary~\ref{cor:conditioned-crossing-moments}, which gives \eqref{eq:conditioned-far-counts} directly under the expectation \eqref{eq:conditioned-height-expectation}. After averaging the loop signs, a term in a product of heights at distinct points can survive only if each contributing loop appears at least twice. A loop contributing at two separated points has a positive lower bound on its diameter, as shown in \eqref{eq:pair-loop-detection}. We therefore bound the number of such loops using the crossing count $N_\delta(U,V)$ of \eqref{eq:medial-crossing-count-definition}. For a compact set $K\subset\mathbb R^2$ and $\rho>0$, let
\begin{equation}
 N_{K,\rho}:=\#\{\ell\in\mathcal L_\delta:\ell\cap K\neq\varnothing,
                         \ \diam(\ell)\geq\rho\}.
 \label{eq:fixed-diameter-loop-count}
\end{equation}

\begin{lemma}
\label{lem:conditioned-fixed-diameter-loops}
For every $\alpha\geq1$ and all sufficiently small $\delta$, we have
\begin{equation}
 \E_{\delta,a\leftrightarrow b}[N_{K,\rho}^{\alpha}]\leq C_{\alpha,K,\rho,a,b}.
 \label{eq:fixed-diameter-loop-moments}
\end{equation}
For fixed $\alpha,K,\rho$, the constant is uniform when $(a,b)$ ranges over a compact set of distinct pairs.
\end{lemma}

\begin{proof}
Choose $s>0$ with $16s<\min\{\rho,|a-b|\}$ and, in this proof only, put
\begin{equation*}
 K':=\bigl(K\cup B_{2s}(a)\cup B_{2s}(b)\bigr)
       \cap\{x:\dist(x,\{a,b\})\geq s\}.
\end{equation*}
Every loop counted by $N_{K,\rho}$ meets $K'$. Indeed, if its point of intersection with $K$ lies in $B_s(a)$, its diameter forces it to leave $B_{2s}(a)$ and hence meet $\partial B_{2s}(a)\subset K'$; the argument at $b$ is identical. Otherwise that point already belongs to $K'$.

Apply the disk cover of Remark~\ref{rem:loop-cover} to $K'$ with $d=s$. Since $K'$ is at distance at least $s$ from $a,b$, all outer disks avoid $B_{s/2}(a)$ and $B_{s/2}(b)$. As $\rho>s$, the $J$ retained centers give
\begin{equation*}
 N_{K,\rho}\leq\sum_{j=1}^J N_\delta(U_j,V_j).
\end{equation*}
By convexity of $x\mapsto x^{\alpha}$ applied to the average of the $J$ counts, and by Corollary~\ref{cor:conditioned-crossing-moments}, we obtain
\begin{equation*}
 \E_{\delta,a\leftrightarrow b}[N_{K,\rho}^{\alpha}]
 \leq J^{\alpha-1}\sum_{j=1}^J\E_{\delta,a\leftrightarrow b}[N_\delta(U_j,V_j)^{\alpha}]
 \leq C_{\alpha,K,\rho,a,b}.
\end{equation*}
The construction works uniformly in a neighborhood of every fixed distinct pair $(a,b)$; a finite cover of a compact set of such pairs gives the final assertion.
\end{proof}

\subsection{Sign averages of products of heights}

Fix $k\geq1$ and distinct $a,b,z_1,\ldots,z_k$. Let $K$ be a closed disk containing these points, and choose $\rho>0$ such that
\begin{equation*}
 4\rho<|a-b|
 \qquad\text{and}\qquad
 4\rho<|z_i-z_j|\quad\forall\,1\leq i<j\leq k.
\end{equation*}
When $k=1$, the second condition is empty.

\begin{lemma}
\label{lem:separated-height-sign-average}
For even $k$, the sign average satisfies
\begin{equation}
 \left|\mathbb E_{\boldsymbol{\epsilon}}\!\left[
       \prod_{i=1}^k H_\delta(\widetilde z_i)\,\middle|\,\omega\right]\right|
 \leq\sum_\pi\prod_{\{i,j\}\in\pi}
       \sum_{\ell\in\mathcal L_\delta}|d_\ell(\widetilde z_i)d_\ell(\widetilde z_j)|,
 \label{eq:point-height-pairing-bound}
\end{equation}
where $\pi$ ranges over all pairings of $\{1,\ldots,k\}$. This inequality remains valid when the sum defining each height is restricted to a subfamily of loops, with the same restriction on its coefficients on the right; the subfamilies may depend on $\omega$ but not on the signs. Consequently, the sign average satisfies
\begin{equation}
 \left|\mathbb E_{\boldsymbol{\epsilon}}\!\left[
       \prod_{i=1}^k H_\delta(\widetilde z_i)\,\middle|\,\omega\right]\right|
 \leq C_k(1+N_{K,\rho})^{k/2}.
 \label{eq:height-sign-average-bound}
\end{equation}
Its second moment under $\phi_\delta[\,\cdot\mid a\leftrightarrow b]$ is uniformly bounded. For odd $k$, the sign average is zero.
\end{lemma}

\begin{proof}
Expand the product using \eqref{eq:odd-loop-height}. A tuple of loop indices has nonzero sign average exactly when every index has even multiplicity. Such a tuple admits at least one pairing, so taking absolute values proves \eqref{eq:point-height-pairing-bound}.

For finite projected points $u,v$, the definition \eqref{eq:signed-loop-coefficient} implies
\begin{equation}
 d_\ell(\widetilde u)d_\ell(\widetilde v)\ne0
 \quad\Longrightarrow\quad
 \begin{cases}
 \ell\cap[a,u]\ne\varnothing,\quad\ell\cap[a,v]\ne\varnothing,\\
 \diam(\ell)\geq\min\{|u-v|,|a-b|\}.
 \end{cases}
 \label{eq:pair-loop-detection}
\end{equation}
Indeed, $u,v\in D_\ell$ and $a,b\notin D_\ell$, so both segments from $a$ cross $\ell$. The bounded side contains either $u,v$ or $a,b$, giving the diameter bound. Each segment $[a,z_i]$ lies in $K$, so every pair sum in \eqref{eq:point-height-pairing-bound} is at most $N_{K,\rho}$. This proves \eqref{eq:height-sign-average-bound}, and Lemma~\ref{lem:conditioned-fixed-diameter-loops} gives the second-moment bound. Odd products have zero sign average by symmetry.
\end{proof}

\subsection{Continuity, branch-point decay, and bounds at infinity}

We now bound the functions $M_\delta^{(k)}$ in \eqref{eq:conditional-point-moments}. The same estimates for products containing $H_\delta(\widetilde y_i)-H_\delta(\widetilde x_i)$ will follow by one finite expansion, rather than by a separate circuit argument. The circuit estimate used here is analogous to \cite[Theorem~4.5 and Section~21]{DCKLM}; the bounds below retain the conditioning $a\leftrightarrow b$ and also treat the branch points.

Fix $k\geq2$ and distinct finite projected points $a,b,z_2,\ldots,z_k$, with their lattice approximations and prescribed lifts as above. Each moving argument of $M_\delta^{(k)}$ remains in the domain of \eqref{eq:conditional-point-moments}; in particular, $z,z'$ avoid $a,b,z_2,\ldots,z_k$. In the continuity assertion, the lifts of $z,z'\in B_r(x)$ belong to the same component of $\mathsf{proj}^{-1}(B_R(x))$; this specifies their relative signs. Constants below are independent of $r$, of the sufficiently small mesh, and of the varying point. They may depend on $k$, the fixed radii, and the fixed-point separations, uniformly on compact families satisfying the stated conditions.

\begin{proposition}[Regularity of height correlations and height differences]
\label{prop:height-correlation-regularity}
The following assertions hold.
\begin{enumerate}
\item If $B_{4R}(x)\cap\{a,b,z_2,\ldots,z_k\}=\varnothing$, $0<r<R/8$, and $\delta\leq r/10$, then we have
\begin{equation}
 \begin{split}
 \bigl|M_\delta^{(k)}(a,b;\widetilde z,\widetilde z_2,\ldots,\widetilde z_k)
 &-M_\delta^{(k)}(a,b;\widetilde z',\widetilde z_2,\ldots,\widetilde z_k)\bigr|\\
 &\leq C(r/R)^c
 \qquad(z,z'\in B_r(x)).
 \end{split}
 \label{eq:point-height-continuity}
\end{equation}
\item If $B_{4R}(a)\cap\{b,z_2,\ldots,z_k\}=\varnothing$, $0<r<R/8$, and $\delta\leq r/10$, then, for $z\in B_r(a)\setminus\{a\}$ and either choice of sign, we have
\begin{equation}
 \bigl|M_\delta^{(k)}(a,b;z^\pm,\widetilde z_2,\ldots,\widetilde z_k)\bigr|
 \leq C(r/R)^c.
 \label{eq:point-height-branch-bound}
\end{equation}
The same assertion holds with $a$ and $b$ interchanged.
\item If $R>2\max\{1,|a|,|b|,|z_2|,\ldots,|z_k|\}$, then we have
\begin{equation}
 \sup_{|z|\geq R}\ \max_{\sigma\in\{+,-\}}
 \bigl|M_\delta^{(k)}(a,b;z^\sigma,\widetilde z_2,\ldots,\widetilde z_k)\bigr|
 \leq C,
 \label{eq:point-height-infinity-bound}
\end{equation}
where the supremum is over $z\in\delta\mathbb Z^{2,\tssquare}$ with $|z|\geq R$.
\end{enumerate}
Each estimate also holds when any fixed factor $H_\delta(\widetilde z_i)$ in \eqref{eq:conditional-point-moments} is replaced by $H_\delta(\widetilde y_i)-H_\delta(\widetilde x_i)$. Here $x_i,y_i\in\delta\mathbb Z^{2,\tssquare}$ are height-face centers with prescribed lifts, and every choice of one projected endpoint per factor satisfies the corresponding separation conditions. No lower bound on $|x_i-y_i|$ is needed. All these expectations vanish for odd $k$.

In particular, take $x_i,y_i\in U_i$, $i\in\{2,\ldots,k\}$, where the $U_i$ are the pairwise separated neighborhoods preceding Proposition~\ref{prop:reflection-height-increment-moment}. Its lifted paths specify $\widetilde x_i,\widetilde y_i$. If $B_{4R}(a)$ avoids $b$ and every $\overline U_i$, the branch-point assertion gives
\begin{equation}
 \left|\E_{\delta,a\leftrightarrow b}\!\left[
 H_\delta(\widetilde z)
 \prod_{i=2}^k\bigl(H_\delta(\widetilde y_i)-H_\delta(\widetilde x_i)\bigr)
 \right]\right|\leq C(r/R)^c
 \qquad(z\in B_r(a)).
 \label{eq:branch-decay}
\end{equation}
If $B_{4R}(x)$ avoids $a,b$ and every $\overline U_i$, its continuity assertion gives
\begin{equation}
 \left|\E_{\delta,a\leftrightarrow b}\!\left[
 (H_\delta(\widetilde z)-H_\delta(\widetilde z'))
 \prod_{i=2}^k\bigl(H_\delta(\widetilde y_i)-H_\delta(\widetilde x_i)\bigr)
 \right]\right|\leq C(r/R)^c
 \qquad(z,z'\in B_r(x)).
 \label{eq:odd-height-holder}
\end{equation}
Both displays have $0<r<R/8$ and $\delta\leq r/10$, and the lifts in \eqref{eq:odd-height-holder} lie on the same component over $B_R(x)$.
\end{proposition}

\begin{proof}
For odd $k$, sign symmetry gives zero. Suppose $k$ is even.

\emph{Step 1. Continuity and branch-point decay.} Put $t:=x$ in (1) and $t:=a$ in (2). Choose a closed disk $K$ containing $a,b,z_2,\ldots,z_k,B_R(t)$, and choose $\rho>0$ with
\begin{gather*}
 4\rho<\min\{|a-b|,\dist(B_R(t),\{z_2,\ldots,z_k\})\}
 \qquad\text{and}\\
 4\rho<|z_i-z_j|\quad\forall\,2\leq i<j\leq k.
\end{gather*}
For each admissible $v\in B_r(t)$ and either lift, \eqref{eq:pair-loop-detection} bounds every pair sum by $N_{K,\rho}$. Summing over pairings gives
\begin{equation*}
 \sup_{v\in B_r(t)}\ \max_{\sigma\in\{+,-\}}
 \left|\mathbb E_{\boldsymbol{\epsilon}}\!\left[
 H_\delta(v^\sigma)\prod_{i=2}^kH_\delta(\widetilde z_i)
 \,\middle|\,\omega\right]\right|
 \leq C_k(1+N_{K,\rho})^{k/2}.
\end{equation*}
The varying difference is the difference of two such expressions; $v=z$ and $v=z'$ are never paired with one another. Define the event
\begin{equation*}
 \mathcal E_t:=\{\exists\text{ a simple open primal circuit }\gamma\subset B_R(t)\setminus B_{2r}(t):
                      B_{2r}(t)\subset\operatorname{int}(\gamma)\}.
\end{equation*}
No medial loop crosses $\gamma$. If $\ell\subset\operatorname{int}(\gamma)$, then $D_\ell=\operatorname{int}(\ell)$, since $b$ lies outside $\gamma$ and no loop separates $a,b$. Hence $d_\ell(\widetilde z_i)=0$ for every $i\geq2$. If $\ell$ lies outside $\gamma$, its coefficient is constant on the chosen lift of $\operatorname{int}(\gamma)$ in the first assertion, and its disk excludes both $a$ and $z$ in the second. Consequently, for every $i\geq2$, we obtain
\begin{align*}
 \1_{\mathcal E_x}\sum_\ell
 |(d_\ell(\widetilde z)-d_\ell(\widetilde z'))d_\ell(\widetilde z_i)|&=0,\\
 \1_{\mathcal E_a}\sum_\ell
 |d_\ell(\widetilde z)d_\ell(\widetilde z_i)|&=0.
\end{align*}
Every pairing contains the varying factor. Therefore the corresponding sign averages vanish on $\mathcal E_x$ and $\mathcal E_a$, respectively. RSW and FKG give
\begin{equation}
 \phi_\delta[\mathcal E_t^{\complement}\mid a\leftrightarrow b]
 \leq\phi_\delta[\mathcal E_t^{\complement}]\leq C(r/R)^{2c}.
 \label{eq:regularity-circuit-failure}
\end{equation}
Using \eqref{eq:conditioned-height-expectation} and Cauchy--Schwarz, we obtain
\begin{align*}
 &\left|\E_{\delta,a\leftrightarrow b}\!\left[
 (H_\delta(\widetilde z)-H_\delta(\widetilde z'))
 \prod_{i=2}^kH_\delta(\widetilde z_i)\right]\right|\\
 &\quad\leq C_k\phi_\delta[\mathcal E_x^{\complement}\mid a\leftrightarrow b]^{1/2}
            \E_{\delta,a\leftrightarrow b}[(1+N_{K,\rho})^k]^{1/2}
 \stackref{\leq}{\substack{\eqref{eq:regularity-circuit-failure}\\\eqref{eq:fixed-diameter-loop-moments}}}
 C(r/R)^c.
\end{align*}
This is \eqref{eq:point-height-continuity}. With $H_\delta(z^\pm)$ in place of the difference and $\mathcal E_a$ in place of $\mathcal E_x$, the same two bounds prove \eqref{eq:point-height-branch-bound}.

\smallskip
\noindent\emph{Step 2. The bound for $|z|\geq R$.} Choose a fixed closed disk $K$ containing the segments $[a,z_i]$, $2\leq i\leq k$, and choose $\rho>0$ such that
\begin{equation*}
 \rho<|a-b|,\qquad \rho<R/2,
 \qquad\text{and}\qquad
 \rho<|z_i-z_j|\quad\forall\,2\leq i<j\leq k.
\end{equation*}
A pair of fixed arguments is controlled by \eqref{eq:pair-loop-detection}. For a pair containing the varying argument, we have $|z-z_i|\geq R-|z_i|>R/2$, and hence
\begin{equation*}
 d_\ell(\widetilde z)d_\ell(\widetilde z_i)\neq0
 \quad\Longrightarrow\quad
 \ell\cap[a,z_i]\neq\varnothing
 \quad\text{and}\quad
 \diam(\ell)\geq\min\{R/2,|a-b|\}>\rho.
\end{equation*}
Thus every pair sum is at most $N_{K,\rho}$, with $K,\rho$ independent of $z$. The pairing bound gives
\begin{equation*}
 \sup_{|z|\geq R}\ \max_{\sigma\in\{+,-\}}
 |M_\delta^{(k)}(a,b;z^\sigma,\widetilde z_2,\ldots,\widetilde z_k)|
 \leq C_k\E_{\delta,a\leftrightarrow b}[(1+N_{K,\rho})^{k/2}]
 \stackref{\leq}{\eqref{eq:fixed-diameter-loop-moments}} C.
\end{equation*}
This proves \eqref{eq:point-height-infinity-bound}.

\smallskip
\noindent\emph{Step 3. Replace fixed heights by height differences.} For this finite expansion only, put $\widetilde v_i^0:=\widetilde x_i$ and $\widetilde v_i^1:=\widetilde y_i$. Multilinearity gives
\begin{equation}
 \E_{\delta,a\leftrightarrow b}\!\left[
 H_\delta(\widetilde z)\prod_{i=2}^k
   \bigl(H_\delta(\widetilde y_i)-H_\delta(\widetilde x_i)\bigr)\right]
 =\sum_{\sigma\in\{0,1\}^{k-1}}
   (-1)^{k-1-\sum_{i=2}^k\sigma_i}
   M_\delta^{(k)}(a,b;\widetilde z,\widetilde v_2^{\sigma_2},\ldots,
                                      \widetilde v_k^{\sigma_k}),
 \label{eq:fixed-height-difference-expansion}
\end{equation}
where the coordinates of $\sigma$ are indexed by $2,\ldots,k$. Each summand selects only one endpoint from each fixed factor. The first two steps therefore apply with constants independent of the within-pair distances $|x_i-y_i|$. Replacing the first height by its difference gives the continuity assertion in the same way. Expanding only the selected factors proves the mixed case. In particular, \eqref{eq:fixed-height-difference-expansion} and \eqref{eq:point-height-branch-bound} prove \eqref{eq:branch-decay}, and \eqref{eq:point-height-continuity} gives \eqref{eq:odd-height-holder}.
\end{proof}

\section{Rotation, compactness, and harmonicity with two branch points}
\label{sec:rotation-harmonicity}

The Gaussian pairing formula in \eqref{eq:reflection-Wick-limit} is harmonic in each height variable away from the other points and the branch points. To characterize the limiting correlations in the same way, we must remove the line-separation hypothesis in \eqref{eq:line-separation-hypothesis}. A disk surrounded by observations need not admit any separating line. We will move two groups of observations in different directions until such a line exists, and use analyticity in each displacement to return to the original positions. Since Proposition~\ref{prop:planar-transfer} moves points along a lattice axis, we first show that rotating all the marked points and paths leaves the limiting correlations unchanged.

\subsection{The curves and the sign-averaged height product}
\label{sec:rotation-observables}

We use $\mathcal M_\delta$ of \eqref{eq:normalized-pair-height-increment}, including the case $k=0$ in which the product equals one. The cut $\Gamma_{a,b}$ imposes $a\leftrightarrow b$, and the paths $\eta_i$ locate the increments. To apply Proposition~\ref{prop:reflection-height-increment-moment}, choose
\begin{equation}
 \eta_i([0,1])\subset U_i\Subset V_i\Subset V_i^+,
 \qquad
 \overline V_i^+\cap\overline V_j^+=\varnothing\ (i\ne j),
 \qquad
 \overline V_i^+\cap\Gamma_{a,b}([0,1])=\varnothing.
 \label{eq:rotation-path-neighborhoods}
\end{equation}
All the indicated gaps, including the distances from the paths to $a,b$, have positive lower bounds independent of $\delta$. A compact family below means a compact set of pairwise distinct finite projected marked points, with curves and neighborhoods chosen continuously in local charts and with these separation bounds preserved. The lifted endpoints are continued in the same charts. The lattice approximations and discretization of disks are those of \eqref{eq:primal-discretization}.

The comparison with a rotated configuration will first discard loops meeting small neighborhoods of $a$ or $b$. For $\omega$ with $a\leftrightarrow b$ and a subfamily $\mathcal L_\delta'\subset\mathcal L_\delta(\omega)$, denote by $Q_{a,b}^{\mathcal L_\delta'}$ the sign average retaining only these loops. With $c_i(\ell)=d_\ell(\widetilde y_i)-d_\ell(\widetilde x_i)$ from \eqref{eq:height-increment-loop-coefficient-definition}, equation \eqref{eq:reflection-loop-expansion} reads
\begin{equation}
 Q_{a,b}^{\mathcal L_\delta'}(\omega)
 :=\sum_{\substack{f:\{1,\ldots,k\}\to\mathcal L_\delta'\\
       |f^{-1}(\ell)|\text{ even for every }\ell}}
       \prod_{i=1}^k c_i(f(i)),
 \qquad\text{and}\qquad
 Q_{a,b}(\omega):=Q_{a,b}^{\mathcal L_\delta(\omega)}(\omega).
 \label{eq:restricted-sign-average}
\end{equation}
For $k=2$ this is $\sum_{\ell\in\mathcal L_\delta'}c_1(\ell)c_2(\ell)$. Taking all loops recovers
\begin{equation}
 \mathcal M_\delta(a,b;\eta_1,\ldots,\eta_k)
 =\frac{\phi_\delta[\1_{\{a\leftrightarrow b\}}Q_{a,b}]}{\pi_1(1/\delta)^2}.
 \label{eq:pair-height-increment-polynomial}
\end{equation}
For ordinary increments, rotation invariance of the height correlations is deduced from that of FK loops in the manuscript in preparation~\cite{ACDHKMX} (see~\cite[Theorem~4.1]{DCKLM}). For $1\leq q<4$, the expansion in~\cite[(174)]{DCKLM} can involve loops surrounding a single endpoint. By~\cite[Lemma~4.5]{ACDHKMX}, discarding those contained in the $\epsilon$-disk about that endpoint changes the correlation by $O(\epsilon^c)$ for some $c>0$ (see~\cite[(175)]{DCKLM}).

At $q=4$, the independent symmetric signs force every selected loop in~\eqref{eq:restricted-sign-average} to occur an even number of times. Every loop in a nonzero summand of \eqref{eq:restricted-sign-average} meets at least two distinct path neighborhoods. Thus for $k\ge2$ its diameter is at least $\min_{i\ne j}\dist(U_i,U_j)>0$. Smaller loops therefore drop out of $Q_{a,b}$ exactly. Their effect on the event $a\leftrightarrow b$ in~\eqref{eq:pair-height-increment-polynomial} is treated separately in Subsection~\ref{sec:rotation-localization}.

For $N_i$ as in \eqref{eq:individual-loop-crossing-counts}, equations \eqref{eq:reflection-orientation-bound} and \eqref{eq:conditioned-far-counts} give
\begin{equation}
 |Q_{a,b}^{\mathcal L_\delta'}|\leq\prod_{i=1}^kN_i
 \qquad\text{and}\qquad
 \phi_\delta[|Q_{a,b}^{\mathcal L_\delta'}|^{\alpha}\mid a\leftrightarrow b]\leq C_{\alpha},
 \quad \alpha\in[1,\infty).
 \label{eq:pair-polynomial-moments}
\end{equation}
uniformly even when $\mathcal L_\delta'$ depends on $\omega$.

\subsection{Coupling the original and rotated lattices}
\label{sec:rotation-coupling}

The sign average in \eqref{eq:restricted-sign-average} distinguishes individual loops, while the connection of two disks depends on how the loops surround one another. We need to compare both quantities in a single coupling. The rotation theorem of \cite{Rotations} gives a nearby loop of the same type for each loop in a fixed window. To obtain a bijection preserving containment, we shall find a point inside each large loop which distinguishes it from all the others.

Fix a rotation $I$, $0<r<R/8$ and $0<\epsilon<r$. We couple ordinary FK configurations $\omega,\omega'$ on $\delta\mathbb Z^2$ and $I^{-1}(\delta\mathbb Z^2)$, respectively. Thus the coupling $\mathbb P_\delta$ satisfies
\begin{equation}
 \mathbb P_\delta[\omega\in A]=\mathbb P_\delta[I\omega'\in A]=\phi_\delta[A]
 \qquad\text{for every measurable }A.
 \label{eq:rotation-coupling-marginals}
\end{equation}
A loop has primal or dual type according to the cluster on its inner side. Orient it with the primal region on its right. For loops of the same type, put
\begin{equation}
 d_{\rm loop}(\ell,\ell'):=\inf_{\theta}\sup_{t\in\mathbb S^1}|\ell(t)-\ell'(\theta(t))|,
 \label{eq:oriented-loop-distance}
\end{equation}
where $\theta$ ranges over orientation-preserving homeomorphisms of the circle.

Even if both disks lie in $B_r$, a cluster joining them may leave the window where we compare the loops. To keep its entire boundary in that window, let
\begin{equation}
 \begin{split}
 \mathcal E_\delta(r,R):=\bigl\{&\text{in both configurations, every primal or dual cluster region}\\
 &\text{meeting }B_{2r}\text{ is contained in }B_{R/2}\bigr\}.
 \end{split}
 \label{eq:rotation-cluster-containment-event}
\end{equation}
Its failure requires a primal or dual arm from $B_{2r}$ to distance $R/2$ up to a mesh error. By \eqref{eq:closed-cluster-regions} and the circuit bound in successive fixed-ratio annuli, $\mathbb P_\delta[\mathcal E_\delta(r,R)^{\complement}]\leq C(r/R)^c$ for all sufficiently small $\delta$.

\begin{lemma}[Matching the boundary loops]
\label{lem:quantitative-loop-coupling}
There are couplings satisfying \eqref{eq:rotation-coupling-marginals}, deterministic errors $\tau_\delta>0$ and events $\mathcal G_\delta$ with
\begin{equation}
 \lim_{\delta\downarrow0}\tau_\delta=0,\qquad
 \lim_{\delta\downarrow0}\mathbb P_\delta[\mathcal G_\delta^{\complement}]=0,\qquad
 \limsup_{\delta\downarrow0}\mathbb P_\delta[\mathcal E_\delta(r,R)^{\complement}]\leq C(r/R)^c.
 \label{eq:quantitative-loop-coupling-error}
\end{equation}
On $\mathcal G_\delta$ there is a type-preserving bijection $\mathfrak b$ between finite families of loops, including on each side every loop contained in $B_R$ of diameter at least $\epsilon/2$. It satisfies
\begin{gather}
 d_{\rm loop}(\ell,\mathfrak b(\ell))<\tau_\delta,\notag\\
 \operatorname{int}(\ell_1)\subsetneq\operatorname{int}(\ell_2)
 \quad\Longleftrightarrow\quad
 \operatorname{int}(\mathfrak b(\ell_1))\subsetneq\operatorname{int}(\mathfrak b(\ell_2)).
 \label{eq:rotation-loop-matching}
\end{gather}
In particular, if $\dist(\ell,P)>2\tau_\delta$ for a finite set $P$, the paired loops are homotopic in $\mathbb C\setminus P$ with their prescribed orientations.
\end{lemma}

\begin{proof}
By \cite[Theorem~1.2 and (1)--(2)]{Rotations}, at criticality for $1\leq q\leq4$ the two full-plane laws admit a coupling in which, except with probability at most $C\delta^c$, every loop contained in $B_{1/(C\delta^c)}$ has a loop of the same type in the other configuration within uniform distance $C\delta^c$ after reparametrization, in both directions. The parametrizations may reverse orientation. Here $q=4$, the rotation is $I^{-1}$ and the local smoothing in Section~\ref{sec:cluster-regions} changes distances by at most $C\delta$. Choose $0<\beta<\min(c,1)$ and $\tau_\delta:=\delta^\beta$. Let $\mathcal A_\delta$ be the event that this two-sided approximation holds in $B_R$ with error strictly less than $\tau_\delta$.

For either configuration $\sigma$, consider all loops in $B_{2R}$ of diameter at least $\epsilon/4$. Let $W_\delta(\sigma)$ be the event that for each such $\ell$ there exists a point $z_\ell$ at distance greater than $4\tau_\delta$ from all these loops such that, for every loop $m$ in this family,
\begin{equation}
 z_\ell\in\operatorname{int}(m)
 \quad\Longleftrightarrow\quad
 \operatorname{int}(\ell)\subseteq\operatorname{int}(m).
 \label{eq:rotation-interior-points}
\end{equation}
Set $\mathcal G_\delta:=\mathcal A_\delta\cap W_\delta(\omega)\cap W_\delta(\omega')$.

\emph{Why these points suffice.} Keep every pair supplied by the distance and type conditions of $\mathcal A_\delta$ for which at least one member lies in $B_R$ and has diameter at least $\epsilon/2$. Both members then lie in the larger families above. Two candidates for the same partner would be within $2\tau_\delta$ of one another after reparametrization. The straight-line deformation between them would avoid every $z_\ell$ of their configuration, so the candidates would enclose exactly the same points. By \eqref{eq:rotation-interior-points} distinct loops cannot do so. This proves uniqueness in both directions.

For each pair choose parametrizations within $\tau_\delta$. The deformation
\begin{equation}
 (s,t)\longmapsto(1-s)\ell(t)+s\mathfrak b(\ell)(t),
 \qquad (s,t)\in[0,1]\times\mathbb S^1,
 \label{eq:close-loop-homotopy}
\end{equation}
preserves the winding number about every $z_m$ of the first configuration. At $z_\ell$ the winding number is nonzero, so equality of types forces the chosen parametrizations to agree in orientation. For two loops, the locations of their two points relative to both loops distinguish disjoint interiors from either order of nesting. This proves \eqref{eq:rotation-loop-matching} and the assertion about $P$.

\begin{figure}[!htb]
\centering
\begin{tikzpicture}[x=.94cm,y=.94cm,line cap=round,line join=round,font=\small]
 \definecolor{matblue}{HTML}{244F88}
 \definecolor{matgreen}{HTML}{00705B}
 \definecolor{matred}{HTML}{A24D23}
 \tikzset{orig/.style={draw=matblue,line width=1pt},mate/.style={draw=matred,dashed,line width=.95pt},circ/.style={draw=matgreen,line width=1pt}}
 \draw[orig] (0,0) ellipse (2.6 and 1.11);
 \draw[mate] (-.07,.08) ellipse (2.56 and 1.12);
 \draw[orig] (1.03,0) ellipse (.91 and .69);
 \draw[mate] (1.13,-.06) ellipse (.92 and .67);
 \foreach \x/\n in {-1.24/\ell,1.04/m}{
  \fill[matgreen!13] (\x,0) circle (.24);
  \draw[circ] (\x,0) circle (.29);
  \fill[matgreen] (\x,0) circle (1.7pt);
  \node[below] at (\x,-.26) {$z_{\n}$};
 }
 \node[matblue] at (-2.85,0) {$\ell$};
 \node[matblue] at (-.13,0) {$m$};
 \node[matred] at (1.90,1.09) {$\ell'$};
 \node[matred] at (1.62,.13) {$m'$};
 \begin{scope}[shift={(6.55,0)}]
  \fill[black!6] (-2.26,-1.18) -- (-1.2,-1.18) -- (-1.48,-.65) -- (-1.23,.05) -- (-1.55,.51) -- (-1.36,1.18) -- (-2.26,1.18) -- cycle;
  \draw[black!38] (-2.26,-1.18) rectangle (2.60,1.18);
  \draw[orig] (-1.2,-1.18) -- (-1.48,-.65) -- (-1.23,.05) -- (-1.55,.51) -- (-1.36,1.18);
  \node[matblue] at (-1.89,.26) {$\Gamma$};
  \draw[circ] (-1.73,-.22) -- (-1.23,-.88) -- (.19,-.85) -- (.66,-.24) -- (.39,.78) -- (-.67,.94) -- (-1.59,.58) -- cycle;
  \fill[matgreen!13] (-.65,0) circle (.15);
  \draw[circ] (-.65,0) circle (.25);
  \fill[matgreen] (-.65,0) circle (1.7pt);
  \draw[circ] (-.4,0)--(-.16,.09)--(.06,-.1)--(.58,.1);
  \draw[thin] (-.65,-.05)--(-.08,-.46)--(1,-.46);
  \node[right] at (1,-.46) {$z_\ell$};
  \node[right] at (.81,.39) {\footnotesize unexplored};
 \end{scope}
\end{tikzpicture}
\caption{Left, the solid and dashed loops enclose the same test points. Both outer loops enclose $z_\ell$ and $z_m$, while only $z_m$ lies inside the inner pair. Right, the large green circuit meets the crossing $\Gamma$. Following the green connection from the small circuit up to its first hit of $\Gamma$ uses only edges on the unexplored side.}
\label{fig:rotation-test-points}
\end{figure}
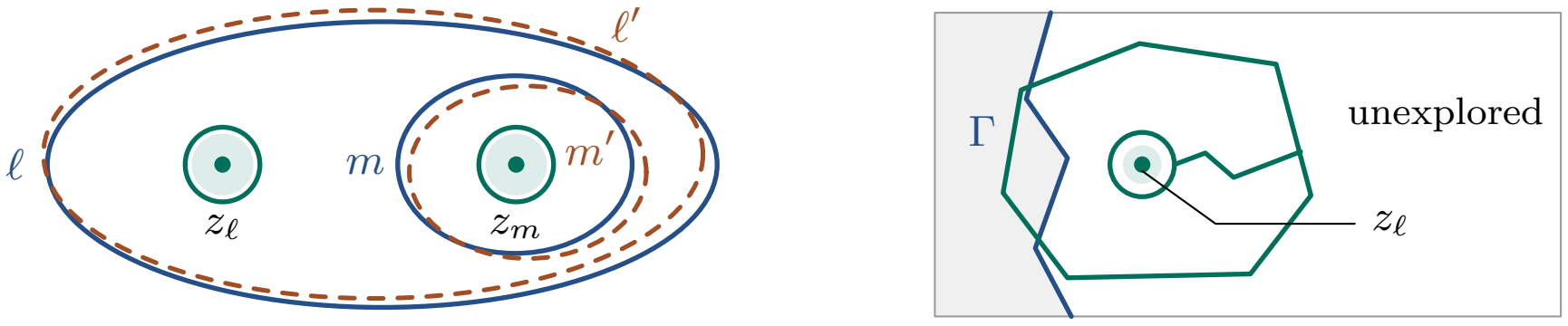

\emph{Finding the points.} Let $h:=\epsilon/100$ and $r_*:=\sqrt{h\tau_\delta}$. The cluster bordering $\ell$ on its inner side has diameter at least $\epsilon/4-O(\delta)$ by \eqref{eq:closed-cluster-regions}. Suppose it contains a circuit of diameter less than $\epsilon/4$ surrounding a disk of radius $r_*$. Its center works as $z_\ell$. Indeed the circuit and the inner side of $\ell$ lie in the same component of the complement of all medial loops. No loop of diameter at least $\epsilon/4$ fits inside the circuit. Each such loop therefore either encloses the entire circuit or misses its closed interior, proving \eqref{eq:rotation-interior-points} with distance at least $r_*$.

We need the circuit to be small as well as joined to this particular cluster. We give the local argument of \cite[Lemma~3.10]{Rotations}. The cluster crosses the short direction of one of $O((1+R/h)^2)$ rectangles of size $4h$ by $h$, aligned with its lattice. Indeed, around a grid point of spacing $h$ nearest a cluster vertex, follow the cluster from the box of radius $h$ to the boundary of the box of radius $2h$ and use the side it reaches. Round to lattice lines. In each rectangle explore successive leftmost vertex-disjoint open crossings, taking the short direction vertical. Use the dual lattice for a dual cluster. After each crossing search strictly to its right. This finds a crossing of each crossing cluster, since any crossing disjoint from the leftmost one lies to its right. The event that a given crossing $\Gamma$ is the leftmost available one is determined by the edges on it and to its left. Any competing crossing entering the region to its left would give a leftward detour between two points of $\Gamma$ or between $\Gamma$ and the horizontal sides.

Fix a rectangle and an index $j$. On the event that the $j$th crossing exists, stop the exploration when it finds this crossing $\Gamma$. For this estimate condition only on the searches up to $\Gamma$, leaving all later crossings and the circuit trials for every other index unrevealed.

In the middle third of the rectangle choose levels spaced $60r_*$ apart. At each level move right from the rightmost intersection with $\Gamma$ until the distance to $\Gamma$ is $4r_*$, continuing beyond the rectangle if necessary. In the box of radius $20r_*$ about this center, let $U$ be the component on the unexplored side containing the center after removing $\Gamma$. Include the edges from $U$ to $\Gamma$ when testing for a connection. We ask for an open circuit around the center in the square annulus of radii $r_*,2r_*$ in $U$, joined to $\Gamma$ by an open path in $U$ up to its first hit of $\Gamma$ (Figure~\ref{fig:rotation-test-points}). The inner square of radius $2r_*$ lies in $U$ since $2\sqrt2\,r_*<4r_*$.

Under free boundary conditions in the full box, RSW and FKG give probability at least $c_*>0$ for two open circuits around the center in the annuli of radii $r_*,2r_*$ and $8r_*,16r_*$, joined inside the box. The outer circuit meets $\Gamma$, which visits the disk of radius $8r_*$ and has both ends outside the box. Following the connection and then the outer circuit up to the first hit of $\Gamma$ gives the event in $U$. Under the free law, revealing the complement of this subgraph in the box can induce identifications only among vertices of $\Gamma$. In the exploration all these vertices are already wired together. By monotonicity in the boundary partition, the conditional probability of the increasing event in $U$ is therefore at least $c_*$.

For this fixed crossing the boxes at different levels are disjoint. The same bound holds after revealing the earlier trials for this crossing, since the vertices of $\Gamma$ remain wired. There are at least $ch/r_*$ levels. After averaging over the exploration, the probability that the $j$th crossing exists and all its trials fail is at most $(1-c_*)^{ch/r_*}$. Summing over at most $Ch/\delta$ indices, we bound the probability that some selected crossing has no such circuit by
\begin{equation*}
 C(h/\delta)\exp(-ch/r_*).
\end{equation*}
This tends to zero since $r_*=\sqrt{h}\,\delta^{\beta/2}$. The inner circuit has diameter at most $4\sqrt2\,r_*+O(\delta)<\epsilon/4$ for small $\delta$, and $r_*>4\tau_\delta$. Apply the argument to primal and dual crossings in each marginal and sum over the rectangles. This proves the assertion about $\mathcal G_\delta$.
\end{proof}

In particular, the probability that either event fails satisfies
\begin{equation}
 \lim_{R\uparrow\infty}\lim_{\epsilon\downarrow0}\limsup_{\delta\downarrow0}
 \mathbb P_\delta[(\mathcal G_\delta\cap\mathcal E_\delta(r,R))^{\complement}]=0
 \qquad(r,I\text{ fixed}).
 \label{eq:rotation-limit-order}
\end{equation}

Fix $a,b$ such that $B_{2\eta}(a)$ and $B_{2\eta}(b)$ are disjoint and contained in $B_r$. In either configuration $\sigma$, write $E_\rho(\sigma)$ for the event that $B_\rho(a)$ and $B_\rho(b)$ are connected, with the discretization \eqref{eq:primal-discretization}. A small displacement of a cluster may change this event for a particular radius. We average over $\eta\leq\rho\leq2\eta$ to bound the error by the displacement.

\begin{lemma}[Disk connections under the same coupling]
\label{lem:joint-loop-connection-comparison}
For sufficiently small $\epsilon$ and then $\delta$, set
\begin{equation*}
 t:=2\epsilon+2\tau_\delta+C_0\delta<\eta,
\end{equation*}
where $C_0$ is a sufficiently large absolute constant. On $\mathcal G_\delta\cap\mathcal E_\delta(r,R)$, for $\eta\leq\rho\leq2\eta$, we have
\begin{equation}
 \1_{E_{\rho-t}(\omega)}
 \leq\1_{E_\rho(\omega')}
 \leq\1_{E_{\rho+t}(\omega)}.
 \label{eq:matched-cluster-sandwich}
\end{equation}
For any functions $F=F(\omega)$ and $F'=F'(\omega')$ bounded in absolute value by $M$, the average over the radius satisfies
\begin{align}
 &\frac1\eta\int_\eta^{2\eta}
 \mathbb E_{\mathbb P_\delta}
 \left[|F\1_{E_\rho(\omega)}-F'\1_{E_\rho(\omega')}|\right]d\rho\notag\\
 &\quad\leq
 \mathbb E_{\mathbb P_\delta}
 [|F-F'|\1_{\mathcal G_\delta\cap\mathcal E_\delta(r,R)}]
 +\frac{2Mt}{\eta}
 +2M\mathbb P_\delta[(\mathcal G_\delta\cap\mathcal E_\delta(r,R))^{\complement}].
 \label{eq:joint-radius-average-bound}
\end{align}
\end{lemma}

\begin{proof}
On $\mathcal G_\delta\cap\mathcal E_\delta(r,R)$ consider a primal cluster joining the disks at radius $\rho$ or $\rho-t$ in either configuration. Its region lies in $B_{R/2}$ and its outer loop has diameter greater than $2\epsilon$ by the separation of the disks. The matched outer loop bounds a primal region in $B_R$.

The holes of a region are bounded by the maximal loops strictly inside its outer loop. Retain a hole whenever its boundary or its partner has diameter at least $\epsilon$. A hole whose boundary has no partner is smaller than $\epsilon/2$ and is discarded. The retained holes correspond exactly. Indeed, the partner of such a boundary has diameter at least $\epsilon-2\tau_\delta>\epsilon/2$. Any loop intervening between it and the matched outer loop would also have diameter greater than $\epsilon/2$, hence would be matched, contradicting \eqref{eq:rotation-loop-matching}. This explains the use of the smaller cutoff in Lemma~\ref{lem:quantitative-loop-coupling}.

Fill each remaining hole by adjoining its interior to the region. This changes each region by at most $\epsilon$ in Hausdorff distance, since every added point is within $\epsilon$ of the boundary. A point farther than $\tau_\delta$ from all retained boundaries, including the outer one, belongs to both filled regions or to neither by \eqref{eq:close-loop-homotopy}. Any other point in one is within $2\tau_\delta$ of a boundary of the other. Undoing both fillings gives Hausdorff distance at most $2\epsilon+2\tau_\delta$ between the original regions.

By \eqref{eq:closed-cluster-regions} and \eqref{eq:primal-discretization}, the unions of closed mesh squares centered at vertices of the two clusters are therefore at Hausdorff distance at most $t$. On $E_{\rho-t}(\omega)$ take a point $u$ of the first union in $B_{\rho-t}(a)$. The second union contains $u'$ with
\begin{equation*}
 |u'-a|\leq |u'-u|+|u-a|\leq t+(\rho-t)=\rho.
\end{equation*}
The same matched cluster meets the disk at $b$ in this sense, giving $E_\rho(\omega')$. Interchanging the configurations and starting at radius $\rho$ gives the second inequality in \eqref{eq:matched-cluster-sandwich}.

Finally $\rho\mapsto\1_{E_\rho(\omega)}$ is increasing, so
\begin{equation*}
 \int_\eta^{2\eta}
 (\1_{E_{\rho+t}(\omega)}-\1_{E_{\rho-t}(\omega)})\,d\rho\leq2t.
\end{equation*}
Bound the integrand in \eqref{eq:joint-radius-average-bound} by $|F-F'|$ plus $M$ times this difference of indicators on the good event, and by $2M$ on its complement.
\end{proof}

\subsection{Removing endpoint neighborhoods and rotating the moments}
\label{sec:rotation-localization}

The coupling of Lemma~\ref{lem:quantitative-loop-coupling} compares the two unconditioned laws. An error tending to zero under these laws may be much larger than $\phi_\delta[a\leftrightarrow b]$. We therefore use Proposition~\ref{prop:proved-exterior-replacement} to replace the connection by one between disks of fixed radius. Its application requires a bounded observable determined away from $a,b$.

Choose disjoint disks $B_R(a_0),B_R(b_0)$ avoiding all the paths $\eta_i$. Take $0<r<R/8$, with $a\in B_{r/4}(a_0)$ and $b\in B_{r/4}(b_0)$. Keeping the centers $a_0,b_0$ fixed will allow us to move the branch points in Subsection~\ref{sec:rotation-endpoint-continuity}. On every configuration retain the loops
\begin{equation}
 \begin{split}
 \mathcal L_\delta^{(r)}:=\{\ell\in\mathcal L_\delta(\omega):
 &\ \ell\cap(B_r(a_0)\cup B_r(b_0))=\varnothing,\\
 &\ a_0,b_0\text{ lie on the same side of }\ell\}.
 \end{split}
 \label{eq:endpoint-deleted-loop-sum}
\end{equation}
Each retained loop has a side free of both branch points, so its coefficients in \eqref{eq:restricted-sign-average} are defined even off $\{a\leftrightarrow b\}$. Write $Q^{(r)}:=Q_{a,b}^{\mathcal L_\delta^{(r)}}$. As $a,b$ vary in the smaller disks, continue the lifts of the fixed paths. The two lifts of the branch-free side contain the same marked endpoints throughout, up to exchanging their labels. This exchange changes all coefficients of the loop by a common sign, which cancels in \eqref{eq:restricted-sign-average}. Hence $Q^{(r)}$ is the same function of the configuration for all these $a,b$. For $\delta\leq r/C$ it is measurable outside $B_{r/2}(a_0)\cup B_{r/2}(b_0)$. Indeed, the local resolutions of Subsection~\ref{sec:cluster-regions} allow us to trace a loop until it closes or hits a deleted disk, in which case we discard it.

On $\{a\leftrightarrow b\}$ no loop separates $a$ from $b$. Suppose also that for each $v\in\{a_0,b_0\}$ an open primal circuit surrounds $B_{2r}(v)$ in $B_R(v)\setminus B_{2r}(v)$. Every contributing loop meets a path outside $B_R(v)$, so it cannot enter $B_r(v)$ across the circuit. Thus $Q_{a,b}=Q^{(r)}$. By FKG and the annular circuit estimate the conditional probability that either circuit is missing is at most $C(r/R)^c$. Cauchy--Schwarz and \eqref{eq:pair-polynomial-moments} give, after decreasing $c$,
\begin{equation*}
 \phi_\delta[|Q_{a,b}-Q^{(r)}|\mid a\leftrightarrow b]\leq C(r/R)^c.
\end{equation*}
For $M\geq1$ set $F_{r,M}:=\max\{-M,\min\{M,Q^{(r)}\}\}$. Since $|Q^{(r)}-F_{r,M}|\leq |Q^{(r)}|^2/M$, the same second moment bounds the conditional truncation error by $C/M$.

Put $E_\rho:=\{B_\rho(a)\leftrightarrow B_\rho(b)\}$. The function $F_{r,M}$ is measurable outside $B_{r/4}(a)\cup B_{r/4}(b)$. Applying Proposition~\ref{prop:proved-exterior-replacement} there and using \eqref{eq:pair-height-increment-polynomial} and \eqref{eq:two-point-one-arm-comparison}, we obtain, for $\delta\leq\rho\leq r/C$,
\begin{equation}
 \left|\mathcal M_\delta-
 \frac{\varepsilon_\delta(\rho)^2}{\pi_1(1/\delta)^2}
 \phi_\delta[\1_{E_\rho}F_{r,M}]\right|
 \leq C\bigl((r/R)^c+M^{-1}+M(\rho/r)^c\bigr).
 \label{eq:pair-disk-approximation}
\end{equation}
Once $0<2\eta\leq r/C$ is fixed, Proposition~\ref{prop:uniform-circuit-onearm} and fixed-ratio arm extension give
\begin{equation}
 \sup_{\rho\in[\eta,2\eta]}
 \frac{\varepsilon_\delta(\rho)^2}{\pi_1(1/\delta)^2}\leq C_\eta,
 \qquad \delta\leq\eta.
 \label{eq:fixed-radius-normalization}
\end{equation}

Even arbitrarily close loops can lie on opposite sides of the cutoff in \eqref{eq:endpoint-deleted-loop-sum}. We therefore average over the deletion radius and set
\begin{equation}
 \overline F_{r,M}:=\frac1r\int_r^{2r}F_{u,M}\,\mathrm du.
 \label{eq:averaged-exterior-loop-function}
\end{equation}
Indeed, if $d_{\rm loop}(\ell,\ell')\leq t$ and $P_0:=\{a_0,b_0\}$, the distances to $P_0$ differ by at most $t$. The distance tests can disagree only for radii between these two distances, so
\begin{equation}
 \int_r^{2r}
 \big|\1_{\{\dist(\ell,P_0)>u\}}-
       \1_{\{\dist(\ell',P_0)>u\}}\big|\,\mathrm du\leq t.
 \label{eq:averaged-loop-cutoff-bound}
\end{equation}
Averaging \eqref{eq:pair-disk-approximation} in $u$ gives the same estimate for $\overline F_{r,M}$.

\begin{proposition}[Rotation of normalized height-increment moments]
\label{prop:reflection-rotation}
For every fixed planar rotation $I$, we have
\begin{equation}
 \lim_{\delta\downarrow0}
 \bigl(\mathcal M_\delta(a,b;\eta_1,\ldots,\eta_k)
 -\mathcal M_\delta(Ia,Ib;I\eta_1,\ldots,I\eta_k)\bigr)=0.
 \label{eq:rotated-increment-moments}
\end{equation}
The convergence is uniform on compact families satisfying \eqref{eq:rotation-path-neighborhoods}. Here $I\eta_i:=I\circ\eta_i$, and the lifted endpoints are transported by the induced identification of the covers. We round the rotated points to nearest lattice sites of the required type. The continuity estimates below allow arbitrary convergent approximations.
\end{proposition}

\begin{proof}
Use the two lattices of \eqref{eq:rotation-coupling-marginals} in the same plane, taking $a_0,b_0$ to be the positions on the first lattice. On the second lattice the corresponding points differ by $O(\delta)$, as do the projected height endpoints. Apply \eqref{eq:pair-disk-approximation} with \eqref{eq:averaged-exterior-loop-function} in each marginal and average $\rho$ over $[\eta,2\eta]$. The factor in \eqref{eq:fixed-radius-normalization} is common to both laws by \eqref{eq:canonical-epsilon}, since the lattice and the disk rotate together. The total error is bounded by
\begin{equation}
 C\bigl((r/R)^c+M^{-1}+M(\eta/r)^c\bigr).
 \label{eq:rotation-replacement-error}
\end{equation}

\emph{Comparison of the loop sums.} Take $B_{r_0}(0)$ containing all the paths and endpoint disks in its interior. Use Lemmas~\ref{lem:quantitative-loop-coupling} and~\ref{lem:joint-loop-connection-comparison} with $R_0>8r_0$ and write $A_\delta:=\mathcal G_\delta\cap\mathcal E_\delta(r_0,R_0)$. For $k=0$ we have $\overline F_{r,M}=1$, and for odd $k$ both moments vanish. For even $k\geq2$ fix $0<d<\min_{i\ne j}\dist(U_i,U_j)$ and take $\epsilon<d/4$. Every contributing loop meets $B_{r_0}(0)$ and has diameter at least $d$ by \eqref{eq:restricted-sign-average}. On $A_\delta$ it therefore has a partner. Write $Z$ for the total number, in the two configurations, of loops of diameter at least $d$ meeting $B_{r_0}(0)$. Remark~\ref{rem:loop-cover} and \eqref{eq:buffered-FK-interface-moment} give $\mathbb E_{\mathbb P_\delta}[Z]\leq C$ for fixed $r_0,d$.

To compare the coefficients we need the deformation between matched loops to avoid the marks $P:=\{a_0,b_0,x_1,y_1,\ldots,x_k,y_k\}$. Put $s_\delta:=4\tau_\delta+C_0\delta$, with $C_0$ large enough to cover rounding. The probability that a loop counted by $Z$ enters $B_{s_\delta}(v)$ for some $v\in P$ is at most $C(s_\delta/d)^c$. Indeed, such a loop must leave $B_{d/4}(v)$, which precludes an open primal circuit surrounding $B_{2s_\delta}(v)$ in the intervening annulus. Apply the annular circuit estimate at each mark in both marginals.

Outside this exceptional event, move each rounded mark to the corresponding point of $P$ by an isotopy supported in disjoint disks of radius $O(\delta)$ around the marks. With $C_0$ sufficiently large, these disks miss the contributing loops, their partners and the deformation between them. Lifting the isotopy identifies the two covers with the prescribed continuation of the marked lifts. On $A_\delta$ with this identification, the deformation \eqref{eq:close-loop-homotopy} preserves the nonseparation condition and, for nonseparating loops, the membership of lifted endpoints in the two lifted disks, up to exchanging the disks. For the latter assertion, the winding number of a lifted boundary around a lifted endpoint, in the sphere punctured at the branch point over $a$, is unchanged during the deformation. Consequently each relevant pair satisfies
\begin{equation*}
 c'_i(\mathfrak b(\ell))=\sigma_\ell c_i(\ell)
 \quad\text{for all }i,\qquad \sigma_\ell\in\{-1,1\}.
\end{equation*}
The sign cancels by even multiplicity in \eqref{eq:restricted-sign-average}. Thus the clipped sums coincide except possibly on a set of deletion radii of length at most $Z\tau_\delta$ by \eqref{eq:averaged-loop-cutoff-bound}. On this set and on the exceptional event their difference is at most $2M$. It follows that
\begin{equation}
 \mathbb E_{\mathbb P_\delta}\!\left[
 \1_{A_\delta}|\overline F_{r,M}(\omega)-\overline F'_{r,M}(\omega')|\right]
 \leq CM\bigl(\tau_\delta/r+(s_\delta/d)^c\bigr).
 \label{eq:averaged-loop-comparison}
\end{equation}

\emph{Comparison of the disk events.} Lemma~\ref{lem:joint-loop-connection-comparison} applies to the same matching. Increasing the constant in $t=2\epsilon+2\tau_\delta+C_0\delta$ allows for the displacement of the disk centers by rounding. By \eqref{eq:fixed-radius-normalization}, \eqref{eq:joint-radius-average-bound} and \eqref{eq:averaged-loop-comparison}, the difference of the two averaged expressions in \eqref{eq:pair-disk-approximation} is bounded by
\begin{equation*}
 C_\eta M\left(\tau_\delta/r+(s_\delta/d)^c+t/\eta+
 \mathbb P_\delta[A_\delta^{\complement}]\right),
\end{equation*}
with the first two terms omitted for $k=0$. For fixed $r,M,\eta$, this tends to zero as we take $\delta\downarrow0$, then $\epsilon\downarrow0$ and $R_0\uparrow\infty$, by \eqref{eq:quantitative-loop-coupling-error}. The limsup of the absolute difference in \eqref{eq:rotated-increment-moments} is therefore bounded by \eqref{eq:rotation-replacement-error}. Choosing $r/R$ small, then $M$ large, then $\eta/r$ small proves the claim. All choices are uniform on the indicated compact families.
\end{proof}

\subsection{Continuity in the branch points}
\label{sec:rotation-endpoint-continuity}

The translations used below may move one or both branch points. To return to the original configuration we need continuity in these variables as well as in the height endpoints.

\begin{lemma}
\label{lem:reflection-endpoint-continuity}
On compact families satisfying \eqref{eq:rotation-path-neighborhoods}, keep the projected paths $\eta_i$ fixed and continue their lifts as $a,b$ vary locally. Then we have
\begin{equation}
 \lim_{h\downarrow0}\limsup_{\delta\downarrow0}
 \sup_{|a-a'|\vee|b-b'|\leq h}
 |\mathcal M_\delta(a,b;\eta_1,\ldots,\eta_k)
 -\mathcal M_\delta(a',b';\eta_1,\ldots,\eta_k)|=0.
 \label{eq:branch-coordinate-equicontinuity}
\end{equation}
The functions are precompact for locally uniform convergence in all marked-point coordinates. This includes $k=0$, when the function is $\phi_\delta[a\leftrightarrow b]/\pi_1(1/\delta)^2$.
\end{lemma}

\begin{proof}
Choose $a,a'\in B_{r/4}(a_0)$ and $b,b'\in B_{r/4}(b_0)$ as in \eqref{eq:endpoint-deleted-loop-sum}. The two approximations \eqref{eq:pair-disk-approximation} use the same $F_{r,M}$ and the same factor $\varepsilon_\delta(\rho)$. Only the disk event changes. For lattice centers with displacements at most $h<\eta/4$, write $E'_\rho$ for the event with centers $a',b'$. Disk inclusion gives $E_{\rho-h}\subset E'_\rho\subset E_{\rho+h}$. Since $\1_{E_\rho}$ increases from zero to one at most once, we obtain
\begin{equation*}
 \int_\eta^{2\eta}|\1_{E_\rho}-\1_{E'_\rho}|\,\mathrm d\rho
 \leq\int_\eta^{2\eta}(\1_{E_{\rho+h}}-\1_{E_{\rho-h}})\,\mathrm d\rho\leq 2h.
\end{equation*}
Rounding the centers replaces $h$ by $h+C\delta$. Averaging \eqref{eq:pair-disk-approximation} over $[\eta,2\eta]$ and using \eqref{eq:fixed-radius-normalization}, we bound the difference in \eqref{eq:branch-coordinate-equicontinuity} by
\begin{equation*}
 C\bigl((r/R)^c+M^{-1}+M(\eta/r)^c\bigr)+2C_\eta M(h+C\delta)/\eta.
\end{equation*}
First let $\delta\downarrow0$ and $h\downarrow0$, then make the first three terms small as in the proof of Proposition~\ref{prop:reflection-rotation}. A finite cover gives uniformity on compact families. For the height endpoints use \eqref{eq:odd-height-holder} and \eqref{eq:two-point-one-arm-comparison}. These continuity estimates allow any convergent mesh approximations in \eqref{eq:rotated-increment-moments}. The uniform bound from \eqref{eq:pair-polynomial-moments} and the Arzel\`a--Ascoli theorem now give precompactness, using continuous interpolations whose errors tend locally uniformly to zero.
\end{proof}

\subsection{Harmonicity by translation and spectral interpolation}
\label{sec:rotation-global-harmonicity}

We can now use Proposition~\ref{prop:separated-harmonicity-analyticity} in any direction. Rotation permits a different choice of axis for each of the two translations below, and continuity allows us to return to zero displacement.

\begin{proposition}[Harmonicity and compactness of height correlations]
\label{prop:reflection-global-harmonicity}
Every locally uniform subsequential limit of \eqref{eq:normalized-pair-height-increment} is harmonic in each endpoint of a height difference away from $a,b$ and the other endpoints. For each $k\geq1$, the conditional moments \eqref{eq:conditional-point-moments} are precompact for locally uniform convergence in all marked-point coordinates, including $a,b$, and every mesh sequence has a subsequence giving such convergence simultaneously for all $k$.

For fixed $a,b$, every resulting real-valued limit $M^{(k)}$ is harmonic in each height variable away from the branch points, the other height points, and their opposite-sheet lifts. It tends to zero at either branch point, is bounded at both points above planar infinity, and satisfies
\begin{equation}
 M^{(k)}(a,b;\iota\widetilde z_1,\widetilde z_2,\ldots,\widetilde z_k)
 =-M^{(k)}(a,b;\widetilde z_1,\widetilde z_2,\ldots,\widetilde z_k).
 \label{eq:limiting-point-oddness}
\end{equation}
The same oddness holds in every variable, and $M^{(k)}=0$ for odd $k$.
\end{proposition}

\begin{proof}
Pass to a subsequence along which the normalized increment moments converge locally uniformly for every order on compact families satisfying \eqref{eq:rotation-path-neighborhoods}. Lemma~\ref{lem:reflection-endpoint-continuity} permits this by a diagonal extraction over the orders and a countable exhaustion of the configuration charts. We may start with any given subsequential limit.

\emph{Step 1. The mean-value defect.} Let $u$ be the terminal point of the first increment. Choose a lift of a small disk $B_r(u)$ avoiding the other endpoints, the remaining paths and $a,b$. For $s_\theta:=u+re^{\img\theta}$ let $\eta_\theta$ be the segment from $u$ to $s_\theta$ in this disk. Subtracting the center value from the circle average cancels the initial height of the first increment. Thus the defect in \eqref{eq:separated-mean-value-defect} takes the form
\begin{equation}
 \mathscr D_{\delta,r}:=
 \frac1{2\pi}\int_0^{2\pi}
 \mathcal M_\delta(a,b;\eta_\theta,\eta_2,\ldots,\eta_k)\,\mathrm d\theta.
 \label{eq:rotation-circular-defect}
\end{equation}
Write $\mathscr D_r$ for its limit. The other endpoint of the first increment no longer occurs. If a vertical line puts the disk strictly to its left and all the remaining paths and $a,b$ strictly to its right, we can draw the cut joining $a$ to $b$ on the right. Then \eqref{eq:line-separation-hypothesis} holds and \eqref{eq:line-separated-mean-value} gives $\mathscr D_r=0$. For any other separating line, rotate the configuration to this position. Proposition~\ref{prop:reflection-rotation} applies uniformly in $\theta$, so the limiting defect is unchanged.

\emph{Step 2. Translating one group.} Let a line $\{x:x\cdot\nu=c\}$ with unit normal $\nu$ avoid the disk, $a,b$ and all remaining paths. Suppose the disk lies in $\{x:x\cdot\nu<c\}$. Translate every path and branch point on the other side by the same distance $\lambda\geq0$, using
\begin{equation*}
 S_\lambda(x):=
 \begin{cases}
 x+\lambda\nu,&x\cdot\nu>c,\\
 x,&x\cdot\nu<c.
 \end{cases}
\end{equation*}
Continue the lifts and denote the resulting limiting defect by $\mathscr D_r(\lambda)$. It is continuous for $\lambda\geq0$ by Lemma~\ref{lem:reflection-endpoint-continuity}.

For this particular line choose a rotation sending $\nu$ to the positive horizontal direction. On each compact interval of displacements the rotated data give the same limit by \eqref{eq:rotated-increment-moments}. We may thus apply the transfer matrix in its lattice direction. If $a,b$ are on the same side, keep the cut on that side. Otherwise run it once through the intervening strip along the seam as in Figure~\ref{fig:cap-cut-seam}. The disjoint closed Jordan neighborhoods of the paths and the disk leave room to draw such a cut in their complement. Its choice does not affect the moment by \eqref{eq:two-endpoint-planar-functional}. Thus the intervening matrix is $T_{I_2}$ in the first case and $T_J$ in the second, where $J=\img\sigma_x$.

For a translation by $n\delta$, Proposition~\ref{prop:planar-transfer} and \eqref{eq:separated-matrix-coefficient} give the planar defect as the $N\to\infty$ limit of
\begin{equation*}
 \frac{\langle \mathbf w_{N,\delta},T_\tau^n \mathbf v_{N,\delta,r}\rangle}
 {\pi_1(1/\delta)^2}.
\end{equation*}
Here the vectors are those of \eqref{eq:left-right-matrix-vectors}, with the average over $\theta$ included in the left vector as in \eqref{eq:circular-observable-matrix}. The exponent $2$ in the denominator counts the two branch points, regardless of their distribution between the blocks. Corollary~\ref{cor:reflection-vector-norm} bounds the product of the norms by $C\pi_1(1/\delta)^2$.

For each mesh choose $N$ large enough that the error in this planar approximation is at most $\delta$ for all integers $0\leq n\leq \delta^{-2}$. By Proposition~\ref{prop:separated-harmonicity-analyticity}, the functions obtained by replacing $n$ with $\zeta/\delta$ as in \eqref{eq:complex-transfer-interpolation} have a holomorphic subsequential limit on $\operatorname{Re}\zeta>0$. At every $\lambda>0$, \eqref{eq:discrete-continuous-gap-error} identifies its value with the limit for $n=\lfloor\lambda/\delta\rfloor$, hence with $\mathscr D_r(\lambda)$ by local uniform convergence. The identity theorem and continuity at zero now give
\begin{equation}
 \mathscr D_r(\lambda)=0\text{ on a nonempty open interval in }(0,\infty)
 \quad\Longrightarrow\quad \mathscr D_r(0)=0.
 \label{eq:translation-identity-theorem}
\end{equation}

\emph{Step 3. Two successive translations.} We use the geometry of \cite[proof of Proposition~7.2, following (152)]{DCKLM}, including $a,b$ among the objects to be moved. Subdivide each remaining lifted path into short segments. Its height difference is the sum of the successive differences, so each term in the expansion of \eqref{eq:rotation-circular-defect} uses just one segment from each path.

For each term choose a line through $u$ staying a positive distance from all selected segments and $a,b$. To see that the subdivision can be fixed in advance, consider the unoriented directions from $u$ to $a,b$ and to one point on each selected segment. There are at most $k+1$ such directions modulo $\pi$. The midpoint of the largest gap is at angular distance at least $\pi/(2k+2)$ from all of them. As the original paths and branch points stay a positive distance from $u$, sufficiently short segments leave a uniform gap about the chosen line.

In coordinates with this line horizontal, place the origin slightly to the left of $u$. For $0<\alpha<1$ small enough the two lines $y=\pm\alpha x$ put every selected segment and branch point either in $y>\alpha|x|$ or in $y<-\alpha|x|$. For all sufficiently small $r$ the tested disk lies in $x>0$, $|y|<\alpha x$. There are only finitely many terms, so the same range of radii works for them all.

\begin{figure}[htbp]
\centering
\begin{tikzpicture}[font=\small,>=Latex,line cap=round,
  paths/.style={darkblue,very thick},branches/.style={darkblue},
  motion/.style={darkred,thick,->},guide/.style={black!55,thin}]
 \begin{scope}[scale=.98]
  \draw[guide] (-2.4,-1.68)--(2.5,1.75) node[right,black] {$y=\alpha x$};
  \draw[guide] (-2.4,1.68)--(2.5,-1.75) node[right,black] {$y=-\alpha x$};
  \draw[darkgreen,fill=darkgreen!9] (1.35,0) circle (.38);
  \fill[darkgreen] (1.35,0) circle (1.2pt) node[below=1pt] {$u$};
  \node[right,darkgreen] at (1.78,0) {$B_r(u)$};
  \fill[branches] (-1.6,1.53) circle (1.8pt) node[above] {$a$};
  \fill[branches] (1.86,-1.86) circle (1.8pt) node[right] {$b$};
  \draw[paths] (1.5,1.65) .. controls (1.69,2.13) and (1.89,1.77) .. (2.08,2.09);
  \draw[motion] (-.1,1.03)--(-.8,2.03) node[right=1pt,pos=.72] {$L(-\alpha,1)$};
  \draw[motion] (-.1,-1.03)--(-.8,-2.03) node[right=1pt,pos=.72] {$L'(-\alpha,-1)$};
 \end{scope}
 \begin{scope}[xshift=9.55cm,scale=.535]
  \draw[guide,dashed] (.68,-4.55)--(.68,4.55);
  \draw[darkgreen,fill=darkgreen!9] (1.35,0) circle (.38);
  \fill[darkgreen] (1.35,0) circle (1.1pt);
  \node[right,darkgreen] at (1.83,0) {$B_r(u)$};
  \fill[branches] (-3.28,3.93) circle (1.8pt) node[left] {$a$};
  \fill[branches] (.18,-4.26) circle (1.8pt) node[left] {$b$};
  \draw[paths] (-.18,4.05) .. controls (.01,4.53) and (.21,4.17) .. (.40,4.49);
  \draw[black!40,densely dotted] (-1.6,1.53)--(-3.28,3.93)
   (1.86,-1.86)--(.18,-4.26) (2.08,2.09)--(.40,4.49);
  \draw[black!40] (-1.6,1.53) circle (1.8pt) (1.86,-1.86) circle (1.8pt);
  \draw[black!40] (1.5,1.65) .. controls (1.69,2.13) and (1.89,1.77) .. (2.08,2.09);
 \end{scope}
\end{tikzpicture}
\caption{The disk stays fixed. Left, the upper group consists of $a$ and one selected segment, and the lower group of $b$. Each arrow is normal to one of the two lines. Right, after both translations a single line separates the disk from the other observations. The former positions are shown in gray.}
\label{fig:harmonic-translations}
\end{figure}
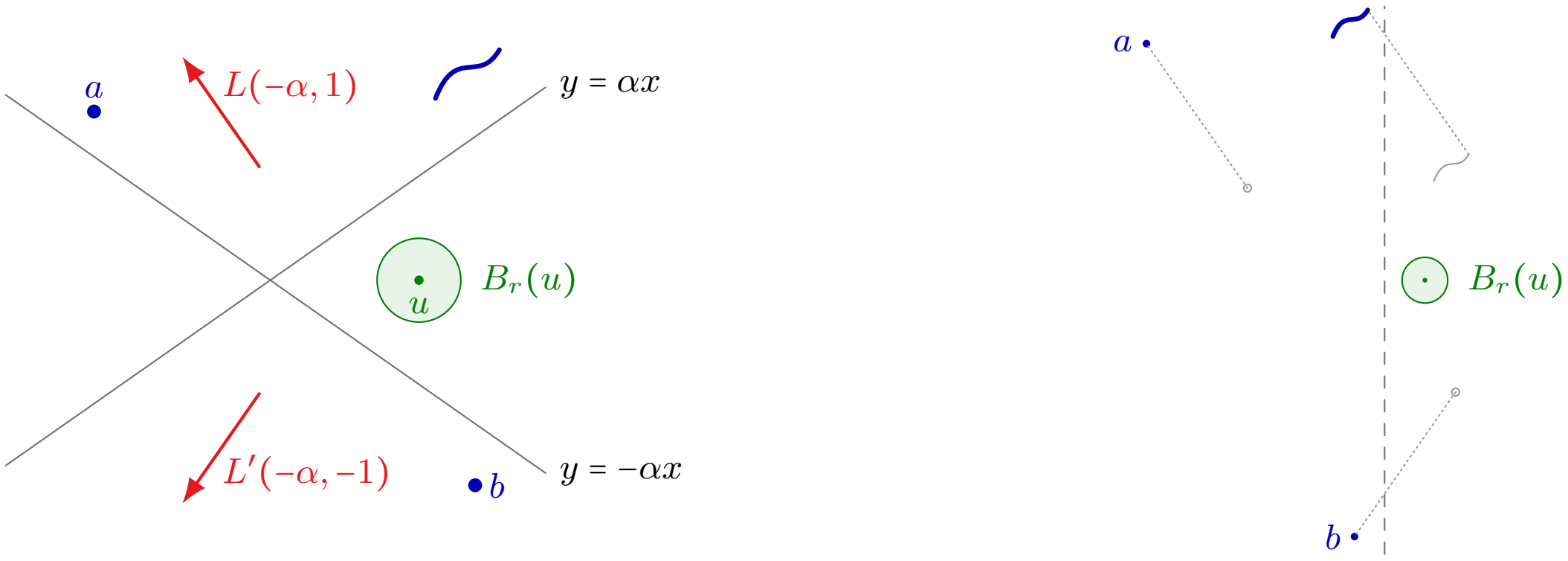

As in Figure~\ref{fig:harmonic-translations}, translate the upper group by $L(-\alpha,1)$ and the lower group by $L'(-\alpha,-1)$, with $L,L'\geq0$. These are outward normal displacements for the two lines. The first keeps the upper group above the second line, since
\begin{equation*}
 (y+L)+\alpha(x-\alpha L)=y+\alpha x+(1-\alpha^2)L>0.
\end{equation*}
For $L,L'$ large enough both groups lie strictly to the left of the disk, so Step~1 gives a vanishing defect. Fix any such $L$ and apply \eqref{eq:translation-identity-theorem} in $L'$ to return the lower group to its initial position. The defect still vanishes for all sufficiently large $L$. Apply \eqref{eq:translation-identity-theorem} again in $L$, using the rotation appropriate to the other normal. This proves the mean-value identity for each term, hence for their sum. The continuous limit is harmonic in $u$.

\emph{Step 4. From increments to point heights.} A simple closed curve surrounding $a$ but not $b$ lifts to a path from one sheet to the other. Choose disjoint nested Jordan curves $\gamma_i$ through $z_i$, each enclosing $a$ but not $b$. For instance, map the marked points by a planar diffeomorphism to a configuration with $a$ at the origin, the $z_i$ on distinct concentric circles and $b$ outside them all, then pull the circles back. By \eqref{eq:height-oddness} the height difference along the lift starting at $\widetilde z_i$ is $-2H_\delta(\widetilde z_i)$. Subdivide each curve into $m_i\geq2$ proper arcs $\eta_{i,j}$ with their induced lifts. Expanding the product gives
\begin{equation}
 \begin{split}
 &\frac{\phi_\delta[a\leftrightarrow b]}{\pi_1(1/\delta)^2}
 M_\delta^{(k)}(a,b;\widetilde z_1,\ldots,\widetilde z_k)\\
 &\quad=\left(-\frac12\right)^k
 \sum_{j_1=1}^{m_1}\cdots\sum_{j_k=1}^{m_k}
 \mathcal M_\delta(a,b;\eta_{1,j_1},\ldots,\eta_{k,j_k}).
 \end{split}
 \label{eq:point-moment-increment-representation}
\end{equation}
Only one arc from each curve occurs in a summand. These disjoint arcs admit disjoint Jordan neighborhoods avoiding $a,b$, and the cut can be drawn in their complement separately in each summand. The construction persists locally as the marked points vary. Thus the left-hand side converges locally uniformly along our subsequence. Its prefactor converges by the case $k=0$ of Lemma~\ref{lem:reflection-endpoint-continuity} and is bounded above and away from zero on compact sets by \eqref{eq:two-point-one-arm-comparison}. Dividing proves simultaneous compactness of the conditional moments.

To test harmonicity in $z_1$, use the curves only for $i\geq2$, choosing them to avoid a small disk about $z_1$. Subtracting the center value from the circle average leaves precisely the local increment in \eqref{eq:rotation-circular-defect} in the first variable. Steps~1--3 apply to every term. Division by the limiting prefactor preserves harmonicity since it depends only on $a,b$. The bounds at the branch points and at infinity follow from \eqref{eq:point-height-branch-bound} and \eqref{eq:point-height-infinity-bound}. Finally \eqref{eq:height-oddness} gives \eqref{eq:limiting-point-oddness}, and reversing all loop signs makes the odd moments vanish.

For arbitrary increments with pairwise distinct projected endpoints, expand the product by choosing one height from each factor. The normalized moment is then a linear combination of the point moments just treated, multiplied by the prefactor in \eqref{eq:point-moment-increment-representation}. This proves the asserted harmonicity independently of the original choice of paths.
\end{proof}

\section{Local fusion in the law conditioned on a connection}
\label{sec:reflection-fusion}

Harmonicity leaves open the behavior of a moment when two of its arguments meet. We show that its singular part is the ordinary logarithmic covariance of these two heights times the moment of the remaining heights. This relation between orders $k$ and $k-2$ will give the induction in Section~\ref{sec:gaussian-correlations}. The comparison follows the strategy of \cite[Section~23]{DCKLM}. Here an open circuit around the two nearby points allows us to remove the conditioning on $a\leftrightarrow b$ in its interior.

\subsection{The ordinary covariance in a wired domain}

Let $D$ be the domain bounded by a simple primal circuit, with the boundary wired. Identifying primal sites with even faces gives the even domain of \cite[Definition~14.2]{DCKLM}. Give its medial loops independent symmetric signs and set the height on the boundary to zero. This is the ordinary height with $\mathbf a=\mathbf b=1$ and $\mathbf c=2$ of \cite[Section~14.4]{DCKLM}. Averaging the signs shows that its covariance $X_D(z,y)$ is the expected number of loops enclosing both $z$ and $y$. Set $X_D(z,y):=0$ if either point lies outside $D$ or $D=\varnothing$.

We use two properties of $X_D$. It is increasing under inclusion of domains by \cite[Lemmas~20.7 and~20.10]{DCKLM}. Moreover, the proof of \cite[Lemma~23.4, equations~(404)--(407)]{DCKLM} bounds its increment by a constant when the radius of a ball centered at $y$ increases by a fixed factor, uniformly in the two faces. Here and below we take the largest even domain in a ball or box, with the empty set allowed. Comparing inscribed and circumscribed balls and summing these increments gives, for $\delta\leq s\leq R$,
\begin{equation}
 0\leq X_{\Lambda_R(y)}(z,y)-X_{\Lambda_s(y)}(z,y)
 \leq C\bigl(1+\log(R/s)\bigr).
 \label{eq:wired-covariance-log-Lipschitz}
\end{equation}

\subsection{The finite-mesh collision estimate}

Fix $k\geq2$ and distinct $a,b,y,z_3,\ldots,z_k$ and choose $R>0$ so that $B_{4R}(y)$ avoids $a,b,z_3,\ldots,z_k$. For $0<|z-y|<R/10$, take $\widetilde z,\widetilde y$ on the same local sheet over $B_R(y)$ and arbitrary lifts of the other points. Write $P:=\prod_{i=3}^k H_\delta(\widetilde z_i)$, with $P=1$ when $k=2$.

\begin{theorem}[Fusion of two signed heights]
\label{thm:reflection-fusion}
For all sufficiently small $\delta<|z-y|/10$, the following estimate holds
\begin{equation}
 \left|\E_{\delta,a\leftrightarrow b}[H_\delta(\widetilde z)H_\delta(\widetilde y)P]
 -X_{\Lambda_R(y)}(z,y)\E_{\delta,a\leftrightarrow b}[P]\right|\leq C,
 \label{eq:finite-reflection-fusion}
\end{equation}
where $C$ is independent of $z$ and $\delta$ and uniform on compact families of the fixed distinct points with the stated separation. The estimate also holds for products of differences of the remaining heights, provided their endpoints satisfy the same separation conditions.
\end{theorem}

\begin{proof}
\emph{Isolating the two heights.} Explore from the exterior to find the outermost open primal circuit surrounding $y$ in $B_R(y)$. Denote its interior by $D$, taking $D=\varnothing$ on failure. The explored exterior determines whether $a\leftrightarrow b$, since each part of a connecting path inside $D$ can be replaced by an arc of the circuit. Thus, even after conditioning on $a\leftrightarrow b$, the interior has the wired FK law.

Write $H_o$ for the contribution of loops outside the circuit, taking $H_o=H_\delta$ on failure. All remaining observation points are outside $B_{4R}(y)$. Since the labels $D_\ell^\pm$ depend only on $\ell,a,b$, these exterior loops and their signs determine $P$. The interior contribution at either point is centered and vanishes if the point lies outside $D$. A loop inside $D$ enclosing both points contributes the same sign at their chosen lifts, since its bounded interior lies in $B_R(y)$. Averaging the interior signs and configuration therefore gives
\begin{equation}
 \begin{split}
 \E_{\delta,a\leftrightarrow b}[H_\delta(\widetilde z)H_\delta(\widetilde y)P]
 &=\E_{\delta,a\leftrightarrow b}[X_D(z,y)P]\\
 &\quad+\E_{\delta,a\leftrightarrow b}[H_o(\widetilde z)H_o(\widetilde y)P].
 \end{split}
 \label{eq:reflection-random-domain-split}
\end{equation}

\emph{Replacing the random domain by a box.} Let $r_D$ be the supremum of the radii $s\in[\delta,R]$ for which $\Lambda_s(y)\subset D$, setting $r_D=\delta$ if there is no such radius. Monotonicity and \eqref{eq:wired-covariance-log-Lipschitz} bound $X_{\Lambda_R(y)}-X_D$ between zero and $C(1+\log(R/r_D))$. Indeed, use the inner box of radius $r_D/2$ if $r_D\geq2\delta$. Otherwise use $X_D\geq0$ and the bounded number of faces at scale $\delta$.

For $\delta\leq s\leq R/8$, the event $r_D<s$ precludes an open circuit surrounding $B_{2s}(y)$ in $B_R(y)\setminus B_{2s}(y)$. This absence is decreasing, so FKG and the crossing estimates on successive annuli give
\begin{equation*}
 \phi_\delta[r_D<s\mid a\leftrightarrow b]\leq C(s/R)^c.
\end{equation*}
Hence $\log(R/r_D)$ has bounded second moment, and
\begin{equation}
 \E_{\delta,a\leftrightarrow b}\bigl[(X_D(z,y)-X_{\Lambda_R(y)}(z,y))^2\bigr]\leq C.
 \label{eq:conditioned-random-covariance}
\end{equation}
Since the covariances depend only on the edges, we may replace $P$ by its sign average in the first term of \eqref{eq:reflection-random-domain-split}. This average has bounded second moment by Lemma~\ref{lem:separated-height-sign-average}. Cauchy--Schwarz and \eqref{eq:conditioned-random-covariance} now yield
\begin{equation}
 \left|\E_{\delta,a\leftrightarrow b}[(X_D-X_{\Lambda_R(y)})P]\right|\leq C.
 \label{eq:reflection-covariance-factorization}
\end{equation}

\emph{Bounding the exterior term.} In \eqref{eq:point-height-pairing-bound}, only the pair $z,y$ can involve arbitrarily small loops, by \eqref{eq:pair-loop-detection}. At most two loops contributing to $H_o(\widetilde y)$ lie in $B_R(y)$. Indeed, if there were three, take three consecutive ones in nesting order around $y$. The regions on the two sides of the middle loop have opposite types, so one is a primal cluster region between two consecutive loops. A curve in that region winding once around $y$ retracts onto a closed walk of open edges by Subsection~\ref{sec:cluster-regions}. This walk contains an open circuit around $y$ in $B_R(y)$ enclosing the innermost of the three loops. That loop would then lie in $D$, a contradiction.

Every other loop contributing to $H_o(\widetilde y)$ either surrounds $y$ and leaves $B_R(y)$ or encloses both $a,b$. Its diameter is at least $\min\{R,|a-b|\}$. Thus for a fixed disk $K$ containing all marked points and some $\rho>0$ independent of $z,\delta$, every pair count is at most $2+N_{K,\rho}$. Lemma~\ref{lem:conditioned-fixed-diameter-loops} gives
\begin{equation}
 \left|\E_{\delta,a\leftrightarrow b}[H_o(\widetilde z)H_o(\widetilde y)P]\right|\leq C.
 \label{eq:reflection-exterior-loop-bound}
\end{equation}
Together with \eqref{eq:reflection-random-domain-split} and \eqref{eq:reflection-covariance-factorization}, this proves \eqref{eq:finite-reflection-fusion}. The assertion for differences follows by multilinearity.
\end{proof}

\subsection{Logarithmic singularities of subsequential moments}

Let $M^{(j)}$ be simultaneous locally uniform subsequential limits of \eqref{eq:conditional-point-moments} as in Proposition~\ref{prop:reflection-global-harmonicity}, with $M^{(0)}=1$. We suppress $a,b$ in their arguments.

\begin{corollary}[Collision formula for limiting moments]
\label{cor:limiting-point-collision}
Fix distinct $a,b,z_2,\ldots,z_k$ and lifts of the height points. As $\widetilde z\to\widetilde z_2$, we have
\begin{equation}
 M^{(k)}(\widetilde z,\widetilde z_2,\ldots,\widetilde z_k)
 =-\frac1{\pi^2}\log|z-z_2|\,
 M^{(k-2)}(\widetilde z_3,\ldots,\widetilde z_k)+O(1).
 \label{eq:limiting-same-sheet-collision}
\end{equation}
As $\widetilde z\to\iota\widetilde z_2$, the logarithmic coefficient changes sign. The remainders are uniform in the subsequence and on compact families of the fixed distinct points.
\end{corollary}

\begin{proof}
Set $y:=z_2$ and choose $R$ as above. To determine the coefficient of $X_{\Lambda_R(y)}$, take two distinct reference points $u,v$ outside $B_{4R}(y)$. In the ordinary full plane, the same circuit decomposition gives
\begin{equation*}
 \E_\delta[(h_\delta(z)-h_\delta(u))(h_\delta(y)-h_\delta(v))]
 =X_{\Lambda_R(y)}(z,y)+O(1).
\end{equation*}
Indeed, the interior term is unchanged, with the unconditioned bound on $r_D$. An exterior loop surviving the sign average separates $z$ from $u$ and $y$ from $v$. Unless it surrounds $z,y$ in $B_R(y)$, it has diameter bounded below by a fixed positive constant. At most two loops surround $z,y$ in $B_R(y)$ outside the circuit, as above. All other surviving exterior loops meet $[y,v]$ and have bounded expected count by Remark~\ref{rem:loop-cover}.

For fixed $z\ne y$, Theorem~\ref{thm:DCKLM-full-plane-input} gives the limit of this ordinary covariance as $-\pi^{-2}\log|z-y|+O(1)$, since the three distances involving the reference points stay bounded away from zero. Consequently, we obtain
\begin{equation}
 \limsup_{\delta\downarrow0}
 \left|X_{\Lambda_R(y)}(z,y)+\frac1{\pi^2}\log|z-y|\right|\leq C
 \qquad(0<|z-y|<R/10).
 \label{eq:wired-covariance-collision-coefficient}
\end{equation}
In \eqref{eq:finite-reflection-fusion} we may therefore replace $X_{\Lambda_R(y)}$ by $-\pi^{-2}\log|z-y|$ at a bounded cost in the limit, since $|\E_{\delta,a\leftrightarrow b}[P]|\leq C$ by Lemma~\ref{lem:separated-height-sign-average}. Taking the subsequential mesh limit first at each fixed $z\ne y$ gives \eqref{eq:limiting-same-sheet-collision} with a bound independent of $z$. The other lift follows from \eqref{eq:limiting-point-oddness}.
\end{proof}

\section{Proof of the Gaussian limits on the double cover}
\label{sec:gaussian-correlations}

\subsection{Uniqueness of the subsequential moment limits}
\label{sec:Gaussian-uniqueness-proof}

\begin{proof}[Proof of Theorem~\ref{thm:separated-reflection-Gaussian}]
Take any sequence of meshes tending to zero. By Proposition~\ref{prop:reflection-global-harmonicity}, pass to a subsequence along which the moments converge locally uniformly in all marked points, simultaneously for every order. Fix $a,b$ and denote the limits by $M^{(k)}$. Odd moments vanish. We prove the Wick formula for even $k$ by induction from $M^{(0)}=1$.

Suppose the formula holds at order $k-2$. Group the pairings of $\{1,\ldots,k\}$ according to the partner $j$ of $1$. By induction, summing over the remaining pairs gives the moment of order $k-2$ with the arguments $1,j$ omitted. Hence the difference between the limiting moment and the Wick formula is
\begin{equation}
 \begin{split}
 D(\widetilde z)
 &:=M^{(k)}(\widetilde z,\widetilde z_2,\ldots,\widetilde z_k)\\
 &\quad-\sum_{j=2}^k G_{a,b}(\widetilde z,\widetilde z_j)
 M^{(k-2)}\bigl((\widetilde z_i)_{2\leq i\leq k,\ i\ne j}\bigr).
 \end{split}
 \label{eq:Wick-uniqueness-difference}
\end{equation}
By Proposition~\ref{prop:reflection-global-harmonicity} and the formula \eqref{eq:explicit-reflection-Green} for $G_{a,b}$, this difference is harmonic away from the branch points, the two points above planar infinity and the two lifts of each $z_j$. Oddness under sheet exchange gives
\begin{equation}
 D(\iota\widetilde z)=-D(\widetilde z),
 \label{eq:Wick-difference-oddness}
\end{equation}
since $w(\iota\widetilde z)=-w(\widetilde z)$ and \eqref{eq:limiting-point-oddness} holds.

We check that all these punctures are removable. Near $\widetilde z_j$, the function $w-w(\widetilde z_j)$ has a simple zero in the local coordinate $z-z_j$, while $w+w(\widetilde z_j)$ stays away from zero. Substituting in~\eqref{eq:explicit-reflection-Green} gives
\begin{equation}
 G_{a,b}(\widetilde z,\widetilde z_j)=-\frac1{\pi^2}\log|z-z_j|+O(1)
 \qquad(\widetilde z\to\widetilde z_j).
 \label{eq:Wick-kernel-local-singularity}
\end{equation}
Only the $j$th summand of \eqref{eq:Wick-uniqueness-difference} is singular there. By Corollary~\ref{cor:limiting-point-collision} its logarithmic term is exactly that of $M^{(k)}$. The cancellation gives $D=O(1)$ near $\widetilde z_j$, and \eqref{eq:Wick-difference-oddness} gives the same bound near $\iota\widetilde z_j$. At the remaining punctures $M^{(k)}$ is bounded by Proposition~\ref{prop:reflection-global-harmonicity}. Each kernel tends to zero at $w=0,\infty$ and has finite limits at $w=\pm1$, the points above planar infinity by \eqref{eq:cover-projection-in-w}.

The removable singularity theorem \cite[Theorem~2.3]{ABR}, applied in the coordinate $w$ and in $1/w$ near infinity, now extends $D$ harmonically to the whole covering sphere. On this compact connected surface the maximum principle \cite[Theorem~1.8]{ABR} makes $D$ constant. By \eqref{eq:Wick-difference-oddness} the constant equals its negative, hence vanishes. This proves the induction step.

All subsequential limits agree. Local precompactness therefore gives \eqref{eq:reflection-Wick-limit} along the full family, locally uniformly also in $a,b$. The assertion for differences follows by multilinearity.
\end{proof}

\subsection{Spatial averages and the two height extensions}
\label{sec:smeared-reflection}

\begin{proof}[Proof of Corollary~\ref{cor:smeared-reflection-Gaussian}]
Theorem~\ref{thm:separated-reflection-Gaussian} gives the limit at distinct points. To integrate it we need a bound near the diagonals, where several integration points can approach one another. We first use the facewise constant extension of \eqref{eq:reflection-smearing}.

\emph{Loops shared by two heights.} For height-face centers $z,z'\in\delta\mathbb Z^{2,\tssquare}$ in a compact set $K$ away from $a,b$, the number of loops contributing to both heights is
\begin{equation*}
 L_\delta(z,z'):=\sum_{\ell\in\mathcal L_\delta}|d_\ell(\widetilde z)d_\ell(\widetilde z')|.
\end{equation*}
We claim that for $1\leq \alpha<\infty$, with $\log^+ t:=\max\{0,\log t\}$,
\begin{equation}
 \bigl(\E_{\delta,a\leftrightarrow b}[L_\delta(z,z')^{\alpha}]\bigr)^{1/\alpha}
 \leq C_{\alpha}\left(1+\log^+\frac1{|z-z'|\vee\delta}\right).
 \label{eq:pair-loop-log-moments}
\end{equation}
Choose $R\in(0,1)$ with $8R<\min\{|a-b|,\dist(K,\{a,b\})\}$. Every contributing loop meets $[a,z]$ by \eqref{eq:pair-loop-detection}. Lemma~\ref{lem:conditioned-fixed-diameter-loops}, applied to a closed disk containing $K$ and $a$, thus bounds the $L^{\alpha}$ norm of the count with diameter at least $R$.

A contributing loop of diameter less than $R$ cannot enclose both branch points. Hence it encloses $z,z'$ and has diameter at least $|z-z'|$. Consider the loops of diameter in $[r,2r)$ for $r=2^{-j}R\geq\delta$, $j\geq1$. Each lies in $B_{2r}(z)$. By \eqref{eq:loop-cover} in Remark~\ref{rem:loop-cover} with $d=r$, the number of such loops is bounded by
\begin{equation*}
 \sum_{x:\,U_x\cap B_{2r}(z)\ne\varnothing} N_\delta(U_x,V_x).
\end{equation*}
The ratio of the covering radius $2r$ to the diameter threshold $r$ is always two, so the number of centers is bounded independently of $r$. All outer disks lie in $B_{3R}(z)$, away from the branch points. Corollary~\ref{cor:conditioned-crossing-moments} therefore bounds the $L^{\alpha}$ norm of this sum uniformly in $r,\delta$. Figure~\ref{fig:pair-loop-scales} illustrates the count.

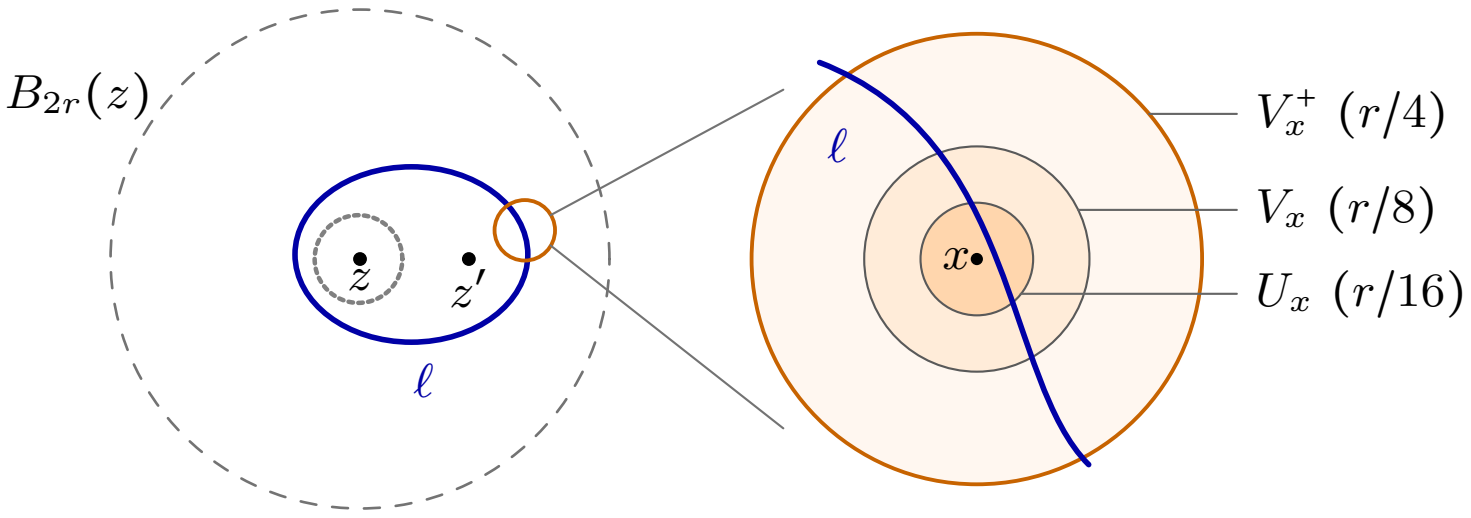
\begin{figure}[!htb]
\centering
\begin{tikzpicture}[font=\small,line cap=round,line join=round,
  shared/.style={draw=blue!65!black,line width=1.05pt},
  disk/.style={draw=black!55,dashed,line width=.5pt}]
 \begin{scope}[shift={(0,0)}]
  \draw[disk] (0,0) circle[radius=1.65];
  \node[anchor=east] at (-1.25,1.08) {$B_{2r}(z)$};
  \draw[shared] (.34,.03) ellipse[x radius=.77,y radius=.58];
  \draw[black!50,densely dotted,line width=.85pt] (-.01,0) circle[radius=.29];
  \fill (0,0) circle[radius=1.3pt] node[below,inner sep=1.8pt] {$z$};
  \fill (.72,0) circle[radius=1.3pt] node[below,inner sep=1.8pt] {$z'$};
  \node[blue!65!black] at (.42,-.80) {$\ell$};
  \draw[orange!78!black,line width=.72pt] (1.09,.19) circle[radius=.20];
  \draw[black!55,thin] (1.26,.29)--(2.80,1.12);
  \draw[black!55,thin] (1.26,.09)--(2.80,-1.12);
 \end{scope}
 \begin{scope}[shift={(4.08,0)}]
  \filldraw[fill=orange!6,draw=orange!78!black,line width=.72pt] (0,0) circle[radius=1.49];
  \filldraw[fill=orange!15,draw=black!65] (0,0) circle[radius=.745];
  \filldraw[fill=orange!32,draw=black!65] (0,0) circle[radius=.3725];
  \draw[shared] (.74,-1.36) .. controls (.18,-.80) and (.28,.79) .. (-1.04,1.30);
  \fill (0,0) circle[radius=1.15pt] node[left,inner sep=1.0pt] {$x$};
  \draw[black!60] (1.14,.96)--(1.72,.96) node[right,text=black] {$V_x^+\ (r/4)$};
  \draw[black!60] (.67,.325)--(1.72,.325) node[right,text=black] {$V_x\ (r/8)$};
  \draw[black!60] (.29,-.23)--(1.72,-.23) node[right,text=black] {$U_x\ (r/16)$};
  \node[blue!65!black] at (-.92,.75) {$\ell$};
 \end{scope}
\end{tikzpicture}
\caption{A loop of diameter in $[r,2r)$ enclosing both points lies in $B_{2r}(z)$. The dotted loop encloses only $z$. The enlargement shows one grid disk $U_x$ met by $\ell$. Since $V_x$ has diameter $r/4$, the blue arc has to leave it and contributes at least one excursion to $N_\delta(U_x,V_x)$.}
\label{fig:pair-loop-scales}
\end{figure}

Only scales with $2r>|z-z'|$ can contribute. The remaining loops of diameter less than $2\delta$ lie in $B_{2\delta}(z)$ and are bounded in number deterministically. Summing the $L^{\alpha}$ norms over at most $C(1+\log^+(1/(|z-z'|\vee\delta)))$ scales proves \eqref{eq:pair-loop-log-moments}. Replacing face centers by points in their cells changes $|z-z'|\vee\delta$ by at most a constant factor.

\emph{Integrating the correlations.} Write $k=2m$. Average the signs as in \eqref{eq:point-height-pairing-bound}, which applies also to repeated cells by the same expansion. H\"older's inequality with exponent $m$ for the $m$ pair counts and \eqref{eq:pair-loop-log-moments} give, off the projected diagonals,
\begin{equation*}
 \left|\E_{\delta,a\leftrightarrow b}\left[\prod_{i=1}^{2m}H_\delta(\widetilde z_i)\right]\right|
 \leq C_m\sum_\pi\prod_{\{i,j\}\in\pi}
 \left(1+\log^+\frac1{|z_i-z_j|}\right).
\end{equation*}
Each product is integrable on $K^{2m}$, since its pairs use disjoint variables and $\int_0^1 r\log(1/r)\,\mathrm dr<\infty$.

Take bounded test functions $f_i$ with supports in $K$, each with its chosen local lift. We allow repetitions and set the integrand to zero where a test function vanishes. At fixed mesh the cell sums are finite and the heights on $K$ are bounded by the number of medial edges in a disk containing $K$ and $a$. Fubini therefore gives
\begin{equation*}
 \E_{\delta,a\leftrightarrow b}\left[\prod_{i=1}^{2m}H_\delta(f_i)\right]
 =\int_{K^{2m}}\left(\prod_{i=1}^{2m} f_i(z_i)\right)
 \E_{\delta,a\leftrightarrow b}\left[\prod_{i=1}^{2m}H_\delta(\widetilde z_i)\right]
 \,\mathrm dz_1\cdots\mathrm dz_{2m}.
\end{equation*}
Almost every tuple has distinct projections, even for overlapping supports or opposite sheets. There the inner expectation converges by Theorem~\ref{thm:separated-reflection-Gaussian}. The preceding integrable bound allows passage to the limit by dominated convergence. Writing $\widetilde x_i$ for the lift chosen for $f_i$, Fubini factors each pairing integral into a product of covariances, giving
\begin{equation*}
 \lim_{\delta\downarrow0}\E_{\delta,a\leftrightarrow b}\left[\prod_{i=1}^{2m}H_\delta(f_i)\right]
 =\sum_\pi\prod_{\{i,j\}\in\pi}
 \iint f_i(x)f_j(y)G_{a,b}(\widetilde x_i,\widetilde y_j)\,\mathrm dx\,\mathrm dy.
\end{equation*}
These are the Wick moments with covariance \eqref{eq:smeared-reflection-covariance}, which is positive semidefinite as a limit of covariance matrices. Odd moments vanish. The argument also applies to moving branch points and fixed-radius disks as in the statement, since the bounds are uniform on the common compact supports, the lifts are continued locally and the disk indicators converge almost everywhere. Each real linear combination therefore converges in moments to a centered Gaussian, hence also in law by moment determinacy. Cram\'er--Wold gives joint convergence. Agreement on overlapping sheets and the sign change on exchanging lifts follow from the corresponding discrete identities.

\emph{Changing the height extension.} Couple the cluster-region and facewise constant extensions using the same loops and signs. Their difference $\Delta H_\delta(x)$ is a sum of terms from loops meeting $B_{C\delta}(x)$, since the segment to the cell center has length $O(\delta)$. The number of these loops is bounded deterministically. In the sign average of $\Delta H_\delta(x)\Delta H_\delta(y)$ only loops meeting both neighborhoods survive. For $|x-y|>4C\delta$, such a loop precludes an open primal circuit surrounding $B_{C\delta}(x)$ inside $B_{|x-y|/2}(x)$. FKG bounds the probability of this decreasing event under $a\leftrightarrow b$ by its unconditioned probability. The crossing bounds on disjoint annuli therefore give, for some $\vartheta>0$,
\begin{equation}
 \left|\E_{\delta,a\leftrightarrow b}[\Delta H_\delta(x)\Delta H_\delta(y)]\right|
 \leq C\left(\frac{\delta}{|x-y|\vee\delta}\right)^{\vartheta}.
 \label{eq:cluster-region-cell-comparison}
\end{equation}
At shorter distances the deterministic bound suffices. The right-hand side tends to zero off the diagonal and is uniformly bounded. Integration against $f(x)f(y)$ gives $\int f\Delta H_\delta\to0$ in $L^2$ as $\delta\downarrow0$, also for the moving disks. Since $|\int f\Delta H_\delta|\leq C\|f\|_1$, convergence holds in every finite $L^{\alpha}$. H\"older's inequality applied to the difference of products transfers the joint moment limits, and convergence in probability transfers the joint law.
\end{proof}

\begin{proof}[Proof of Theorem~\ref{thm:intro-odd}]
By Corollary~\ref{cor:smeared-reflection-Gaussian}, it suffices to identify the covariance of the field defined in Subsection~\ref{sec:intro-double-cover}. For a bounded measurable function $\psi$ on $\mathbb C$, the change of variables $u=w(\widetilde x)$ gives
\begin{equation*}
 \int_{\mathbb C}\psi(u)\big(f_w(u)-f_w(-u)\big)\,\mathrm du
 =\int_U f(x)\big(\psi(w(\widetilde x))-\psi(-w(\widetilde x))\big)\,\mathrm dx.
\end{equation*}
Apply this identity in each variable of the covariance integral in~\eqref{e.GFF_cov}, first truncating the logarithm and then removing the truncation by local integrability. Writing $u=w(\widetilde x)$ and $v=w(\widetilde y)$, we obtain the covariance kernel
\begin{equation*}
 -\frac1{2\pi^2}\big(2\log|u-v|-2\log|u+v|\big)
 =\frac1{\pi^2}\log\left|\frac{u+v}{u-v}\right|
 =G_{a,b}(\widetilde x,\widetilde y).
\end{equation*}
Integrating against $f(x)g(y)\,\mathrm dx\,\mathrm dy$ thus gives~\eqref{eq:smeared-reflection-covariance}. Since both families are centered Gaussian, they have the same joint laws.
\end{proof}

\emph{The ordinary disk observables.} For the ordinary height fix the same additive constant at a common face center. The proof of \eqref{eq:cluster-region-cell-comparison} applies without conditioning. It remains to justify the moving centers in \eqref{eq:fixed-radius-ordinary-expectation}. Let $D_\delta$ be the difference of the moving and limiting profiles $F_\delta,F$ used there. It has integral zero, is uniformly bounded on a common closed disk $K$ containing the supports, and tends to zero almost everywhere. Use the cluster-region extension. A loop missing $K$ has constant interior indicator on $K$, so contributes zero to $\int D_\delta h_\delta$. Among loops meeting $K$, the expected number enclosing $x,y$ is at most $C_K(1+\log^+(1/|x-y|))$. Indeed, the proof of \eqref{eq:pair-loop-log-moments} applies to the small loops with \eqref{eq:buffered-FK-interface-moment} in place of \eqref{eq:conditioned-far-counts}, and Remark~\ref{rem:loop-cover} bounds the number of large loops meeting $K$ in expectation. Averaging the signs gives
\begin{equation*}
 \E_\delta\!\left[\left|\int D_\delta h_\delta\right|^2\right]
 \leq C_K\iint_{K^2}|D_\delta(x)D_\delta(y)|
 \left(1+\log^+\frac1{|x-y|}\right)\,\mathrm dx\,\mathrm dy.
\end{equation*}
The right-hand side tends to zero by dominated convergence. Together with the extension comparison and $|e^{\img u}-e^{\img v}|\leq |u-v|$, this gives \eqref{eq:ordinary-M-formula} for the moving profiles in Subsection~\ref{sec:vertex-normalization-cancellation}.

\small
\bibliographystyle{amsplain}
\begingroup
\raggedbottom
\providecommand{\bysame}{\leavevmode\hbox to3em{\hrulefill}\thinspace}
\providecommand{\MR}{\relax\ifhmode\unskip\space\fi MR }
\providecommand{\MRhref}[2]{\href{http://www.ams.org/mathscinet-getitem?mr=#1}{#2}
}
\providecommand{\href}[2]{#2}

\endgroup

\end{document}